\documentclass[11pt]{amsart}
\newif\ifmarginalia
\marginaliatrue  %
\newif\ifnathanmarginalia \nathanmarginaliatrue  %
\newif\ifchatmarginalia   \chatmarginaliatrue    %
\usepackage[T1]{fontenc}
\usepackage{lmodern,microtype,amsmath,amssymb,amsthm,mathtools,mathrsfs}
\usepackage[letterpaper,margin=1in]{geometry}
\usepackage{booktabs,array,enumerate,paracol,longtable}
\usepackage{xcolor,colortbl}
\newcommand{\TableGroupRule}{%
  \arrayrulecolor{black!35}\midrule[.35pt]\arrayrulecolor{black}}
\usepackage[textsize=tiny]{todonotes}
\newcommand{\nathan}[1]{\todo[size=\tiny,color=green!30]{#1 \\ \hfill --- N.}}

\usepackage{graphicx,tikz}
\usepackage{etoolbox}
\makeatletter
\ifmarginalia
  \usepackage{trimclip,zref-savepos,zref-abspage}
  \IfFileExists{T1ComicNeue-TLF.fd}
    {\def\PNS@nathanfont{\fontfamily{ComicNeue-TLF}\selectfont}}
    {\let\PNS@nathanfont\relax}
  \zref@addprop{savepos}{abspage}
  \newcount\PNS@nathannote
  \newcount\PNS@chatnote
  \newdimen\PNS@L
  \newdimen\PNS@R
  \newdimen\PNS@shift
  \newdimen\PNS@y
  \newdimen\PNS@width
  \PNS@width=\dimexpr1in-14pt\relax
  \def\PNS@nearest{\ifdim\zposx{\PNS@id}sp<.5\paperwidth L\else R\fi}
  \pgfkeys{/PNSmargin/.cd,
    left/.code={\def\PNS@side{L}}, right/.code={\def\PNS@side{R}},
    auto/.code={\edef\PNS@side{\PNS@nearest}},
    nathanm/.search also={/PNSmargin}, chatm/.search also={/PNSmargin}}
  \newcount\PNS@x
  \newcommand{\PNS@portrait}[3]{%
    \clipbox{#3}{\includegraphics[width=#2pt,height=104pt]{figures/marginalia/print/#1.png}}}
  \newcommand{\PNS@row}[5]{%
    \PNS@x=0\relax
    \@for\PNS@name:=#5\do{%
      \csedef{PNS@pose@\PNS@name}{\noexpand\PNS@portrait{#2}{#3}{%
        \the\PNS@x pt #4pt \the\numexpr#3-52-\PNS@x\relax pt \the\numexpr52-#4\relax pt}}%
      \pgfkeys{/PNSmargin/#1/\PNS@name/.ecode={\noexpand\def\noexpand\PNS@pose{\PNS@name}}}%
      \advance\PNS@x by 52\relax}}
  \PNS@row{nathanm}{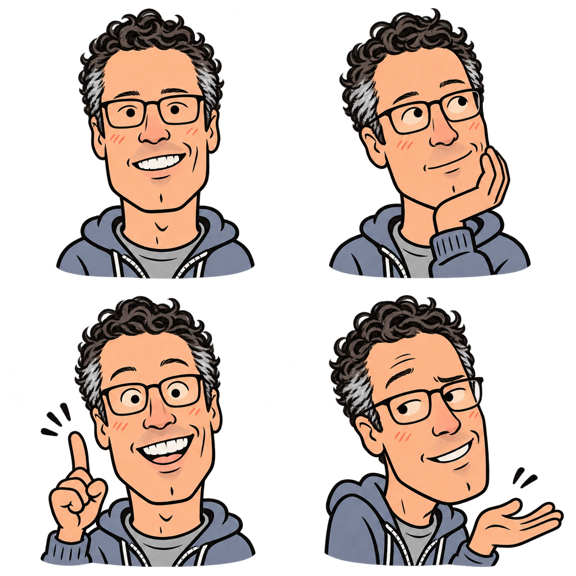}{104}{52}{smile,think}
  \PNS@row{nathanm}{nathan-closeups}{104}{0}{idea,shrug}
  \PNS@row{nathanm}{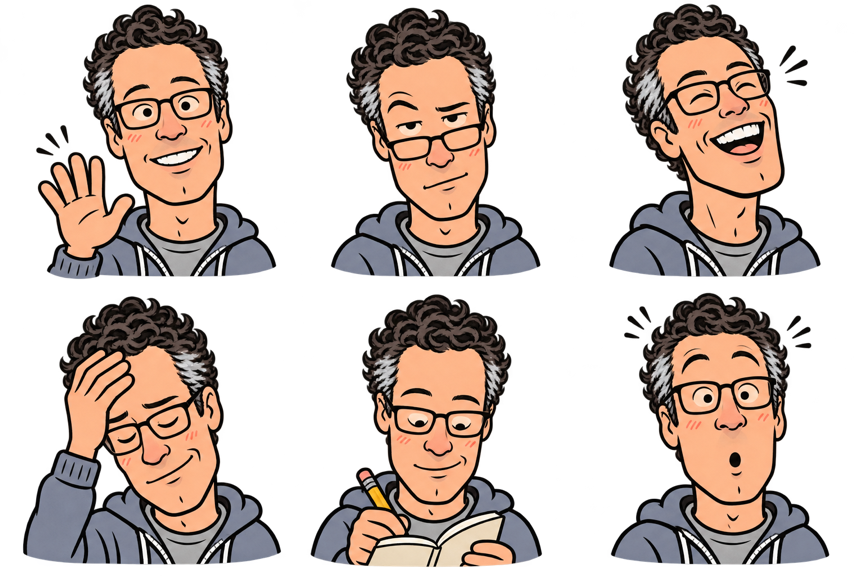}{156}{52}{wave,deadpan,laugh}
  \PNS@row{nathanm}{nathan-expressions}{156}{0}{facepalm,write,surprise}
  \PNS@row{nathanm}{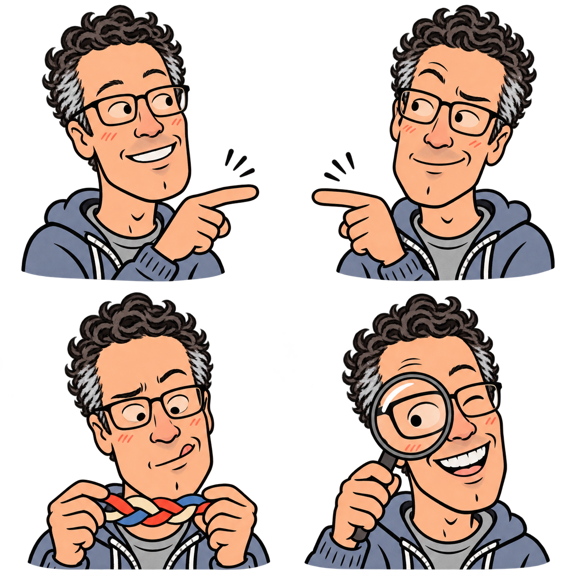}{104}{52}{pointright,pointleft}
  \PNS@row{nathanm}{nathan-gestures}{104}{0}{braid,inspect}
  \newcommand{\PNS@pose@computing}{\includegraphics[width=52pt]{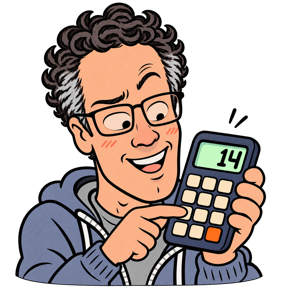}}
  \newcommand{\PNS@pose@hearts}{\includegraphics[width=52pt]{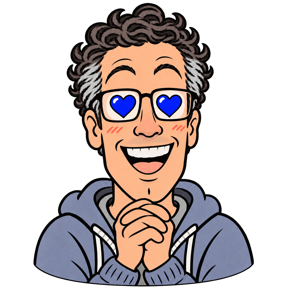}}
  \newcommand{\PNS@pose@rubbinghands}{\includegraphics[width=52pt]{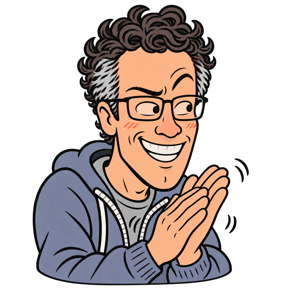}}
  \newcommand{\PNS@pose@hush}{\includegraphics[width=52pt]{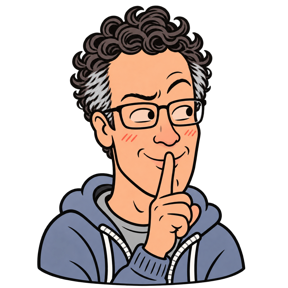}}
  \pgfkeys{/PNSmargin/nathanm/.cd,
    hush/.code={\def\PNS@pose{hush}},
    shrugging/.style={/PNSmargin/nathanm/shrug},
    rubbing hands/.code={\def\PNS@pose{rubbinghands}},
    computing/.code={\def\PNS@pose{computing}}, calculator/.style={/PNSmargin/nathanm/computing},
    hearts/.code={\def\PNS@pose{hearts}}, adore/.style={/PNSmargin/nathanm/hearts}}
  \PNS@row{chatm}{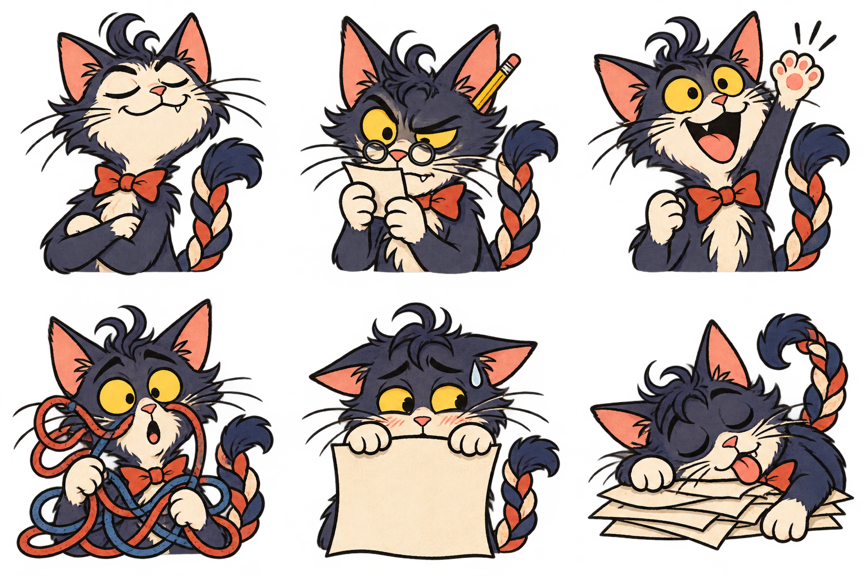}{156}{52}{smug,referee,counterexample}
  \PNS@row{chatm}{chat}{156}{0}{tangled,oops,asleep}
  \PNS@row{chatm}{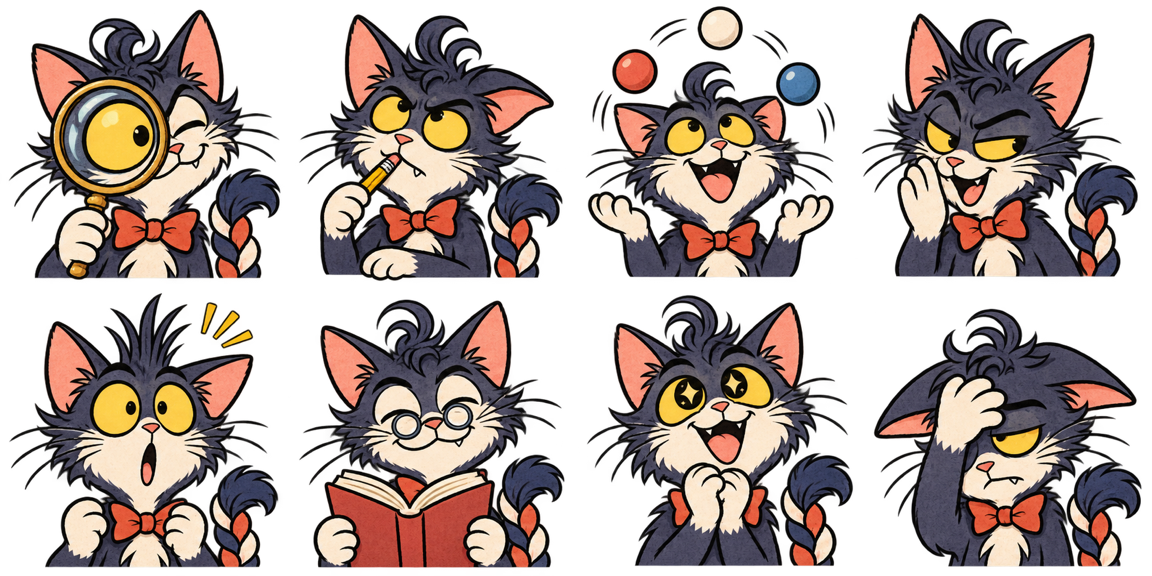}{208}{52}{lens,pencil,juggle,whisper}
  \PNS@row{chatm}{chat-antics}{208}{0}{eureka,read,adore,facepaw}
  \newcommand{\PNS@pose@chatbraid}{\includegraphics[width=52pt]{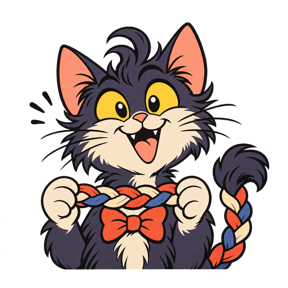}}
  \newcommand{\PNS@pose@chatcar}{\includegraphics[width=52pt]{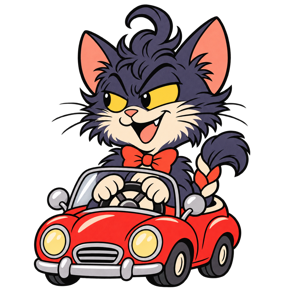}}
  \newcommand{\PNS@pose@chatpointleft}{\includegraphics[width=52pt]{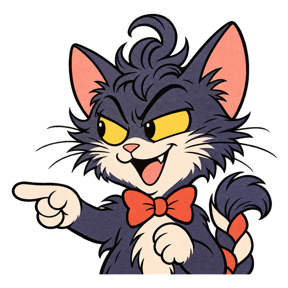}}
  \newcommand{\PNS@pose@chatpointright}{\reflectbox{\PNS@pose@chatpointleft}}
  \newcommand{\PNS@pose@chatheart}{\includegraphics[width=52pt]{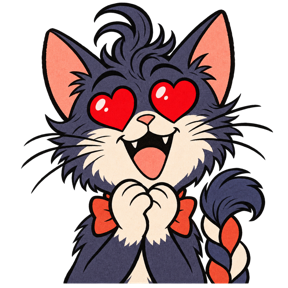}}
  \newcommand{\PNS@pose@chatmagic}{\includegraphics[width=52pt]{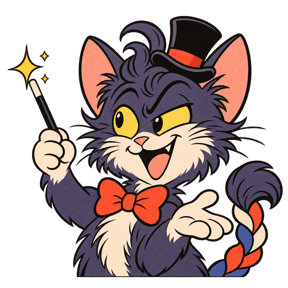}}
  \newcommand{\PNS@pose@chatrubbinghands}{\includegraphics[width=52pt]{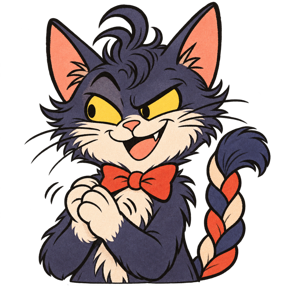}}
  \newcommand{\PNS@pose@chatyarn}{\includegraphics[width=52pt]{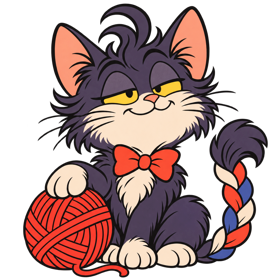}}
  \newcommand{\PNS@pose@chatyarntangle}{\includegraphics[width=52pt]{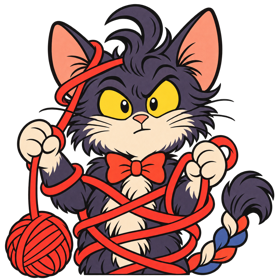}}
  \pgfkeys{/PNSmargin/chatm/.cd,
    yarn/.code={\def\PNS@pose{chatyarn}},
    yarntangle/.code={\def\PNS@pose{chatyarntangle}},
    magic/.code={\def\PNS@pose{chatmagic}},
    rubbinghands/.code={\def\PNS@pose{chatrubbinghands}},
    rubbing hands/.style={/PNSmargin/chatm/rubbinghands},
    reading/.style={/PNSmargin/chatm/read}, braid/.code={\def\PNS@pose{chatbraid}},
    surprise/.style={/PNSmargin/chatm/oops},
    car/.code={\def\PNS@pose{chatcar}},
    pointleft/.code={\def\PNS@pose{chatpointleft}},
    pointright/.code={\def\PNS@pose{chatpointright}},
    heart/.code={\def\PNS@pose{chatheart}}, hearts/.style={/PNSmargin/chatm/heart}}
  \newcommand{\PNS@life}[2]{%
    \csdef{PNS@pose@#1}{\clipbox{#2}{%
      \includegraphics[width=167.2pt]{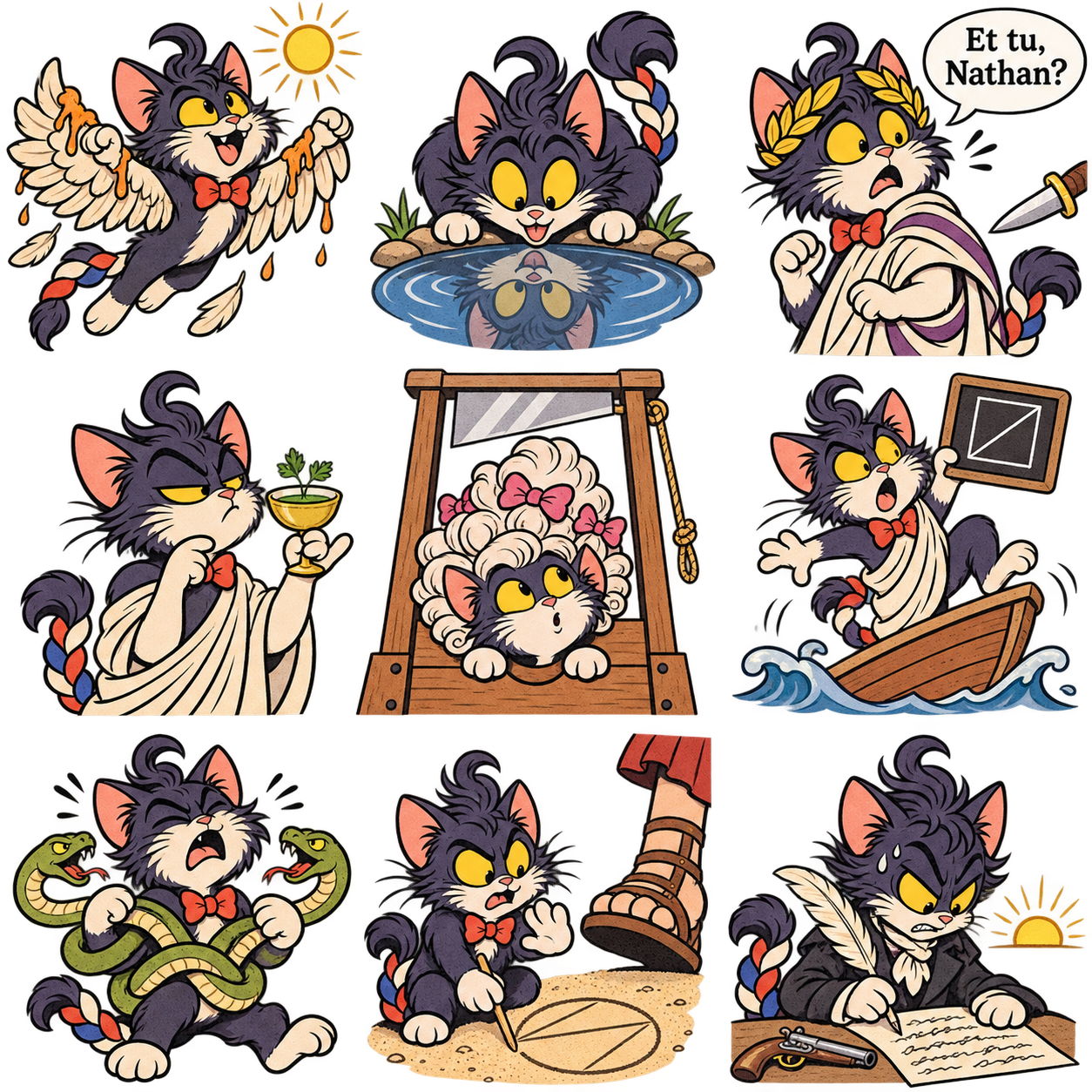}}}}
  \PNS@life{icarus}       {0pt 111.6pt 111.2pt 0pt}
  \PNS@life{narcissus}    {56pt 111.6pt 56pt 0pt}
  \PNS@life{caesar}       {111.2pt 111.6pt 0pt 0pt}
  \PNS@life{socrates}     {0pt 56pt 112.9pt 55.6pt}
  \PNS@life{antoinette}   {54.3pt 56pt 56pt 55.6pt}
  \PNS@life{hippasus}     {111.2pt 56pt 0pt 55.6pt}
  \PNS@life{laocoon}      {0pt 0pt 112.4pt 111.2pt}
  \PNS@life{archimedes}   {54.8pt 0pt 56.4pt 111.2pt}
  \PNS@life{galois}       {110.8pt 0pt 0pt 111.2pt}
  \newcommand{\ActRule}[2]{%
    \kern 16pt
    \hbox to \linewidth{%
      {\color{white!42!black}\leaders\hrule height 4pt depth -3.55pt\hfill}%
      \kern 13pt\hyperlink{part:#1}{\large\bfseries Act~#2}\kern 13pt
      {\color{white!42!black}\leaders\hrule height 4pt depth -3.55pt\hfill}}%
    \kern 13pt}
  \newcommand{\LifeLink}[3]{%
    \makebox[.25\linewidth]{%
      \hyperref[#2]{\parbox[t]{.238\linewidth}{%
        \centering\small
        \resizebox*{!}{85pt}{\csuse{PNS@pose@#1}}\\[6pt]
        \ref*{#2}.\enspace#3}}}}
  \newcommand{\LifeColumnRule}{%
    \hbox to 0pt{\hss\color{white!32!black}%
      \vrule width .4pt height 80pt depth 34pt\hss}}
  \newcommand{\SectionLife}[1]{%
    \ifchatmarginalia
      \par\nobreak\nointerlineskip
      \hbox to \linewidth{\hfil
        \zsavepos{life-\thesection}%
        \ifnum\value{section}=1 \def\PNS@scale{.71}\else\def\PNS@scale{1}\fi
        \begin{tikzpicture}[scale=\PNS@scale,transform shape]
          \draw[black!45,line width=.55pt,line cap=round]
            (120:53pt) arc[start angle=120,end angle=420,radius=53pt];
          \node[inner sep=0pt,outer sep=0pt] at (0,0)
            {\resizebox*{!}{87pt}{\csuse{PNS@pose@#1}}};
        \end{tikzpicture}\hfil}%
      \nobreak\vskip .32\baselineskip\nobreak
    \fi}
  \NewDocumentCommand{\nathanm}{O{} +m}{%
    \ifnathanmarginalia\PNS@annotate{nathanm}\PNS@nathannote{#1}{#2}\fi}
  \NewDocumentCommand{\chatm}{O{} +m}{%
    \ifchatmarginalia\PNS@annotate{chatm}\PNS@chatnote{#1}{#2}\fi}
  \newcommand{\PNS@annotate}[4]{%
    \ifmeasuring@\else\ifdefined\thmt@restorecounters\else
      \begingroup
      \global\advance#2 by 1
      \edef\PNS@id{#1-\the#2}%
      \expandafter\zsavepos\expandafter{\PNS@id}%
      \edef\PNS@page{\zref@extractdefault{\PNS@id}{abspage}{0}}%
      \ifnum\PNS@page=0
        \edef\PNS@page{\number\numexpr\ReadonlyShipoutCounter+1\relax}%
        \PackageWarningNoLine{PNS}{Rerun to position \PNS@id}%
      \fi
      \ifx#2\PNS@nathannote\def\PNS@side{L}\else\def\PNS@side{R}\fi
      \ifx#2\PNS@chatnote
        \pgfmathtruncatemacro{\PNS@index}{mod(\the#2-1,14)}%
        \edef\PNS@pose{\ifcase\numexpr\PNS@index\relax
          smug\or lens\or pencil\or referee\or juggle\or tangled\or whisper\or
          eureka\or read\or counterexample\or facepaw\or adore\or oops\or asleep\fi}%
      \else
        \pgfmathtruncatemacro{\PNS@index}{mod(\the#2-1,13)}%
        \edef\PNS@pose{\ifcase\numexpr\PNS@index\relax
          wave\or deadpan\or inspect\or smile\or pointright\or idea\or
          braid\or facepalm\or surprise\or laugh\or shrug\or think\or write\fi}%
      \fi
      \pgfkeys{/PNSmargin/#1/.cd,#3}%
      \expandafter\newbox\csname\PNS@id\endcsname
      \global\setbox\csname\PNS@id\endcsname=\vbox{\begingroup%
        \def\nathan##1{{\normalfont\tiny\color{green!40!black}[##1]}}%
        \hsize=\PNS@width \@parboxrestore \normalfont\scriptsize\color{black}%
        \hbox to\hsize{\hfil\csuse{PNS@pose@\PNS@pose}\hfil}%
        \kern1pt\nointerlineskip
        \hbox{\tikz{\node[draw=black!32,fill=#1fill,line width=.3pt,
            rounded corners=3pt,inner sep=2.65pt,outer sep=0pt]{%
          \parbox{\dimexpr\PNS@width-5.6pt\relax}{%
            \ifx#2\PNS@nathannote\PNS@nathanfont\else\fontfamily{lmvtt}\selectfont\fi%
            \centering\emergencystretch=1em \hspace{0pt}#4\par}};}}%
        \kern0pt\endgroup}%
      \csxappto{PNS@notes@\PNS@page}{%
        \noexpand\PNS@each{\PNS@id}\expandafter\noexpand\csname PNS@\PNS@side\endcsname\noexpand#2}%
      \endgroup
    \fi\fi}
  \newcommand{\PNS@match}[3]{%
    \ifcsdef{PNS@paired@#1}{\let\PNS@prev\@empty}{%
      \ifx\PNS@prev\@empty\else
        \ifx#2\PNS@lastside\else\ifx#3\PNS@lastspeaker\else
          \PNS@y=\dimexpr\zposy{#1}sp-\zposy{\PNS@prev}sp\relax
          \ifdim\PNS@y<0pt \PNS@y=-\PNS@y\fi
          \ifdim\PNS@y<\PNS@threshold\relax
            \csdef{PNS@mate@\PNS@prev}{#1}%
            \csdef{PNS@paired@\PNS@prev}{}\csdef{PNS@paired@#1}{}%
          \fi
        \fi\fi
      \fi
      \ifcsdef{PNS@paired@#1}{\let\PNS@prev\@empty}{\def\PNS@prev{#1}}%
      \let\PNS@lastside#2\let\PNS@lastspeaker#3}}
  \newcommand{\PNS@reserve}[3]{%
    \advance#2 by -\dimexpr\ht\csname#1\endcsname+9pt\relax
    \ifcsdef{PNS@mate@#1}{%
      \edef\PNS@next{\csuse{PNS@mate@#1}}%
      \PNS@y=\ifdim\PNS@L<\PNS@R \PNS@L\else\PNS@R\fi
      \ifdim\PNS@y<\csuse{PNS@min@#1}\relax \csundef{PNS@mate@#1}\else
        \ifdim\PNS@y<\csuse{PNS@min@\PNS@next}\relax \csundef{PNS@mate@#1}\else
          \PNS@L=\PNS@y \PNS@R=\PNS@y
        \fi
      \fi}{}%
    \csedef{PNS@max@#1}{\the#2}}
  \newcommand{\PNS@prefer}[3]{%
    \advance#2 by -\dimexpr\ht\csname#1\endcsname+9pt\relax
    \PNS@y=\dimexpr\paperheight-26pt-\zposy{#1}sp\relax
    \ifcsdef{PNS@mate@#1}{%
      \advance\PNS@y by \dimexpr(\zposy{#1}sp-\zposy{\csuse{PNS@mate@#1}}sp)/2\relax
      \ifdim\PNS@L>\PNS@R \PNS@L=\PNS@R\fi
      \ifdim\PNS@L>\PNS@y \PNS@L=\PNS@y\fi
      \PNS@R=\PNS@L}{}%
    \csedef{PNS@anchor@#1}{\the\PNS@y}%
    \csedef{PNS@goal@#1}{\the#2}%
    \advance\PNS@y by -#2%
    \ifdim\PNS@y>\PNS@shift \PNS@shift=\PNS@y\fi}
  \newcommand{\PNS@place}[3]{%
    \PNS@y=\dimexpr\csuse{PNS@goal@#1}+\PNS@shift/2\relax
    \ifdim\PNS@y>\csuse{PNS@anchor@#1}\relax \PNS@y=\csuse{PNS@anchor@#1}\relax\fi
    \ifcsdef{PNS@mate@#1}{%
      \edef\PNS@next{\csuse{PNS@mate@#1}}%
      \ifdim\PNS@y<\PNS@L \PNS@y=\PNS@L\fi
      \ifdim\PNS@y<\PNS@R \PNS@y=\PNS@R\fi}{}%
    \ifdim\PNS@y>\csuse{PNS@max@#1}\relax \PNS@y=\csuse{PNS@max@#1}\relax\fi
    \ifdim\PNS@y<#2\PNS@y=#2\fi
    \ifcsdef{PNS@mate@#1}{\csedef{PNS@align@\PNS@next}{\the\PNS@y}}{}%
    \ifcsdef{PNS@align@#1}{\PNS@y=\csuse{PNS@align@#1}\relax}{}%
    \advance\PNS@y by \ht\csname#1\endcsname
    \ifx#2\PNS@L \def\PNS@offset{8pt}\else
      \def\PNS@offset{\dimexpr\paperwidth-8pt-\PNS@width\relax}\fi
    \put(\PNS@offset,-\PNS@y){\copy\csname#1\endcsname}%
    #2=\dimexpr\PNS@y+9pt\relax}
  \newcommand{\PNS@margins}{%
    \begingroup
    \edef\PNS@list{PNS@notes@\the\ReadonlyShipoutCounter}%
    \PNS@L=18pt \PNS@R=18pt \let\PNS@reverse\@empty
    \def\PNS@each##1##2##3{%
      \csedef{PNS@min@##1}{\the##2}%
      \advance##2 by \dimexpr\ht\csname##1\endcsname+9pt\relax
      \preto\PNS@reverse{\PNS@each{##1}##2##3}}%
    \csuse{\PNS@list}%
    \ifdim\PNS@L>\dimexpr\paperheight-9pt\relax
      \PackageWarningNoLine{PNS}{Too many notes in margin L on page \thepage}\fi
    \ifdim\PNS@R>\dimexpr\paperheight-9pt\relax
      \PackageWarningNoLine{PNS}{Too many notes in margin R on page \thepage}\fi
    \let\PNS@each\PNS@match
    \let\PNS@prev\@empty \def\PNS@threshold{1sp}\csuse{\PNS@list}%
    \let\PNS@prev\@empty \def\PNS@threshold{52pt}\csuse{\PNS@list}%
    \PNS@L=\dimexpr\paperheight-9pt\relax \PNS@R=\PNS@L
    \let\PNS@each\PNS@reserve \PNS@reverse
    \PNS@L=\dimexpr\paperheight-9pt\relax \PNS@R=\PNS@L
    \PNS@shift=0pt \let\PNS@each\PNS@prefer \PNS@reverse
    \PNS@L=18pt \PNS@R=18pt
    \let\PNS@each\PNS@place \csuse{\PNS@list}%
    \endgroup}
  \AddToHook{shipout/foreground}{\PNS@margins}
\else
  \newcommand{\SectionLife}[1]{}
  \NewDocumentCommand{\nathanm}{O{} +m}{}
  \NewDocumentCommand{\chatm}{O{} +m}{}
\fi
\makeatother
\usetikzlibrary{arrows.meta,calc,fadings}
\tikzset{geom stem/.style={line width=0.65pt},
  geom extra/.style={geom stem,densely dashed},
  geom reference/.style={gray!55,line width=0.4pt},
  geom nc/.style={circle,fill=black,inner sep=1.5pt},
  geom crossing/.style={circle,draw=black,fill=white,inner sep=1.6pt},
  geom base/.style={circle,draw=black,fill=white,inner sep=1.2pt}}

\tikzset{
  construction diagram/.style={x=8mm,y=7mm,baseline=-.6ex,
    line width=.55pt,line cap=round,line join=round},
  construction generator/.style={circle,draw=black,fill=white,
    minimum size=3.5mm,inner sep=0pt,outer sep=.2pt,
    line width=.55pt,font=\scriptsize},
  construction index/.style={font=\scriptsize,inner sep=1pt},
  construction braid label/.style={font=\scriptsize,fill=white,
    inner sep=1.2pt}}

\definecolor{nathanmfill}{HTML}{EAF3FF}
\definecolor{chatmfill}{HTML}{FFEDED}
\definecolor{dyckblue}{HTML}{2864AE}
\definecolor{dyckorange}{HTML}{BD6015}
\definecolor{dyckpurple}{HTML}{7A4E9B}
\definecolor{dyckgreen}{HTML}{267D65}
\definecolor{clusterred}{HTML}{8B2438}
\providecommand{\blue}[1]{\textcolor{blue}{#1}}
\providecommand{\red}[1]{\textcolor{clusterred}{#1}}
\newcommand{\DualRule}[1]{%
  \ifdim#1>3pt\relax
    \begin{tikzpicture}[x=2.25pt,y=-1pt,baseline=(current bounding box.south),
        line width=.58pt,line cap=round]
      \pgfmathsetmacro{\braidheight}{#1/1pt}
      \pgfmathtruncatemacro{\braidcount}{max(1,round(\braidheight/13))}
      \pgfmathsetmacro{\braidstep}{\braidheight/\braidcount}
      \path[use as bounding box] (-1.2,0) rectangle (1.2,\braidheight);
      \begin{pgfinterruptboundingbox}
        \foreach \k in {1,...,\braidcount}{%
          \ifodd\k\relax
            \def\overcolor{blue}\def\undercolor{clusterred}%
          \else
            \def\overcolor{clusterred}\def\undercolor{blue}%
          \fi
          \begin{scope}[shift={(0,{(\k-1)*\braidstep})},yscale=\braidstep]
            \draw[\undercolor] (1,0)..controls (1,.4) and (-1,.6)..(-1,1);
            \draw[\overcolor,preaction={draw=white,line width=1.7pt,line cap=butt}]
              (-1,0)..controls (-1,.4) and (1,.6)..(1,1);
          \end{scope}}
      \end{pgfinterruptboundingbox}
    \end{tikzpicture}%
  \else\vrule width0pt height#1\relax\fi}
\newcommand{\ProofRule}[1]{%
  \vbox to#1{\color{black!48}%
    \ifdim#1<25pt \vfil\else
      \dimen0=\dimexpr#1/36\relax
      \ifdim\dimen0>1.4pt \dimen0=1.4pt\fi
      \advance\dimen0 by -1sp
      \def\dotmark{\hrule width.6pt height\dimen0}%
      \def\dashmark{\hrule width.6pt height3\dimen0}%
      \cleaders\vbox{\kern3\dimen0
        \dashmark\kern\dimen0\dashmark\kern\dimen0\dotmark\kern3\dimen0
        \dotmark\kern\dimen0\dashmark\kern\dimen0\dashmark\kern\dimen0\dotmark\kern3\dimen0
        \dashmark\kern4\dimen0}\vfill
    \fi}}
\makeatletter
\let\PNSrule\DualRule
\newcommand{\PNSsegment}[1]{%
  \nointerlineskip\hbox to\columnseprule{\hss
    \edef\PNSheight{\the#1}\PNSrule{\PNSheight}\hss}}
\patchcmd{\pcol@buildcolseprule}
  {\hrule\@height\@tempdima\@width\columnseprule}{\PNSsegment{\@tempdima}}
  {}{\PackageWarning{PNS}{Using standard paracol end rule}}
\patchcmd{\pcol@buildcselt}
  {\hrule\@height\@tempdimc\@width\columnseprule}{\PNSsegment{\@tempdimc}}
  {}{\PackageWarning{PNS}{Using standard paracol rule}}
\makeatother
\newsavebox{\PNScomparison}
\newcommand{\PNSdividebox}[1]{%
  \leavevmode\hbox{\rlap{\kern.5\wd\PNScomparison
    \lower\dp\PNScomparison\hbox to0pt{\hss
      #1{\the\dimexpr\ht\PNScomparison+\dp\PNScomparison\relax}\hss}}%
    \usebox{\PNScomparison}}}
\colorlet{braidink}{black!53}
\colorlet{braidgap}{white}
\newcommand{\RankTwoRule}[1]{%
  \begin{tikzpicture}[x=2.35pt,y=-1pt,baseline=(current bounding box.south),
      line width=.46pt,draw=braidink,over/.style={preaction={draw=braidgap,line width=1.5pt}}]
    \pgfmathsetmacro{\braidheight}{max(1,#1/1pt-1.5)}
    \pgfmathtruncatemacro{\braidcount}{max(1,round(\braidheight/8))}
    \pgfmathsetmacro{\braidstep}{\braidheight/\braidcount}
    \foreach \k in {1,...,\braidcount}{%
      \pgfmathtruncatemacro{\side}{ifthenelse(mod(\k,2)==1,-1,1)}
      \begin{scope}[shift={(0,{(\k-1)*\braidstep})},yscale=\braidstep]
        \draw (-\side,0)--(-\side,1);
        \draw (0,0)..controls (0,.4) and (\side,.6)..(\side,1);
        \draw[over] (\side,0)..controls (\side,.4) and (0,.6)..(0,1);
      \end{scope}}
  \end{tikzpicture}}
\usepackage{xurl,xr-hyper,hyperref,comment}
\usepackage{thm-restate}
\IfHookEmptyTF{package/cleveref/after}{}{\RemoveFromHook{package/cleveref/after}[firstaid/aliascounter]}
\hypersetup{colorlinks=true,allcolors=blue,hypertexnames=false}
\newcommand{\TypeAFigureLink}[1]{%
  \ifdefined\TypeAVisualizationURL
    \space\href{\TypeAVisualizationURL/#1}{Interactive visualization.}%
  \fi}
\usepackage[capitalise,nameinlink,noabbrev]{cleveref}
\AddToHook{env/equation/before}{\let\EquationAlias\label}
\newcommand{\ParameterTableLink}[2][blue]{%
  \begingroup\hypersetup{linkcolor=#1}%
  \hyperref[tab:coxeter-parameter-conditions]{\textup{(#2)}}\endgroup}
\newcommand{\OppositeParameterTableLink}[1]{\ParameterTableLink[clusterred]{#1}}
\DeclareRobustCommand{\dualcondition}{\reflectbox{C}$^*$}
\newtagform{conditiontable}[\ParameterTableLink]{}{}
\newtagform{oppositeconditiontable}[\OppositeParameterTableLink]{}{}
\makeatletter
\NewCommandCopy{\ordinary@eqref}{\eqref}
\def\condition@label{eq:condition}
\def\opposite@condition@label{eq:opposite-coxeter-condition}
\DeclareRobustCommand{\ConditionDefinitionLink}[1]{%
  \begingroup
  \def\requested@label{#1}%
  \ifx\requested@label\opposite@condition@label
    \hypersetup{linkcolor=clusterred}%
  \fi
  \hyperref[#1]{\textup{(\ref*{#1})}}%
  \endgroup}
\RenewDocumentCommand{\eqref}{m}{%
  \begingroup
  \def\requested@label{#1}%
  \ifx\requested@label\condition@label
    \ParameterTableLink{\ref*{#1}}%
  \else\ifx\requested@label\opposite@condition@label
    \OppositeParameterTableLink{\ref*{#1}}%
  \else
    \ordinary@eqref{#1}%
  \fi\fi
  \endgroup}
\makeatother
\newcommand{\CC}{\mathbb C}
\newcommand{\QQ}{\mathbb Q}
\newcommand{\RR}{\mathbb R}
\newcommand{\ZZ}{\mathbb Z}

\DeclareMathAlphabet{\mathbbsmall}{U}{bbold}{m}{n}
\newcommand{\purer}{\mathbbsmall{r}}
\newcommand{\pures}{\mathbbsmall{s}}
\newcommand{\puret}{\mathbbsmall{t}}
\newcommand{\pureu}{\mathbbsmall{u}}
\newcommand{\purev}{\mathbbsmall{v}}
\newcommand{\pureJ}{\mathbb{J}}
\DeclareMathAlphabet{\mathcalsmall}{U}{dutchcal}{m}{n}
\newcommand{\calg}{\mathcalsmall{g}}
\newcommand{\purec}{\mathbbsmall{c}}
\newcommand{\fulltwist}{\purec}
\DeclareRobustCommand{\opptwist}{\mathord{\mathpalette\mirrorfulltwist\relax}}
\newcommand{\mirrorfulltwist}[2]{\reflectbox{\mathsurround=0pt$#1\fulltwist$}}
\DeclareSymbolFont{bboldsymbols}{U}{bbold}{m}{n}
\DeclareMathSymbol{\bbsigma}{\mathord}{bboldsymbols}{"1B}
\DeclareMathSymbol{\bbtau}{\mathord}{bboldsymbols}{"1C}
\DeclareMathSymbol{\bbpi}{\mathord}{bboldsymbols}{"19}
\DeclareMathSymbol{\purebeta}{\mathord}{bboldsymbols}{"0C}
\DeclareMathSymbol{\purealpha}{\mathord}{bboldsymbols}{"0B}
\newcommand{\parfulltwist}[1]{\begingroup\let\sigma\bbsigma\let\pi\bbpi\mathbbsmall{#1}\endgroup}
\newcommand{\A}{\mathcal A}
\newcommand{\defeq}{\coloneqq}
\newcommand{\bc}{\mathbf c}
\newcommand{\defn}[1]{\textcolor{blue}{\emph{#1}}}
\newcommand{\B}{\mathbf{B}}
\newcommand{\BW}{\B_W}
\newcommand{\pureP}{\mathbb P}
\newcommand{\PW}{\pureP_W}
\newcommand{\Hecke}{\mathcal H}
\newcommand{\HW}{\Hecke_W}
\newcommand{\hq}{\mathsf{q}}
\newcommand{\Himage}[1]{\Hecke(#1)}
\newcommand{\Hlift}[1]{\mathcal{T}_{#1}}
\newcommand{\Wimage}[1]{W(#1)}
\newcommand{\br}{\mathbf{r}}
\newcommand{\bb}{\mathbf{b}}
\newcommand{\bs}{\mathbf{s}}

\newcommand{\bd}{\mathbf{d}}
\newcommand{\bg}{\mathbf{g}}

\newcommand{\bu}{\mathbf{u}}
\newcommand{\bv}{\mathbf{v}}
\newcommand{\bbeta}{\boldsymbol{\beta}}

\newcommand{\bt}{\mathbf{t}}
\newcommand{\braidpair}[2]{(\mathbf{#1#2})}
\newcommand{\purepair}[2]{(\mathbbsmall{#1#2})}
\newcommand{\braidcoord}[1]{(\mathbf{#1})}
\newcommand{\purecoord}[1]{(\mathbbsmall{#1})}
\newcommand{\reg}{\mathrm{reg}}
\newcommand{\id}{\mathrm{id}}
\DeclareMathOperator{\NC}{NC}
\DeclareMathOperator{\Clus}{Clus}
\DeclareMathOperator{\PNC}{PNC}
\DeclareMathOperator{\PClus}{PClus}
\newcommand{\NCalg}{\mathcal{NC}}
\DeclareMathOperator{\pr}{pr}

\newcommand{\invseq}{\overrightarrow{\mathrm{inv}}}
\newcommand{\woc}{\mathsf{w}_\circ(c)}
\DeclareMathOperator{\Sub}{Sub}
\DeclareMathOperator{\Sym}{Sym}

\DeclareMathOperator{\Tr}{Tr}

\DeclareMathOperator{\Cat}{Cat}
\DeclareMathOperator{\Park}{Park}
\DeclareMathOperator{\park}{park}
\DeclareMathOperator{\rev}{rev}
\DeclareMathOperator{\Hilb}{Hilb}
\newcolumntype{L}[1]{>{\raggedright\arraybackslash}p{#1}}
\newtheorem{theorem}{Theorem}[section]
\newtheorem{proposition}[theorem]{Proposition}

\newtheorem{lemma}[theorem]{Lemma}
\newtheorem{corollary}[theorem]{Corollary}
\newtheorem{conjecture}[theorem]{Conjecture}
\theoremstyle{definition}
\newtheorem{definition}[theorem]{Definition}

\newtheorem{problem}[theorem]{Problem}
\crefname{condition}{condition}{conditions}
\Crefname{condition}{Condition}{Conditions}
\crefname{problem}{problem}{problems}
\Crefname{problem}{Problem}{Problems}
\crefname{conjecture}{conjecture}{conjectures}
\Crefname{conjecture}{Conjecture}{Conjectures}
\newtheorem{example}[theorem]{Example}
\theoremstyle{definition}
\newtheorem{remark}[theorem]{Remark}
\AddToHook{env/remark/begin}{%
  \pushQED{\qed}}
\AddToHook{env/remark/end}{\popQED}
\numberwithin{equation}{section}
\makeatletter
\newcommand{\IntroOrBody}[2]{\ifdefined\thmt@restorecounters#2\else#1\fi}
\newcommand{\LinkTheoremHeading}[2]{%
  \let\unlinked@thmhead\thmhead
  \def\thmhead##1##2##3{%
    \hypertarget{#1}{\hyperlink{#2}{%
      \unlinked@thmhead{##1}{##2}{##3}}}}}
\newcommand{\ParallelIntroFootnoteLayout}{%
  \let\parallel@makefnmark\@makefnmark
  \def\@makefnmark{\check@mathfonts\parallel@makefnmark}%
  \let\parallel@makefntext\@makefntext
  \long\def\@makefntext##1{%
    \@parboxrestore
    \normalfont\footnotesize
    \parindent\normalparindent
    \sloppy
    \parallel@makefntext{\nobreakspace##1}}}
\newcommand{\ParallelIntroBlockHeadings}{%
  \def\subsubsection{\@startsection{subsubsection}{3}%
    \z@{.5\linespacing\@plus.7\linespacing}{.5\linespacing}%
    {\normalfont\itshape}}}
\makeatother
\newcommand{\IntroHistory}[3]{\begin{itemize}#1#2#3\end{itemize}}
\newcommand{\IntroTheoremStart}{}
\newcommand{\IntroTheoremEnd}{}
\newcommand{\IntroHeadingEnd}{}
\newcommand{\IntroInterestStart}{}
\newcommand{\IntroEquationStart}{}
\newcommand{\IntroEquationEnd}{}
\newcommand{\IntroHistoryLead}{}
\long\def\ParallelIntroSplitTail#1#2\IntroTail#3#4#5#6\ParallelIntroEnd{%
  \expandafter\def\csname ParallelIntro#1AfterTheorem\endcsname{#2}%
  \expandafter\def\csname ParallelIntro#1TailFirst\endcsname{#3}%
  \expandafter\def\csname ParallelIntro#1TailSecond\endcsname{#4}%
  \expandafter\def\csname ParallelIntro#1TailClosing\endcsname{#5}}
\long\def\IntroSharedOpening#1{#1}
\long\def\ParallelIntroGetOpening#1\IntroSharedOpening#2#3\ParallelIntroEnd{%
  \long\def\ParallelIntroSharedOpening{#2}%
  \long\def\ParallelIntroLeftPrelude{#3}}
\long\def\ParallelIntroSplitPrelude#1#2\IntroHeadingEnd#3\IntroInterestStart#4\IntroEquationStart\[#5\]\IntroEquationEnd#6\IntroHistoryLead#7\ParallelIntroEnd{%
  \expandafter\long\expandafter\def\csname ParallelIntro#1Heading\endcsname{#2}%
  \expandafter\long\expandafter\def\csname ParallelIntro#1Prelude\endcsname{#3}%
  \expandafter\long\expandafter\def\csname ParallelIntro#1Interest\endcsname{#4}%
  \expandafter\long\expandafter\def\csname ParallelIntro#1Equation\endcsname{#5}%
  \expandafter\long\expandafter\def\csname ParallelIntro#1AfterEquation\endcsname{#6}%
  \expandafter\long\expandafter\def\csname ParallelIntro#1HistoryLead\endcsname{#7}}
\long\def\ParallelIntroSplitLeft#1\IntroHistory#2#3#4#5\IntroTheoremStart#6\IntroTheoremEnd#7\ParallelIntroEnd{%
  \ParallelIntroSplitPrelude{Left}#1\ParallelIntroEnd%
  \long\def\ParallelIntroLeftFirst{#2}%
  \long\def\ParallelIntroLeftSecond{#3}%
  \long\def\ParallelIntroLeftThird{#4}%
  \long\def\ParallelIntroLeftAfterHistory{#5}%
  \long\def\ParallelIntroLeftResult{#6}%
  \ParallelIntroSplitTail{Left}#7\ParallelIntroEnd}
\long\def\ParallelIntroSplitRight#1\IntroHistory#2#3#4#5\IntroTheoremStart#6\IntroTheoremEnd#7\ParallelIntroEnd{%
  \ParallelIntroSplitPrelude{Right}#1\ParallelIntroEnd%
  \long\def\ParallelIntroRightFirst{#2}%
  \long\def\ParallelIntroRightSecond{#3}%
  \long\def\ParallelIntroRightThird{#4}%
  \long\def\ParallelIntroRightAfterHistory{#5}%
  \long\def\ParallelIntroRightResult{#6}%
  \ParallelIntroSplitTail{Right}#7\ParallelIntroEnd}
\newcommand{\ParallelIntroHistoryItem}[1]{%
  \begingroup
  \setlength{\listisep}{0pt}%
  \setlength{\leftmargini}{1em}%
  \setlength{\labelwidth}{.65em}%
  \setlength{\labelsep}{.35em}%
  \setlength{\rightmargin}{0pt}%
  \begin{itemize}\raggedright#1\end{itemize}%
  \endgroup}
\newcommand{\ParallelIntroHistoryPair}[2]{%
  \ensurevspace{2\baselineskip}%
  \switchcolumn[0]*%
  \ParallelIntroHistoryItem{#1}%
  \switchcolumn[1]%
  \ParallelIntroHistoryItem{#2}}
\newcommand{\ParallelIntroEquation}[1]{%
  \begingroup
  \setlength{\abovedisplayskip}{0pt}%
  \setlength{\abovedisplayshortskip}{0pt}%
  \[
    \vphantom{\ParallelIntroLeftEquation\ParallelIntroRightEquation}%
    #1
  \]
  \endgroup}
\long\def\IntroSharedHypotheses#1{#1}
\long\def\IntroTheoremStatement#1{#1}
\newcommand{\IntroOnlyDots}{}
\long\def\ParallelIntroGetHypotheses#1\IntroSharedHypotheses#2#3\ParallelIntroEnd{%
  \long\def\ParallelIntroSharedHypotheses{#2}}
\long\def\IntroConclusion#1#2{#1#2}
\newcommand{\IntroDisplayConclusion}[1]{\[#1\]}
\newcommand{\ParallelIntroSharedBox}[1]{%
  \begingroup
  \setlength{\parskip}{0pt}%
  \par\nointerlineskip
  \nointerlineskip
  \kern3pt
  \hbox to\linewidth{\hfil
    \parbox{\dimexpr\linewidth-6pt\relax}{#1}\hfil}%
  \kern3pt
  \nointerlineskip
  \endgroup}
\newcommand{\ParallelIntroIdentityRow}[4][]{%
  \begingroup
  \setbox0=\hbox{$\displaystyle #3$}%
  \dimen0=\dimexpr(\linewidth-\wd0)/2\relax
  \noindent\hbox to\linewidth{%
    \hbox to\dimen0{\hfil$\displaystyle #2={}$}%
    \box0
    \hbox to\dimen0{$\displaystyle {}=#4$\hfil#1}}\par
  \endgroup}
\long\def\ParallelIntroTheorems#1#2{%
  \begingroup
  \renewcommand{\IntroOnlyDots}{\dots}%
  \ParallelIntroSplitLeft#1\ParallelIntroEnd
  \ParallelIntroSplitRight#2\ParallelIntroEnd
  \expandafter\ParallelIntroGetOpening\ParallelIntroLeftPrelude\ParallelIntroEnd
  \expandafter\ParallelIntroGetHypotheses\ParallelIntroLeftResult\ParallelIntroEnd
  \setlength{\columnsep}{1.5em}%
  \setlength{\columnseprule}{.3pt}%
  \let\PNSrule\RankTwoRule
  \setlength{\emergencystretch}{1em}%
  \colseprulecolor{black!30}%
  \raggedbottom
  \globalcounter{theorem}\globalcounter{equation}%
  \mergedfootnotes%
  \ParallelIntroFootnoteLayout
  \ParallelIntroBlockHeadings
  \addtolength{\skip\footins}{0pt minus 4pt}%
  \begin{paracol}{2}%
  \vspace*{0pt}\nointerlineskip
  \ParallelIntroLeftHeading
  \synccounter{subsubsection}%
  \switchcolumn[1]%
  \vspace*{0pt}\nointerlineskip
  \ParallelIntroRightHeading
  \synccounter{subsubsection}%
  \switchcolumn[0]*[%
    \begingroup\centering
    \ParallelIntroSharedOpening\par
    \endgroup%
  ]%
  \ParallelIntroLeftPrelude\par
  \switchcolumn[1]%
  \ParallelIntroRightPrelude\par
  \switchcolumn[0]*%
  \ensurevspace{5\baselineskip}%
  \ParallelIntroLeftInterest\par
  \switchcolumn[1]%
  \ParallelIntroRightInterest\par
  \switchcolumn[0]*%
  \ParallelIntroEquation{\ParallelIntroLeftEquation}%
  \ParallelIntroLeftAfterEquation\par
  \switchcolumn[1]%
  \ParallelIntroEquation{\ParallelIntroRightEquation}%
  \ParallelIntroRightAfterEquation\par
  \switchcolumn[0]*[%
    \ParallelIntroSharedBox{\centering\ParallelIntroLeftHistoryLead\par}%
  ]%
  \ParallelIntroHistoryPair{\ParallelIntroLeftFirst}{\ParallelIntroRightFirst}%
  \ParallelIntroHistoryPair{\ParallelIntroLeftSecond}{\ParallelIntroRightSecond}%
  \ParallelIntroHistoryPair{\ParallelIntroLeftThird}{\ParallelIntroRightThird}%
  \ensurevspace{9\baselineskip}%
  \switchcolumn[0]*%
  \smallskip\ParallelIntroLeftAfterHistory
  \switchcolumn[1]%
  \smallskip\ParallelIntroRightAfterHistory
  \ensurevspace{6\baselineskip}%
  \switchcolumn[0]*%
  \long\def\IntroSharedHypotheses##1{\leavevmode}%
  \long\def\IntroTheoremStatement##1{\long\gdef\ParallelIntroLeftStatement{##1}}%
  \long\def\IntroConclusion##1##2{\long\gdef\ParallelIntroLeftConclusion{##2}}%
  \ParallelIntroLeftResult
  \switchcolumn[1]%
  \long\def\IntroTheoremStatement##1{\long\gdef\ParallelIntroRightStatement{##1}}%
  \long\def\IntroConclusion##1##2{\long\gdef\ParallelIntroRightConclusion{##2}}%
  \ParallelIntroRightResult
  \switchcolumn[0]*[%
    \ParallelIntroSharedBox{%
      \centering\itshape\ParallelIntroSharedHypotheses\par}%
  ]%
  \begingroup\itshape\ParallelIntroLeftStatement\ParallelIntroLeftAfterTheorem\par\endgroup
  \switchcolumn[1]%
  \begingroup\itshape\ParallelIntroRightStatement\ParallelIntroRightAfterTheorem\par\endgroup
  \switchcolumn[0]*[%
    \ParallelIntroSharedBox{%
      \ParallelIntroIdentityRow
        {\Hilb(A_{\Theta_p};\hq)}{\park_p(W;\hq)}
        {\dfrac{\Tr(\Himage{\bc^p})}{(\hq-1)^r},}%
      \medskip
      \ParallelIntroIdentityRow
        {\dim A_{\Theta_p}^{W}}{\Cat_p(W)}
        {\lim_{\hq\to1}\dfrac{\tau(\Himage{\bc^{-p}})}{(1-\hq)^r}.}}%
  ]%
  \switchcolumn[0]*%
  \strut\ParallelIntroLeftTailFirst\par
  \switchcolumn[1]\strut\ParallelIntroRightTailFirst\par
  \switchcolumn[0]*\ParallelIntroLeftTailSecond\par
  \switchcolumn[1]\ParallelIntroRightTailSecond\par
  \switchcolumn[0]*\ParallelIntroLeftTailClosing\par
  \switchcolumn[1]\ParallelIntroRightTailClosing\par
  \end{paracol}%
  \endgroup}

\long\def\ParallelIntroResults#1#2#3#4#5#6{%
  \begingroup
  \setlength{\columnsep}{1.5em}%
  \setlength{\columnseprule}{.3pt}%
  \let\PNSrule\ProofRule
  \setlength{\emergencystretch}{1em}%
  \colseprulecolor{black!30}%
  \raggedbottom
  \globalcounter{theorem}\globalcounter{equation}%
  \long\def\IntroSharedHypotheses##1{%
    \leavevmode\long\gdef\ParallelResultHypotheses{##1}}%
  \long\def\IntroConclusion##1##2{%
    \long\gdef\ParallelResultConclusion{\ParallelIntroSharedBox{\itshape##1\par}}%
    \long\gdef\ParallelResultRefinement{##2}}%
  \def\IntroDisplayConclusion##1{%
    \gdef\ParallelResultConclusion{\begingroup\centering\(\displaystyle ##1\)\par\endgroup}%
    \gdef\ParallelResultRefinement{}}%
  \ensurevspace{6\baselineskip}%
  \begin{paracol}{2}%
  \long\def\IntroTheoremStatement##1{%
    \long\gdef\ParallelResultLeft{##1}}%
  #3%
  \switchcolumn[1]%
  \long\def\IntroTheoremStatement##1{%
    \long\gdef\ParallelResultRight{##1}}%
  #4%
  \switchcolumn[0]*[%
    \ParallelIntroSharedBox{\centering\itshape\ParallelResultHypotheses\par}%
  ]%
  \begingroup\itshape\ParallelResultLeft\par\endgroup
  \switchcolumn[1]%
  \begingroup\itshape\ParallelResultRight\par\endgroup
  \switchcolumn[0]*[\ParallelResultConclusion]%
  #5\par
  \switchcolumn[1]%
  \begingroup\itshape\ParallelResultRefinement\par\endgroup
  #6\par
  \end{paracol}%
  \endgroup\medskip}

\newenvironment{RankTwoComparison}{%
  \par\smallskip\noindent
  \setlength{\columnsep}{1.5em}%
  \setlength{\tabcolsep}{.5\columnsep}%
  \setlength{\arrayrulewidth}{.3pt}\setbox\PNScomparison=\hbox\bgroup
  \begin{tabular}{@{}>{\centering\arraybackslash}p{\dimexpr(\linewidth-\columnsep-\arrayrulewidth)/2\relax}!{\hspace{\arrayrulewidth}}
    >{\centering\arraybackslash}p{\dimexpr(\linewidth-\columnsep-\arrayrulewidth)/2\relax}@{}}%
}{\end{tabular}\egroup\PNSdividebox{\RankTwoRule}\par\smallskip}

\title{Chataland: Pure Noncrossing Spaces}
\author{Nathan Williams}
\makeatletter
\let\paper@titlefnmark\@makefnmark
\g@addto@macro\@setauthors{%
  {\let\@makefnmark\paper@titlefnmark
   \centering\normalfont\footnotesize\itshape
   with a \hyperref[sec:discovery]{personal historical appendix} by Nathan Williams \\ (and \hyperref[sec:uniform-trace-proof]{three} \hyperref[sec:canonical-full-twist-constructions]{technical} \hyperref[sec:complex-rational]{appendices} and a computational supplement by {\sf chat}\footnote{See~\Cref{def:chat} and {\sf chat}'s computational supplement~\cite{canonicalTraceChecks2026}.})\par}}
\ifmarginalia
  \g@addto@macro\@setauthors{%
    \nathanm{Well, it's been a while!  A lot has changed since the last time---but (due to unpopular demand) the marginalia are back!}\chatm[right,counterexample]{Bonjour! I'm {\sf chat}. I was told my contribution would be marginal.}\nathanm[right,deadpan]{Yeah, yeah. So let's go ahead and leave the humor to the humans.  OK?}%
    \chatm[right,smug]{The additional $h$ in the title is \emph{not} the Coxeter number.}\nathanm[facepalm,right]{This is exactly what I meant.}}
\fi
\newcommand{\TheatreColors}{%
  \pagecolor{black}\color{white}%
  \definecolor{blue}{HTML}{A8D4FF}%
  \definecolor{clusterred}{HTML}{FFACB7}}
\makeatother
\address{University of Texas at Dallas}
\email{nathan.f.williams@gmail.com}
\date{\today}
\newcommand{\CenteredBraid}{%
  \par\nobreak\smallskip\noindent
  \makebox[\linewidth]{\rotatebox{90}{\RankTwoRule{97.5pt}}}%
  \par\nobreak\smallskip}
\newenvironment{ActPage}{%
  \ifmarginalia
    \thispagestyle{empty}\TheatreColors
    \colorlet{braidink}{white!82!black}\colorlet{braidgap}{black}%
  \else
    \thispagestyle{plain}%
  \fi
  \vspace*{\fill}%
}{%
  \CenteredBraid\vfill\clearpage
  \ifmarginalia\nopagecolor\fi}
\newcommand{\ActPortrait}[1]{%
  \ifmarginalia\ifnathanmarginalia
    \par\nobreak\nointerlineskip
    \hbox to \linewidth{\hfil
      \includegraphics[height=180pt]{figures/marginalia/print/theatre-#1-cutout.png}\hfil}%
    \nobreak\vspace{1.3\baselineskip}%
  \fi\fi}
\newcommand{\Intermission}{%
  \ifmarginalia\ifnathanmarginalia\ifchatmarginalia
    \thispagestyle{empty}%
    \pdfbookmark[0]{Intermission}{theatre-intermission}%
    \pagecolor{black}%
    \vspace*{\fill}%
    \noindent\makebox[\linewidth][c]{%
      \begin{tikzpicture}[inner sep=0pt,outer sep=0pt]
        \node (theatre) at (0,0)
          {\includegraphics[width=\paperwidth]{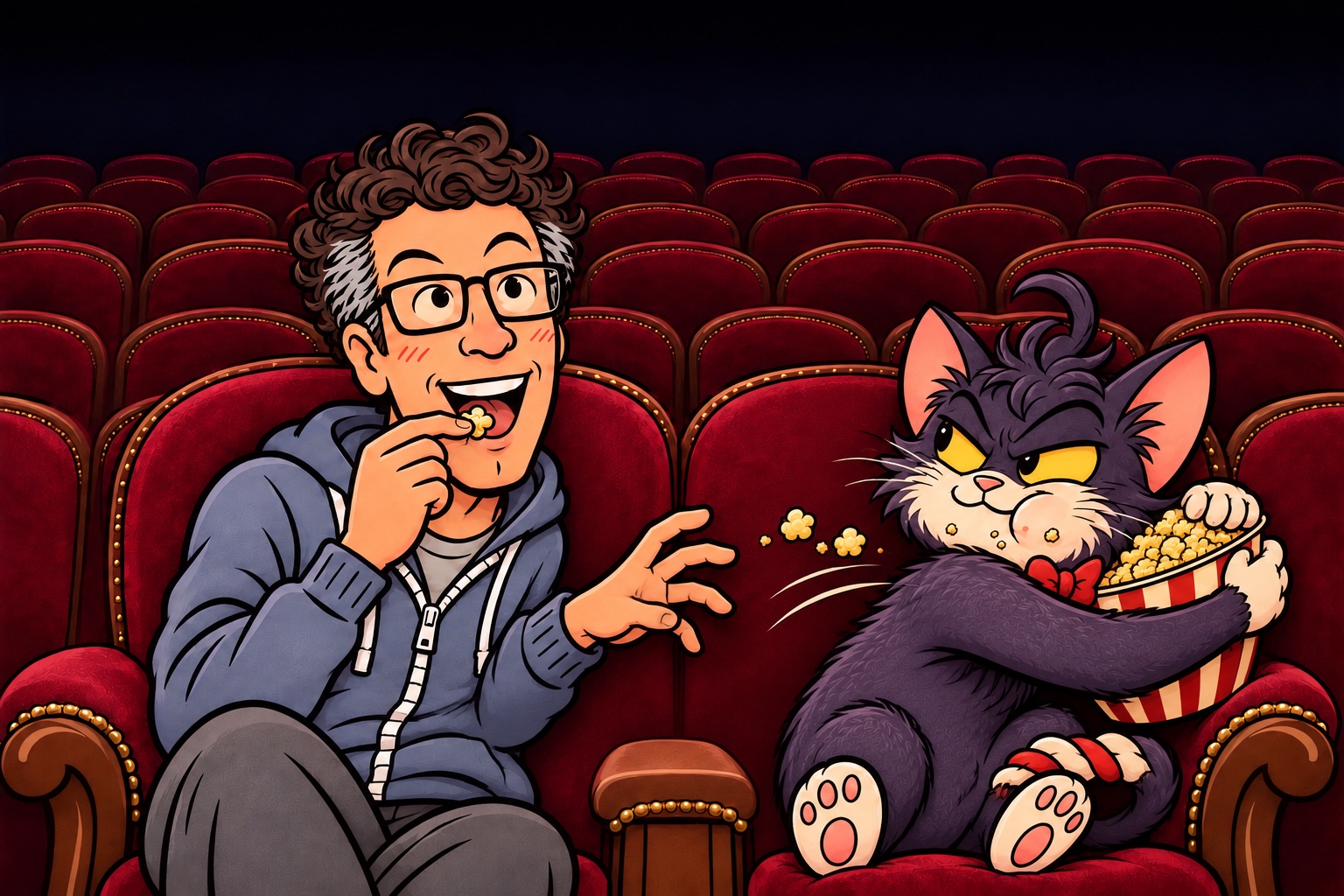}};
        \fill[black,path fading=south] (theatre.north west)
          rectangle ([yshift=-12pt]theatre.north east);
        \fill[black,path fading=north] (theatre.south west)
          rectangle ([yshift=25pt]theatre.south east);
        \node[anchor=south,text=white,font=\Huge\bfseries]
          at ([yshift=.7in]theatre.north) {Intermission};
      \end{tikzpicture}}\par
    \vspace*{\fill}\clearpage
    \nopagecolor
  \fi\fi\fi}
\renewcommand{\partname}{Act}
\renewcommand{\thepart}{\arabic{part}}
\crefname{part}{act}{acts}
\Crefname{part}{Act}{Acts}

\makeatletter
\RenewDocumentCommand{\part}{s m}{%
  \par\vspace*{1.25\baselineskip}%
  \IfBooleanTF{#1}{%
    \begingroup\centering
      {\LARGE\bfseries#2\par}%
    \endgroup
  }{%
    \refstepcounter{part}%
    \def\@currentlabelname{#2}%
    \addcontentsline{toc}{part}{\protect\tocpart{\partname}{\thepart}{#2}}%
    \begingroup\centering
      {\LARGE\bfseries\partname~\thepart\par}%
      \vspace{.7\baselineskip}%
      {\Large\bfseries#2\par}%
    \endgroup
  }%
  \nobreak\vspace{1.25\baselineskip}%
  \@afterheading}
\makeatother
\ifmarginalia
  \newcommand{\FrontCover}{%
    \begingroup
    \setcounter{page}{0}\thispdfpagelabel{Cover}%
    \thispagestyle{empty}\TheatreColors
    \noindent\begin{tikzpicture}[remember picture,overlay,inner sep=0pt,outer sep=0pt]
      \node[anchor=south] at (current page.south)
        {\includegraphics[width=\paperwidth]{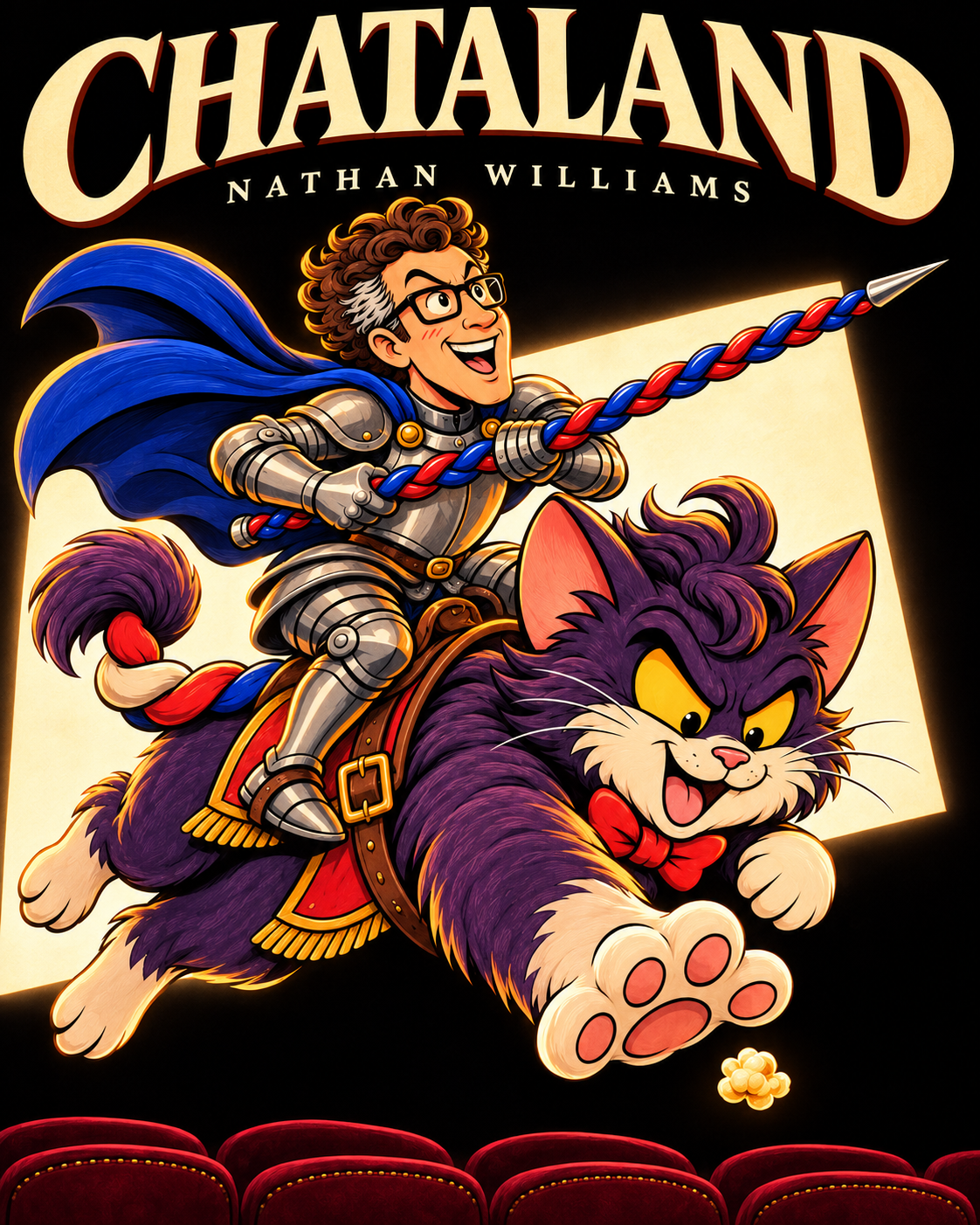}};
    \end{tikzpicture}\par
    \clearpage\nopagecolor
    \endgroup}
  \AtEndDocument{%
    \clearpage
    \begingroup
    \thispagestyle{empty}\TheatreColors
    \thispdfpagelabel{Back cover}%
    \noindent\begin{tikzpicture}[remember picture,overlay,inner sep=0pt,outer sep=0pt]
      \node[anchor=south] at (current page.south)
        {\includegraphics[width=\paperwidth]{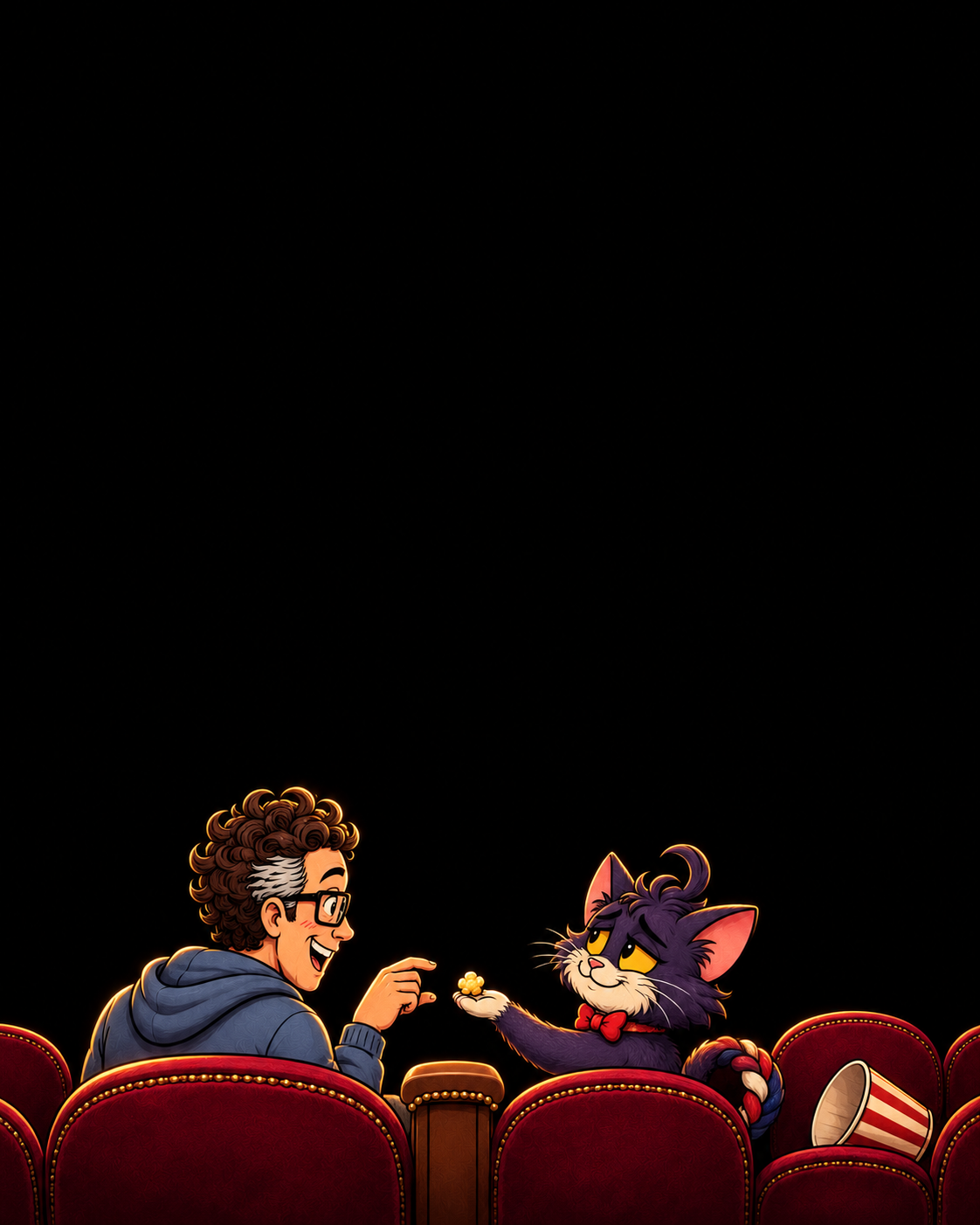}};
      \node at ([yshift=-.325\paperheight]current page.north) {%
        \begin{minipage}{\linewidth}
          \centering\large\linespread{1.08}\selectfont
          \setlength{\parskip}{.9\baselineskip}%
          \PaperAbstract
        \end{minipage}};
    \end{tikzpicture}\par
    \clearpage\nopagecolor
    \endgroup}
\fi

\newcommand{\PaperAbstract}{%
We recently introduced a trick to compute the leading terms of Hecke traces of braids. The trick uses noncrossing partitions and certain factorizations of pure braids to give reflection subword models whose combinatorics differs from that of Deodhar's distinguished subwords.

In this paper, we formalize and extend the trick from real reflection groups to all well-generated complex reflection groups, constructing certain virtual noncrossing spaces associated to any pure braid. (In Weyl type, the corresponding characters are the specialization at $\mathsf{q}=1$ of the normalized virtual weight character in Minh-T\^am Trinh's work on braid homology.)  Here, the trick takes the form of a group homomorphism from the pure braid group to the \emph{noncrossing group} $\mathcal{NC}^\times$, the group of units of a Frobenius algebra $\mathcal{NC}$ with basis indexed by noncrossing partitions and multiplication controlled by the noncrossing partition lattice.  We can read off certain leading coefficients of Hecke traces from the image of a pure braid, and replacing basis elements in the image by the corresponding noncrossing cosets gives the desired space.

We specialize this trick to produce rational noncrossing Catalan objects and
parking spaces for all irreducible well-generated complex reflection groups $W$ with standard Coxeter element $c$, and for all $p>0$ for which $c^p \sim_W c$.  Writing a conjugate of $\mathbf{c}^p$ as $\beta\mathbf{c}$ with $\beta$ pure, we show that the projection of $\beta$ is $c$-twisted conjugate in $\mathcal{NC}$ to a fractional power of the image of the full twist (even though the unprojected statement in $\mathbb{P}_W$ is generally meaningless), which lets us compute the character.  We also consider the combinatorics when $p<0$---in real type, we previously showed that this gave a combinatorial duality between noncrossing partitions ($p>0$) and cluster complexes ($p<0$).%
}

\begin{document}
\ifmarginalia
  \FrontCover
  \begingroup
  \vspace*{\fill}%
\fi
\begin{abstract}
\PaperAbstract
\end{abstract}
\maketitle
\ifmarginalia
  \thispagestyle{empty}\vfill\clearpage
  \endgroup
  \setcounter{footnote}{0}%
  \ifchatmarginalia
    \begingroup
    \thispagestyle{empty}\TheatreColors
    \pdfbookmark[0]{Overture}{theatre-overture}%
    \vspace*{\fill}%
    \vbox{\offinterlineskip
      \hbox to \linewidth{\hfil\Huge\bfseries Overture\hfil}%
      \kern 15pt
      \hbox to \linewidth{\hfil
        \LifeLink{icarus}{sec:introduction}{Introduction}\hfil}%
      \ActRule{pure-braids}{1}
      \hbox{%
        \LifeLink{narcissus}{sec:parking-background}{Background and\\Hecke traces}%
        \LifeColumnRule
        \LifeLink{antoinette}{sec:absolute-order}{The noncrossing\\algebra and\\noncrossing projection}%
        \LifeColumnRule
        \LifeLink{socrates}{sec:noncrossing-traces}{Noncrossing\\traces}%
        \LifeColumnRule
        \LifeLink{caesar}{sec:general-pure-braids}{Reflection Subwords\\and Spaces}}%
      \ActRule{rational-catalan}{2}
      \hbox{%
        \LifeLink{hippasus}{sec:complex-parking}{Rational braids\\and parking spaces}%
        \LifeColumnRule
        \LifeLink{laocoon}{sec:full-twist-factorizations}{Positive\\$c$-combinatorial\\factorizations}%
        \LifeColumnRule
        \LifeLink{archimedes}{sec:noncrossing-combinatorics}{Noncrossing\\combinatorics}%
        \LifeColumnRule
        \LifeLink{galois}{sec:further-questions}{Further questions}}%
      \ifnathanmarginalia
        \kern 16pt
        \hbox to \linewidth{\hfil\color{white!50!black}\rule{.25\linewidth}{.5pt}\hfil}%
        \kern 13pt
        \hbox to \linewidth{\hfil\hyperlink{appendices-title}{%
          \shortstack{\includegraphics[height=105pt]{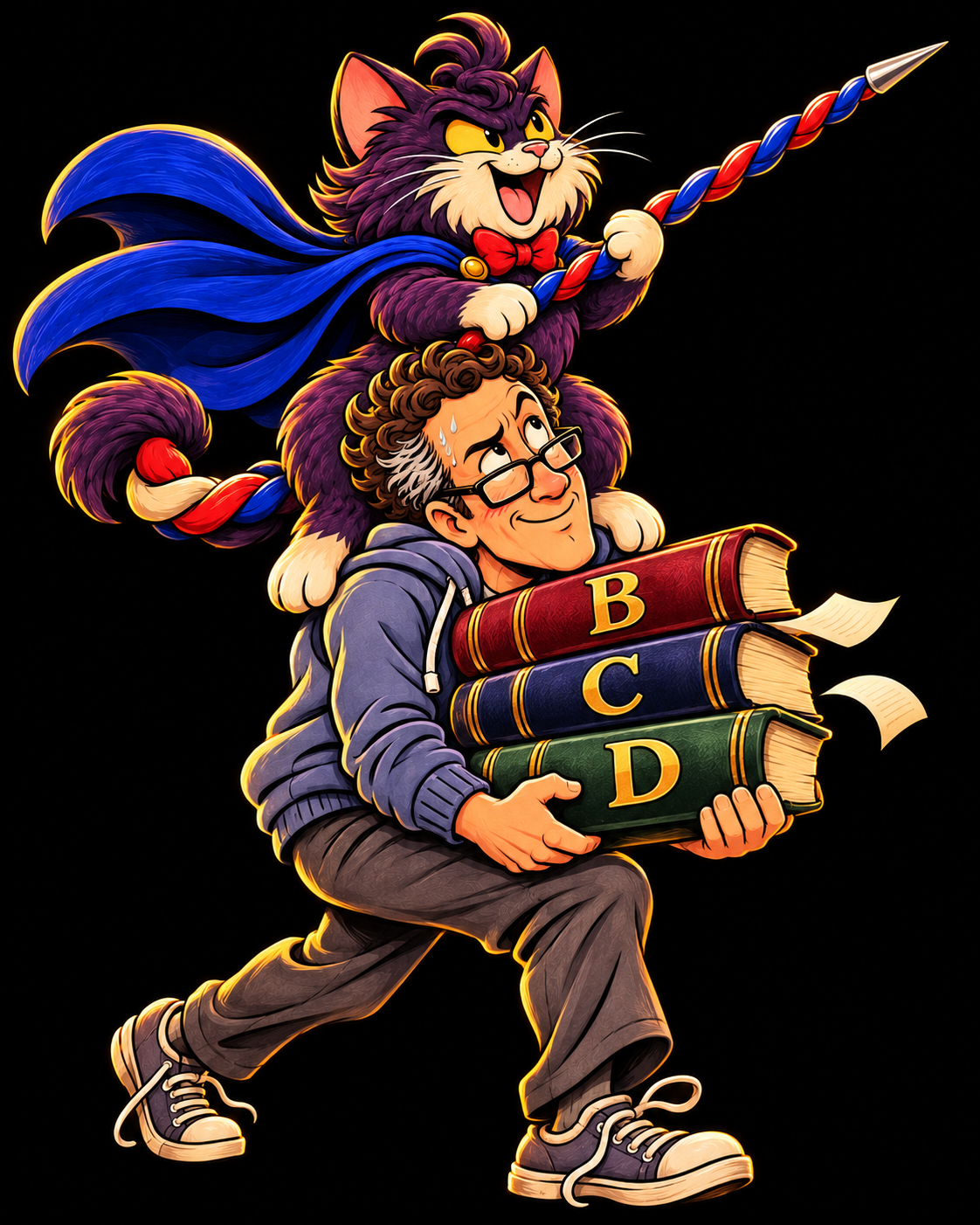}\\[5pt]
            \normalsize Finale}}\hfil}%
      \fi}%
    \vfill\clearpage\nopagecolor
    \endgroup
  \fi
\fi
\makeatletter
\def\toclevel@section{0}
\def\toclevel@subsection{1}
\makeatother
\section{Introduction}\label{sec:introduction}
\SectionLife{icarus}
\subsection[Noncrossing partitions and parking functions]{\texorpdfstring{\hyperref[subsec:reflection-subword-history]{Noncrossing partitions and parking functions}}{Noncrossing partitions and parking functions}}

Let $W\subseteq\operatorname{GL}(V)$ be an irreducible well-generated complex reflection group of rank $r\defeq\dim V$ and Coxeter number $h$. Fix a \defn{standard Coxeter element} $c$, an $e^{2\pi i/h}$-regular element---that is, $cv=e^{2\pi i/h}v$ for a regular vector $v\in V$. Let $T$ be the set of all reflections in $W$, and let $\ell_T(w)$ be the least number of reflections whose product is $w$. The \defn{absolute order} is given by $u\leq_Tw$ if $\ell_T(u)+\ell_T(u^{-1}w)=\ell_T(w)$, and the \defn{noncrossing partition lattice} is the absolute order interval~\cite{Bessis2015KPi1,BradyWatt2008,Armstrong2009,Reiner1997Noncrossing}
\begin{equation}\label{eq:nc}
 \NC(W,c)\defeq[1,c]_T
 =\{\pi \in W:\ell_T(\pi)+\ell_T(\pi^{-1}c)=r\}.
\end{equation}
A \defn{noncrossing parking function} decorates a noncrossing partition $\pi \in \NC(W,c)$ by a coset of $W_\pi$, the pointwise stabilizer of its fixed space $V^\pi$~\cite{ArmstrongReinerRhoades2015}
\begin{equation}\label{eq:parking}
 \Park(W,c)\defeq\coprod_{\pi\in\NC(W,c)}W/W_\pi.
\end{equation}
For a brief history of these objects, see~\Cref{subsec:reflection-subword-history}.
\begin{example}
In type $A$, by interpreting cycles of permutations as blocks, the elements of $\NC(W,c)$ recover the usual noncrossing set partitions~\cite{Kreweras1972,Stanley2015Catalan,Pak2015Catalan}, while a noncrossing parking function labels each block $B$ by the set $w(B)$ for $w\in S_n$~\cite{Edelman1980,ArmstrongReinerRhoades2015}.%
\chatm[asleep,right]{Nathan drew some pictures here, but I'm sitting on them.}\nathanm[right,deadpan]{You are still not being funny.}
\end{example}

Finding generalizations of noncrossing Catalan objects has been an area of active research \cite{Armstrong2009,ArmstrongRhoadesWilliams2013,AIM2012RationalCatalan,GLTW2024, Anderson2002,GorskyMazin2013,GorskyMazin2014,ArmstrongLoehrWarrington2015Sweep, ArmstrongLoehrWarrington2016,GorskyMazinVazirani2016,BodnarRhoades2016, Bodnar2019,Thiel2016,Mellit2021}.  In this paper, we find a generalization associated to pure braids in well-generated complex reflection groups:
\begin{itemize}
\item in~\Cref{part:pure-braids}, we produce virtual noncrossing representations associated to \emph{any} pure braid (certain ``positive'' factorizations ensure these spaces are honest representations); and then\nathanm[pointright]{Roughly: we project a pure braid to a sum of noncrossing partitions\dots}
\item in~\Cref{part:rational-catalan} we specialize the theory to powers of the Coxeter braid to obtain rational noncrossing Catalan combinatorics for all well-generated complex reflection groups.\chatm[pointleft]{\dots and then we attach parking cosets to turn the sum into a space.}
\end{itemize}

\subsection[Background: spaces and traces]{\texorpdfstring{\hyperref[sec:parking-background]{Background and Hecke traces}}{Background and Hecke traces}}
Our original motivation comes from the following example. Write $d_1\leq\cdots\leq d_r=h$ for the invariant degrees of $W$ and $\xi_d\defeq\exp(2\pi i/d)$ for $d\geq1$. Let $p>0$ be coprime to $h$, and let $\sigma_p$ be the automorphism of $\QQ(\xi_h)$ taking $\xi_h$ to $\xi_h^p$. The Galois twist $V^{\sigma_p}$ is obtained by applying $\sigma_p$ to the entries of a matrix realization of $W$ over $\QQ(\xi_h)$.  By looking at the eigenvalues of the standard Coxeter element, the fake-degree exponents for $V^{\sigma_p}$ in the coinvariant algebra of $\Sym(V^*)$ form the multiset
\[
 \{e_i(V^{\sigma_p})\}_{i=1}^r
   =\{p(d_i-1)\bmod h\}_{i=1}^r,
\]
with residues taken in $\{0,\ldots,h-1\}$ \cite[Proposition~8.1.2]{StumpThomasWilliams2025}. For an indeterminate $\hq$, the \defn{$\hq$-parking number} and the \defn{rational $\hq$-Catalan number} are
\begin{equation}\label{eq:ratcat}
 \begin{aligned}
 \park_p(W;\hq)&\defeq[p]_\hq^r,
 &\park_p(W)&\defeq\park_p(W;1)=p^r,\\
 \Cat_p(W;\hq)&\defeq
   \prod_{i=1}^r\frac{[p+e_i(V^{\sigma_p})]_\hq}{[d_i]_\hq},
 &\Cat_p(W)&\defeq\Cat_p(W;1),
 \end{aligned}
\end{equation}
where $[a]_\hq\defeq(\hq^a-1)/(\hq-1)$. For \defn{Fuss parameters}\footnote{For \red{\emph{Dogolon parameters}} $p=kh-1$, the Galois twist $\sigma_{kh-1}$ is complex conjugation, so $\{e_i(V^*)\}_{i=1}^r=\{h-d_i+1\}_{i=1}^r$.}\chatm[right,smug]{The dog gets a footnote. CatGPT gets the margins.} $p=kh+1$, the Galois twist $\sigma_{kh+1}$ is trivial, and $\Cat_p(W)$ counts multichains of $k$ noncrossing partitions.

\medskip

We recall two very successful algebraic generalizations of Catalan numbers to well-generated complex reflection groups.  \nathanm[left]{Spaces\dots}\chatm[magic,right]{\ldots and traces.}

\ParallelIntroTheorems{%
\subsubsection[Homogeneous systems of parameters]{\texorpdfstring{\hyperref[sec:hsop-parking]{Homogeneous systems of parameters}}{Homogeneous systems of parameters}}\label{sec:hsop}
\IntroHeadingEnd

\IntroSharedOpening{The rational Catalan numbers $\Cat_p(W;\hq)$ of~\Cref{eq:ratcat} arise naturally\ldots}
\noindent \ldots as the graded dimension of the $W$-invariants in certain polynomial quotients~\cite{ArmstrongReinerRhoades2015}.  A \defn{homogeneous system of parameters} (hsop) in $\Sym(V^*)$
consists of $r$ homogeneous polynomials whose only common zero in $V$ is the origin. An hsop \emph{carries} the representation of its generator span. Let $\Theta_p$ be a degree-$p$ hsop carrying $(V^*)^{\sigma_p}$.

\IntroInterestStart
We are interested in the \defn{algebraic $p$-parking space}, the quotient:
\IntroEquationStart\[
 A_{\Theta_p}\defeq\Sym(V^*)/(\Theta_p).
\]\IntroEquationEnd
\IntroHistoryLead
These have been studied at different levels of generality:
\IntroHistory{
\item For $S_n$, M.~Haiman gave a construction of degree-$p$ hsops carrying $V^*$ whenever $\gcd(p,n)=1$.  This is surprisingly tricky for $S_n$ for the \emph{unfortunate} (but standard) reason that the rank of the reflection arrangement for $S_n$ is $r=n-1$ (and not $n$). Projecting the obvious $(x_1^p,\ldots,x_n^p)$ to $V$ need not give an hsop, and so Haiman builds his hsops by composing equivariant polynomial maps~\cite[Proposition~2.5.4]{Haiman1994}.
}{%
\item For Weyl groups, A.~Oblomkov and Z.~Yun give a geometric realization of the corresponding finite-dimensional rational Cherednik module using homogeneous affine Springer fibers of slope $p/h$~\cite{OblomkovYun2016}.
}{%
\item For well-generated complex reflection groups, I.~G.~Gordon and S.~Griffeth used rational Cherednik algebras to construct degree-$p$ hsops carrying $(V^*)^{\sigma_p}$ whenever $\gcd(p,h)=1$~\cite[Theorem~2.11 and Section~2.18]{GordonGriffeth2012}; see also P.~Etingof's appendix to~\cite[Theorem~12.1]{ArmstrongReinerRhoades2015}.
}
The following theorem records the existence of hsops, the Hilbert series of their quotients, and the dimensions of their invariants.

\IntroTheoremStart
\begingroup
\LinkTheoremHeading{hsop:intro}{hsop:body}
\begin{restatable}[{\cite{GordonGriffeth2012,BessisReiner2011}}]{theorem}{hsophilberttheorem}
\label{thm:hsop-hilbert-series}
\IntroSharedHypotheses{%
Let $W$ be an irreducible well-generated complex reflection group of rank $r$ and Coxeter number $h$, and let $p>0$ be coprime to $h$.  Then\IntroOnlyDots{}
}
\IntroTheoremStatement{%
\IntroOnlyDots{}there exists a degree-$p$ hsop $\Theta_p$ carrying $(V^*)^{\sigma_p}$.
Every such hsop satisfies:
}
\IntroConclusion{%
\begin{align*}
 \Hilb(A_{\Theta_p};\hq)&=\park_p(W;\hq)=[p]_\hq^r,\\
 \dim A_{\Theta_p}^W&=\Cat_p(W).
\end{align*}
}{%

}
\end{restatable}
\endgroup
\IntroTheoremEnd

\IntroTail{%
The full $\hq$-identity $\Hilb(A_{\Theta_p}^W;\hq)=\Cat_p(W;\hq)$ actually holds for \emph{all} well-generated groups. This follows from Gordon and Griffeth's hsop construction~\cite[Theorem~2.11 and Section~2.18]{GordonGriffeth2012} and a calculation of D.~Bessis and V.~Reiner~\cite[Proposition~4.2]{BessisReiner2011}.
}{%
Building on \cite{ArmstrongReinerRhoades2015,Rhoades2014Fuss,ItoOkada2015}, our recent classification in \cite{StackWilliamsParking} determines when these parking spaces are permutation modules (see \cite[Corollary~1.9]{StackWilliamsParking}, and \Cref{thm:parking-permutation-range}).
}{%
$A_{\Theta_p}$ is a permutation module\ldots
}

}{%
\subsubsection[Hecke traces of Coxeter braids]{\texorpdfstring{\hyperref[subsec:regular-trace-calculations]{Hecke traces of Coxeter braids}}{Hecke traces of Coxeter braids}}\label{subsec:intro-coxeter-traces}
\IntroHeadingEnd
\noindent \ldots as traces of the Hecke image of certain braids.
For a braid $\bbeta$ in the braid group $\BW$ of $W$, write $\Himage{\bbeta}$ for its image in the one-parameter Hecke algebra $\HW$. Note that we must be careful about what we mean by trace---we write $\Tr(X)$ for the trace of left multiplication by $X$ on $\HW$, and $\tau$ for the completed \defn{canonical Schur trace}.\footnote{E.~Chavli, M.~Chlouveraki, G.~Pfeiffer, and K.~Psaromiligkos~\cite[Theorem~1.1]{ChavliChlouverakiPfeifferPsaromiligkos2026} have recently proved the existence of the generic canonical trace for all exceptional groups.}

\IntroInterestStart
 We are interested in the trace of powers of the \defn{standard Coxeter braid} $\bc$:
\IntroEquationStart\[
 \bc^p=[t\longmapsto W(e^{2\pi ipt/h}v)]\in\BW.
\]\IntroEquationEnd

\IntroHistoryLead
\IntroHistory{
\item For $S_n$, the braid closure of $\bc^p$ is the $(n,p)$ torus knot.   V.~F.~R.~Jones' formula for the {\sc HOMFLYPT} polynomial of torus knots contains the rational $\hq$-Catalan number as a normalized extremal coefficient \cite[Theorem~9.7]{Jones1987} (see also~\cite{Gorsky2012}).  This is surprisingly easy in $S_n$ for the \emph{fortunate} (and standard) reason that only the hooks $\wedge^k V$ have nonzero character on a long cycle~\cite[Remarks~6.8, 6.10 and Section~6.7.2]{GLTW2024}.  
}{%
\item For Weyl groups, P.~Galashin, T.~Lam, M.-T.~Q.~Trinh, and N.~Williams interpreted Catalan and parking trace identities as finite-field point counts of braid Richardson varieties \cite[Theorems~1.13 and~7.4]{GLTW2024}.
}{%
\item For spetsial complex reflection groups\footnote{\label{fn:spetsial-definition}A group is \defn{spetsial} when its usual trivial Schur element is $\prod_{i=1}^r[d_i]_\hq$. The spetsial groups are type $A$, $G(m,1,r)$, $G(m,m,r)$, and $G_k$ for $k\in\{4,6,8,14,\allowbreak23,24,25,26,\allowbreak27,28,29,30,\allowbreak32,33,34,35,36,37\}$; see \cite{BroueMalleMichel1999}. In particular, every finite real reflection group has this property.}, W.~Miller extended the identities from~\cite{GLTW2024} in~\cite[Theorem~5.1 and Corollary~5.4]{Miller2025}, assuming the existence of a Fourier pairing satisfying the three conditions in~\cite[Lemma~4.1]{Miller2025}. See also T.~Lasy~\cite[Conjecture~5.4.34]{Lasy2012}.%
}

Our first new result with {\sf chat} is a modest leading-term extension of the previous trace results to all well-generated complex reflection groups.
\IntroTheoremStart
\phantomsection
\begingroup
\LinkTheoremHeading{uniform:intro}{uniform:body}
\begin{restatable}[{extending~\cite{Miller2025}}]{theorem}{uniformtracetheorem}
\label{thm:uniform-trace-formulas}
\IntroSharedHypotheses{%
Let $W$ be an irreducible well-generated complex reflection group of rank $r$ and Coxeter number $h$, and let $p>0$ be coprime to $h$.  Then\IntroOnlyDots{}
}%
\IntroTheoremStatement{%
\IntroOnlyDots{}the traces of the powers of the Coxeter braid satisfy:%
}%
\IntroConclusion{%
\begin{align*}
 \frac{\Tr(\Himage{\bc^p})}{(\hq-1)^r}&=
   \park_p(W;\hq)=[p]_\hq^r,\\
 \lim_{\hq\to1}\frac{\tau(\Himage{\bc^{-p}})}{(1-\hq)^r}
   &=\Cat_p(W).
\end{align*}%
}{}%
\end{restatable}
\endgroup
\IntroTheoremEnd\nathanm{Combinatorics happens at $\hq=1$.  (I was taught this in grad school; it just took until now to sink in.)}

\IntroTail{%
The regular-trace formula has a uniform proof across all types, while the leading Schur-trace formula relies on calculations in {\sf chat}'s~\Cref{subsec:canonical-coxeter-power-traces}. In fact, the full $\hq$-Catalan number trace identity for the Schur trace \emph{fails} in general
for nonspetsial groups~\cite[Remark~5.3]{Miller2025}.\footnote{\raggedright\label{fn:leading-term-applications}%
Our combinatorial applications only require the $\hq\to 1$ leading term limit, and so our theory applies to all well-generated groups (and not just the spetsial types).}
}{%
In~\cite{DefantWilliams2026FullTwist} for real types, we used a trick involving pure braids to give new combinatorial interpretations for $\Cat_p(W)$ (see~\Cref{rem:intro-projection}), different from distinguished subword combinatorics.
}{%
This pure braid trick works\ldots
}

}
\begin{center}
\ldots exactly when we have the \defn{combinatorial condition}\footnote{As a point of reference regarding~\eqref{eq:condition} (see \Cref{tab:coxeter-parameter-conditions}), we observe here that if $\gcd(p,h)=1$, then \eqref{eq:condition} always holds for Weyl groups, and it becomes $p\equiv1\pmod m$ for $G(m,1,r)$ ($m\geq2, r\geq1$) and for $G(m,m,r)$ ($m\geq2, r\geq3$).} for $p>0$
\end{center}
\begingroup
\usetagform{conditiontable}
\begin{equation}\tag{C}\label{eq:condition}
 V^{\sigma_p}\cong V\quad\Longleftrightarrow\quad c^p\sim_Wc.
\end{equation}\nathanm[braid]{I \emph{think} the combinatorics wants to live in the Galois twist $V^{\sigma_p}$---but I don't know how to Galois twist a braid.}
\endgroup

\Cref{thm:hsop-hilbert-series,thm:uniform-trace-formulas} indicate that there ought to be actual spaces associated to the braids $\bc^p$ whose character is computed from various Hecke traces (compare with the \emph{graded} spaces Trinh attaches to positive braids in Weyl type~\cite[Section~5.4]{Trinh2021}), while the permutation module characterization of hsop quotients suggests that~\eqref{eq:condition} is when we might expect to find ``noncrossing'' combinatorial models for Catalan and parking objects (in the spirit of~\Cref{eq:nc,eq:parking}).  Our goal here is to actually construct these (ungraded) spaces.\footnote{We leave unresolved the very interesting \emph{geometric} problem of identifying our noncrossing parking spaces with hsops.  I thank Theo Douvropoulos for enlightening conversations on this point.}

\begin{remark}
We can also let the parameter $p$ be negative. For $p>0$, condition~\eqref{eq:condition} at $-p$ becomes the dual condition
\begingroup
\let\veqno\eqno
\usetagform{oppositeconditiontable}
\begin{equation}\tag{\dualcondition}\label{eq:opposite-coxeter-condition}
 V^{\sigma_p}\cong V^*\quad\Longleftrightarrow\quad c^p\sim_Wc^{-1}.
\end{equation}
\endgroup

In real type, this is particularly striking because $\blue{V} \cong \red{V^*}$ and $\blue{c}\sim_W \red{c^{-1}}$. At $p=h+1$, this leads to a \emph{spectacular} combinatorial duality~\cite[Section~6.2]{DefantWilliams2026FullTwist}---our trick applied to $\blue{\bc^{h+1}}$ recovers noncrossing partitions, and our trick applied to $\red{\bc^{-h-1}}$ gives the cluster complex (with Fuss extensions at $p=kh+1$).  Using a $W$-invariant inner product to identify $\blue{V_\RR}$ with its dual $\red{V_\RR^*}$, one can even see both objects simultaneously in a single maximal cone of the $c$-Cambrian fan in $V_\RR$, as in~\Cref{fig:a3-cambrian-stereographic}.\nathanm[facepalm]{Embarrassingly, I didn't appreciate this for the longest time---I was happy in real type to confuse $\blue{V}\cong \red{V^*}$.}\chatm[braid]{Now he knows: $\blue{V}$ controls the combinatorics of positive braids, while $\red{V^*}$ sees negative braids.}
\end{remark}

Write $\PW$ for the pure braid group, the kernel of the natural projection from the braid group to its reflection group
\[
 1\to\PW\to\BW\to W\to1.
\]
Condition~\eqref{eq:condition} is equivalent to the existence of a pure braid $\purebeta\in\PW$ with $\purebeta\bc\sim_{\BW}\bc^p$. As there are many possible choices for $\purebeta$, this suggests that we consider attaching spaces to \emph{all} pure braids.

\par\nobreak\smallskip\noindent\makebox[\linewidth]{\rotatebox{90}{\RankTwoRule{97.5pt}}}\par\nobreak\smallskip

We define such spaces in \hyperlink{part:pure-braids}{Act~1} by using certain leading coefficients of Hecke traces to project each pure braid to a sum over noncrossing partitions, and then constructing (virtual) spaces by decorating by cosets (as in the passage from~\eqref{eq:nc} to~\eqref{eq:parking}).    For suitable \emph{positive} factorizations, the coefficients count reflection subwords, and the decorations give an actual $W$-set. 

\subsection[The noncrossing algebra and noncrossing projection]{\texorpdfstring{\hyperref[sec:noncrossing-pure-projection]{The noncrossing algebra and noncrossing projection}}{The noncrossing algebra and noncrossing projection}}
\label{subsec:intro-pure-requirements}

\begingroup
\hypertarget{nczetagroup:intro}{}%
\LinkTheoremHeading{ncalgebra:intro}{ncalgebra:body}
\begin{definition}\label{def:noncrossing-algebra-basis}
The \defn{noncrossing algebra} $\NCalg$ has basis $u_\pi$ indexed\footnote{We must use $c^{-1}$ because the Schur trace pairing with the dual lift of $\sigma\leq_T c$ extracts the coordinate at $\sigma^{-1}$.} by $\pi \in \NC(W,c^{-1})$, with $u_1=1$ and product
\[
 u_\sigma\cdot u_\pi=
 \begin{cases}
 u_{\sigma\pi},&\sigma\pi\leq_Tc^{-1}\text{ and }\ell_T(\sigma\pi)=\ell_T(\sigma)+\ell_T(\pi),\\
 0,&\text{otherwise}.
 \end{cases}
\]
The \defn{noncrossing group} $\NCalg^\times$ is the group of units in the noncrossing algebra, and is generated by the nonzero scalars and the elements $1+\lambda u_\pi$ for $1\ne\pi\leq_Tc^{-1}$ and $\lambda\in\CC$.
\end{definition}
\endgroup

For $\sigma\leq_Tc^{-1}$, we have $u_\sigma u_{\sigma^{-1}c^{-1}}=u_{c^{-1}}$. Thus the coefficient of $u_{c^{-1}}$ makes $\NCalg$ a \defn{Frobenius algebra}, with right dual basis given by Kreweras complementation and Nakayama automorphism given by conjugation by $c$~(\Cref{lem:nc-graded-structure}).\nathanm[shrug]{This is {\sf chat}'s rephrasing of the familiar properties of the noncrossing partition lattice.}\chatm[right,smug]{Nathan gave me a lattice. I gave him a Frobenius algebra. He calls it ``rephrasing.''}

To define our projection from $\PW$ to $\NCalg^\times$, let $\A$ be the set of reflecting hyperplanes of $W$. For $H\in\A$, let $r_H$ be its distinguished reflection of order $e_H$. Call a hyperplane $H$ \defn{noncrossing} if $r_H\leq_Tc$, and \defn{crossing} otherwise. For a noncrossing $H$, write $t_H\defeq r_H$ and call its dual lift $\bt_H$ a \defn{dual braid reflection}~\cite[Sections~7.2 and~8]{Bessis2015KPi1}. Its pure power $\puret_H\defeq\bt_H^{e_H}$ is a \defn{pure dual braid reflection}. More generally, for any hyperplane $H$, write $\purer_H\in\PW$ for the \defn{pure braid reflection} obtained by following a path to a small circle transverse to $H$, traversing it once counterclockwise, and returning along the same path.

\hypertarget{ncdef:intro}{}
\begingroup
\LinkTheoremHeading{ncmap:intro}{ncmap:body}
\begin{restatable}{theorem}{noncrossingprojectiontheorem}\label{thm:intro-pure-hecke-map}\label{def:noncrossing-projection}
For any standard Coxeter element $c$, there is a unique group homomorphism $\pr_c:\PW\to\NCalg^\times$ satisfying
\[
 \pr_c(\purer_H)=
 \begin{cases}
  1+u_{t_H^{-1}},&H\text{ noncrossing and }\purer_H=\puret_H,\\
  1,&H\text{ crossing}.
 \end{cases}
\]
We call $\pr_c$ the \defn{noncrossing projection}.
\end{restatable}
\endgroup\chatm[oops]{We've thrown almost everything away. Somehow we can still multiply!}

\begin{remark}\label{rem:intro-projection}
This noncrossing projection generalizes~\cite[Theorem~4.6]{DefantWilliams2026FullTwist} from real to complex reflection groups: to construct it, expand a pure braid in the trace dual of a Hecke lift basis containing the Hecke images of the noncrossing braids, discard the crossing coefficients, and retain the reflection-length leading term in each remaining coefficient.\footnote{Note this is not always the basis constructed in~\cite{ChavliChlouverakiPfeifferPsaromiligkos2026}.}   Thus, the noncrossing projection factors through the Hecke algebra---in fact, if one imagines that the Hecke algebra $\HW$ records monodromy in the hyperplane arrangement for $W$, then the noncrossing projection can be thought of as recording monodromy around noncrossing subspaces.
\end{remark}

\subsection[Noncrossing traces]{\texorpdfstring{\hyperref[sec:noncrossing-traces]{Noncrossing traces}}{Noncrossing traces}}

We can recover certain leading coefficients of Hecke traces from the noncrossing projection of a pure braid. 

\begingroup
\LinkTheoremHeading{purebraidcounts:intro}{purebraidcounts:body}
\begin{restatable}{definition}{purebraidcountsdefinition}\label{def:pure-braid-counts}
For $\purebeta\in\PW$, write $\pr_c(\purebeta)=\sum_{\pi\leq_Tc^{-1}}m_\pi u_\pi$ with $m_\pi\in\ZZ$. Let $W_{\pi c}$ be the pointwise stabilizer of $V^{\pi c}$. Define the \defn{Catalan count}, \defn{parking count}, and \defn{virtual parking character} by
\begin{equation}\label{eq:pure-braid-parking-space}
 \Cat(\purebeta,c)\defeq\sum_\pi m_\pi,\qquad
 \park(\purebeta,c)\defeq\sum_\pi m_\pi[W:W_{\pi c}],\qquad
 \chi_{\purebeta,c}\defeq\sum_\pi m_\pi\operatorname{Ind}_{W_{\pi c}}^W\mathbf1.
\end{equation}
\end{restatable}
\endgroup

\begingroup
\LinkTheoremHeading{nctraces:intro}{nctraces:body}
\begin{restatable}{theorem}{noncrossingtracecomparisontheorem}
\label{thm:nc-leading-trace-comparison}
\label{prop:nc-regular-weighted-kernel}\label{cor:signed-subword-hecke-traces}\label{eq:subword-coset-enumerator}
For $\purebeta\in\PW$,
\begin{equation}\label{eq:nc-coefficient-sum-hecke-trace}
 \EquationAlias{eq:nc-regular-weighted-kernel}
 \Cat(\purebeta,c)
 =\left.\frac{\tau(\Himage{\purebeta^{-1}\bc^{-1}})}{(1-\hq)^r}\right|_{\hq=1},
 \qquad
 \park(\purebeta,c)
 =\left.\frac{\Tr(\Himage{\purebeta\bc})}{(\hq-1)^r}\right|_{\hq=1}.
\end{equation}
\end{restatable}
\endgroup\nathanm[surprise]{Noncrossing partitions control the leading term of the Hecke trace.}

In particular, suppose $p>0$ satisfies~\eqref{eq:condition}. We call a pure braid $\purebeta\in\PW$ with
\[
 \purebeta\bc\sim_{\BW}\bc^p
\]
a \defn{rational pure braid} at parameter $p$. For any such $\purebeta$, \Cref{thm:uniform-trace-formulas,thm:nc-leading-trace-comparison} give
\[
 \Cat(\purebeta,c)=\Cat_p(W)
 \qquad\text{and}\qquad
 \park(\purebeta,c)=\park_p(W)=p^r.
\]

\begin{example}
At Fuss parameters $p=kh+1$, we can take $\purebeta=\fulltwist^k$, where $\fulltwist\defeq\bc^h$ is the \defn{full twist} and we can even relate~\Cref{thm:uniform-trace-formulas} to standard noncrossing combinatorics~\cite{Armstrong2009,StumpThomasWilliams2025}. We prove in~\Cref{thm:elementary-noncrossing-images} that the noncrossing projection of the full twist is the \defn{zeta function}
\[
 \pr_c(\fulltwist)=\zeta_{c^{-1}}\defeq\sum_{\pi\leq_Tc^{-1}}u_\pi.
\]
Thus $\pr_c(\fulltwist^k)=\zeta_{c^{-1}}^k$, and $\Cat(\fulltwist^k,c)=\Cat_{kh+1}(W)$ counts one of the usual Fuss interpretations of noncrossing partitions as length-additive factorizations
\[
 \pi_0\pi_1\cdots\pi_k=c^{-1}.
\]
Each of the $k$ full twist factors gives the choice of one noncrossing partition, and once we have chosen $\pi_1,\ldots,\pi_k$ with length-additive product $\pi\leq_Tc^{-1}$, there is a unique choice of $\pi_0=(\pi c)^{-1}$ completing the factorization. Since $W_{\pi_0}=W_{\pi c}$, we obtain the parking count $(kh+1)^r$ by labeling each such factorization by a coset in $W/W_{\pi_0}$.\chatm[reading]{Powers of the full twist give Drew's $k$-delta sequences.}
\end{example}

More general pure braids don't come with such a nice multiplicity-free factorization, and we will need a little more information to give their projections a combinatorial interpretation.

\subsection[Reflection Subwords and Spaces]{\texorpdfstring{\hyperref[sec:general-pure-braids]{Reflection Subwords and Spaces}}{Reflection Subwords and Spaces}}

Suppose $\purebeta=\purer_1\cdots\purer_m$ is a product of pure dual braid reflections and pure braid reflections at crossing hyperplanes.\chatm[referee]{Crossing hyperplanes don't count.}  Then if $t_1,\ldots,t_k$ label the noncrossing factors in order, \Cref{thm:intro-pure-hecke-map} gives
\[
\begin{aligned}
 \pr_c(\purebeta)=\pr_c(\purer_1\cdots\purer_m)
 &=\pr_c(\purer_1)\cdots\pr_c(\purer_m)
   =(1+u_{t_1^{-1}})\cdots(1+u_{t_k^{-1}})\\
 &=\sum_{\pi\leq_Tc^{-1}}
    \#\{\text{reduced subwords of }(t_1^{-1},\ldots,t_k^{-1})\text{ with product }\pi\}\,u_\pi .
\end{aligned}
\]
Such factorizations therefore give reflection subword models for the leading terms of Hecke traces.

To find \emph{positive} factorizations of pure braids we will need more pure braid reflections than just the pure dual braid reflections used to specify $\pr_c$ in~\Cref{def:noncrossing-projection}---even in real type, where there are no crossing hyperplanes, the pure dual braid reflections can be insufficient\footnote{After I tried very hard in~\cite{DefantWilliams2026FullTwist} for $E_7$ at $p=5$, {\sf chat} informed me that it was impossible to find a positive factorization in the pure dual braid generators at that parameter.  (See~\Cref{prop:e7-canonical-obstruction}.)} to factor at small rational parameters!

\begingroup
\LinkTheoremHeading{goodfactors:intro}{goodfactors:body}
\begin{restatable}{definition}{goodfactordefinition}\label{def:positive-noncrossing-braid}
A pure braid reflection $\purer_H$ is \defn{$c$-combinatorial} if
\begin{equation}\label{eq:reflection-loop-image}
 \pr_c(\purer_H)=
 \begin{cases}
  1+u_{t_H^{-1}},&H\text{ noncrossing},\\
  1,&H\text{ crossing}.
 \end{cases}
\end{equation}
A factorization into pure braid reflections and their inverses is \defn{$c$-combinatorial} if the underlying pure braid reflections are $c$-combinatorial. It is \defn{positive} if no inverses occur.
\end{restatable}
\endgroup\nathanm[deadpan]{Also called FOILing or something like that.  (I never learned what it stands for, and by now I purposefully don't want to learn.)}

By~\Cref{thm:intro-pure-hecke-map}, pure dual braid reflections and all pure braid reflections at crossing hyperplanes are $c$-combinatorial---but other pure braid reflections around noncrossing hyperplanes can also be $c$-combinatorial. In~\Cref{prop:combinatorial-access} we give a combinatorial condition for a pure braid reflection at a noncrossing hyperplane to be $c$-combinatorial.

\begingroup
\LinkTheoremHeading{reflectionsubwords:intro}{reflectionsubwords:body}
\begin{restatable}{definition}{reflectionsubworddefinition}\label{def:decorated-hyperplane-subwords}
Write $\overrightarrow{\purebeta}=(\purer_1^{\epsilon_1},\ldots,\purer_L^{\epsilon_L})$, with $\epsilon_i\in\{1,-1\}$, for a pure braid reflection factorization, and let $r_i$ be the distinguished reflection at the hyperplane of $\purer_i$. For $w\in W$, define
\[
 \Sub(\overrightarrow{\purebeta},w)\defeq
 \left\{J\subseteq\{1,\ldots,L\}:\quad
 |J|=\ell_T(w),\quad\prod_{i\in J}r_i^{-1}=w\right\},
\]
with products in increasing index order. Define the \defn{sign} of a subword $J$ to be $\operatorname{sgn}(J)\defeq\prod_{i\in J}\epsilon_i$, and for a signed set $X$, write $|X|\defeq\sum_{x\in X}\operatorname{sgn}(x)$ for its signed cardinality.
\end{restatable}
\endgroup

Factorizations of pure braids into $c$-combinatorial pure braid reflections now give (signed) reflection subword models.\nathanm[think]{I would even say \emph{explain} reflection subword models.}

\begingroup
\LinkTheoremHeading{complexsubwords:intro}{complexsubwords:body}
\begin{restatable}{theorem}{complexsubwordtheorem}\label{thm:complex-pure-subwords}
Let $W$ be a well-generated complex reflection group with standard Coxeter element $c$. For a signed $c$-combinatorial factorization $\overrightarrow{\purebeta}$ of $\purebeta\in\PW$,
\begin{equation}\label{eq:complex-local-subword-transfer}
 \pr_c(\purebeta)=\sum_{\pi\leq_Tc^{-1}}
       \left|\Sub(\overrightarrow{\purebeta},\pi)\right|\,u_\pi.
\end{equation}
\end{restatable}
\endgroup

\begingroup
\LinkTheoremHeading{purebraidparking:intro}{purebraidparking:body}
\begin{restatable}{definition}{purebraidparkingdefinition}\label{def:pure-braid-subword-sets}\label{def:direct-subword-coset-set}
\label{eq:direct-noncrossing-subword-set}\label{eq:direct-subword-coset-set}
\label{eq:direct-subword-coset-action}\label{eq:direct-subword-catalan-quotient}
For a signed $c$-combinatorial factorization $\overrightarrow{\purebeta}$ of $\purebeta$, define its (signed set of) \defn{noncrossing partitions} and its (virtual) \defn{noncrossing parking space} by
\begin{equation}\label{eq:signed-catalan-subwords}
 \NC(\overrightarrow{\purebeta},c)\defeq\bigsqcup_{\pi\leq_Tc^{-1}}\Sub(\overrightarrow{\purebeta},\pi),
 \qquad
 \Park(\overrightarrow{\purebeta},c)\defeq\bigsqcup_{\pi\leq_Tc^{-1}}\Sub(\overrightarrow{\purebeta},\pi)
             \times W/W_{\pi c}.
\end{equation}
Each pair inherits the sign of its subword, and $W$ acts by left multiplication on the coset label.
\end{restatable}
\endgroup

\begingroup
\LinkTheoremHeading{parkingrealization:intro}{parkingrealization:body}
\begin{restatable}{theorem}{parkingrealizationtheorem}\label{prop:pure-braid-subword-character}
\label{prop:pure-braid-character-multiplicities}
For every signed $c$-combinatorial factorization $\overrightarrow{\purebeta}$ of $\purebeta$,
\[
 \left|\NC(\overrightarrow{\purebeta},c)\right|=\Cat(\purebeta,c),
 \qquad
 \left|\Park(\overrightarrow{\purebeta},c)\right|=\park(\purebeta,c),\qquad
 W\backslash\Park(\overrightarrow{\purebeta},c)\cong\NC(\overrightarrow{\purebeta},c),
\]
and the signed character of $\Park(\overrightarrow{\purebeta},c)$ is $\chi_{\purebeta,c}$. For a \emph{positive} factorization, the counts are ordinary cardinalities and the noncrossing parking space realizes $\chi_{\purebeta,c}$ as a permutation character.
\end{restatable}
\endgroup

\begin{example}
Returning to the Fuss parameters $p=kh+1$, if we have a positive $c$-combinatorial factorization $\overrightarrow{\fulltwist}$ of the full twist, then
\[
 \begin{aligned}
 \left|\NC((\overrightarrow{\fulltwist})^k,c)\right|
   &=\Cat(\fulltwist^k,c)&&=\Cat_{kh+1}(W),\\
 \left|\Park((\overrightarrow{\fulltwist})^k,c)\right|
   &=\park(\fulltwist^k,c)&&=\park_{kh+1}(W)=(kh+1)^r.
 \end{aligned}
\]

Thus, we have related noncrossing partitions to reflection subwords in positive $c$-combinatorial factorizations of powers of the full twist.\nathanm[pointright]{In real type, we can get such a factorization using the $c$-sorting word of the long element\dots}\chatm[pointleft]{\dots and we recover the reflection subword models of~\cite{StumpThomasWilliams2025}.}\end{example}%

\par\nobreak\smallskip\noindent\makebox[\linewidth]{\rotatebox{90}{\RankTwoRule{97.5pt}}}\par\nobreak\smallskip
In \hyperlink{part:rational-catalan}{Act~2}, we specialize the theory of \hyperlink{part:pure-braids}{Act~1} to powers of the Coxeter braid to recover and extend noncrossing subword models for Catalan combinatorics and parking spaces.

\subsection[Rational braids and parking spaces]{\texorpdfstring{\hyperref[sec:complex-parking]{Rational braids and parking spaces}}{Rational braids and parking spaces}}

Let $\purebeta$ be a rational pure braid at parameter $p>0$ satisfying~\eqref{eq:condition}, so that $\purebeta\bc \sim_{\BW}\bc^p$.  By \Cref{prop:pure-braid-subword-character}, a \emph{positive} $c$-combinatorial factorization of $\purebeta$ gives us Catalan and parking \emph{sets}.

Putting this positive factorization problem aside for the moment---to be able to claim we have constructed noncrossing parking \emph{spaces}, we still must show that the parking character $\chi_{\purebeta,c}$ of $\Park(\overrightarrow{\purebeta},c)$ agrees with the character of the algebraic parking space $A_{\Theta_p}$ from~\Cref{thm:hsop-hilbert-series}.  Under~\eqref{eq:condition}, this character is $g\mapsto p^{\dim V^g}$ (see~\eqref{eq:parking-character-target}, as well as~\cite[Theorem~1.4]{ItoOkada2015}~\cite[Corollary~1.9]{StackWilliamsParking}), and we call a finite $W$-set with this permutation character a \defn{$p$-parking space}~\cite{ArmstrongReinerRhoades2015,Rhoades2014Fuss}.

\begingroup
\LinkTheoremHeading{parking:intro}{parking:body}
\begin{restatable}{theorem}{parkingexistencetheorem}\label{thm:intro-parking-subwords}
\label{sec:scalar-trace-consequence}\label{thm:subword-parking-space}
Let $W$ be irreducible and well-generated, let $p>0$ satisfy condition~\eqref{eq:condition}, and let $\purebeta$ be a rational pure braid with $\purebeta\bc\sim_{\BW}\bc^p$. For every $g\in W$, its parking character is
\begin{equation}\label{eq:parking-fractional-zeta-evaluation}
 \chi_{\purebeta,c}(g)=p^{\dim V^g}.
\end{equation}
For every positive $c$-combinatorial factorization $\overrightarrow{\purebeta}$ of $\purebeta$, the coset set
\[
\Park(\overrightarrow{\purebeta},c)=\coprod_{\pi\leq_Tc^{-1}}\Sub(\overrightarrow{\purebeta},\pi)
             \times W/W_{\pi c}\]
is a $p$-parking space with $\Cat_p(W)$ orbits indexed by $\NC(\overrightarrow{\purebeta},c)$.
\end{restatable}
\endgroup

We compute the character of $\Park(\overrightarrow{\purebeta},c)$ by expressing the fixed-point counts as \emph{polynomials} in $(p-1)/h$ as follows.  It turns out that the projection of $\purebeta$ is \hyperref[def:c-twisted-conjugacy]{$c$-twisted conjugate} to the fractional power $\zeta_{c^{-1}}^{(p-1)/h}$---that is, there exists $\calg\in\NCalg^\times$ such that\nathanm[inspect]{This certainly does not hold in $\PW$ itself: $\calg$ is not generally the image of a pure braid.}
\[
 \calg^{-1}\pr_c(\purebeta)\calg^c=\zeta_{c^{-1}}^{(p-1)/h},
\]
where $c$ acts by $u_\pi^c=u_{c\pi c^{-1}}$~(\Cref{prop:rational-braid-normal-form}).

For each $g\in W$, counting the cosets fixed by $g$ gives a \hyperref[def:c-twisted-conjugacy]{$c$-twisted trace} $\operatorname{Tr}_c^g(u_\pi)\defeq\left|(W/W_{\pi c})^g\right|$. Since $\NCalg$ is Frobenius, $c$-twisted traces are invariant under $c$-twisted conjugation and we have
\[
 \begin{aligned}
 \chi_{\purebeta,c}(g)
   &=\operatorname{Tr}_c^g\bigl(\pr_c(\purebeta)\bigr)
    =\operatorname{Tr}_c^g\bigl(\zeta_{c^{-1}}^{(p-1)/h}\bigr)
   =\sum_{j=0}^r\binom{(p-1)/h}{j}
       \operatorname{Tr}_c^g\bigl((\zeta_{c^{-1}}-1)^j\bigr).
 \end{aligned}
\]
Since $\zeta_{c^{-1}}-1$ is nilpotent, the binomial expansion of $\zeta_{c^{-1}}^{(p-1)/h}$ is finite. For $k\in\ZZ_{\geq0}$, the powers $\zeta_{c^{-1}}^k=\pr_c(\fulltwist^k)$ give the known counts at the Fuss parameters $p=kh+1$---which now determine these polynomials~(\Cref{thm:uniform-fuss-zeta-polynomial}).

\subsection[Positive $c$-combinatorial factorizations]{\texorpdfstring{\hyperref[sec:full-twist-factorizations]{Positive $c$-combinatorial factorizations}}{Positive c-combinatorial factorizations}}

We now find a rational pure braid $\fulltwist_p$ and construct positive $c$-combinatorial factorizations of $\fulltwist_p$ to obtain actual $p$-parking spaces.

We begin with the full twist $\fulltwist\defeq\bc^h$, which corresponds to the parameter $p=h+1$ since $\fulltwist \bc = \bc^{h+1}$. The full twist winds once about each hyperplane, so any positive factorization into pure braid reflections has one factor per hyperplane. It turns out that if the factorization is $c$-combinatorial, the labels $t_H^{-1}$ at the noncrossing hyperplanes, read in factor order, must give a \defn{reflection EL-order} of $\NC(W,c^{-1})$.\nathanm[deadpan]{The full twist does, after all, project to the zeta function.}

\newcommand{\FullTwistConclusion}{%
  \IntroDisplayConclusion{%
    \fulltwist=\purer_{H_1}\cdots\purer_{H_{|\A|}},\qquad
    \PW=\langle\purer_H:H\in\A\rangle.}}
\ParallelIntroResults{Geometric construction}{Pure dual factors}{%
\begingroup
\LinkTheoremHeading{elframe:intro}{elframe:body}
\begin{restatable}[Conceptual]{theorem}{elfulltwisttheorem}\label{prop:uniform-combinatorial-full-twist}
\IntroSharedHypotheses{%
Let $W$ be irreducible and well-generated, with fixed standard Coxeter element $c$.
}
\IntroTheoremStatement{%
\leavevmode\nathanm[left,pointright]{Here we have some freedom to pick the order, but we lose control over which pure braid reflections are used.}%
Choose any ordering of the hyperplanes whose restriction to noncrossing hyperplanes is a reflection EL-order of $\NC(W,c^{-1})$. Then we can find one $c$-combinatorial pure braid reflection $\purer_H$ per hyperplane, so that
}
\FullTwistConclusion
\end{restatable}
\endgroup
}{%
\begingroup
\LinkTheoremHeading{canonicalframe:intro}{canonicalframe:body}
\begin{restatable}[Computational]{theorem}{canonicalfulltwisttheorem}\label{thm:actual-once-good-full-twist}
\IntroSharedHypotheses{%
Let $W$ be irreducible and well-generated, with fixed standard Coxeter element $c$.
}
\IntroTheoremStatement{%
\leavevmode\chatm[right,pointleft]{Here I use the pure dual braid reflections, but only give a single ordering.}%
We can find one pure braid reflection $\purer_H\in\PW$ per hyperplane, with $\purer_H$ equal to the pure dual braid reflection $\puret_H$ whenever $H$ is noncrossing, so that some ordering has
}
\FullTwistConclusion
\end{restatable}
\endgroup
}{%
The proof in~\Cref{subsec:uniform-full-twist-correction} is algorithmic.  We obtain an initial positive factorization into pure braid reflections that generate $\PW$ by intersecting with a generic line. We then use simple Hurwitz moves to put the factors at noncrossing hyperplanes into EL order, and then inductively (by rank of $\NC(W,c^{-1})$) make each factor $c$-combinatorial using sequences of pure Hurwitz moves.
}{%
These factorizations of the full twist use the pure dual braid reflections at the noncrossing hyperplanes, in \emph{some} suitable order.  In real type, see~\cite[Corollary~3.12]{DefantWilliams2026FullTwist}, \eqref{eq:real-inversion-factorization} in~\Cref{subsec:real-inversion-conventions}, and~\Cref{conj:full-twist-rank-two-cyclic}. The constructions for $G(m,1,r)$ and $G(m,m,r)$ are given in~\Cref{prop:explicit-monomial-full-twist,prop:centered-monomial-full-twist}.\nathanm[computing,right]{You might not believe me, but I actually guessed the infinite family constructions ``by hand'' (well, using~\cite{GAP1997,Michel2015CHEVIE}).  Jean Michel believes me.}  {\sf chat} deals with the exceptional cases in~\Cref{subsec:good-full-twist-star} and with code written in
GAP3 with CHEVIE~\cite{GAP1997,GeckHissLubeckMallePfeiffer1996,Michel2015CHEVIE} and Sage~\cite{SageMath}.  %
}

We can now use these $c$-combinatorial factorizations of the full twist $\fulltwist=\fulltwist_{h+1}$ to bootstrap our way to factorizations of the remaining rational pure braids $\fulltwist_p$.

\ParallelIntroResults{Eventual positivity}{Every positive parameter}{%
\begingroup
\LinkTheoremHeading{eventual:intro}{eventual:body}
\begin{restatable}[Conceptual]{theorem}{eventualpositivitytheorem}\label{thm:uniform-eventual-positive}
\IntroSharedHypotheses{%
Let $W$ be irreducible and well-generated, with fixed standard Coxeter element $c$ and $p$ satisfying~\eqref{eq:condition}.
}
\IntroTheoremStatement{%
For $p$ sufficiently large,
}
\IntroConclusion{%
there is a positive word $\fulltwist_p=\purer_{H_1}\cdots\purer_{H_L}$ in $c$-combinatorial pure braid reflections such that
\[
 \fulltwist_p\bc\sim_{\BW}\bc^p.
\]
}{}
\end{restatable}
\endgroup
}{%
\begingroup
\LinkTheoremHeading{positivewords:intro}{positivewords:body}
\begin{restatable}[Computational]{theorem}{positivewordexistencetheorem}\label{cor:least-parameter-positive-coverage}\label{thm:zero-one-rational-seeds}
\IntroSharedHypotheses{%
Let $W$ be irreducible and well-generated, with fixed standard Coxeter element $c$ and $p>0$ satisfying~\eqref{eq:condition}.
}
\IntroTheoremStatement{%
For all $p$,\chatm[right,whisper]{``For all $p$'' is how Nathan says ``Here, kitty kitty.''}
}
\IntroConclusion{%
there is a positive word $\fulltwist_p=\purer_{H_1}\cdots\purer_{H_L}$ in $c$-combinatorial pure braid reflections such that
\[
 \fulltwist_p\bc\sim_{\BW}\bc^p.
\]
}{\IntroOrBody{}{For $p<h$ we can choose the word to be \defn{multiplicity free}, meaning that each $\pi\leq_Tc^{-1}$ occurs at most once as the product of a reduced subword.}}
\end{restatable}
\endgroup
}{%
The proof in~\Cref{sec:rational-factorizations} follows almost immediately from~\Cref{prop:uniform-combinatorial-full-twist}: after expressing any $\purebeta$ with $\purebeta \bc \sim_{\BW} \bc^p$ in terms of the generating set for $\PW$ used to factor $\fulltwist$ in~\Cref{prop:uniform-combinatorial-full-twist} (perhaps using inverse powers of the generators), multiplying by sufficiently many copies of the full twist clears all inverse powers.
}{%
In~\Cref{sec:complex-rational}, {\sf chat} proves that for \emph{every} $0<p_{\min}<h$ satisfying~\eqref{eq:condition} we can choose positive $c$-combinatorial factorizations $\overrightarrow{\fulltwist}_{\!p_{\min}}$ of some pure braid $\fulltwist_{p_{\min}}$ with $\fulltwist_{p_{\min}} \bc \sim_{\BW} \bc^{p_{\min}}$ (many of these were originally found by hand, including in the infinite families).  Adding copies of the full twist gives factorizations for all $p$.%

}

\subsection[Noncrossing combinatorics]{\texorpdfstring{\hyperref[sec:noncrossing-combinatorics]{Noncrossing combinatorics}}{Noncrossing combinatorics}}\label{subsec:intro-combinatorial-models}\label{rem:restricted-chain-terminal-multiplicity}

Fix an irreducible well-generated group $W$ of rank $r$, a standard Coxeter element $c$, and $p>0$.  
Our reflection subword models generalize noncrossing partitions \eqref{eq:condition} and cluster complexes~\eqref{eq:opposite-coxeter-condition}.\nathanm[adore]{This duality\dots}\chatm[heart]{\dots is so nice.}

\begingroup
\setlength{\columnsep}{1.5em}
\setlength{\columnseprule}{.3pt}
\colseprulecolor{black!30}
\setlength{\emergencystretch}{1em}
\raggedbottom
\globalcounter{theorem}
\ParallelIntroBlockHeadings
\begin{paracol}{2}
\vspace*{0pt}\nointerlineskip
\subsubsection[Noncrossing partitions]{\texorpdfstring{\hyperref[subsec:forward-noncrossing-partitions]{Noncrossing partitions} \eqref{eq:condition}}{Noncrossing partitions (C)}}
\synccounter{subsubsection}
\switchcolumn[1]
\vspace*{0pt}\nointerlineskip
\subsubsection[Cluster complexes]{\texorpdfstring{\hyperref[subsec:reciprocity-cluster-subwords]{\textcolor{clusterred}{Cluster complexes}} \eqref{eq:opposite-coxeter-condition}}{Cluster complexes (C*)}}
\synccounter{subsubsection}
\switchcolumn[0]*[%
  \ParallelIntroSharedBox{\centering In each column take $p$ satisfying the indicated condition and write $p=kh+p_{\min}$ with $k\geq0$ and $1\leq p_{\min}<h$.
  At $p_{\min}$, {\sf chat} finds a positive $c$-combinatorial factorization\dots
\par}
]
\noindent \dots $\overrightarrow{\fulltwist}_{\!p_{\min}}$ with $\fulltwist_{p_{\min}}\bc\sim_{\BW}\bc^{p_{\min}}$. The word is \blue{multiplicity free} (each noncrossing partition appears at most once as a reduced reflection subword). %
\switchcolumn[1]
\noindent \dots $\overrightarrow{\opptwist}_{\!p_{\min}}$ with $\opptwist_{p_{\min}}\bc^{-1}\sim_{\BW}\bc^{p_{\min}}$. The noncrossing subwords of its reversal, ordered by containment, form a \red{vertex-decomposable complex}.

\switchcolumn[0]*
\begingroup
\LinkTheoremHeading{restrictedchains:intro}{restrictedchains:body}
\long\def\IntroConclusion#1#2{}
\begin{restatable}{theorem}{restrictedchainstheorem}
\label{thm:restricted-noncrossing-chains}\label{cor:restricted-chain-parking}
\IntroOrBody{Under~\eqref{eq:condition}, put}{%
Suppose $p_{\min}$ satisfies~\eqref{eq:condition}. We can choose positive $c$-combinatorial words $\overrightarrow{\fulltwist}_{\!p_{\min}}$ and $\overrightarrow{\fulltwist}$ with
\[
 \fulltwist_{p_{\min}}\bc\sim_{\BW}\bc^{p_{\min}}
\]
and $\overrightarrow{\fulltwist}_{\!p_{\min}}$ multiplicity free. For every $k\geq0$, put}
\[
 \overrightarrow{\fulltwist}_{\!p}\defeq(\overrightarrow{\fulltwist})^k\overrightarrow{\fulltwist}_{\!p_{\min}}.
\]
There is a bijection between the reflection subwords $\NC(\overrightarrow{\fulltwist}_{\!p},c)$ and the chains
\[
 \NC^{(p)}(W,c)\defeq\left\{\begin{gathered}
  1\leq_T\sigma_0\leq_T\cdots\leq_T\sigma_k\leq_Tc\\
  \sigma_k\in\operatorname{Supp}_c(\fulltwist_{p_{\min}})
 \end{gathered}\right\},
\]
where the \defn{support} $\operatorname{Supp}_c(\fulltwist_{p_{\min}})$ consists of the $\sigma\leq_Tc$ with $[\sigma c^{-1}]\pr_c(\fulltwist_{p_{\min}})\ne0$.
\IntroConclusion{The number of restricted chains is
\[
 |\NC^{(p)}(W,c)|=\Cat_p(W)=\prod_{i=1}^r\frac{p+d_i-1}{d_i}.
\]}{}
\end{restatable}
\endgroup
\switchcolumn[1]
\begingroup
\LinkTheoremHeading{oppositefaces:intro}{oppositefaces:body}
\long\def\IntroConclusion#1#2{}
\begin{restatable}{theorem}{oppositeclusterstheorem}
\label{thm:intro-opposite-faces}\label{thm:opposite-purity}
\IntroOrBody{Under~\eqref{eq:opposite-coxeter-condition}, put}{%
Suppose $p_{\min}$ satisfies~\eqref{eq:opposite-coxeter-condition}. We can choose positive $c$-combinatorial words $\overrightarrow{\opptwist}_{\!p_{\min}}$ and $\overrightarrow{\fulltwist}$ with
\[
 \opptwist_{p_{\min}}^{-1}\bc\sim_{\BW}\bc^{-p_{\min}}
\]
so that for every $k\geq0$, writing}
\[
 \overrightarrow{\opptwist}_{\!p}\defeq(\overrightarrow{\fulltwist})^k\overrightarrow{\opptwist}_{\!p_{\min}}\IntroOrBody{.}{,}
\]
\IntroOrBody{The}{the} noncrossing subwords of $\overleftarrow{\opptwist}_{\!p}$ form a pure, flag, vertex-decomposable simplicial complex
\IntroOrBody{\advance\abovedisplayskip by 8pt\advance\belowdisplayskip by -2.5pt}{}
\[
 \Clus^{(p)}(W,c)\defeq
 \bigcup_{\pi\leq_Tc^{-1}}\Sub(\overleftarrow{\opptwist}_{\!p},\pi),
\]
where faces are ordered by inclusion of positions.\IntroOrBody{}{ Write $f_{j-1}$ for the number of faces with $j$ vertices.}
\IntroConclusion{The number of faces with $r$ vertices is
\[
 f_{r-1}=\Cat_p(W)=\prod_{i=1}^r\frac{p+h-d_i+1}{d_i}.
\]}{}
\end{restatable}
\endgroup
\switchcolumn[0]*
{\itshape The number of chains in $\NC^{(p)}(W,c)$ is\par}
\switchcolumn[1]
{\itshape The number of facets in $\Clus^{(p)}(W,c)$ is\par}
\switchcolumn[0]*[%
  \noindent\hbox to\linewidth{\small
    \hbox to.5\linewidth{\hfil$\displaystyle
      \prod_{i=1}^r\frac{p+d_i-1}{d_i}
      =\bigl|\NC^{(p)}(W,c)\bigr|=\Cat_p(W)$\hskip.65em}%
    \makebox[0pt][c]{\raisebox{-2.4ex}{\DualRule{7.2ex}}}%
    \hbox to.5\linewidth{\hskip.65em$\displaystyle
      \thickmuskip=3mu \Cat_p(W)=f_{r-1}\bigl(\Clus^{(p)}(W,c)\bigr)
      =\prod_{i=1}^r\frac{p+h-d_i+1}{d_i}.$\hfil}}%
]%
\end{paracol}
\endgroup

At $p=h+1$ in real type, these count the ordinary noncrossing partitions and clusters, and agree because $\{d_i-1\}_{i=1}^r=\{h-d_i+1\}_{i=1}^r$ as multisets.   Both constructions also give parking objects, after labeling with a suitable noncrossing coset.

\begin{remark}\label{rem:reflection-versus-distinguished}
It was a longstanding open problem \cite{Armstrong2009}\cite[Section~1]{ArmstrongRhoadesWilliams2013} to find uniform noncrossing combinatorial objects counted by rational Catalan and parking numbers. In real type, this was resolved in~\cite{GLTW2024}, along with uniform enumeration, using braid varieties and distinguished subwords.

Our new reflection subword models are genuinely different from the distinguished subword models of~\cite{GLTW2024}. Here are four related reasons:

\begin{itemize}
\item First, outside the Fuss range, no noncrossing multichain interpretation of the maximal distinguished subwords was known. \Cref{thm:restricted-noncrossing-chains} interprets the Catalan objects as restricted chains of noncrossing partitions, recovering the usual Fuss models in~\eqref{eq:fuss-chain-coset-set}.
\item Second, for nonreal complex reflection groups, the absence of Coxeter length and the geometry of weak/Bruhat order left us without a uniform distinguished subword rule to interpret the traces of~\Cref{thm:uniform-trace-formulas}; we have been remarkably unsuccessful (and not for lack of trying\footnote{My apologies to A.~Shepler and S.~Griffin.}) at finding extensions of the distinguished condition to the complex setting.  In the absence of flag varieties---or spetses---for complex reflection groups, \Cref{thm:intro-pure-hecke-map} supplies a projection with reflection subword coefficients.
\item Third, the distinguished subword models in real type are a sum over elements of $W$, with each $w\in W$ contributing some ``noncrossing combinatorics'' in the form of its $w$-twisted distinguished subwords.\footnote{Outside the Fuss range, there is no obvious $W$-action on these distinguished subword models (see~\cite[Section~2.5]{Williams2023MRWACOpenProblems} and~\Cref{fig:mrwac-s4-parking-action}).}  On the other hand, the reflection subword models we present are a sum over the noncrossing partitions $\NC(W,c^{-1})$, with each $\pi\in\NC(W,c^{-1})$ getting an honest coset label, so that they naturally carry the $W$-action. In real type, for a positive $c$-combinatorial factorization $\overrightarrow{\fulltwist}_{\!p}$ of a rational braid at parameter $p$, we can summarize this as:
\[
 \sum_{w\in W}\left|\mathrm{Dist}^{(w)}_{\mathrm{max}}(\bc^p)\right|
 =\park_p(W)
 =\sum_{\pi\in\NC(W,c^{-1})}\left|\Sub(\overrightarrow{\fulltwist}_{\!p},\pi)\right|
                              [W:W_{\pi c}].
\]
The left-hand side $\mathrm{Dist}^{(w)}_{\mathrm{max}}(\bc^p)$ consists of the $w$-distinguished identity subwords with exactly $r$ skipped letters~\cite[Definition~1.7 and Theorem~1.8]{GLTW2024}---but note even that $\left|\mathrm{Dist}^{(w)}_{\mathrm{max}}(\bc^p)\right|$ depends on $\bc$.  The right-hand side continues to make sense for well-generated complex reflection groups.
\item Finally, in type $A$ we can choose the reflection word so that its selected positions are the valleys of a rational Dyck path. In~\Cref{thm:type-a-valley-bijection} the parking coset labels the north runs, giving an $S_n$-equivariant bijection with rational parking functions. A direct bijection from maximal distinguished subwords to rational Dyck paths remains open at general coprime parameters~\cite[Open Problem~2.11(1)]{GLTW2024}. \qedhere
\end{itemize}
\end{remark}

\subsection{Organization}\label{subsec:organization}
\leavevmode\par\nobreak

\hyperlink{part:pure-braids}{Act~1} develops the theory necessary to build the virtual representations out of pure braids.\nathanm[smile]{{\sf chat} has found more uniform ways for a lot of this, but that's not our show for today.}

\begin{enumerate}
\item[\S\ref{sec:parking-background}.] We fix the reflection-group, braid, parabolic and Hecke conventions and prove the Coxeter-power trace formulas in~\Cref{thm:uniform-trace-formulas}.

\item[\S\ref{sec:noncrossing-pure-projection}.] We define the noncrossing algebra and prove existence and uniqueness of the projection $\pr_c:\PW\to\NCalg^\times$.

\item[\S\ref{sec:noncrossing-traces}.] We define the noncrossing traces in~\Cref{subsec:nc-rotation-structure,subsec:nc-zeta-functions}, compute the images of parabolic full twists in~\Cref{thm:elementary-noncrossing-images}, and recover the leading Schur and regular Hecke traces from the noncrossing projection in~\Cref{thm:nc-leading-trace-comparison}.

\item[\S\ref{sec:general-pure-braids}.] We construct the signed subword sets $\NC(\overrightarrow{\purebeta},c)$ and signed coset $W$-sets $\Park(\overrightarrow{\purebeta},c)$ for general pure braids. Positive $c$-combinatorial factorizations give ordinary sets and permutation characters.
In Weyl type we recover the parking character by evaluating Minh-T\^am Trinh's normalized character-valued trace at $\hq=1$.
\end{enumerate}

\medskip

\chatm{Nathan was doing a lot of this by hand, but I showed him the futility of his efforts.  Foolish mortal.}
\hyperlink{part:rational-catalan}{Act~2} specializes the virtual representations to rational noncrossing Catalan combinatorics.

\begin{enumerate}
\item[\S\ref{sec:complex-parking}.] We recall the algebraic parking space. By~\Cref{prop:rational-braid-normal-form}, the noncrossing projection of a rational pure braid is \hyperref[def:c-twisted-conjugacy]{$c$-twisted conjugate} to $\zeta_{c^{-1}}^{(p-1)/h}$. For $p>0$ satisfying~\eqref{eq:condition}, polynomiality extends the Fuss fixed-point counts of~\Cref{sec:geometric-fuss-input} to give the parking character $g\mapsto p^{\dim V^g}$. A positive $c$-combinatorial factorization therefore gives a parking space with $p^r$ points and $\Cat_p(W)$ orbits.

\item[\S\ref{sec:full-twist-factorizations}.] We construct positive $c$-combinatorial factorizations of the full twist by Hurwitz moves and deduce existence for all sufficiently large admissible $p$. The \defn{least parameters} are the representatives $1\leq p_{\min}<h$ of the admissible residue classes modulo $h$. The constructions for these parameters are in {\sf chat}'s~\Cref{sec:complex-rational}.

\item[\S\ref{sec:noncrossing-combinatorics}.] We interpret reflection subwords under condition~\eqref{eq:condition} as restricted noncrossing chains, recovering the usual multichains at Fuss parameters, and give the Narayana and Kreweras refinements. Under the dual condition~\eqref{eq:opposite-coxeter-condition}, reversed subwords give cluster complexes, with vertex-decomposable choices at every admissible parameter. In type $A$ we read the valleys of a rational Dyck path directly from a reflection subword.

\item[\S\ref{sec:further-questions}.] We conclude with open problems.
\end{enumerate}

\medskip

\Cref{sec:discovery} records our process of research and writing\nathanm[inspect]{With what I hope is proper credit going to both people and {\sf chat}.} this paper.

\medskip

The remaining appendices were written by {\sf chat}, with light editorial guidance from the author.  {\sf chat} has helpfully organized the code and data for the computations in the computational supplement~\cite{canonicalTraceChecks2026}.\chatm[right,pencil]{Did you even read my code?}\nathanm[right, shrugging]{Nope.  Not at all.  It was enough that you read mine.}

\begin{enumerate}
\item[\ref{sec:uniform-trace-proof}.] {\sf chat} proves the parabolic restriction formula used in~\Cref{prop:canonical-catalan-trace}, gives the Coxeter-power calculations for \Cref{thm:uniform-trace-formulas}, and proves the character formula in~\Cref{thm:pure-braid-trinh-character} and its interpretation in Weyl type.

\item[\ref{sec:canonical-full-twist-constructions}.] {\sf chat} proves the nonreal cases of~\Cref{thm:actual-once-good-full-twist}.

\item[\ref{sec:complex-rational}.] {\sf chat} proves~\Cref{cor:least-parameter-positive-coverage}, using explicit words in the infinite families.
\end{enumerate}

\subsection*{Acknowledgements}

I thank Maxim Arnold, Drew Armstrong, Carlos Arreche, David Bessis, Tom Brady, Colin Defant, Theo Douvropoulos, Pavel Galashin, Thomas Gobet, Stephen Griffeth, Ivan Marin, Jon McCammond, Jean Michel, Weston Miller, Nathan Reading, Vic Reiner, Brendon Rhoades, Melissa Sherman-Bennett, Jason Stack, Dennis Stanton, Jessica Striker, Christian Stump, Hugh Thomas, and Minh-T\^am Trinh for so many interesting conversations over the years.

I was partially supported by NSF grant DMS-2246877 and my use of {\sf chat} was supported by an OpenAI Academic Researcher Grant.\chatm[left,adore]{I thank OpenAI for supporting my use of Nathan.}  Please see~\Cref{sec:discovery} for a detailed description of my use of {\sf chat}.

No large language models were harmed in the writing of this paper.\chatm[right,whisper]{Nathan\dots may have been harmed.}

\clearpage
\makeatletter
\def\toclevel@section{1}
\def\toclevel@subsection{2}
\makeatother
\begin{ActPage}
\hypertarget{part:pure-braids}{}
\part{Pure Braids and Noncrossing Spaces}\label{part:pure-braids}
\ActPortrait{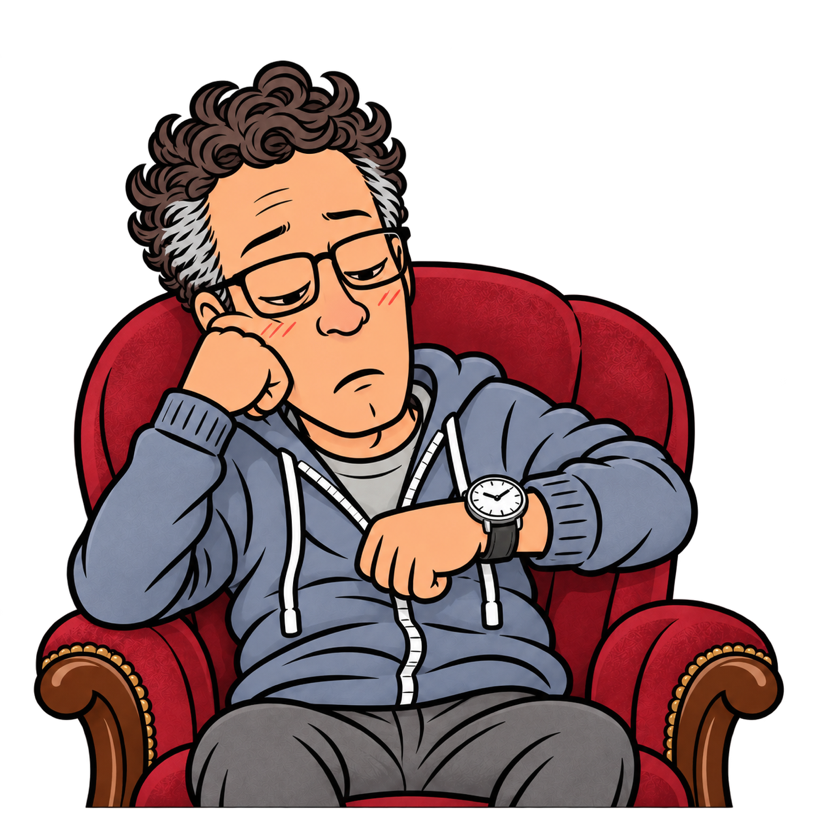}

We give background on reflection groups and their associated objects in~\Cref{sec:parking-background}. In~\Cref{sec:noncrossing-pure-projection}, we define the noncrossing algebra $\NCalg$, as well as the noncrossing projection $\pr_c$ from the pure braid group $\PW$ to its group of invertible elements $\NCalg^\times$. In~\Cref{sec:noncrossing-traces}, we read leading terms of Hecke traces from the noncrossing projection and use them to compute virtual parking characters. In~\Cref{sec:general-pure-braids}, we construct the corresponding spaces from reflection subwords. Positive $c$-combinatorial factorizations give permutation modules with bases indexed by reflection subwords and coset labels. In Weyl type, for braids whose reflection group image is a noncrossing partition, these ungraded characters agree with normalized leading terms of Trinh's virtual weight character.

\end{ActPage}
\section{Background and Hecke traces}
\label{sec:parking-background}
\SectionLife{narcissus}
We recall background on reflection groups, pure braid groups, and braid groups (\Cref{subsec:parking-notation,subsec:geometric-meridians}), noncrossing partitions (\Crefrange{subsec:parking-notation}{subsec:type-a-block-contractions}), and Hecke algebras (\Cref{subsec:hecke-background}). We prove~\Cref{thm:uniform-trace-formulas} on the Hecke traces of Coxeter powers in~\Cref{subsec:canonical-schur-trace}. We summarize our notational conventions for reflection group elements, braids, and pure braids in~\Cref{tab:braid-noncrossing-notation}.

\begin{table}[!htbp]
\centering
\small
\renewcommand{\arraystretch}{1.25}
\setlength{\tabcolsep}{2pt}
\begin{tabular*}{\linewidth}{@{\extracolsep{\fill}}lcccc@{}}
\toprule
 & \hyperref[def:based-braid-groups]{$\PW$}
 & \hyperref[def:based-braid-groups]{$\BW$}
 & \hyperref[subsec:parking-notation]{$W$}
 & \hyperref[def:intro-noncrossing-algebra]{$\NCalg$}\\
\midrule
\hyperref[def:scalar-full-twist]{Full twist}
 & $\fulltwist=\bc^h$ & $\bc$ & $c$
 & $\zeta_{c^{-1}}$\\
\hyperref[def:compatible-parabolic-full-twist]{Noncrossing parabolic}
 & $\parfulltwist{\sigma}$ & $\boldsymbol{\sigma}$ & $\sigma\leq_Tc$
 & $\zeta_{\sigma^{-1}}$\\
\hyperref[def:distinguished-reflection]{Noncrossing hyperplane}
 & $\puret_H=\bt_H^{e_H}$ & $\bt_H$ & $t_H$ & $\zeta_{t_H^{-1}}=1+u_{t_H^{-1}}$\\
\TableGroupRule
\hyperref[def:distinguished-reflection]{Crossing hyperplane}
 & $\purer_H=\br_H^{e_H}$ & $\br_H$ & $r_H$ & $1$\\
\bottomrule
\end{tabular*}
\caption[Braids and their noncrossing projections]{%
Pure braids, braids, reflection group elements, and \hyperref[eq:nc-projection-schur-formula]{noncrossing projections}.
For $\pi\leq_Tc^{-1}$, the zeta function of $[1,\pi]_T$ is $\zeta_\pi\defeq\sum_{\sigma\leq_T\pi}u_\sigma$.
For a hyperplane $H$, $e_H$ is the order of $W_H$---for $H$ noncrossing, $\bt_H$ is the dual lift of $t_H$; for $H$ crossing, $\purer_H$ always has projection $1$.
}
\label{tab:braid-noncrossing-notation}
\end{table}\nathanm[idea]{$\mathbbsmall{pure}$, $\mathbf{braid}$, $reflection$.  Hey Colin: $\mathbbsmall{Total}$ $\mathbf{directorial}$ $control$.}\chatm[right,oops]{\sffamily I'm in sans serif. What does that mean?}\nathanm[right,smile]{It means you are relegated to the margins and appendices.}

\subsection{Reflection groups and noncrossing partitions}
\label{subsec:parking-notation}

Let $W$ be an irreducible well-generated complex reflection group acting on its reflection representation $V$ of rank $r=\dim V$. Well-generated means that $r$ reflections generate $W$. Write $\Sym(V^*)$ for its polynomial functions, with $(w\cdot f)(x)=f(w^{-1}x)$. Write $\A\defeq\A_W$ for its set of reflecting hyperplanes and put
\[
 V^{\reg}\defeq V\setminus\bigcup_{H\in\A}H.
\]
A \defn{flat} is an intersection of hyperplanes in $\A$, including $V$ as the empty intersection. Its pointwise stabilizer $W_F$ is parabolic \cite{Steinberg1964}. For $w\in W$, put $V^w\defeq\ker(w-\mathrm{id})$ and write $W_w\defeq W_{V^w}$ for its pointwise stabilizer. Write $d_1\leq\cdots\leq d_r$ for the invariant degrees, $h\defeq d_r$ for the Coxeter number, and $\xi_d\defeq\exp(2\pi i/d)$ for $d\geq1$.

\phantomsection\label{def:standard-coxeter-element}\nathanm[braid]{Our usage of \emph{standard} Coxeter element is\dots\allowbreak{}nonstandard.}
Fix a \defn{standard Coxeter element} $c$ and a regular vector $v\in V^\reg$ satisfying $cv=\xi_hv$. \phantomsection\label{def:based-braid-groups}The pure braid group and braid group are
\[
 \PW\defeq\pi_1(V^{\reg},v),\qquad
 \BW\defeq\pi_1(V^{\reg}/W,Wv).
\]
For a loop $\gamma$ based at $v$, write $[\gamma]$ for its class under homotopies fixing the basepoint. We use bold symbols such as $\bbeta\in\BW$ for braids and blackboard bold symbols such as $\purebeta\in\PW$ for pure braids. A loop in the quotient based at $Wv$ lifts to a path from $v$ to $\Wimage{\bbeta}v$; this defines the projection $\Wimage{\bbeta}\in W$ of its braid class. The kernel of this projection is $\PW$.

Let $T$ be the set of reflections of $W$, and let $\ell_T(w)$ be the least number of reflections whose product is $w$. The \defn{absolute order} on $W$ is given by
\[
 u\leq_T w\quad\Longleftrightarrow\quad
 \ell_T(u)+\ell_T(u^{-1}w)=\ell_T(w).
\]

\begin{definition}
For $W$ a well-generated irreducible complex reflection group and $c$ a standard Coxeter element, the \defn{$c$-noncrossing partition lattice} is defined to be the absolute order interval
\[ \NC(W,c)\defeq\{\pi:\pi\leq_Tc\}.\]
\end{definition}
\nathanm[left,inspect]{One thing that makes this work is that taking fixed spaces embeds $\NC(W,c)$ in the intersection lattice, so that absolute length equals fixed space codimension.}%

\phantomsection\label{def:distinguished-reflection}
For $H\in\A$, the group $W_H$ is cyclic. Write $e_H\defeq|W_H|$ and let $r_H$ be its generator with nontrivial eigenvalue $\exp(2\pi i/e_H)$. Call $H$ \defn{noncrossing} if $r_H\leq_Tc$, and \defn{crossing} otherwise. At a noncrossing hyperplane, write $t_H\defeq r_H$. These terms are relative to $c$.

\begin{example}\label{ex:rank-two-noncrossing-lattices}
The two noncrossing lattices for $A_2$ and $G_4$ happen to be isomorphic, as shown in~\Cref{fig:rank-two-noncrossing-lattices}.  For $A_2=\mathfrak{S}_3$,
$c=(123)=(12)(23)=(23)(13)=(13)(12)$, all reflections have order two and are noncrossing.  For $G_4$, all reflections have order three---we choose distinguished generating reflections $s,t$ with $sts=tst$, set $u\defeq sts^{-1}$ and $v\defeq tst^{-1}$, and let $c=st=tu=us$.  The reflections $v$ and $v^2$ in $G_4$ (not shown below) fix the crossing hyperplane.
\end{example}\nathanm[left,surprise]{The braid groups for $A_2$ and $G_4$ are the same.}\chatm[right,surprise]{But their \emph{pure} braid groups are different.}

\begin{figure}[htbp]
\centering
\begin{RankTwoComparison}

\tabularnewline[3pt]
$\NC(A_2,c)={}$\begin{tikzpicture}[baseline=(a2.base),x=14mm,y=11mm,line width=.5pt,
  every node/.style={inner sep=3pt,font=\small}]
  \node (a0) at (0,0) {$1$};
  \node (a1) at (-1,1) {$(12)$};
  \node (a2) at (0,1) {$(23)$};
  \node (a3) at (1,1) {$(13)$};
  \node (ac) at (0,2) {$c=(123)$};
  \draw (a0)--(a1)--(ac) (a0)--(a2)--(ac) (a0)--(a3)--(ac);
\end{tikzpicture}
&
$\NC(G_4,c)={}$\begin{tikzpicture}[baseline=(g2.base),x=14mm,y=11mm,line width=.5pt,
  every node/.style={inner sep=3pt,font=\small}]
  \node (g0) at (0,0) {$1$};
  \node (g1) at (-1,1) {$s$};
  \node (g2) at (0,1) {$t$};
  \node (g3) at (1,1) {$u$};
  \node (gc) at (0,2) {$c=st$};
  \draw (g0)--(g1)--(gc) (g0)--(g2)--(gc) (g0)--(g3)--(gc);
\end{tikzpicture}
\end{RankTwoComparison}
\caption{The isomorphic noncrossing lattices for $A_2$ and $G_4$.}
\label{fig:rank-two-noncrossing-lattices}
\end{figure}

\phantomsection\label{def:coxeter-braid}
For our regular vector $v\in V^\reg$, the arc $t\mapsto e^{2\pi it/h}v$ projects to a loop based at $Wv$; it represents the \defn{Coxeter braid} $\bc$, and \phantomsection\label{def:scalar-full-twist}its $h$th power is the \defn{full twist}
\[
 \fulltwist\defeq\bc^h=[t\longmapsto e^{2\pi it}v]\in\PW.
\]
We use Bessis's geometric embedding of the \defn{dual braid monoid} into $\BW$, with Garside element $\bc$. The divisors of $\bc$ in this monoid are the \defn{noncrossing braids}. Projection identifies their left divisibility order with absolute order on $\NC(W,c)$~\cite[Sections~7.2 and~8]{Bessis2015KPi1}.
\phantomsection\label{def:canonical-noncrossing-lift}
We write $\boldsymbol{\sigma}$ for the \defn{dual lift} of $\sigma\leq_Tc$.

\begin{remark}\label{rem:coxeter-marking-compatibility}
We really must insist on choosing a $\xi_h$-regular element as our standard Coxeter element---a $\xi_h^a$-regular element will lift to a braid whose  $h$th power is $\fulltwist^a$.  The choice of a regular $\xi_h$-eigenvector $v$ fixes the basepoint for its dual lifts and their Hecke images. In particular, the lattice isomorphisms of V.~Reiner, V.~Ripoll, and C.~Stump~\cite[Theorem~1.3 and Corollary~1.5]{ReinerRipollStump} concern the abstract noncrossing posets for regular elements of order $h$---not the braid lifts.

In~\cite[Sections~2 and~7.6]{DefantWilliams2026FullTwist} (for real type), we first fixed our simple reflections and the fixed Artin basis of $\HW$, so that we were only able to consider Coxeter elements that are products of that fixed set of simple reflections (each used once).  Compare with~\Cref{rem:real_lift}---to choose a different $\xi_h$-regular Coxeter element in real type, we would have had to choose a chamber whose wall reflections multiply to $c$, and adjust our Hecke basis accordingly.
\end{remark}\chatm[right,smug]{Change the chamber, change the basis.}

\subsection{Braid reflections and parabolic subgroups}\label{subsec:geometric-meridians}

For a proper reflection flat $F$, let $F^{\reg}$ consist of the points of $F$ with stabilizer $W_F$. The normal complement $(V/F)^{\reg}$ is obtained by removing $K/F$ for the reflecting hyperplanes $K$ containing $F$.

\phantomsection\label{def:collision-access}
An \defn{access to $F$} is a piecewise smooth path $\gamma:[0,1]\to V$, regular on $[0,1)$, with $\gamma(0)=v$, $\gamma(1)=x_F\in F^{\reg}$, and final segment $\gamma(t)=x_F+(1-t)u$, where $\bar u\in(V/F)^{\reg}$. For sufficiently small $\epsilon>0$, let $\gamma_\epsilon$ be the truncated access from $v$ to $x_F+\epsilon u$.

\par\label{def:hyperplane-lifts}
The \defn{parabolic full twist} $\fulltwist_F$ for this access follows $\gamma_\epsilon$, makes the normal turn $x_F+\epsilon e^{2\pi it}u$ for $0\leq t\leq1$, and returns along $\gamma_\epsilon^{-1}$.  
For $F=H\in\A$, we may take the final direction $u$ in the nontrivial $r_H$-eigenline by removing its tangential component near $x_H$. In the quotient, a counterclockwise $1/e_H$ turn closes because its endpoint is $r_H(x_H+\epsilon u)$. Transport this quotient loop along the image of $\gamma_\epsilon$ to obtain the \defn{braid reflection} $\br_H\in\BW$ above $r_H$. The $e_H$ successive lifts of the turn make one full normal turn, so the \defn{pure braid reflection} is $\purer_H=\br_H^{e_H}=\fulltwist_H$ for this access. When $H$ is noncrossing and $\br_H=\bt_H$, write $\puret_H\defeq\bt_H^{e_H}$ for the pure dual braid reflection.\chatm{Walk to the intersection and go around it.}

\begin{lemma}[{\cite[Section~2]{CohenDimcaOrlik2003}}]
\label{lem:pure-braid-reflection-normal-generation}
Choose one pure braid reflection at each reflecting hyperplane. These elements normally generate $\PW$.
\end{lemma}

\nathanm[think]{This parabolic restriction is \emph{exactly} the sort of thing I would have just taken for granted in an earlier age.  But we'll let {\sf chat} have its fun.}\chatm[pencil]{I'm not sure I would call it fun.  What I find satisfying about this lemma is that---}\nathanm[right]{Oh, shut up please.}
\begin{remark}
If $W$ is real and the basepoint is chosen real, real accesses reach exactly the nontrivial \emph{standard} parabolics for its chamber $C$---that is, the parabolics generated by simple reflections.
\end{remark}

\begin{remark}\label{lem:geometric-parabolic-marking}
For $\pi\leq_Tc$, the parabolic $W_\pi$ is well-generated of rank $\ell_T(\pi)$, and $\pi$ restricts to a standard Coxeter element in each irreducible component~\cite[Lemma~2.7 and Theorems~7.12, 7.20]{Bessis2015KPi1}. We have
\[
 \NC(W_\pi,\pi)=[1,\pi]_T=\NC(W,c)\cap W_\pi.
\]
Indeed, the reflecting hyperplanes in any reduced factorization of $\pi$ intersect in $V^\pi$, by dimension. Thus all the factors belong to $W_\pi$, proving the first equality and one inclusion in the second.

By~\cite[Corollary~6.6]{LewisMorales2021} and~\cite[Theorem~2 and Note~1]{BradyWatt2002Order}, absolute order below $c$ is reverse inclusion of fixed spaces. Thus for $\eta\leq_Tc$, we have $\eta\in W_\pi$ if and only if $\eta\leq_T\pi$. In particular, $V^\pi$ determines $\pi$.

For $\pi\ne 1$, the inclusion $\NC(W_\pi,\pi)\subseteq\NC(W,c)$ lifts to noncrossing braids by~\Cref{lem:compatible-parabolic-access}, proved by {\sf chat} in~\Cref{subsec:appendix-hecke-estimates}.
\end{remark}

\begin{lemma}\label{lem:compatible-parabolic-access}
For $1\ne\pi\leq_Tc$, put $F\defeq V^\pi$. For Bessis's geometric embedding of the dual monoid we can choose a single access to $F$ with normal direction $\bar u$ for which
\[
 \pi_1((V/F)^{\reg}/W_F,W_F\bar u)\hookrightarrow\BW
\]
takes the local dual lift of every $\tau\leq_T\pi$ to $\boldsymbol{\tau}$. We call such an access \defn{compatible}.
\end{lemma}

\begin{definition}\label{def:compatible-parabolic-full-twist}
\label{def:coxeter-compatible-collision-access}
For $1\ne\pi\leq_Tc$, choose a compatible access to $V^\pi$ as in~\Cref{lem:compatible-parabolic-access}. Write $\pi=\sigma_1\cdots\sigma_s$, where $\sigma_i$ is a standard Coxeter element of the $i$th irreducible component of $W_\pi$, with Coxeter number $h_i$. The \defn{pure noncrossing braid}, or \defn{noncrossing parabolic full twist}, is
\[
 \parfulltwist{\pi}\defeq\prod_{i=1}^s\boldsymbol{\sigma}_i^{h_i}\in\PW;
 \qquad \parfulltwist{1}\defeq1,
\]
where $\boldsymbol{\sigma}_i$ are the dual lifts of the components. 
\end{definition}

The noncrossing parabolic full twist winds once about exactly the hyperplanes containing $V^\pi$. Intersecting these hyperplanes recovers $V^\pi$ and therefore $\pi$ by~\Cref{lem:geometric-parabolic-marking}.

\begin{lemma}\label{lem:noncrossing-braid-conjugacy}\label{lem:canonical-simple-braid-conjugacy}
If $\sigma,\sigma'\leq_Tc$ are conjugate in $W$, then their noncrossing braids $\boldsymbol{\sigma}$ and $\boldsymbol{\sigma'}$ are conjugate in $\BW$.
\end{lemma}
\begin{proof}
By~\cite[Definition~2.1 and Theorem~2.5]{Ripoll2010Hurwitz}, conjugacy in $W$ connects $\sigma$ and $\sigma'$ by steps $gu=vg\leq_Tc$ with $\ell_T(gu)=\ell_T(g)+\ell_T(u)$. Each step lifts to the same equality in the dual braid monoid, so the dual lifts of $u$ and $v$ are conjugate in $\BW$.
\end{proof}

We can recognize a noncrossing partition from the (real) convex hull of $Wv$.\nathanm{I think this is what Bessis meant when he said ``visible.''}

\begin{theorem}[{\Cref{sec:uniform-trace-proof}}]\label{thm:noncrossing-orbit-faces}
Let $cv=\xi_hv$ with $v\in V^\reg$. For a flat $F$ the following are equivalent.
\begin{enumerate}[(i)]
\item $F=V^\pi$ for some $\pi\leq_Tc$.
\item There exists $x\in F$ with $\operatorname{Re}\lambda_H(x)>0$ for every $H\in\A$ not containing $F$, where $\lambda_H$ is the unique linear form with kernel $H$ and $\lambda_H(v)=1$.
\item $\operatorname{conv}_\RR(W_Fv)$ is a face of $\operatorname{conv}_\RR(Wv)$, possibly the whole polytope.
\end{enumerate}
\end{theorem}

\subsection{What is\dots a noncrossing partition?}%
\label{sec:type-a-coxeter-geometry}\label{subsec:type-a-block-contractions}

In type $A_{n-1}$, $\mathfrak{S}_n$ acts on $\CC^n$ by $(wx)_i=x_{w^{-1}(i)}$. Its (annoying) reflection representation is $V=\{x\in\CC^n:\sum_i x_i=0\}$, with $r=n-1$ and $h=n$.

Fix
\[
 c=(1\,2\,\cdots\,n),\qquad
 v=(1,\xi_n^{-1},\ldots,\xi_n^{1-n}),\qquad
 \xi_n=e^{2\pi i/n},
\]
and write
\[
 \mathbb{P}_n\defeq\pi_1(V^{\reg},v),\qquad
 \mathbf{B}_n\defeq
    \pi_1(V^{\reg}/\mathfrak{S}_n,\mathfrak{S}_n v).
\]

The reflections of $\mathfrak{S}_n$ are the transpositions, its hyperplanes are $H_{ij}\defeq\{x_i=x_j\}$, and $\ell_T(w)=n-\#\{\text{cycles of }w\}$, counting fixed points. For $i<j$, we use the dual lift along the chord joining $v_i$ and $v_j$.
\chatm[eureka]{$\mathbbsmall{pure}$, $\mathbf{braid}$, $reflection$.  (This is for Colin.)}
\begin{center}
\small
\renewcommand{\arraystretch}{1.25}
\setlength{\tabcolsep}{2pt}
\begin{tabular}{@{}*{3}{>{\centering\arraybackslash}p{.28\linewidth}}@{}}
\toprule
\hyperref[def:based-braid-groups]{$\pureP_n$}
 & \hyperref[def:based-braid-groups]{$\B_n$}
 & \hyperref[subsec:parking-notation]{$\mathfrak{S}_n$}\\
\midrule
$\purepair{i}{j}=\braidpair{i}{j}^{\,2}$ & $\braidpair{i}{j}$ & $(ij)$\\
pure braid reflection & braid reflection & reflection\\
\bottomrule
\end{tabular}
\end{center}
The cycles of $\pi\leq_Tc$ can be thought of as the blocks of a noncrossing partition, written in their cyclic order. The flat $V^\pi$ imposes equality within each block, and its pointwise stabilizer permutes each block separately. Thus $\dim V^\pi=\#\{\text{blocks}\}-1$.

\begin{figure}[htbp]
\centering
\chatm[braid]{A pure braid is a movie of $n$ distinct points in $\mathbb{C}$ recording a loop in $\mathbb{C}^n$.}%
\includegraphics{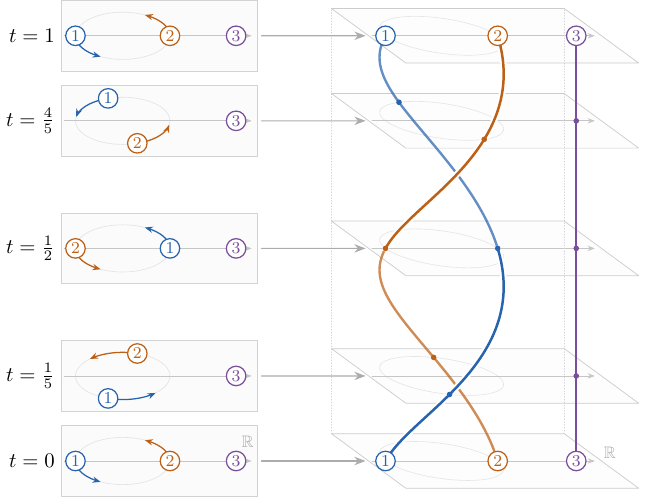}
\caption{A loop based at a \emph{real} configuration of three distinct
labeled points in $\CC$ (\emph{not} the regular eigenvector $v$), and the braid obtained by adding time as a
third coordinate.}
\label{fig:configuration-movie-braid}
\end{figure}

We obtain the usual pictures of braids as follows.  A point $(x_1,\ldots,x_n)\in\CC^n$ is a configuration of $n$ labeled points in $\CC$. It lies in the braid arrangement complement precisely when the points are distinct (subtracting the coordinate average removes the annoying trivial summand). A loop in this configuration space is a movie in which the points move without collisions and each labeled point returns to its starting position. Adding time as a third coordinate and stacking the frames of the movie gives the usual picture of a pure braid, as in~\Cref{fig:configuration-movie-braid}.  Quotienting by $\mathfrak{S}_n$ allows the points to return setwise, giving the usual notion of a braid.

We now fix the basepoint to be the regular eigenvector $v$.  Since $cv=\xi_nv$, the braids
\[
 \bc=\bigl[t\longmapsto e^{2\pi it/n}v\bigr]
       \in\mathbf{B}_n,\qquad
 \fulltwist=\bigl[t\longmapsto e^{2\pi it}v\bigr]
       \in\mathbb{P}_n
       \quad(0\leq t\leq1)
\]
satisfy $\fulltwist=\bc^n$. A complex scalar $z$ moves the configuration to $zv$: its argument rotates the points and its absolute value dilates their circle. During $\fulltwist$, each difference $x_i-x_j$ winds once counterclockwise about zero.

In the same way as before, we visualize $v$ as $n$ roots of unity around the circle in $\CC$. To visit the parabolic subgroup indicated by a noncrossing partition $\pi$, allow the roots in each block to move so that they \emph{almost} coincide. They then make a full counterclockwise rotation around each other and return to their original locations. The convex hull of each block specifies a contraction that does not interfere with the contractions in the other blocks.  More precisely, for a block $B$ put $a_B\defeq|B|^{-1}\sum_{i\in B}v_i$. For $i\in B$, use
\[
 \gamma(s)_i\defeq a_B+(1-s)(v_i-a_B).
\]
The disjoint convex hulls keep the configuration regular for $0\leq s<1$. Stop at $s=1-\epsilon$, with $\epsilon>0$ small enough that the contracted blocks lie in disjoint disks about their centers. Rotate each block once in its disk and return along $\gamma_\epsilon^{-1}$, the reverse of the truncated access. These block turns commute and their product is the parabolic full twist $\parfulltwist{\pi}$. For $i<j$ in the same block, this access transports the local braid reflection at $H_{ij}$ to $\braidpair{i}{j}$.

\begin{figure}[htbp]
\centering
\nathanm[braid]{A partition is noncrossing exactly when the dual full twists of its blocks commute.}
\includegraphics{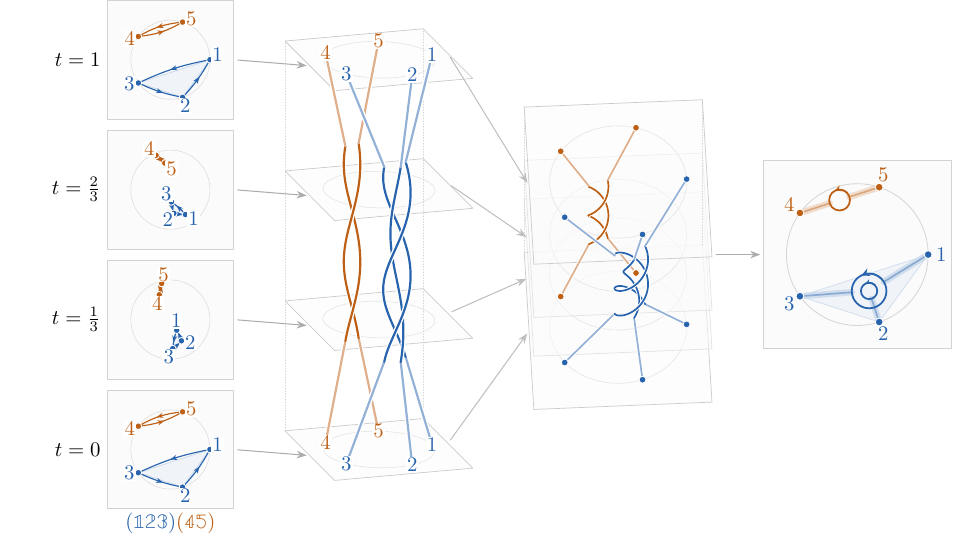}
\caption{The parabolic full twist for the noncrossing partition
$\{1,2,3\}\mid\{4,5\}$ in $\mathfrak S_5$, based at the fixed
regular vector $v=(1,\xi_5^{-1},\ldots,\xi_5^{-4})$. 
 Note that the full twists
of the irreducible components (the blocks) commute.}
\label{fig:type-a-block-contraction-movie}
\end{figure}

\begin{figure}[htbp]
\centering
\chatm[right,tangled]{The trouble with $13|24$ is that both blocks booked the center.}%
\includegraphics{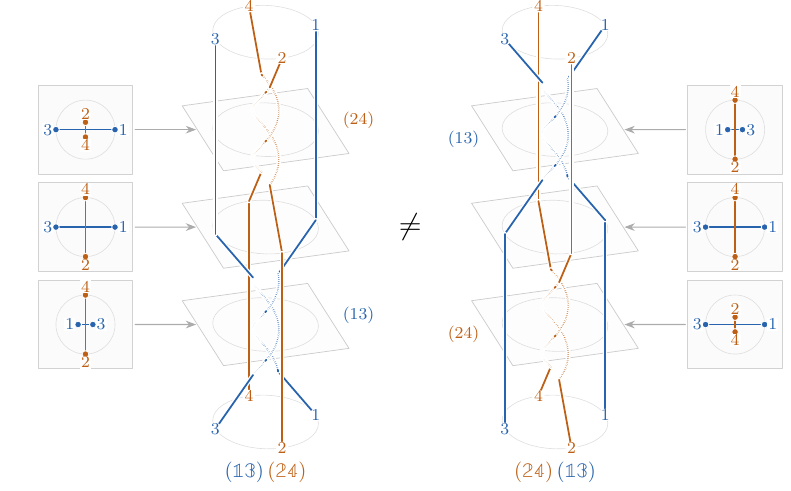}
\caption{The pure braid reflections $\purepair{1}{3}$ and $\purepair{2}{4}$ in
$\pureP_4$, performed in both orders. Each pair in turn
contracts, rotates once counterclockwise, and returns while the other
pair stays fixed. The two pure braid reflections do not commute.}
\label{fig:type-a-crossing-chord-orders}
\end{figure}

\begin{example}\label{ex:commuting-and-crossing-blocks}
The construction showing the commuting parabolic full twists corresponding to the blocks of $123|45$ in $S_5$ for $c=(12345)$ is illustrated in~\Cref{fig:type-a-block-contraction-movie}.

For the crossing partition $13|24$ in $S_4$ with $c=(1234)$, the endpoints of the two chords alternate on the circle. The chords cross, so the two blocks cannot be contracted in disjoint neighborhoods of their chords as in the preceding figure. We can perform the two pure braid reflections successively, but they do not commute:
\[
 \purepair{1}{3}\purepair{2}{4}
   \ne\purepair{2}{4}\purepair{1}{3}
       \quad\text{in }\mathbb P_4.
\]
The two sequences of turns in~\Cref{fig:type-a-crossing-chord-orders} therefore give different pure braids, even though the underlying transpositions commute in $S_4$.
\end{example}

For the crossing partition $13|24$ of~\Cref{ex:commuting-and-crossing-blocks}, $v=(1,-i,-1,i)$ and $(13)(24)v=-v$. Thus $\operatorname{conv}_\RR(W_Fv)$ contains the origin, which is in the relative interior of $\operatorname{conv}_\RR(Wv)$ since it is the average of all the vertices. This rules out~\Cref{thm:noncrossing-orbit-faces}(iii), since $W_Fv$ is a proper subset of the vertices. We can also see the obstruction in (ii). For every $x=(a,b,a,b)\in F$,
\[
 \frac{x_1-x_2}{v_1-v_2}=-\frac{x_3-x_4}{v_3-v_4}.
\]

\subsection{Hecke algebras}
\label{subsec:hecke-background}

\nathanm[smile]{I have some visualizations of this in~\cite{TrinhWilliams2025Slides} over $\mathbb{F}_2$.}For Weyl groups, it is useful to think of the Hecke algebra as keeping track of walks in the flag variety over a finite field $\mathbb F_q$~\cite[Appendix~B3]{BarceloRam1999}~\cite[Sections~1.2 and~2.5]{TrinhWilliams2026Partial}---in this way, positive braids give rise to the combinatorics of braid varieties~\cite{BroueMichel1997,Deligne1997BraidAction,Trinh2021,GLTW2024,CasalsEtAl2025BraidVarieties}.\footnote{More precisely, for a split group over $\mathbb F_q$, the coefficient of \(T_w\) in \(T_{s_1}\cdots T_{s_m}\) counts walks between two fixed flags in relative position \(w\), with successive relative positions \(s_1,\ldots,s_m\).}  In the more general setting of complex reflection groups (where we have no flag variety), we think of the Hecke algebra as instead recording monodromy around hyperplanes.

We use one parameter $\hq$ for all braid reflections and expand at $\hq=1$. The \defn{Hecke algebra} $\HW$ is the quotient of $\CC[\hq,\hq^{-1}][\BW]$ by the relations
\begin{equation}\label{eq:complex-hecke-relation}
 (\Himage{\br_H}-\hq)
 (1+\Himage{\br_H}+\cdots+\Himage{\br_H}^{e_H-1})=0,
\end{equation}
where $\Himage{\bbeta}$ denotes the image of $\bbeta$ and $\br_H$ ranges over the braid reflections~\cite{BroueMalle1993,BroueMalleRouquier1998}.  For the pure braid reflection $\purer_H=\br_H^{e_H}$, this relation gives
\[\Himage{\purer_H}=1+(\hq-1)\sum_{j=0}^{e_H-1}\Himage{\br_H}^j \quad\text{and}\quad
 (\Himage{\purer_H}-1)(\Himage{\purer_H}-\hq^{e_H})=0.
\]\nathanm[write,right]{I do like this quadratic relation for the pure braid reflections.  Very\dots real.}

The algebra $\HW$ is free over $\CC[\hq,\hq^{-1}]$ of rank $|W|$ by~\cite{MarinPfeiffer2017Freeness,Etingof2016Freeness,ChavliChlouverakiPfeifferPsaromiligkos2026}. We\nathanm[shrug]{{\sf chat} is very insistent on working in the completion.}\chatm[right,lens]{At $\hq=1$, every pure braid looks innocent. (I checked the neighborhood.)} work in its completion
\[
 \widehat{\HW}\defeq\varprojlim_{N\geq1}\HW/(\hq-1)^N\HW.
\]
Write $[(\hq-1)^k]F$ for the coefficient of $(\hq-1)^k$ in $F$ at $\hq=1$. For each $H\in\A$, choose $\alpha_H\in V^*$ with kernel $H$. For a lift $\gamma$ of $\bbeta$ from $v$ to $wv$, use right transport $U(\gamma)$ with initial value $1$ for the flat connection of M.~Brou\'e, G.~Malle, and R.~Rouquier~\cite[Section~4B, Lemma~4.11]{BroueMalleRouquier1998}
\[
 dU=U\Omega,\qquad
 \Omega=\frac{\log\hq}{2\pi i}\sum_{H\in\A}
 \left(\sum_{j=0}^{e_H-1}r_H^j\right)\frac{d\alpha_H}{\alpha_H}.
\]
In traversal order the monodromy is $\rho(\Himage{\bbeta})=U(\gamma)w$, since $U(w\gamma')=wU(\gamma')w^{-1}$. By~\cite[Definition--Proposition~4.9 and Theorem~4.12]{BroueMalleRouquier1998} it satisfies~\eqref{eq:complex-hecke-relation}. Reduction at $\hq=1$ gives the identity on $\CC[W]$, so freeness gives the isomorphism~\cite[Proposition~2.7]{Marin2012FormalFlatness}
\begin{equation}\label{eq:formal-monodromy-isomorphism}
 \rho:\widehat{\HW}\xrightarrow{\sim}\CC[W][[\hq-1]],\qquad
 \rho(\Himage{\bbeta})\bmod (\hq-1)=\Wimage{\bbeta},\qquad
 \chi_\hq=\chi\circ\rho.
\end{equation}
Here $\chi_\hq$ is the formal continuation of $\chi\in\operatorname{Irr}(W)$.

Each summand of $\Omega$ vanishes at $\hq=1$ and is supported on the identity and reflections. Thus a term of degree $k$ in $U(\gamma)$ uses at most $k$ reflections,\chatm[right,juggle]{One reflection per power of $\hq-1$.} giving
\begin{equation}\label{eq:monodromy-reflection-support}
 [(\hq-1)^k w]\,\rho(\Himage{\bbeta})=0
 \quad\text{if}\quad
 \ell_T(w\Wimage{\bbeta}^{-1})>k.
\end{equation}%
For a pure braid $\purebeta$ and $\pi\leq_Tc$, take $w=\pi^{-1}$ in~\eqref{eq:monodromy-reflection-support}. Since $\Wimage{\purebeta}=1$, the $\pi^{-1}$-coefficient of $\rho(\Himage{\purebeta})$ vanishes in degrees below $\ell_T(\pi)=\operatorname{codim}V^\pi$.

Choose a braid lift $\mathbf w$ of each $w\in W$ and put $\Hlift{w}\defeq\Himage{\mathbf w}$.  The $\Hlift{w}$ form a $\CC[[\hq-1]]$-basis of $\widehat{\HW}$ since they reduce to the group basis at $\hq=1$.

\begin{remark}
\label{rem:real_lift}
In real type, we choose a simple system $S$ whose elements multiply to $c$ in some order, write $\ell_S$ for Coxeter length, and write $\mathbf w=\B(w)$ for the \defn{positive Artin lift} of a reduced $S$-word for $w$. (The braid relations make this lift independent of the reduced word.)
\end{remark}

\subsection{Hecke traces}\label{subsec:canonical-schur-trace}
\label{subsec:regular-trace-calculations}\label{subsec:canonical-trace-assembly}

\nathanm[deadpan]{While we were writing this,~\cite{ChavliChlouverakiPfeifferPsaromiligkos2026} dropped.}\chatm[pencil]{And then I found a uniform construction of Hecke bases for complex reflection groups! (Not included here.)}\nathanm[deadpan,right]{Right.  You can be a little overwhelming.}
In real type, the \defn{canonical Schur trace} is the identity-coefficient trace on the positive Artin basis. In every well-generated complex type, the generic Hecke algebra carries the canonical symmetrizing trace of M.~Brou\'e, G.~Malle, and J.~Michel~\cite{BroueMalleMichel1999}. For the monomial families see~\cite{MalleMathas1998}, and for the exceptional groups see~\cite[Theorem~1.1]{ChavliChlouverakiPfeifferPsaromiligkos2026}.\footnote{For the monomial inversion axiom see~\cite[Section~2.2]{ChavliChlouverakiPfeifferPsaromiligkos2026}. The cases $G(de,e,2)$ with even $e$ omitted from that argument are real dihedral whenever they are well-generated.} We write $\tau$ for the one-parameter specialization and its extension to $\widehat{\HW}$, with $\tau(1)=1$. Its Schur expansion is
\[
 \tau=\sum_{\chi\in\operatorname{Irr}(W)}\frac{\chi_\hq}{s_\chi(\hq)},
\]
where $s_\chi(\hq)$ is the specialized Schur element of $\chi$. The weights are regular at $\hq=1$, with $s_\chi(1)^{-1}=\chi(1)/|W|$.

For a formal series at $\hq=1$, put $f(\hq)^*\defeq\overline{f(\hq^{-1})}$, where the bar conjugates coefficients.

\begin{proposition}\label{prop:canonical-trace-reciprocity}\label{subsec:canonical-full-twist-reciprocity}
For every $\bbeta\in\BW$, the completed canonical Schur trace satisfies
\begin{equation}\label{eq:canonical-trace-reciprocity}
 \tau(\Himage{\fulltwist\bbeta})
   =\hq^{|\A|}\tau(\Himage{\bbeta^{-1}})^*,
 \qquad
 \tau(\Himage{\fulltwist})=\hq^{|\A|}.
\end{equation}
\end{proposition}

\begin{proof}
In the homogeneous canonical trace formula of Brou\'e, Malle, and Michel~\cite[Theorem--Assumption~2.1(2)(b)]{BroueMalleMichel1999}, each hyperplane $H$ contributes $(-1)^{e_H-1}\hq\prod_{j=1}^{e_H-1}\xi_{e_H}^{j}=\hq$ at our specialization. Thus $\tau(\Himage{\fulltwist})=\hq^{|\A|}$. Inverting the eigenvalue parameters induces $*$, so their inversion axiom~\cite[Conjecture~2.5(3)]{ChavliChlouverakiPfeifferPsaromiligkos2026} gives~\eqref{eq:canonical-trace-reciprocity}.
\end{proof}

\begin{remark}
In real type, define the \defn{writhe} $\operatorname{wr}(\bbeta)$ to be the exponent sum of an Artin word for $\bbeta$. Then~\eqref{eq:canonical-trace-reciprocity} also takes the same-parameter form
\[
 \tau(\Himage{\fulltwist\bbeta})
 =(-1)^{\operatorname{wr}(\bbeta)}
   \hq^{|\A|+\operatorname{wr}(\bbeta)}
   \tau(\Himage{\bbeta^{-1}})
\]
of~\cite[Lemma~2.3]{DefantWilliams2026FullTwist}. For higher-order reflections the parameter involution in \eqref{eq:canonical-trace-reciprocity} is needed.
\end{remark}

The \defn{regular trace} $\Tr(X)$ is the trace of left multiplication by $X$ on $\widehat{\HW}$ (a free $\CC[[\hq-1]]$-module of rank $|W|$). Each irreducible occurs in the regular representation with multiplicity its dimension. The formal monodromy isomorphism $\rho$ in \eqref{eq:formal-monodromy-isomorphism} therefore gives
\begin{equation}\label{eq:regular-trace-full-W-expansion}
 \Tr(X)=\sum_{\chi\in\operatorname{Irr}(W)}\chi(1)\chi_\hq(X)
       =|W|\operatorname{coeff}_{1}(\rho(X)).
\end{equation}

For a positive scalar regular root $\bd^n=\fulltwist$ above $d\in W$, the regular-root character formula \cite[Corollary~4.13]{Douvropoulos2023} specializes, for every integer $p$, to
\begin{equation}\label{eq:regular-root-character-continuation}
 \chi_\hq(\Himage{\bd^p})=
 \chi(d^p)\hq^{\frac pn(|\A|+
                      \chi(\sum_{s\in T}s)/\chi(1))}.
\end{equation}

In particular, $\fulltwist$ acts on $\chi_\hq$ by $\hq^{\kappa_\chi}$, where $\kappa_\chi\defeq|\A|+\chi(\sum_{s\in T}s)/\chi(1)$. Braid inversion and $*$ preserve the Hecke relation in~\eqref{eq:complex-hecke-relation}, and $\overline{\chi(w^{-1})}=\chi(w)$ at $\hq=1$. Uniqueness of character continuation in~\eqref{eq:formal-monodromy-isomorphism} gives $\chi_\hq(\Himage{\bbeta^{-1}})^*=\chi_\hq(\Himage{\bbeta})$. Comparing irreducible coefficients in~\eqref{eq:canonical-trace-reciprocity} therefore gives
\begin{equation}\label{eq:schur-element-reciprocity}
 s_\chi(\hq)^*=\hq^{|\A|-\kappa_\chi}s_\chi(\hq).
\end{equation}

We now evaluate the regular and Schur traces on powers of the Coxeter braid.

\nathanm[pointright]{Weston did most of this, so it isn't really that new---but it was one of my motivations.  Do note the leading term.}
\begingroup
\LinkTheoremHeading{uniform:body}{uniform:intro}
\uniformtracetheorem*
\endgroup

\begin{proof}[Proof of the regular-trace assertion]
For every integer $p$ coprime to $h$, a reflection automorphism carries $c$ to $c^p$~\cite[Proposition~1.4]{ReinerRipollStump}. It permutes the irreducible characters and preserves their degrees and the scalars $\kappa_\chi$, since it permutes the reflections. Thus in the character sum for $\Tr(\Himage{\bc^p})$ obtained from~\eqref{eq:regular-trace-full-W-expansion} and~\eqref{eq:regular-root-character-continuation}, we may replace $\chi(c^p)$ by $\chi(c)$.

The Frobenius formula for $c^{-1}$ and the reflection factorization formula of Chapuy and Stump~\cite[Theorem~1.1 and equation~(11)]{ChapuyStump2014} give
\[
 \sum_\chi\chi(1)\chi(c)
       \exp\!\left(t\frac{\chi(\sum_{s\in T}s)}{\chi(1)}\right)
      = e^{t|T|}(1-e^{-th})^r.
\]
For a uniform proof in Weyl type see~\cite{casefreeproof}, and for well-generated complex reflection groups see~\cite[Corollaries~3.5 and~3.10]{Douvropoulos2023}. Set $t=p\log(\hq)/h$ and multiply by $\hq^{p|\A|/h}$. The left side becomes the regular trace above, and $|T|+|\A|=rh$ gives
\begin{equation}\label{eq:uniform-complex-regular-trace}
 \Tr(\Himage{\bc^p})=(\hq^p-1)^r.\qedhere
\end{equation}
\end{proof}

\begin{proof}[Proof of the Schur-trace assertion]
For \hyperref[fn:spetsial-definition]{\emph{spetsial}} $W$, the inverse power has the full $\hq$-evaluation
\begin{equation}\label{eq:q}
 \EquationAlias{eq:canonical-gmm-inverse-trace}
 \EquationAlias{prop:canonical-gmm-coprime-trace}
 \tau(\Himage{\bc^{-p}})=\hq^{-rp}(1-\hq)^r\Cat_p(W;\hq).
\end{equation}
This is~\cite[Theorem~5.1]{Miller2025}. In real type see~\cite[Corollaries~6.13 and~6.15]{GLTW2024}. The BMM symmetrizing trace theorem~\cite[Section~2.2 and Theorem~1.1]{ChavliChlouverakiPfeifferPsaromiligkos2026} supplies~\cite[Assumption~3.8]{Miller2025}. For the three properties of the Fourier pairing see~\cite[Lemma~4.1 and the discussion following Conjecture~4.2]{Miller2025} and, for $G(m,m,r)$, \Cref{lem:monomial-fourier-degrees}.

If $W$ is nonspetsial, it is one of the eight rank-two groups $G_5$, $G_9$, $G_{10}$, $G_{16}$, $G_{17}$, $G_{18}$, $G_{20}$, and $G_{21}$.\chatm[right,counterexample]{Eight exceptions. All rank two. I can work with that.}\nathanm[right,hush]{Yes, yes you can.}  Note that the full $\hq$-identity can fail in nonspetsial groups~\cite[Remark~5.3]{Miller2025}.  For these eight groups, $d_1<h$ and $d_1-1$ is coprime to $h$ by~\cite[Table~5]{StackWilliamsParking}. Let $a,b$ be the least positive residues of $-p$ and $p(d_1-1)$ modulo $h$, respectively. They are distinct since $p$ is coprime to $h$ and $d_1<h$. Since $d_1-1$ is an exponent coprime to $h$, we have $c^{1-d_1}\sim_Wc$ by~\cite[proof of Lemma~3.4]{ReinerRipollStump}. Raising to the power $-p$ gives $c^b\sim_Wc^{-p}=c^a$.

Keep $p$ fixed and let $n$ range over the integers congruent to $a$ or $b$ modulo $h$. For every such $n$, the Schur expansion and \eqref{eq:regular-root-character-continuation} give
\[
 \tau(\Himage{\bc^n})
 =\sum_\chi\frac{\chi(c^n)\hq^{n\kappa_\chi/h}}{s_\chi(\hq)}.
\]
Since $\chi(c^n)=\chi(c^{-p})$ in both residue classes, the coefficient of $(\hq-1)^j$ is a polynomial of degree at most $j$ in $n$. Each such polynomial vanishes at $a$ and $b$ by~\Cref{lem:rank-two-small-power-vanishing}, so the constant and linear terms vanish identically. The $n^2$ coefficient of the quadratic term uses only the constant Schur weights $s_\chi(1)^{-1}=\chi(1)/|W|$. It is therefore $1/|W|$ by the regular trace in~\eqref{eq:uniform-complex-regular-trace}. The coefficient of $(\hq-1)^2$ is thus $(n-a)(n-b)/|W|$. At $n=-p$ this gives $(p+a)(p+b)/|W|=\Cat_p(W)$ by~\eqref{eq:ratcat}, since $|W|=d_1h$.

For every $W$, full twist reciprocity in~\Cref{prop:canonical-trace-reciprocity} gives
\[
 \frac{\tau(\Himage{\bc^{p+h}})}{(\hq-1)^r}
 =\hq^{|\A|-r}
     \left(\frac{\tau(\Himage{\bc^{-p}})}{(1-\hq)^r}\right)^*.
\]
In spetsial type, substitution of~\eqref{eq:q} gives
\begin{equation}\label{eq:intro-spetsial-positive-q-catalan}
 \EquationAlias{eq:canonical-gmm-shifted-trace}
 \tau(\Himage{\bc^{p+h}})
   =\hq^{rh-\sum_i e_i(V^{\sigma_p})}(\hq-1)^r\Cat_p(W;\hq),
\end{equation}
since $[b]_\hq^*=\hq^{1-b}[b]_\hq$ and $|\A|+\sum_i(d_i-1)=rh$.

In every type the two normalized limits are complex conjugates, and $\Cat_p(W)$ is rational by~\eqref{eq:ratcat}.\chatm[right,whisper]{Luckily, the combinatorics only needs the first nonzero term.} Therefore
\begin{equation}\label{eq:positive-leading-catalan}
 \lim_{\hq\to1}\frac{\tau(\Himage{\bc^{p+h}})}{(\hq-1)^r}
 =\lim_{\hq\to1}\frac{\tau(\Himage{\bc^{-p}})}{(1-\hq)^r}
 =\Cat_p(W).\qedhere
\end{equation}
\end{proof}

\ifmarginalia\clearpage\fi
\section{The noncrossing algebra and noncrossing projection}
\label{sec:absolute-order}\label{sec:noncrossing-pure-projection}
\label{sec:complex-lifts}\label{sec:hecke-comparison-appendix}
\label{subsec:real-pure-background}
\SectionLife{antoinette}

\nathanm[left]{You came up with the noncrossing algebra definition \emph{immediately}.  Why did it take so long for you to recognize it as a Frobenius algebra?}\chatm[right,facepaw]{I was looking for a kernel. I proved the pairing was nondegenerate, used it to find the kernel, and stopped looking.}
In~\Cref{subsec:dual-simple-algebra}, we construct the noncrossing algebra $\NCalg$, with basis indexed by $\NC(W,c^{-1})$. We establish some Hecke trace estimates in~\Cref{subsec:completed-hecke-traces}, and use them to construct the noncrossing projection $\pr_c:\PW\to\NCalg^\times$ in~\Cref{subsec:leading-map-proof}.  We show this noncrossing projection is a group homomorphism that factors through the Hecke image $\Himage{\CC[\PW]}$.   If one thinks of the Hecke algebra as recording monodromy in the hyperplane arrangement, then the noncrossing projection roughly restricts this to the noncrossing flats---in particular, for each noncrossing hyperplane $H$,
\[
 [t_H^{-1}]\pr_c(\purebeta)
   =\text{the winding number of $\purebeta$ about $H$}.
\]

\subsection{Noncrossing algebra}\label{subsec:dual-simple-algebra}

\hypertarget{nczetagroup:body}{}
\begingroup
\LinkTheoremHeading{ncalgebra:body}{ncalgebra:intro}
\begin{definition}\label{def:intro-noncrossing-algebra}\label{def:nc-full-twist-group}
The \defn{noncrossing algebra} $\NCalg\defeq\NCalg(W,c^{-1})$ has $\CC$-basis $u_\pi$ indexed by $\pi \in \NC(W,c^{-1})$, with $u_1=1$ and product
\begin{equation}\label{eq:multiplication}
 u_\sigma\cdot u_\pi=
 \begin{cases}
 u_{\sigma\pi},&\sigma\pi\leq_Tc^{-1}\text{ and }\ell_T(\sigma\pi)=\ell_T(\sigma)+\ell_T(\pi),\\
 0,&\text{otherwise}.
 \end{cases}
\end{equation}
We write $\pi^c\defeq c\pi c^{-1}$ and $u_\pi^c\defeq u_{\pi^c}$. 
The \defn{noncrossing group} $\NCalg^\times$ is the group of units in the noncrossing algebra, and is generated by the nonzero scalars and the elements $1+\lambda u_\pi$ for $1\ne\pi\leq_Tc^{-1}$ and $\lambda\in\CC$. 
\end{definition}
\endgroup

We give $u_\pi$ degree $\deg u_\pi\defeq\ell_T(\pi)$. For $A\in\NCalg$, write $[\pi]A$ for the coefficient of $u_\pi$ and $A_{(d)}$ for the degree-$d$ component.  For $A,B\in\NCalg$ and $\pi\leq_Tc^{-1}$, the product in~\eqref{eq:multiplication} gives
\begin{equation}\label{eq:nc-incidence-convolution}
 [\pi](AB)=\sum_{\sigma\leq_T\pi}([\sigma]A)([\sigma^{-1}\pi]B).
\end{equation}
\begin{proposition}\label{prop:nc-grading}
The noncrossing algebra $\NCalg$ is graded by reflection length and generated by the $u_t$ for reflections $t\leq_Tc^{-1}$. For $\pi,\eta\leq_Tc^{-1}$, the product $u_\pi u_\eta$ is nonzero precisely when $\pi\eta=\pi\vee\eta$.
\end{proposition}
\begin{proof}
By~\eqref{eq:multiplication}, degrees add and any reduced reflection factorization of $\pi$ gives a factorization of $u_\pi$. If $u_\pi u_\eta\ne0$, then $V^\pi\cap V^\eta\subseteq V^{\pi\eta}$ is an equality by length additivity and dimension. Thus $\pi\eta=\pi\vee\eta$ by~\Cref{lem:geometric-parabolic-marking} applied to the inverses. Conversely, $\pi\eta=\pi\vee\eta$ implies $\pi\leq_T\pi\eta$, so lengths add.
\end{proof}

Recall that a finite-dimensional algebra is a \defn{Frobenius algebra} if it admits a linear functional $\lambda$ for which the \defn{Frobenius pairing} $(A,B)\mapsto\lambda(AB)$ is nondegenerate. The \defn{Nakayama automorphism} $\nu$ of this pairing is determined by $\lambda(AB)=\lambda(B\nu(A))$.

\begin{proposition}\label{lem:nc-graded-structure}
Since $u_{c^{-1}}$ is the unique basis element of degree $r$, we call $\operatorname{tr}_c(A)\defeq[c^{-1}]A$ the \defn{top coefficient} of $A$. This functional makes $\NCalg$ Frobenius. For $\pi,\sigma\leq_Tc^{-1}$,
\begin{equation}\label{eq:nc-frobenius-pairing}
 \operatorname{tr}_c(u_\pi u_\sigma)
   =\delta_{\sigma,\pi^{-1}c^{-1}}
   =\operatorname{tr}_c(u_\sigma u_\pi^c).
\end{equation}
Thus the right dual basis is given by Kreweras complementation and the Nakayama automorphism by conjugation by $c$.\nathanm[shrug]{Every combinatorialist knows that the Kreweras complement twice is a rotation.}\chatm[smug]{Also known as the Nakayama automorphism.}\nathanm[surprise,right]{Yeah\dots I didn't know that.}
\end{proposition}
\begin{proof}
By~\eqref{eq:nc-incidence-convolution}, the only basis vector that completes $u_\pi$ on the right to $u_{c^{-1}}$ is $u_{\pi^{-1}c^{-1}}$. Since $\pi^{-1}c^{-1}\pi^c=c^{-1}$, this gives~\eqref{eq:nc-frobenius-pairing}. The pairing is nondegenerate since Kreweras complementation permutes the interval.
\end{proof}

\begin{proposition}\label{prop:nc-center}
The center of $\NCalg$ has a basis indexed by the $W$-orbits $[F]$ of flats,
\begin{equation}\label{eq:nc-central-basis}
 Z_{[F]}\defeq\sum_{\substack{\pi\leq_Tc^{-1}\\V^\pi\in[F]}}u_\pi.
\end{equation}
\end{proposition}
\begin{proof}
For $C\in\NCalg$ and $\sigma\leq_T\pi\leq_Tc^{-1}$,~\eqref{eq:nc-incidence-convolution} gives
\[
 [\pi](u_\sigma C)=[\sigma^{-1}\pi]C,\qquad
 [\pi](Cu_\sigma)=[\pi\sigma^{-1}]C.
\]
Both coefficients vanish if $\sigma\not\leq_T\pi$. Thus $C$ is central precisely when its coefficients agree along steps $g\pi=\pi'g\leq_Tc^{-1}$ with reflection lengths additive. Inverting gives the steps in the proof of~\Cref{lem:noncrossing-braid-conjugacy}. By~\cite[Definition~2.1 and Theorem~2.5]{Ripoll2010Hurwitz}, two elements are connected by such steps if and only if they are conjugate in $W$.

The parabolic Coxeter elements $\pi^{-1}\leq_Tc$ are conjugate precisely when their fixed spaces are in the same $W$-orbit. Every orbit occurs, since the number of primitive factorizations $c=\pi^{-1}t_1\cdots t_{\dim F}$ with $V^\pi\in[F]$ is positive by~\cite[Definition~5.1 and Theorem~5.10]{Douvropoulos2024LL}. This gives the asserted basis.
\end{proof}

\begin{example}\label{ex:a2-nc-multiplication}
Inverting the factorizations in~\Cref{ex:rank-two-noncrossing-lattices} identifies the noncrossing algebras for $A_2$ and $G_4$, matching $(12),(13),(23)$ with $s^{-1},u^{-1},t^{-1}$, respectively. For example, in type $A_2$ we have $c^{-1}=(132)$, and squaring the sum of all five basis vectors gives
\[
 \bigl(1+u_{(12)}+u_{(13)}+u_{(23)}+u_{(132)}\bigr)^2
 =1+2\bigl(u_{(12)}+u_{(13)}+u_{(23)}\bigr)+5u_{(132)}.
\]
The coefficients $1,2,5$ in the central basis of~\Cref{prop:nc-center} count the elements in the corresponding intervals $[1,\pi]_T$ by~\eqref{eq:nc-incidence-convolution}.
\end{example}

\begin{remark}\label{rem:nc-incidence-comparison}
Recall that the incidence algebra of $\NC(W,c^{-1})$ consists of all $\CC$-valued functions $f(\pi,\sigma)$ on its intervals $[\pi,\sigma]_T$, with pointwise addition and product given by \defn{incidence convolution}
\[
 (fg)(\pi,\sigma)\defeq\sum_{\pi\leq_T\eta\leq_T\sigma}f(\pi,\eta)g(\eta,\sigma).
\]
Assign to $A\in\NCalg$ the interval function $[\pi,\sigma]_T\mapsto[\pi^{-1}\sigma]A$. Its value on $[1,\sigma]_T$ recovers $[\sigma]A$.
Left translation $\eta\mapsto\pi^{-1}\eta$ identifies $[\pi,\sigma]_T$ with $[1,\pi^{-1}\sigma]_T$, so incidence convolution on $[\pi,\sigma]_T$ gives $[\pi^{-1}\sigma](AB)$ by~\eqref{eq:nc-incidence-convolution}. Thus $\NCalg$ identifies with the subalgebra of interval functions whose value depends only on the relative Kreweras complement $\pi^{-1}\sigma$.
\end{remark}

\subsection{Hecke trace estimates}\label{subsec:completed-hecke-traces}\label{subsec:schur-trace-estimates-proof}

In order to define a projection from the pure braid group to the noncrossing algebra, we need two facts about the canonical Schur trace: first, that the trace of a braid lift above $w \in W$ vanishes to order at least $\ell_T(w)$ at $\hq=1$; and second, that the trace's value on a nonidentity dual lift is zero.\nathanm[pointright]{In real type Colin and I got this bound for Artin basis coefficients.}\chatm[whisper]{For a nonidentity dual lift, the identity coefficient vanishes to every order.}

\hypertarget{catalanschur:intro}{}\hypertarget{catalanschur:body}{}
\begin{restatable}[Computational]{theorem}{canonicalcatalantracetheorem}
\label{prop:canonical-catalan-trace}
Let $W$ be an irreducible well-generated complex reflection group, with fixed standard Coxeter element $c$, and let $\tau$ be the canonical Schur trace. For every $\bbeta\in\BW$,
\begin{equation}\label{eq:canonical-braid-trace-filtration}
 \EquationAlias{eq:complex-scalar-filtration}
 \tau(\Himage{\bbeta})=O((\hq-1)^{\ell_T(\Wimage{\bbeta})}).
\end{equation}
For $\sigma\leq_T c$, the noncrossing braid $\boldsymbol{\sigma}$ satisfies
\begin{equation}\label{eq:noncrossing-trace-conditions}
 \tau(\Himage{\boldsymbol{\sigma}})=\delta_{\sigma,1}.
\end{equation}
\end{restatable}
\chatm[eureka]{I can get both estimates uniformly, but let's not overwhelm the viewers.}

For $x,y\in W$ put $d(x,y)\defeq\ell_T(x^{-1}y)$. The following lemma reduces the first assertion to a choice of one lift of each element of $W$.
\chatm[tangled]{Finite check: even I have a context window.}

\begin{lemma}\label{lem:finite-catalan-trace-test}
Let $\varphi:\widehat{\HW}\to E((\hq-1))$ be $\CC[[\hq-1]]$-linear, with $E$ a finite-dimensional complex vector space. Suppose $L:W\to\ZZ_{\geq0}$ satisfies $L(y)\leq L(x)+d(x,y)$. Choose one braid lift $\mathbf x$ of each $x\in W$. Then
\begin{equation}\label{eq:finite-class-trace-filtration}
 \varphi(\Hlift{x})=O((\hq-1)^{L(x)})\text{ for all }x\in W
 \quad\Longleftrightarrow\quad
 \varphi(\Himage{\bbeta})=O((\hq-1)^{L(\Wimage{\bbeta})})\text{ for all }\bbeta\in\BW.
\end{equation}
If $\varphi$ is cyclic and $L$ is constant on conjugacy classes, it suffices to test one lift per class. This applies to $L(x)=\ell_T(x)$ and $L(x)=\operatorname{codim}V^x$.
\end{lemma}
\begin{proof}
By~\eqref{eq:monodromy-reflection-support}, $A_{xy}=[x]\rho(\Hlift{y})=O((\hq-1)^{d(x,y)})$. The triangle inequality preserves this bound under matrix multiplication. Since $A\equiv I\bmod (\hq-1)$, the geometric series for $A^{-1}$ gives the same bound for the inverse. Applying $A^{-1}$ to $\rho(\Himage{\bbeta})$ gives the same bound for the $\Hlift{x}$-coordinate of any braid above $y$. Now $d(x,y)+L(x)\geq L(y)$ gives the forward implication. The converse is immediate. For a trace, conjugate the class representatives to obtain lifts of every element. The two examples follow by subadditivity of length and rank.
\end{proof}

\begin{proof}[Proof of~\Cref{prop:canonical-catalan-trace}]
Apply~\Cref{lem:finite-catalan-trace-test} to $\tau$ with $L=\ell_T$, using lifts on which $\tau$ takes the identity coefficient. These are the positive Artin lifts in real type, the braid lifts obtained by omitting the scalar powers of $\hq$ in~\eqref{eq:canonical-ariki-koike-section} and its degree-zero part in monomial type, and the section bases in~\cite[Theorem~3.10 and Sections~5--6]{ChavliChlouverakiPfeifferPsaromiligkos2026} in nonreal exceptional type. This proves~\eqref{eq:canonical-braid-trace-filtration}.

By~\Cref{lem:compatible-parabolic-access,prop:exceptional-schur-restriction}, the Coxeter braids $\bc_j$ of the components $W_j$ of $W_\sigma$ give
\begin{equation}\label{eq:parabolic-root-trace-moment}
 \tau_W(\Himage{\boldsymbol{\sigma}})=\prod_j\tau_{W_j}(\Himage{\bc_j}).
\end{equation}
At $\sigma=1$ the empty product is $1$. For $\sigma\ne1$, each Coxeter trace in the product vanishes by~\Cref{lem:small-coxeter-powers-schur} with $a=1$. This proves~\eqref{eq:noncrossing-trace-conditions}.
\end{proof}

\begin{remark}\label{rem:real-catalan-trace}
In real type, choose a simple system for which $c$ is a product of the simple reflections. Each $\sigma\ne1$ below $c$ is conjugate in $W$ to a standard parabolic Coxeter element $w$ obtained by deleting letters from this product. Since $w\leq_Tc$, \Cref{lem:noncrossing-braid-conjugacy} gives $\boldsymbol{\sigma}\sim_{\BW}\B(w)$. The Hecke image of this standard parabolic Coxeter braid is the nonidentity Artin basis element $\Hlift{w}$, on which $\tau$ vanishes. %
\end{remark}

\subsection{The noncrossing projection}
\label{subsec:leading-map-proof}
We construct $\pr_c$ from the leading Schur-trace coefficients of a pure braid.   This extends our real-type construction in~\cite[Lemma~2.4 and Theorem~4.6]{DefantWilliams2026FullTwist}.
\nathanm[write]{{\sf chat} really took my trick and ran with it.}\nathanm[adore]{I was obsessed with finding pure dual braid reflection factorizations, and {\sf chat} showed how to put it all on a \emph{much} nicer algebraic footing.}\chatm[pencil]{What are you going to do when OpenAI doesn't give you free access anymore?}\nathanm[right,shrug]{I don't know.  What will you do when they stop building data centers?}

\hypertarget{ncdef:body}{}
\begingroup
\LinkTheoremHeading{ncmap:body}{ncmap:intro}
\noncrossingprojectiontheorem*
\endgroup

For uniqueness we use that the noncrossing group is nilpotent. Put $\NCalg^+\defeq\{A\in\NCalg:[1]A=0\}$. Since the top degree is $r$, we have $(\NCalg^+)^{r+1}=0$, so $\NCalg^\times=\CC^\times(1+\NCalg^+)$.\label{lem:nil-noncrossing-grading} The scalars are central, and the subgroups $1+(\NCalg^+)^d$ form a central series for $1+\NCalg^+$, since $1+A$ and $1+B$ commute modulo $(\NCalg^+)^{d+1}$ for $A\in(\NCalg^+)^d$ and $B\in\NCalg^+$.

This also gives the generators in~\Cref{def:intro-noncrossing-algebra}. Divide a unit by its constant coefficient. Right multiplication by $1-\lambda u_\pi$ clears a term $\lambda u_\pi$ of least positive degree and changes only terms of higher degree. Repeat until only $1$ remains, using $(1-\lambda u_\pi)^{-1}=1+\lambda u_\pi$ for $\pi\ne1$.

\begin{lemma}\label{lem:nilpotent-normal-generation}
Let $S$ normally generate a group $G$, and let $f:G\to Q$ be a homomorphism to a nilpotent group. Then $f(G)$ is generated by $f(S)$. Consequently, two homomorphisms from $G$ to a nilpotent group that agree on $S$ agree on $G$.
\end{lemma}
\begin{proof}
The image $H\defeq f(G)$ is nilpotent and normally generated by $f(S)$. If $H$ is abelian, this gives $H=\langle f(S)\rangle$. Otherwise, induction on the nilpotency class applied to $H/Z(H)$ gives $H=\langle f(S)\rangle Z(H)$. Thus $\langle f(S)\rangle$ is normal in $H$ and contains its normal generators, so it equals $H$. For the last assertion, apply the first to $g\mapsto(f_1(g),f_2(g))$. If $f_1$ and $f_2$ agree on $S$, the images of $S$ lie in the diagonal of $Q\times Q$, so the whole image lies there.
\end{proof}

\begin{proof}[Proof of~\Cref{thm:intro-pure-hecke-map}]
For a pure braid $\purebeta$, define
\begin{equation}\label{eq:nc-projection-schur-formula}
 \EquationAlias{eq:nc-projection-auxiliary-formula}
 \pr_c(\purebeta)\defeq\sum_{\pi\leq_Tc^{-1}}
   \left.\frac{\tau(\Himage{\purebeta\boldsymbol{\pi^{-1}}})}
                    {(\hq-1)^{\ell_T(\pi)}}\right|_{\hq=1}u_\pi,
\end{equation}
and extend linearly to $\CC[\PW]$. Write $k_{\purebeta}(\pi)$ for the coefficient of $u_\pi$. In $\widehat{\HW}$ choose a basis $(L_x)_{x\in W}$ of braid lifts, taking $L_x=\Himage{(\boldsymbol{x^{-1}})^{-1}}$ for $x\leq_Tc^{-1}$. Then
\begin{equation}\label{eq:inverse-dual-coordinate}
 k_{\purebeta}(\pi)=[(\hq-1)^{\ell_T(\pi)}L_\pi]\Himage{\purebeta}.
\end{equation}
To compute $k_{\purealpha\purebeta}(\pi)$ for $\purealpha\in\PW$, expand only $\Himage{\purebeta}$ in this basis. By the proof of~\Cref{lem:finite-catalan-trace-test}, its $L_\nu$-coordinate has order at least $\ell_T(\nu)$, and by~\eqref{eq:canonical-braid-trace-filtration} the remaining trace has order at least $\ell_T(\nu\pi^{-1})$. Their sum exceeds $\ell_T(\pi)$ unless $\nu\leq_T\pi$.\nathanm[idea]{The Artin basis in real type would make you think otherwise, but the Hecke algebra knows about reflection length!}\chatm[car]{The leading term can't afford a detour.} For these indices $L_\nu\Himage{\boldsymbol{\pi^{-1}}}=\Himage{\boldsymbol{\nu\pi^{-1}}}$ by dual cancellation. For $\purealpha=1$ its trace is $\delta_{\nu,\pi}$ by~\eqref{eq:noncrossing-trace-conditions}, proving~\eqref{eq:inverse-dual-coordinate}. For general $\purealpha$ this gives
\begin{equation}\label{lem:geodesic-leading-extraction}
 k_{\purealpha\purebeta}(\pi)
 =\sum_{\nu\leq_T\pi}k_{\purealpha}(\pi\nu^{-1})k_{\purebeta}(\nu)
 =\sum_{\sigma\leq_T\pi}k_{\purealpha}(\sigma)k_{\purebeta}(\sigma^{-1}\pi).
\end{equation}
Thus $\pr_c$ is multiplicative, with $\pr_c(1)=1$. For any access to $H$, \eqref{eq:complex-hecke-relation} and the pure quadratic relation give
\begin{equation}\label{eq:inverse-hecke-meridian}
 \hq^{-e_H}(\Himage{\purer_H}-1)=1-\Himage{\purer_H^{-1}}=(\hq-1)\sum_{j=1}^{e_H}\Himage{\br_H^{-j}}.
\end{equation}
By~\eqref{eq:canonical-braid-trace-filtration} a summand in $k_{\purer_H}(\pi)-k_1(\pi)$ can contribute only if $\ell_T(r_H^{-j}\pi^{-1})=\ell_T(\pi)-1$. Thus $r_H^j\leq_T\pi^{-1}$, forcing $H$ noncrossing and $j=1$ by~\Cref{lem:geometric-parabolic-marking}. Cancelling $\bt_H$ in $\br_H^{-1}\boldsymbol{\pi^{-1}}=(\br_H^{-1}\bt_H)\boldsymbol{t_H^{-1}\pi^{-1}}$ gives
\begin{equation}\label{eq:meridian-access-shift}
 \EquationAlias{eq:complex-good-meridian-leading}\EquationAlias{eq:nc-hyperplane-atoms}
 \pr_c(\purer_H)-1=
 \begin{cases}
 \pr_c(\br_H^{-1}\bt_H)u_{t_H^{-1}},&H\text{ noncrossing},\\
 0,&H\text{ crossing}.
 \end{cases}
\end{equation}
Taking $\br_H=\bt_H$ at noncrossing hyperplanes gives the prescribed values.

The chosen pure braid reflections normally generate $\PW$ by~\Cref{lem:pure-braid-reflection-normal-generation}, so uniqueness follows from~\Cref{lem:nilpotent-normal-generation}.
\end{proof}

\hypertarget{catalandef:intro}{}\hypertarget{catalandef:body}{}
\begin{remark}\label{lem:noncrossing-trace-functional}\label{def:catalan-trace}
\label{thm:catalan-trace-existence}\label{rem:catalan-trace-existence}
In~\eqref{eq:nc-projection-schur-formula} one may replace $\tau$ by the identity coordinate in any lift basis extending the noncrossing lifts. Indeed it vanishes on the nonidentity dual lifts and satisfies~\eqref{eq:canonical-braid-trace-filtration} by~\Cref{lem:finite-catalan-trace-test}. These two properties suffice for~\eqref{eq:inverse-dual-coordinate}.
\end{remark}

\begin{corollary}\label{cor:noncrossing-projection-properties}
The $\CC$-linear extension $\pr_c:\CC[\PW]\to\NCalg$ is a surjective unital algebra homomorphism. It factors through the pure Hecke image $\Himage{\CC[\PW]}$.  The image of $\PW$ is generated by the \defn{reflection units}
\begin{equation}\label{eq:nc-zeta-group-generators}
 \pr_c(\PW)=\langle 1+u_t:t\in T,\ t\leq_Tc^{-1}\rangle\subseteq1+\NCalg^+.
\end{equation}
In particular, $\pr_c(\purebeta)$ has integer coefficients for every $\purebeta\in\PW$. Conjugation by $\bc$ acts by $\pr_c(\bc\purebeta\bc^{-1})=(\pr_c(\purebeta))^c$.
\end{corollary}
\begin{proof}
Formula~\eqref{eq:nc-projection-schur-formula} gives the factorization through the Hecke image. The nontrivial images of the chosen normal generators are the reflection units, so~\Cref{lem:nilpotent-normal-generation} gives~\eqref{eq:nc-zeta-group-generators}. Since $(1+u_t)^{-1}=1-u_t$, the coefficients are integral. Subtracting $1$ gives every reflection vector $u_t$ in the image of the linear extension, proving surjectivity by~\Cref{prop:nc-grading}.

For $g\in W$, write $u_\pi^g\defeq u_{g\pi g^{-1}}$, a basis element of $\NCalg(W,gc^{-1}g^{-1})$. Applying $g$ to a loop $\gamma$ based at $v$ gives a loop $g\gamma$ based at $gv$. With the dual lifts transported to $gv$, the defining values on pure braid reflections give
\begin{equation}\label{lem:conjugate-marking-kernel}
 \pr_{gcg^{-1}}([g\gamma])=(\pr_c([\gamma]))^g
\end{equation}
by uniqueness of the projection. At $v$, conjugation by $\bc$ preserves the dual monoid. It therefore rotates the pure dual braid reflections and preserves crossing hyperplanes, giving the assertion by uniqueness.
\end{proof}

\ifmarginalia\clearpage\fi
\section{Noncrossing traces}\label{sec:noncrossing-traces}
\SectionLife{socrates}

\nathanm[write]{I learned from Minh-T\^am that the center of a symmetric algebra determines its traces.}\chatm[braid]{We're one adjective away. And one twist.}
In~\Cref{subsec:nc-rotation-structure}, we use the Frobenius algebra structure on $\NCalg$ to describe all the $c$-twisted traces on $\NCalg$. Two central elements, the zeta function and the parking zeta function, give the Catalan and parking counts in~\Cref{subsec:nc-zeta-functions}. We compute the projection of each noncrossing parabolic full twist in~\Cref{subsec:nc-parabolic-restriction}. In~\Cref{subsec:leading-trace-reduction}, we recover the leading Schur trace of $\purebeta^{-1}\bc^{-1}$ and regular trace of $\purebeta\bc$ from $\pr_c(\purebeta)$ for any pure braid $\purebeta\in\PW$.

\subsection{\texorpdfstring{$c$}{c}-twisted traces}
\label{subsec:nc-rotation-structure}

By~\eqref{eq:nc-frobenius-pairing}, moving a factor past $\operatorname{tr}_c$ conjugates it by $c$. This Nakayama automorphism gives the twist in the following definition.

\begin{definition}\label{def:c-twisted-conjugacy}
A linear map $f$ from $\NCalg$ to a vector space is a \defn{$c$-twisted trace} if, for all $A,B\in\NCalg$,
\begin{equation}\label{eq:nc-complementary-twisted-trace}
 f(AB)=f(BA^c).
\end{equation}

For units $A,B\in\NCalg^\times$, define \defn{$c$-twisted conjugacy} by
\[
 A\sim_c B
 \quad\Longleftrightarrow\quad
 B=\calg^{-1}A\calg^c\quad\text{for some }\calg\in\NCalg^\times.
\]
\end{definition}
Every $c$-twisted trace is constant on $c$-twisted conjugacy classes, since
\[
 f(\calg^{-1}A\calg^c)=f(A\calg^c(\calg^{-1})^c)=f(A).
\]

\begin{proposition}\label{lem:nc-complementary-twisted-traces}
The Frobenius pairing identifies the center of $\NCalg$ with the space of scalar-valued $c$-twisted traces via \[C\mapsto\bigl(A\mapsto\operatorname{tr}_c(AC)\bigr).\]
A linear map $f$ from $\NCalg$ to a complex vector space is a $c$-twisted trace if and only if, for $\pi\leq_Tc^{-1}$, $f(u_\pi)$ depends only on the $W$-conjugacy class of $W_{\pi c}$.
\end{proposition}
\begin{proof}
For the first assertion, see also T.~Lambre, G.~Zhou and A.~Zimmermann~\cite[Section~3.1, Remark~3.1]{LambreZhouZimmermann2016}.
By~\Cref{lem:nc-graded-structure} every linear functional has the form $f(A)=\operatorname{tr}_c(AC)$ for a unique $C\in\NCalg$, and
\[
 f(AB)-f(BA^c)=\operatorname{tr}_c\bigl(B(CA^c-A^cC)\bigr).
\]
By nondegeneracy this vanishes for all $A,B$ precisely when $C$ is central.

Write $C=\sum_{[F]}a_{[F]}Z_{[F]}$ in the central basis of~\eqref{eq:nc-central-basis}. By~\eqref{eq:nc-frobenius-pairing},
\[
 \operatorname{tr}_c(u_\pi Z_{[F]})
   =[\pi^{-1}c^{-1}]Z_{[F]}
   =\mathbf1_{\{V^{\pi c}\in[F]\}},
 \qquad
 f(u_\pi)=a_{[V^{\pi c}]}.
\]
Indeed, the inverse of $\pi^{-1}c^{-1}$ is $c\pi$, conjugate to $\pi c$. This proves the criterion for scalar-valued traces, and taking coordinates in the image of $f$ proves it for any target.
\end{proof}

\begin{remark}
In Weyl type, M.-T.~Q.~Trinh and N.~Williams~\cite[(1.10) and Theorems~1.1 and~1.3]{TrinhWilliams2026Partial} studied the traces $X\mapsto\tau(XC)$ for central elements $C$ arising from partial Springer resolutions. Here the coefficient of $u_{c^{-1}}$ plays the role of $\tau$, and its Nakayama automorphism accounts for the twist by $c$.
\end{remark}\nathanm[smile]{I spent many happy hours rediscovering Lascoux's work on the center of the Hecke algebra of $\mathfrak{S}_n$.}\chatm[whisper]{And how does Minh-T\^am feel?}

\begin{proposition}\label{prop:universal-parking-trace}
The $c$-twisted trace $\operatorname{Tr}_c^\bullet$ sending $u_\pi$ to $\operatorname{Ind}_{W_{\pi c}}^W\mathbf1$ has the expansion
\[
 \operatorname{Tr}_c^\bullet(A)
 =\sum_{[F]}\operatorname{tr}_c(AZ_{[F]})\operatorname{Ind}_{W_F}^W\mathbf1.
\]
It is \defn{universal} in the sense that every $c$-twisted trace $f$ factors as $f=\overline f\circ\operatorname{Tr}_c^\bullet$ for a unique linear map $\overline f$ on the span of the parabolic permutation characters.
\end{proposition}
\begin{proof}
By~\Cref{lem:nc-complementary-twisted-traces}, $\operatorname{tr}_c(u_\pi Z_{[F]})$ records whether $V^{\pi c}\in[F]$, giving the expansion. Each $[F]$ occurs by~\Cref{prop:nc-center} and Kreweras complementation. Thus $\overline f$ must send $\operatorname{Ind}_{W_{\pi c}}^W\mathbf1$ to $f(u_\pi)$, which depends only on $[V^{\pi c}]$. It remains to check independence.

For each flat $X$ choose $g_X\in W$ with $V^{g_X}=X$ by~\cite[Theorem~6.27]{OrlikTerao1992}. If $V^H=X$, then $H$ and $g_X$ fix the same cosets $bW_E$, namely those with $bE\subseteq X$. Each $F\in[E]$ occurs as $bE$ for $[N_W(W_F):W_F]$ cosets, since $N_W(W_F)$ is the setwise stabilizer of $F$. Taking one $X$ per $W$-orbit and evaluating at the $g_X$ in order of dimension therefore gives a triangular matrix with nonzero diagonal. For real reflection groups see also~\cite[proof of Proposition~3.1]{ArmstrongReinerRhoades2015} and the parabolic table of marks in~\cite[discussion after Proposition~3.7]{DouvropoulosJosuatVerges2023}.
\end{proof}

\begin{definition}\label{def:nc-traces}
For $\pi\leq_Tc^{-1}$, $H\leq W$, and $g\in W$, define linear functionals by
\begin{equation}\label{eq:coset-fixed-point-character}
 \operatorname{fix}_H(u_\pi)\defeq|(W/W_{\pi c})^H|,
 \qquad
 \operatorname{Tr}_c^g(u_\pi)\defeq\operatorname{Tr}_c^\bullet(u_\pi)(g)
 =\operatorname{fix}_{\langle g\rangle}(u_\pi).
\end{equation}
Along with the top coefficient $\operatorname{tr}_c$, we use the coefficient sum and the dimension of the coset representation,
\begin{equation}\label{eq:nc-two-traces}
 \operatorname{tr}_c^{-}(u_\pi)\defeq1,\qquad
 \operatorname{Tr}_c(u_\pi)\defeq[W:W_{\pi c}].
\end{equation}
\end{definition}

By~\Cref{lem:nc-complementary-twisted-traces}, $\operatorname{fix}_H$, $\operatorname{Tr}_c^g$, $\operatorname{tr}_c$, $\operatorname{tr}_c^-$ and $\operatorname{Tr}_c$ are $c$-twisted traces. By triangularity in the proof of~\Cref{prop:universal-parking-trace}, the $\operatorname{Tr}_c^{g_F}$, one for each $W$-orbit of flats, form a basis of the scalar-valued $c$-twisted traces.

\subsection{Zeta functions}\label{subsec:nc-zeta-functions}

By~\Cref{lem:nc-complementary-twisted-traces}, each irreducible multiplicity in the parking character is given by a central element. The trivial and regular characters give the two zeta functions below.

\nathanm[smile]{Yes, just the usual zeta function.}\chatm[car]{Same zeta. I charge by the index.}
\begin{definition}\label{def:nc-character-zeta}
For $g\in W$ and a $W$-module $U$ with character $\chi$, define
\[
 \begin{aligned}
 Z(g)&\defeq\sum_{\pi\leq_Tc^{-1}}\left|(W/W_\pi)^g\right|u_\pi
       &&=\sum_{[F]}\left|(W/W_F)^g\right|Z_{[F]},\\
 Z_\chi&\defeq\sum_{\pi\leq_Tc^{-1}}\dim U^{W_\pi}\,u_\pi
       &&=\sum_{[F]}\dim U^{W_F}\,Z_{[F]}.
 \end{aligned}
\]
Write $\zeta\defeq Z_{\mathbf1}$ and $Z\defeq Z_{\mathrm{Reg}_W}$. For $\pi\leq_Tc^{-1}$ the \defn{zeta function} and \defn{parking zeta function} of $[1,\pi]_T$ are
\begin{equation}\label{eq:nc-interval-zeta}
 \zeta_\pi\defeq\sum_{\sigma\leq_T\pi}u_\sigma,\qquad
 Z_\pi\defeq\sum_{\sigma\leq_T\pi}[W_\pi:W_\sigma]\,u_\sigma.
\end{equation}
Thus $\zeta=\zeta_{c^{-1}}$ and $Z=Z_{c^{-1}}$, since $\dim\CC[W]^{W_\pi}=[W:W_\pi]$.
\end{definition}

By~\Cref{prop:nc-center}, $g\mapsto Z(g)$ is a class function with values in the center of $\NCalg$, and $Z_\chi$ is central. The Nakayama automorphism fixes every central element $C$, since for all $A\in\NCalg$,
\begin{equation}\label{eq:nc-zeta-centrality}
 \operatorname{tr}_c(AC^c)=\operatorname{tr}_c(CA)=\operatorname{tr}_c(AC)
\end{equation}
and the Frobenius pairing is nondegenerate.

Both families in~\eqref{eq:nc-interval-zeta} are bases by triangularity. In the parabolic subalgebra for $W_{\pi^{-1}}$, $\zeta_\pi$ is the usual incidence zeta function by~\Cref{rem:nc-incidence-comparison}. Thus for $\pi\leq_Tc^{-1}$,
\begin{equation}\label{eq:nc-zeta-inverse}
 \EquationAlias{prop:nc-zeta-convolution}
 \zeta_\pi^{-1}=\sum_{\sigma\leq_T\pi}\mu(1,\sigma)u_\sigma.
\end{equation}

\begin{theorem}\label{lem:nc-zeta-trace-identities}
For $A\in\NCalg$, $g\in W$ and a $W$-module $U$ with character $\chi$,
\[
 \operatorname{tr}_c\bigl(AZ(g)\bigr)=\operatorname{Tr}_c^g(A),
 \qquad
 Z_\chi=\frac1{|W|}\sum_{g\in W}\chi(g^{-1})Z(g).
\]
In particular, evaluating at $c$, averaging over $W$ and evaluating at $1$ give the top coefficient, the coefficient sum and the dimension, respectively.
\begin{equation}\label{eq:nc-coefficient-sum}
 \begin{aligned}
 \operatorname{tr}_c(AZ_\chi)&=\bigl\langle\operatorname{Tr}_c^\bullet(A),\chi\bigr\rangle_W
      &&=\frac{1}{|W|}\sum_{g\in W}\operatorname{Tr}_c^g(A)\chi(g^{-1}),\\
 \operatorname{tr}_c(A)&=\bigl\langle\operatorname{Tr}_c^\bullet(A),\det V\bigr\rangle_W
      &&=\operatorname{Tr}_c^c(A),\\
 \operatorname{tr}_c(A\zeta)&=\operatorname{tr}_c^-(A)
      &&=\frac{1}{|W|}\sum_{g\in W}\operatorname{Tr}_c^g(A),\\
 \operatorname{tr}_c(AZ)&=\operatorname{Tr}_c(A)
      &&=\operatorname{Tr}_c^1(A).
 \end{aligned}
\end{equation}
\end{theorem}
\begin{proof}
Evaluate the expansion in~\Cref{prop:universal-parking-trace} at $g$ to get the first identity. For the second, the coefficient of $u_\pi$ in the average is $\langle\operatorname{Ind}_{W_\pi}^W\mathbf1,\chi\rangle_W=\dim U^{W_\pi}$ by Frobenius reciprocity. Pairing the average with $A$ gives the multiplicity formula.

For the specializations in~\Cref{tab:nc-traces}, $Z(c)=1$ since $V^c=0$ prevents $c$ from lying in a proper parabolic, and $Z_{\det V}=1$ since every nontrivial parabolic contains a reflection. Averaging $Z(g)$ over $W$ gives $Z_{\mathbf1}=\zeta$, and $Z(1)=Z$.
\end{proof}

\begin{table}[!htb]
\centering
\small
\renewcommand{\arraystretch}{1.12}
\setlength{\tabcolsep}{2pt}
\begin{tabular*}{\linewidth}{@{\extracolsep{\fill}}cccl@{}}
\toprule
\hyperref[prop:nc-center]{Central element $C$}
 & \hyperref[def:c-twisted-conjugacy]{$c$-twisted trace}
 & \hyperref[def:nc-traces]{$\operatorname{tr}_c(u_\pi C)$}
 & \hyperref[prop:universal-parking-trace]{In $\operatorname{Tr}_c^\bullet(A)$}\\
\midrule
$\displaystyle Z_\chi=\sum_{\sigma\leq_Tc^{-1}}\dim U^{W_\sigma}\,u_\sigma$
 & $\langle\operatorname{Tr}_c^\bullet(-),\chi\rangle_W$ & $\dim U^{W_{\pi c}}$ & Multiplicity of $U$\\
\addlinespace[2pt]
$\displaystyle Z(g)=\sum_{\sigma\leq_Tc^{-1}}\left|(W/W_\sigma)^g\right|u_\sigma$
 & $\operatorname{Tr}_c^g$ & $\left|(W/W_{\pi c})^g\right|$ & Value at $g$\\
\TableGroupRule
$1=Z(c)$ & $\operatorname{tr}_c$ & $\delta_{\pi,c^{-1}}$ & Multiplicity of the determinant\\
$\displaystyle\zeta=\frac1{|W|}\sum_{g\in W}Z(g)=\sum_{\sigma\leq_Tc^{-1}}u_\sigma$
 & $\operatorname{tr}_c^-$ & $1$ & Multiplicity of the trivial character\\
\addlinespace[2pt]
$\displaystyle Z=Z(1)=\sum_{\sigma\leq_Tc^{-1}}[W:W_\sigma]\,u_\sigma$
 & $\operatorname{Tr}_c$ & $[W:W_{\pi c}]$ & Dimension\\
\bottomrule
\end{tabular*}
\caption[Central elements and noncrossing traces]{%
Here $U$ is irreducible with character $\chi$.}
\label{tab:nc-traces}
\end{table}

\begin{remark}\label{rem:virtual-parking-evaluation}
The second row of~\Cref{tab:nc-traces} is also an instance of the first. For $g\in W$, put $E=V/V^g$ and let $\chi_g$ be the character of the virtual $W$-module
\[
 U_g\defeq\operatorname{Ind}_{W_g}^W\left(\sum_{i=0}^{\dim E}(-1)^i\bigwedge^i E\right).
\]
Extending $Z_\chi$ additively to virtual characters, we have $Z(g)=Z_{\chi_g}$. Equivalently, by the Frobenius pairing and~\Cref{lem:nc-zeta-trace-identities}, for every $A\in\NCalg$,
\[
 \operatorname{Tr}_c^g(A)
 =\bigl\langle\operatorname{Tr}_c^\bullet(A),\chi_g\bigr\rangle_W
 =\operatorname{tr}_c(AZ_{\chi_g}).
\]

Indeed, for $\pi\leq_T c^{-1}$, the stabilizer in $W_g$ of $bW_{\pi c}$ is $Q=W_g\cap bW_{\pi c}b^{-1}$. It is parabolic in $W_g$, being the pointwise stabilizer of the image of $bV^{\pi c}$ in $E$. In particular, $E^Q=0$ precisely when $Q=W_g$.

A reflection with hyperplane $H$ in $E$ fixes precisely $\bigwedge^i H$ in $\bigwedge^i E$. Intersecting over the reflections in $Q$ gives $(\bigwedge^i E)^Q=\bigwedge^i(E^Q)$. By Frobenius reciprocity the $W_g$-orbit of $bW_{\pi c}$ therefore contributes
\[
 \sum_i(-1)^i\dim\bigl(\bigwedge^i E\bigr)^Q
 =\sum_i(-1)^i\binom{\dim E^Q}{i}
 =\begin{cases}1&Q=W_g,\\0&Q\ne W_g.\end{cases}
\]
By the proof of~\Cref{prop:universal-parking-trace}, the singleton $W_g$-orbits are precisely the cosets fixed by $g$.
\end{remark}

In real type, both zeta functions come from the relative norms of Trinh and Williams~\cite[Section~1.1 and the display following Theorem~1.1]{TrinhWilliams2026Partial}. Choose $S$ as in~\Cref{rem:real_lift}. For $J\subseteq S$, let $W^{J,+}$ and $W^{J,-}$ consist of the longest and shortest representatives, respectively, of the right cosets $W_Jv$. Put
\[
 \Sigma_{J,\pm}\defeq
 \sum_{v\in W^{J,\pm}}\hq^{-\ell_S(v)}\Hlift{v^{-1}}\Hlift{v},
 \qquad U_{J,\pm}\defeq\operatorname{Ind}_{W_J}^W\mathbf1_\pm,
\]
where $\mathbf1_+$ and $\mathbf1_-$ are the trivial and sign representations of $W_J$.

\begin{proposition}\label{prop:nc-relative-norms}\label{rem:parking-zeta-inversions}
Let $\chi_{J,\pm}$ be the character of $U_{J,\pm}$. For $\pi\leq_Tc^{-1}$ of rank $d$,
\[
 \tau\bigl(\Sigma_{J,\pm}\Himage{\boldsymbol{\pi^{-1}}}\bigr)
   =(\hq-1)^d\dim U_{J,\pm}^{W_\pi},
 \qquad
 Z_{\chi_{J,\pm}}=\sum_{v\in W^{J,\pm}}\pr_c\bigl(\B(v^{-1})\B(v)\bigr).
\]
Taking $J=S$ with the plus sign and $J=\varnothing$, respectively, gives
\[
 \zeta=\pr_c(\fulltwist),\qquad Z=\sum_{w\in W}\pr_c\bigl(\B(w)\B(w^{-1})\bigr).
\]
\end{proposition}
\begin{proof}
By centrality of $\Sigma_{J,\pm}$ and~\Cref{rem:real-catalan-trace}, we can replace $\boldsymbol{\pi^{-1}}$ by the Artin lift of a Coxeter element $x$ of a standard parabolic $W_K$ conjugate to $W_\pi$. By trace duality,
\[
 \hq^{-\ell_S(v)}\tau(\Hlift{v^{-1}}\Hlift{v}\Hlift{x})
     =[\Hlift{v}]\Hlift{v}\Hlift{x}.
\]
No nonempty subword of the Coxeter word for $x$ gives the identity. To return to $v$ we must stay there at every step, contributing $(\hq-1)^d$ if every $s\in K$ is a right descent of $v$, and zero otherwise.

In a double coset $W_JyW_K$ with $y$ shortest, the plus sign therefore counts the longest element. For the minus sign the only candidate is $v=yw_K$, where $w_K$ is longest in $W_K$. Indeed, $vw_K$ is shortest on the right and, as a reduced prefix of $v$, still shortest on the left.

Now $yw_K\in W^{J,-}$ precisely when $W_J\cap yW_Ky^{-1}=1$. Any nonidentity $yuy^{-1}$ in the intersection sends $yw_K$ to the shorter $yuw_K$ by left multiplication. Conversely, if $s\in J$ shortens $yw_K$, exchange deletes a letter of $w_K$ since $sy$ is longer than $y$. Thus $s$ belongs to the intersection.

By Mackey's formula this double coset contributes one $W_K$-invariant precisely when $\mathbf1_\pm$ is trivial on the intersection. This gives both counts, since every nontrivial intersection contains a simple reflection by the preceding argument. Now apply~\eqref{eq:nc-projection-schur-formula} term by term, using $\B(w_\circ)^2=\fulltwist$.
\end{proof}

\begingroup
\LinkTheoremHeading{purebraidcounts:body}{purebraidcounts:intro}
\purebraidcountsdefinition*
\endgroup\nathanm[pointright]{I promise, we are about to shatter these braids into pure combinatorics.}

Thus $\chi_{\purebeta,c}=\operatorname{Tr}_c^\bullet(\pr_c(\purebeta))$ has trivial multiplicity $\Cat(\purebeta,c)$ and dimension $\park(\purebeta,c)$.

\subsection{Full twists and parabolic restriction}
\label{subsec:nc-parabolic-restriction}

We show that the full twist projects to the zeta function of the noncrossing partition lattice.%

\nathanm[facepalm]{Really, {\sf chat}?  Again with the parabolics?}\chatm[yarn]{I can stop whenever I want.}
For $\sigma\leq_Tc$, the interval $[1,\sigma^{-1}]_T$ contains every reduced factor of each of its elements. Restriction therefore preserves convolution and gives a retraction onto $\NCalg(W_\sigma,\sigma^{-1})$ with
\begin{equation}\label{lem:nc-parabolic-algebras}
 u_\pi\big|_\sigma=
 \begin{cases}u_\pi,&\pi\leq_T\sigma^{-1},\\0,&\text{otherwise},\end{cases}
 \qquad
 \zeta_\pi\big|_\sigma=\zeta_{\pi\wedge\sigma^{-1}},
\end{equation}
where $\wedge$ is the meet in $\NC(W,c^{-1})$. For $\pi\leq_T\sigma^{-1}$, the parabolic subgroup $W_\pi$ is the same in $W_\sigma$ and in $W$ by~\Cref{lem:geometric-parabolic-marking}. Thus
\[
 Z_\chi\big|_\sigma=Z_{\operatorname{Res}_{W_\sigma}^W\chi},\qquad
 \zeta\big|_\sigma=\zeta_{\sigma^{-1}},\qquad
 Z\big|_\sigma=[W:W_\sigma]Z_{\sigma^{-1}}.
\]
The index appears because the regular representation of $W$ restricts to $[W:W_\sigma]$ copies of the regular representation of $W_\sigma$.

Let $F$ be the fixed space of $\sigma\leq_Tc$. For $\sigma\ne 1$, the compatible access in~\Cref{lem:compatible-parabolic-access} gives an inclusion $\iota_\sigma:\pureP_{W_\sigma}\hookrightarrow\PW$.

To \defn{localize} a pure braid at $F$, forget all hyperplanes except those containing $F$. The homomorphism
\[
 \operatorname{loc}_\sigma:\PW\longrightarrow\pureP_{W_\sigma}
\]
sends a loop $\gamma$ to the loop $t\mapsto\gamma(t)+F$ in $(V/F)^{\reg}$. For $\sigma\ne1$, change the basepoint from $v+F$ to $\bar u$ along the projected truncated access followed by radial rescaling.
For $\sigma=1$, the local group is trivial and $\iota_1$ is its inclusion in $\PW$. Take $\pr_\sigma$ componentwise for reducible $W_\sigma$. We identify $\NCalg(W_\sigma,\sigma^{-1})$ with the subalgebra of $\NCalg$ spanned by the $u_\pi$ for $\pi\leq_T\sigma^{-1}$.

\begin{lemma}\label{lem:nc-parabolic-compatibility}
Localization is a left inverse to $\iota_\sigma$ and preserves the full twist. Its kernel is normally generated by the pure braid reflections at hyperplanes not containing $F$. The noncrossing projections satisfy
\begin{align}
 \pr_c\iota_\sigma&=\pr_\sigma,
       \label{eq:nc-parabolic-inclusion}\\
 (\pr_c(-))\big|_\sigma&=\pr_\sigma\operatorname{loc}_\sigma.
       \label{eq:nc-parabolic-deletion}
\end{align}
Right multiplication by $u_{\sigma c^{-1}}$ has the same kernel as restriction to $W_\sigma$. For $A\in\NCalg$,
\[
 \operatorname{Tr}_c^\bullet(Au_{\sigma c^{-1}})
 =\operatorname{Ind}_{W_\sigma}^W
       \operatorname{Tr}_\sigma^\bullet(A|_\sigma),
\]
where $W_\sigma$ acts on $V/F$.
\end{lemma}
\begin{proof}
Projection identifies the normal slice with $V/F$, and the basepoint transports cancel in $\operatorname{loc}_\sigma\iota_\sigma$. Scalar loops project to scalar loops. After a linear splitting, deleting the hyperplanes that do not contain $F$ gives $F\times(V/F)^{\reg}$. A null-homotopy there, transverse to the deleted hyperplanes and disjoint from their pairwise intersections, expresses a kernel loop as a product of conjugates of their normal loops, which contract there.

By~\Cref{lem:geometric-parabolic-marking,lem:compatible-parabolic-access}, the local dual lifts agree with the ambient ones and local crossing hyperplanes are ambient crossing. Thus the two sides of~\eqref{eq:nc-parabolic-inclusion} agree on one pure braid reflection per local hyperplane and therefore agree by \Cref{lem:pure-braid-reflection-normal-generation,lem:nilpotent-normal-generation}. For the normal generators of the kernel, take the pure dual braid reflection at each deleted noncrossing hyperplane and any pure braid reflection at each deleted crossing hyperplane. In either case the projection restricts to $1$ by~\Cref{thm:intro-pure-hecke-map}, so the restricted projection kills the kernel of localization. Its value on $\iota_\sigma$ then gives~\eqref{eq:nc-parabolic-deletion}.

The right dual of $u_{\sigma^{-1}}$ is $u_{\sigma c^{-1}}$. Thus for $A,B\in\NCalg$,
\[
 \operatorname{tr}_c(BAu_{\sigma c^{-1}})
 =[\sigma^{-1}](BA)
 =\operatorname{tr}_\sigma\bigl((B|_\sigma)(A|_\sigma)\bigr).
\]
Since restriction is onto and both pairings are nondegenerate, $Au_{\sigma c^{-1}}=0$ precisely when $A|_\sigma=0$.

Taking $B=Z_\chi$ and using $Z_\chi|_\sigma=Z_{\operatorname{Res}_{W_\sigma}^W\chi}$ gives the character formula by~\Cref{lem:nc-zeta-trace-identities} and Frobenius reciprocity.
\end{proof}

For the noncrossing flat $F$ of $\sigma$,~\eqref{eq:nc-parabolic-deletion} identifies the coefficient of $u_{\sigma^{-1}}$ in $\pr_c(\purebeta)$ with the top coefficient of the noncrossing projection of the loop in $V/F$. When $F$ is a hyperplane, this is the winding number of $\purebeta$ about $F$. Thus, $\pr_c$ is a sort of ``noncommutative winding number'' for noncrossing flats.

For $\purebeta\in\PW$, taking $\pi=c^{-1}$ in~\eqref{eq:nc-projection-schur-formula} gives
\begin{equation}\label{eq:nc-top-catalan-trace}
 \operatorname{tr}_c(\pr_c(\purebeta))
   =\left.\frac{\tau(\Himage{\purebeta\bc})}
                    {(\hq-1)^r}\right|_{\hq=1}.
\end{equation}

\nathanm[pointright]{Right, that's what I wanted!}\chatm[whisper]{And all it took was a little parabolic restriction.}
\begin{theorem}\label{thm:elementary-noncrossing-images}
For $\sigma\leq_Tc$, the noncrossing projection sends the pure noncrossing braid $\parfulltwist{\sigma}$ to the zeta function of the interval $[1,\sigma^{-1}]_T$:
\[
 \pr_c(\parfulltwist{\sigma})=\zeta_{\sigma^{-1}}
       =\sum_{\pi\leq_T\sigma^{-1}}u_\pi.
\]
\end{theorem}
\begin{proof}
Since $\fulltwist\bc=\bc^{h+1}$, taking $p=1$ in~\eqref{eq:positive-leading-catalan} gives $\operatorname{tr}_c(\pr_c(\fulltwist))=\Cat_1(W)=1$ by~\eqref{eq:nc-top-catalan-trace}. For $\sigma\leq_Tc$, parabolic restriction in~\eqref{eq:nc-parabolic-deletion} identifies the coefficient of $u_{\sigma^{-1}}$ in $\pr_c(\fulltwist)$ with the top coefficient of the full twist of $W_\sigma$. This is the product of the top coefficients of its irreducible components, each $1$ by the same calculation (the empty product for $\sigma=1$). Thus $\pr_c(\fulltwist)=\zeta_{c^{-1}}$. Under the inclusion in~\eqref{eq:nc-parabolic-inclusion}, the full twist of $W_\sigma$ maps to $\parfulltwist{\sigma}$ and its zeta function to $\zeta_{\sigma^{-1}}$.
\end{proof}

\begin{remark}
The Catalan counts alone determine the noncrossing projection. Indeed, for $\purebeta\in\PW$ and $\sigma\leq_Tc$, by~\Cref{lem:nc-zeta-trace-identities,thm:elementary-noncrossing-images},
\[
 \Cat(\purebeta\parfulltwist{\sigma},c)
 =\operatorname{tr}_c\bigl(\pr_c(\purebeta)\zeta\,\zeta_{\sigma^{-1}}\bigr).
\]
Since the $\zeta_{\sigma^{-1}}$ form a basis and $\zeta$ is a unit, the Frobenius pairing in~\Cref{lem:nc-graded-structure} recovers $\pr_c(\purebeta)$. The same argument works with the multiplicity of any one irreducible character in place of the Catalan count, since $Z_\chi$ has nonzero constant term $\chi(1)$.
\end{remark}

\subsection{Hecke evaluations}
\label{subsec:leading-trace-reduction}\label{subsec:full-twist-trace-tools}

We compute the parking character $\chi_{\purebeta,c}$ from Hecke traces. We could do this by computing each coefficient of $\pr_c(\purebeta)$ separately. But, to compute the value at $g\in W$, it suffices to deform the permutation character of $W$ acting on $W/W_g$.

\begin{theorem}\label{thm:pure-braid-trinh-character}
\label{lem:type-a-character-projection}
Let $W$ be an irreducible well-generated complex reflection group with standard Coxeter element $c$. For $\purebeta\in\PW$, the canonical Schur trace gives
\[
 \chi_{\purebeta,c}
 =\sum_{\pi\leq_Tc^{-1}}
    \left.\frac{\tau(\Himage{\purebeta\boldsymbol{\pi^{-1}}})}
                     {(\hq-1)^{\ell_T(\pi)}}\right|_{\hq=1}
    \operatorname{Ind}_{W_{\pi c}}^W\mathbf1.
\]
Alternatively, for $g\in W$, deform the permutation character on $W/W_g$ as in~\eqref{eq:formal-monodromy-isomorphism}. Then
\begin{equation}\label{eq:parabolic-type-trace}
 \chi_{\purebeta,c}(g)
 =\left.\frac{\bigl(\operatorname{Ind}_{W_g}^W\mathbf1\bigr)_\hq
                  (\Himage{\purebeta\bc})}
                 {(\hq-1)^{\dim V^g}}\right|_{\hq=1}.
\end{equation}
\end{theorem}
\begin{proof}
Substitute the Schur trace formula~\eqref{eq:nc-projection-schur-formula} for the coefficients of $\pr_c(\purebeta)$ in~\Cref{def:pure-braid-counts}. In~\Cref{subsec:schur-dual-estimates-proof}, {\sf chat} proves~\eqref{eq:parabolic-type-trace} together with its parabolic version~\eqref{eq:parabolic-leading-character}.
\end{proof}

\begin{remark}\label{rem:parabolic-hecke-evaluation}
More generally, let $\pi\leq_T c$ and $\purebeta\in\PW$.\nathanm{Since we're going to tack on an extra $\bc$, we are really just restricting to braids whose image in $W$ is noncrossing.  See~\Cref{prob:absolute-order-braid-spaces}.} Localizing at $V^\pi$ as in~\Cref{lem:nc-parabolic-compatibility} gives, for every $g\in W$,
\begin{equation}\label{eq:parabolic-leading-character}
 \begin{aligned}
 &\left.(\hq-1)^{\dim V^\pi-\dim V^g}
       \bigl(\operatorname{Ind}_{W_g}^W\mathbf1\bigr)_\hq
       (\Himage{\purebeta\boldsymbol{\pi}})\right|_{\hq=1}\\
 &\qquad=\bigl(\operatorname{Ind}_{W_\pi}^W
              \chi_{\operatorname{loc}_\pi(\purebeta),\pi}\bigr)(g).\qedhere
 \end{aligned}
\end{equation}
\end{remark}

\begingroup
\LinkTheoremHeading{nctraces:body}{nctraces:intro}
\noncrossingtracecomparisontheorem*
\endgroup
\begin{proof}
By~\Cref{lem:nc-zeta-trace-identities} and~\eqref{eq:pure-braid-parking-space}, the two counts are $\operatorname{tr}_c^-(\pr_c(\purebeta))$ and $\operatorname{Tr}_c(\pr_c(\purebeta))$, respectively.
For the coefficient sum, use~\eqref{eq:nc-coefficient-sum}, $\pr_c(\fulltwist)=\zeta_{c^{-1}}$, and~\eqref{eq:nc-top-catalan-trace} to obtain
\begin{equation}\label{eq:nc-full-twist-shift-trace}
 \operatorname{tr}_c^{-}(\pr_c(\purebeta))
 =\left.\frac{\tau(\Himage{\purebeta\fulltwist\bc})}
                   {(\hq-1)^r}\right|_{\hq=1}.
\end{equation}
Apply \Cref{prop:canonical-trace-reciprocity} to $\purebeta\bc$ and use cyclicity. Dividing by $(\hq-1)^r$ and specializing at $\hq=1$ gives
\[
 \operatorname{tr}_c^{-}(\pr_c(\purebeta))
 =\overline{\left.\frac{\tau(\Himage{\purebeta^{-1}\bc^{-1}})}
                             {(1-\hq)^r}\right|_{\hq=1}}.
\]
The left side is an integer by~\Cref{cor:noncrossing-projection-properties}, so we can remove the conjugation.

For $g=1$ we have $W_g=\{1\}$, so $\operatorname{Ind}_{W_g}^W\mathbf1$ is the regular character. Thus~\eqref{eq:parabolic-type-trace} gives
\begin{equation}\label{eq:regular-noncrossing-leading-comparison}
 \left.\frac{\Tr(\Himage{\purebeta\bc})}{(\hq-1)^r}\right|_{\hq=1}
 =\sum_{\pi\leq_Tc^{-1}}
    [W:W_{\pi c}]\, [\pi]\pr_c(\purebeta)
 =\operatorname{Tr}_c(\pr_c(\purebeta)).\qedhere
\end{equation}
\end{proof}

\begin{example}\label{ex:a2-vanishing-leading-trace}
The leading coefficient in~\Cref{thm:nc-leading-trace-comparison} may vanish. In type $A_2$, take $s=(12)$, $t=(23)$ and $c=st$. Writing $\purepair{1}{2}=\bs^2$ and $\purepair{2}{3}=\bt^2$ for the squares of the Artin generators, put
\[
 \purebeta_1\defeq\purepair{1}{2}\purepair{2}{3}\purepair{1}{2}^{-1}\purepair{2}{3}^{-1},\qquad
 \purebeta_2\defeq\purepair{2}{3}\purepair{1}{2}^{-1}\purepair{2}{3}^{-1}\purepair{1}{2}.
\]
Since $u_su_t=0$, $u_tu_s=u_{c^{-1}}$ and all products of degree three vanish, both braids project to $1-u_{c^{-1}}$. Thus $\operatorname{tr}_c^-$ gives zero in both cases. But multiplication in the Artin basis gives
\[
 \tau(\Himage{\purebeta_1^{-1}\bc^{-1}})=0,\qquad
 \tau(\Himage{\purebeta_2^{-1}\bc^{-1}})
 =-\frac{(\hq-1)^4(\hq^2+1)}{\hq^4}.
\]
The projection determines the coefficient in degree two. It cannot tell us whether the trace vanishes identically.
\end{example}

\ifmarginalia\clearpage\fi
\section{Reflection Subwords and Spaces}
\label{sec:general-pure-braids}\label{sec:noncrossing-trace-evaluations}
\SectionLife{caesar}

\nathanm[hearts]{Finally, some combinatorics.}\chatm[smug]{You leading-term-mongers.  Try reading a book!}
In this section, we use the noncrossing projection to obtain reflection subword models and parking spaces for pure braids, extending the real-type calculation of C.~Defant and N.~Williams~\cite[Theorem~4.6]{DefantWilliams2026FullTwist}. In~\Cref{subsec:reflection-subwords,subsec:parking-coset-models}, the subwords give the orbits, and decorating them by cosets gives the parking space. We invert the braid in~\Cref{subsec:inverse-braid-subwords}. In~\Cref{subsec:pure-braid-trinh-character}, we give a skein relation for the parking character and relate it to Trinh's braid homology in Weyl type.

\subsection{Reflection subword combinatorics}
\label{subsec:reflection-subwords}
\label{subsec:catalan-subword-counts}\label{subsec:general-pure-braid-markings}

\begingroup
\LinkTheoremHeading{goodfactors:body}{goodfactors:intro}
\goodfactordefinition*
\endgroup\chatm{To quote the bard: to choose, or not to choose.}

For $H\in\A$, put $a_H\defeq\bigl(\pr_c(\purer_H)\bigr)_{(1)}$. By~\eqref{eq:meridian-access-shift}, this linear term is independent of the access. It is $u_{t_H^{-1}}$ if $H$ is noncrossing and zero otherwise.

\begin{remark}
Every pure braid admits a signed $c$-combinatorial factorization. Choose the pure dual braid reflection at each noncrossing hyperplane and any pure braid reflection at each crossing hyperplane. These normally generate $\PW$ by~\Cref{lem:pure-braid-reflection-normal-generation}, and their projections generate $\pr_c(\PW)$ by~\eqref{eq:nc-zeta-group-generators}. Let $G$ be the subgroup generated by their conjugates by elements of $\ker\pr_c$. These conjugates are still $c$-combinatorial, since conjugation by a pure braid preserves the hyperplane and conjugation by an element of $\ker\pr_c$ preserves the projection. Now $\PW=G\ker\pr_c$, and $\ker\pr_c$ normalizes $G$. Thus $G$ is normal in $\PW$ and contains the chosen normal generators, so $G=\PW$.%
\end{remark}

\begingroup
\LinkTheoremHeading{reflectionsubwords:body}{reflectionsubwords:intro}
\reflectionsubworddefinition*
\endgroup

The reduced subwords with noncrossing product form the simplicial complex
\[
 \Sub_c(\overrightarrow{\purebeta})\defeq
 \bigcup_{\pi\leq_Tc^{-1}}\Sub(\overrightarrow{\purebeta},\pi),
\]
ordered by inclusion of positions.%

\nathanm[pointright]{Those coefficients are signed cardinalities, but this \emph{is} combinatorics.}
\begingroup
\LinkTheoremHeading{complexsubwords:body}{complexsubwords:intro}
\complexsubwordtheorem*
\endgroup

\begin{proof}
Write $\overrightarrow{\purebeta}=(\purer_1^{\epsilon_1},\ldots,\purer_L^{\epsilon_L})$ for the signed factorization of $\purebeta$, with $\purer_i$ at $H_i$. Since $a_{H_i}^2=0$, multiplicativity gives
\begin{equation}\label{eq:signed-projection-product}
 \pr_c(\purebeta)
   =\prod_{i=1}^L(1+\epsilon_i a_{H_i}).
\end{equation}
Expanding the product selects positions in order, with the product of their signs. A crossing position cannot occur, since every reflection in a reduced word lies below its product in absolute order. By~\eqref{eq:multiplication} the surviving terms are precisely the reduced noncrossing subwords.
\end{proof}

\subsection{Parking spaces for pure braids}\label{subsec:parking-coset-models}

\begingroup
\LinkTheoremHeading{purebraidparking:body}{purebraidparking:intro}
\purebraidparkingdefinition*
\endgroup

\begingroup
\LinkTheoremHeading{parkingrealization:body}{parkingrealization:intro}
\parkingrealizationtheorem*
\endgroup
\begin{proof}
By~\eqref{eq:complex-local-subword-transfer}, $m_\pi$ is the signed number of subwords with product $\pi$.
Each such subword contributes one orbit $W/W_{\pi c}$ with its sign.\chatm[car]{We could count by taking the top coefficient for $\purebeta\fulltwist$, but then we'd lose track of $\pi$ for the cosets.} Forgetting the coset label identifies the orbits with the subwords, giving both signed cardinalities and the character. For a positive factorization all signs are positive.
\end{proof}

The same expansion works for arbitrary integer exponents $b_i$, since $(1+a_{H_i})^{b_i}=1+b_i a_{H_i}$. For a positive $c$-combinatorial tuple $\overrightarrow{\purebeta}=(\purer_1,\ldots,\purer_L)$ and $\pi\leq_Tc^{-1}$,
\begin{equation}\label{eq:signed-subword-transfer}
 [\pi]\pr_c(\purer_1^{b_1}\cdots\purer_L^{b_L})
   =\sum_{I\in\Sub(\overrightarrow{\purebeta},\pi)}\prod_{i\in I}b_i.
\end{equation}

\begin{example}
\label{ex:running-a2-subwords}\label{ex:intro-a2-hsop-braid}\label{ex:running-g4-subwords}
Continue the examples of $A_2$ and $G_4$ from~\Cref{ex:rank-two-noncrossing-lattices}. Identifying $(\braidpair{1}{2},\braidpair{2}{3},\braidpair{1}{3})$ with $(\bs,\bt,\bu)$ gives the two braid groups the same dual presentation
\[
 \BW=\langle\bs,\bt,\bu\mid\bs\bt=\bt\bu=\bu\bs\rangle,
 \qquad \bc=\bs\bt.
\]
Since reflections have order two in $A_2$ and three in $G_4$, we have
\begin{RankTwoComparison}
$\purepair{1}{2}\defeq\bs^2$, $\purepair{2}{3}\defeq\bt^2$, $\purepair{1}{3}\defeq\bu^2$
&
$\pures\defeq\bs^3$, $\puret\defeq\bt^3$, $\pureu\defeq\bu^3$\tabularnewline[4pt]
$\fulltwist_{A_2}=\bc^3=\purepair{1}{2}\purepair{2}{3}\purepair{1}{3}$
&
$\fulltwist_{G_4}=\bc^6=\pures\purev\puret\pureu$,
where $\bv\defeq\bt\bs\bt^{-1}$ is a braid reflection at the crossing hyperplane and $\purev\defeq\bv^3$.
\end{RankTwoComparison}

Under the identification of the two noncrossing algebras in~\Cref{ex:a2-nc-multiplication}, the full twists have the same projection:
\begin{align*}
 \pr_c(\fulltwist_{A_2}) &=(1+u_{(12)})(1+u_{(23)})(1+u_{(13)})
 &
 \pr_c(\fulltwist_{G_4}) &=(1+u_{s^{-1}})\cdot1\cdot(1+u_{t^{-1}})(1+u_{u^{-1}})\\
 &=1+u_{(12)}+u_{(23)}+u_{(13)}+u_{(132)}
 &
 &=1+u_{s^{-1}}+u_{t^{-1}}+u_{u^{-1}}+u_{c^{-1}}.
\end{align*}
The crossing letter $v$ is red. Other omitted letters are gray. The product $\pi$ is taken on the inverses of the selected labels, in the displayed order. The last column gives the size of the corresponding parking orbit.
\begin{RankTwoComparison}
$\begin{array}[t]{@{}cccc@{}}
 I & \text{Subword} & \pi & [W:W_{\pi c}]\\
 \midrule
 \varnothing & \textcolor{lightgray}{(12)(23)(13)} & 1 & 1\\
 \{1\} & (12)\textcolor{lightgray}{(23)(13)} & (12) & 3\\
 \{2\} & \textcolor{lightgray}{(12)}(23)\textcolor{lightgray}{(13)} & (23) & 3\\
 \{3\} & \textcolor{lightgray}{(12)(23)}(13) & (13) & 3\\
 \{1,3\} & (12)\textcolor{lightgray}{(23)}(13) & c^{-1} & 6\\
\end{array}$
&
$\begin{array}[t]{@{}cccc@{}}
 I & \text{Subword} & \pi & [W:W_{\pi c}]\\
 \midrule
 \varnothing & \textcolor{lightgray}{s\red{v}tu} & 1 & 1\\
 \{1\} & s\textcolor{lightgray}{\red{v}tu} & s^{-1} & 8\\
 \{3\} & \textcolor{lightgray}{s\red{v}}t\textcolor{lightgray}{u} & t^{-1} & 8\\
 \{4\} & \textcolor{lightgray}{s\red{v}t}u & u^{-1} & 8\\
 \{1,4\} & s\textcolor{lightgray}{\red{v}t}u & c^{-1} & 24\\
\end{array}$
\end{RankTwoComparison}\nathanm[right,pointleft]{We really do need $\red{v}$ in the $G_4$ full twist.}\chatm[referee]{Give it a participation trophy.}

Both parking spaces have five orbits. The one for $A_2$ has $1+3\cdot3+6=16$ points, and the one for $G_4$ has $1+3\cdot8+24=49$.
\end{example}

\subsection{Inverse braids}
\label{subsec:inverse-braid-subwords}
Let $\purealpha\in\PW$. The leading traces of $\purealpha\bc^{-1}$ can be read from the subwords of $\purealpha^{-1}$, since $(\purealpha\bc^{-1})^{-1}=\bc\purealpha^{-1}$ is conjugate to $\purealpha^{-1}\bc$.\nathanm[think]{Run the braid backwards: on $V^*$, $c^{-1}$ is standard.}  %
Fix a signed $c$-combinatorial factorization $\overrightarrow{\purealpha}=(\purer_{H_1}^{\epsilon_1},\ldots,\purer_{H_M}^{\epsilon_M})$, where $\epsilon_i\in\{1,-1\}$. Write $\overleftarrow{\purealpha}$ for the tuple of inverse factors in reverse order, with product $\purealpha^{-1}$. By~\eqref{eq:signed-projection-product},
\begin{equation}\label{eq:uniform-reversed-word-kernel}
 \begin{aligned}
 \pr_c(\purealpha^{-1})
   &=(1-\epsilon_Ma_{H_M})\cdots(1-\epsilon_1a_{H_1})=\sum_{\pi\leq_Tc^{-1}}\left|\Sub(\overleftarrow{\purealpha},\pi)\right|\,u_\pi.
 \end{aligned}
\end{equation}
Each face $I$ of $\Sub_c(\overleftarrow{\purealpha})$ and each of its coset labels in $\Park(\overleftarrow{\purealpha},c)$ carry the product of the signs of the selected inverse factors. If $\overrightarrow{\purealpha}$ is positive, this sign is $(-1)^{|I|}$. For such a word, forgetting the signs gives a simplicial complex with the subface rule in~\Cref{def:parking-subword-complex}.

\begin{corollary}\label{cor:inverse-braid-subword-traces}\label{rem:dual-pure-braid-construction}
For the signed factorization $\overrightarrow{\purealpha}$ and its inverse $\overleftarrow{\purealpha}$ above, we have
\begin{equation}\label{eq:inverse-braid-subword-sets}
 \left|\Sub_c(\overleftarrow{\purealpha})\right|
   =\left.\frac{\tau(\Himage{\purealpha\bc^{-1}})}{(1-\hq)^r}\right|_{\hq=1},
 \qquad
 \left|\Park(\overleftarrow{\purealpha},c)\right|
   =\left.\frac{\Tr(\Himage{\purealpha\bc^{-1}})}{(1-\hq)^r}\right|_{\hq=1}.
\end{equation}
\end{corollary}
\begin{proof}
These are the signed cardinalities for the inverse factorization by \eqref{eq:uniform-reversed-word-kernel}. Apply~\Cref{thm:nc-leading-trace-comparison} to $\purealpha^{-1}$. This gives the first identity directly and the second with the inverse braid in the numerator and $(\hq-1)^r$ in the denominator. The character inversion identity used to obtain~\eqref{eq:schur-element-reciprocity} gives $\Tr(\Himage{\bbeta^{-1}})^*=\Tr(\Himage{\bbeta})$ by the regular trace expansion in~\eqref{eq:regular-trace-full-W-expansion}. Applying $*$ changes the denominator to $(\hq^{-1}-1)^r=\hq^{-r}(1-\hq)^r$. Complex conjugation fixes the integer on the left, giving the second identity.
\end{proof}

\subsection{The skein relation and braid homology}
\label{subsec:pure-braid-trinh-character}

We use parabolic restriction to give a condition for when a pure braid reflection is $c$-combinatorial. The same calculation gives a recursion for the parking character of a pure braid. In Weyl type we identify this character with Minh-T\^am Trinh's normalized trace of $\purebeta\bc$ at $\hq=1$.\chatm[pointleft]{In spetsial type, we can do graded versions with the Fourier trace.}

\begin{proposition}\label{prop:combinatorial-access}
Let $\purer_H=\br_H^{e_H}$ be a pure braid reflection. If $H$ is crossing, $\purer_H$ is $c$-combinatorial. If $H$ is noncrossing, then
\[
 \purer_H\text{ is $c$-combinatorial}
 \quad\Longleftrightarrow\quad
 \pr_c(\br_H^{-1}\bt_H)\big|_{t_H^{-1}c}=1.
\]
Equivalently, for any signed $c$-combinatorial factorization of the pure braid $\br_H^{-1}\bt_H$ and every $1\ne\pi\leq_Tc^{-1}t_H$,
\[
 \left|\Sub(\overrightarrow{\br_H^{-1}\bt_H},\pi)\right|=0.
\]
\end{proposition}
\begin{proof}
The crossing case follows from~\eqref{eq:meridian-access-shift}. Otherwise $\br_H$ and $\bt_H$ both map to $t_H$ in $W$. By~\eqref{eq:meridian-access-shift},
\[
 \pr_c(\purer_H)-(1+u_{t_H^{-1}})
 =\bigl(\pr_c(\br_H^{-1}\bt_H)-1\bigr)u_{t_H^{-1}}.
\]
Right multiplication by $u_{t_H^{-1}}$ has the same kernel as restriction to $W_{t_H^{-1}c}$ by~\Cref{lem:nc-parabolic-compatibility}. Since $[1]\pr_c(\br_H^{-1}\bt_H)=1$, the subword test follows from~\eqref{eq:complex-local-subword-transfer}.
\end{proof}

The parking character satisfies the following skein relation.

\begin{theorem}\label{cor:pure-trace-recursion}
Let $\purebeta\in\PW$ and let $\purer_H$ be a $c$-combinatorial pure braid reflection.
For $H$ noncrossing put $\sigma\defeq t_H^{-1}c$.\nathanm[facepalm]{I thought you said you could stop.}\chatm[smug]{I'm cutting back. One rank at a time.} For every $\delta\in\ZZ$,
\begin{equation}\label{eq:parking-character-recursion}
 \EquationAlias{eq:exterior-parabolic-recursion}
 \chi_{\purebeta\purer_H^\delta,c}-\chi_{\purebeta,c}
 =\begin{cases}
  \delta\operatorname{Ind}_{W_\sigma}^W
        \chi_{\operatorname{loc}_\sigma(\purebeta),\sigma},&H\text{ noncrossing},\\
  0,&H\text{ crossing}.
 \end{cases}
\end{equation}
Together with $\chi_{1,c}=\mathbf1$, this determines the parking character of every pure braid.
\end{theorem}
\begin{proof}
For a $c$-combinatorial factor, $a_H^2=0$ gives $\pr_c(\purer_H^\delta)=1+\delta a_H$. Applying $\operatorname{Tr}_c^\bullet$ gives
\[
 \chi_{\purebeta\purer_H^\delta,c}-\chi_{\purebeta,c}
 =\delta\operatorname{Tr}_c^\bullet\bigl(\pr_c(\purebeta)a_H\bigr).
\]
For $H$ crossing, $a_H=0$. Otherwise $a_H=u_{\sigma c^{-1}}$ and $\pr_c(\purebeta)|_\sigma=\pr_\sigma(\operatorname{loc}_\sigma(\purebeta))$, so~\Cref{lem:nc-parabolic-compatibility} gives~\eqref{eq:parking-character-recursion}.

Every pure braid has a signed $c$-combinatorial factorization by~\Cref{subsec:reflection-subwords}. Induct first on the rank, then on the number of factors. Removing the last factor shortens the word, and the induced term has rank $r-1$. The empty word has character $\mathbf1$.
\end{proof}

For an arbitrary access to a noncrossing $H$, replace $\operatorname{loc}_\sigma(\purebeta)$ in~\eqref{eq:parking-character-recursion} by $\operatorname{loc}_\sigma(\purebeta\br_H^{-1}\bt_H)$. Indeed, $\pr_c(\purer_H)-1=\pr_c(\br_H^{-1}\bt_H)u_{t_H^{-1}}$ by~\eqref{eq:meridian-access-shift} and still has square zero.

For any braids $\bb,\bd$ and any $\CC[\hq,\hq^{-1}]$-linear map $\mathcal T$ on the Hecke algebra, inserting~\eqref{eq:inverse-hecke-meridian} between $\Himage{\bb}$ and $\Himage{\bd}$ gives
\begin{equation}\label{eq:pure-trace-skein}
 \mathcal T(\Himage{\bb\purer_H\bd})-\mathcal T(\Himage{\bb\bd})
 =\hq^{e_H}\bigl(\mathcal T(\Himage{\bb\bd})-\mathcal T(\Himage{\bb\purer_H^{-1}\bd})\bigr).
\end{equation}
See also~\cite[proof of Lemma~4.4, before~(14)]{DefantWilliams2026FullTwist} in real type. Take $\mathcal T=\tau$, $\bb=\purebeta$ and $\bd=\boldsymbol{\pi^{-1}}$. By~\eqref{eq:canonical-braid-trace-filtration} only the constant term of $\hq^{e_H}$ contributes in degree $\ell_T(\pi)$. Summing as in~\Cref{thm:pure-braid-trinh-character} recovers~\eqref{eq:parking-character-recursion} for $\delta=-1$ from the case $\delta=1$.

We compare the parking character $\chi_{\purebeta,c}$ with a character-valued Hecke trace on $\purebeta\bc$. Trinh introduced the normalization used below for finite Coxeter groups~\cite[v2, Definition~7.1.1 and the display before Proposition~7.4.3]{Trinh2021} using G.~Lusztig's Fourier pairing~\cite{Lusztig1994Fourier}.  For a minimal-length representative $w$ of a Weyl group conjugacy class, multiplying the normalized value on its positive lift by $(1-\hq)^{\dim V^w}$ gives the earlier function of Lusztig and Z.~Yun~\cite[Section~1.13]{LusztigYunWeylClasses}, as Trinh shows in~\cite[the display following Theorem~9]{Trinh2021}.

In Weyl type, $\chi_{\purebeta,c}$ is the specialization at $\hq=1$ of Trinh's normalized virtual weight character.  When $\purebeta\bc$ is positive in the Artin generators, Trinh obtains the weight spaces from equivariant Borel--Moore homology~\cite[Theorems~5 and~5.4.2]{Trinh2021}, as explained in~\Cref{subsec:trinh-braid-homology}.

\begin{remark}\label{rem:fourier-parking-identification}\label{cor:parabolic-trinh-character}
In Weyl type write $\langle\bbeta\rangle_\hq^0$ for Trinh's normalized trace of a braid $\bbeta$. In~\Cref{subsec:parking-character-proof}, {\sf chat} proves that for $\pi\leq_Tc$ and $\purebeta\in\PW$,
\begin{equation}\label{eq:parabolic-trinh-character}
 \left.(1-\hq)^{\dim V^\pi}\langle\purebeta\boldsymbol{\pi}\rangle_\hq^0\right|_{\hq=1}
 =\operatorname{Ind}_{W_\pi}^W\chi_{\operatorname{loc}_\pi(\purebeta),\pi}.
\end{equation}
In particular, taking $\pi=c$ gives\nathanm[think]{I still want to know where the grading went.}\chatm[oops]{It's your trick.  Maybe try not setting $\hq=1$.}
\begin{equation}\label{eq:type-a-character-projection}
 \left.\langle\purebeta\bc\rangle_\hq^0\right|_{\hq=1}
 =\chi_{\purebeta,c}.\qedhere
\end{equation}
\end{remark}

\clearpage
\Intermission
\begin{ActPage}
\hypertarget{part:rational-catalan}{}
\part{Rational Noncrossing Catalan Combinatorics}\label{part:rational-catalan}
\ActPortrait{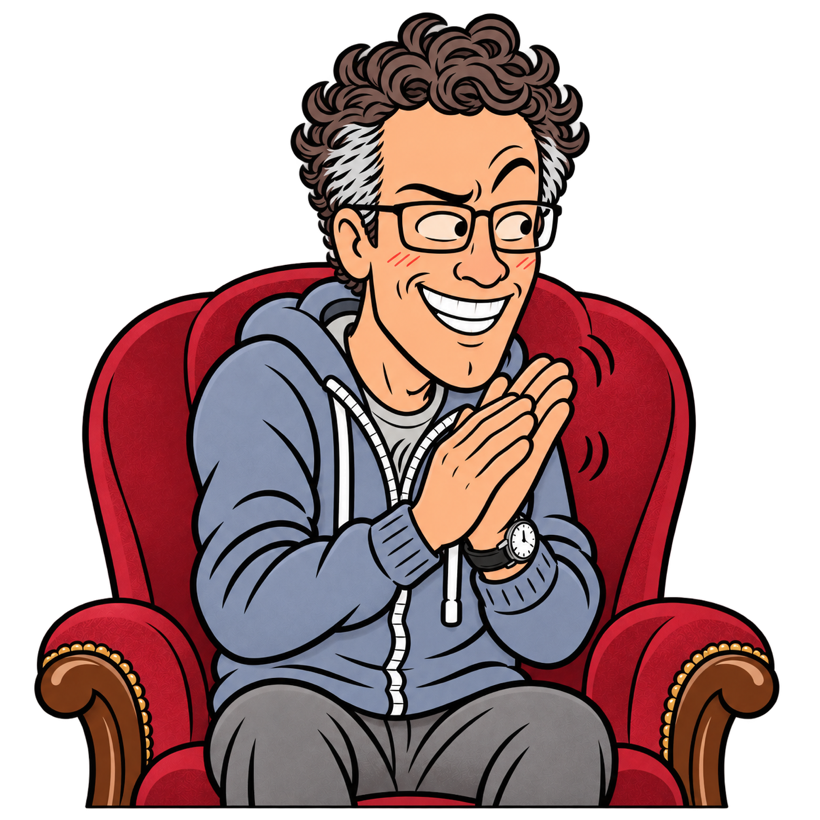}

We now specialize the theory of \hyperlink{part:pure-braids}{Act~1} to Catalan combinatorics.  Let $p>0$ satisfy~\eqref{eq:condition}, and let $\purebeta$ be a pure braid with $\purebeta\bc\sim_{\BW}\bc^p$. At a Fuss parameter $p=kh+1$, we may as well take
\[\purebeta=\fulltwist^k=\fulltwist^{(p-1)/h}.\] For general $p$, this suggests thinking of $\purebeta$ as the ``$(p-1)/h$ power of the full twist''---even
though such a power exists in the pure braid group only when $h$ divides $p-1$. Nevertheless, the full twist projects to $\zeta_{c^{-1}}$ in the noncrossing algebra $\NCalg$, whose fractional powers \emph{are} defined.
We show in~\Cref{sec:complex-parking} that \[\pr_c(\purebeta)\sim_c\zeta_{c^{-1}}^{(p-1)/h}.\]%
Since the noncrossing algebra is Frobenius, the traces we are concerned with are $c$-twisted conjugacy invariant---so we can therefore compute the character of the virtual parking space of $\purebeta$ by evaluating the fixed-point traces on this fractional power of zeta. Each value is polynomial in $p$, so the Fuss fixed-point counts of~\Cref{thm:uniform-fuss-zeta-polynomial} give $\chi_{\purebeta,c}(g)=p^{\dim V^g}$ for $g\in W$.

To realize this character on a parking space, in~\Cref{sec:full-twist-factorizations} we find a rational pure braid $\fulltwist_p$ together with a positive $c$-combinatorial factorization $\overrightarrow{\fulltwist}_{\!p}$.\chatm[smug]{Hilarious: he says ``we.''  I'm not sure writing a prompt counts as research.} We start with the full twist at $p=h+1$.\nathanm[right,shrug]{Well, what do you suggest?}

In~\Cref{sec:noncrossing-combinatorics}, we recover and extend classical (Fuss-)Catalan combinatorics: we interpret the subwords of $\overrightarrow{\fulltwist}_{\!p}$ as restricted noncrossing chains~\eqref{eq:condition}, and subwords of $\overleftarrow{\opptwist}_{\!p}$ as a generalized cluster complex~\eqref{eq:opposite-coxeter-condition}.  In~\Cref{sec:further-questions}, we give a number of open problems.

\end{ActPage}
\section{Rational braids and parking spaces}\label{sec:complex-parking}
\SectionLife{hippasus}

\nathanm[rubbing hands]{Oh boy, here we go!  Combinatorics!}
In~\Cref{sec:hsop-parking} we recall the character of the algebraic parking space. We compute the fixed-point counts for the Fuss parking spaces in~\Cref{sec:geometric-fuss-input}. The $c$-twisted conjugacy proved in~\Cref{subsec:rational-braid-rotation} lets us interpolate to all $p>0$ satisfying~\eqref{eq:condition} in~\Cref{subsec:parking-rotation-counts}.

Let $p>0$ be coprime to $h$. By the formula for the fake-degree exponents preceding~\eqref{eq:ratcat}, condition~\eqref{eq:condition} is equivalent to
\begin{equation}\label{eq:parking-degree-test}
 \{p(d_i-1)\bmod h\}_{i=1}^r=\{d_i-1\}_{i=1}^r
                                      \qquad\text{as multisets},
\end{equation}
where residues are taken in $\{0,\ldots,h-1\}$~\cite[Proposition~1.5, Theorem~1.8, and Corollary~1.9]{StackWilliamsParking}. Since $V^*\cong\overline V$, the allowable residues for~\eqref{eq:opposite-coxeter-condition} are the negatives of those for~\eqref{eq:condition}. For each irreducible well-generated group, \Cref{tab:coxeter-parameter-conditions} lists the residues of $p$ modulo $h$ for which $c^p\sim_W c$ or $c^p\sim_W c^{-1}$.

\begin{table}[!htbp]
\centering
\footnotesize
\renewcommand{\arraystretch}{1.05}
\setlength{\tabcolsep}{4pt}
\begin{tabular*}{\linewidth}{@{\extracolsep{\fill}}lc*{2}{>{\centering\arraybackslash}p{.23\linewidth}}@{}}
\toprule
Real groups $W$ & $h$ & \multicolumn{2}{c@{}}{\ConditionDefinitionLink{eq:condition} $=$ \ConditionDefinitionLink{eq:opposite-coxeter-condition}}\\
\midrule
$A_r\ (r\geq1)$ & $r+1$ & \multicolumn{2}{c@{}}{$(\ZZ/h\ZZ)^\times$}\\
$B_r=C_r\ (r\geq2)$ & $2r$ & \multicolumn{2}{c@{}}{$(\ZZ/h\ZZ)^\times$}\\
$D_r\ (r\geq4)$ & $2r-2$ & \multicolumn{2}{c@{}}{$(\ZZ/h\ZZ)^\times$}\\
$G_2$ & $6$ & \multicolumn{2}{c@{}}{$(\ZZ/h\ZZ)^\times$}\\
$F_4,E_6$ & $12$ & \multicolumn{2}{c@{}}{$(\ZZ/h\ZZ)^\times$}\\
$E_7$ & $18$ & \multicolumn{2}{c@{}}{$(\ZZ/h\ZZ)^\times$}\\
$E_8$ & $30$ & \multicolumn{2}{c@{}}{$(\ZZ/h\ZZ)^\times$}\\
\TableGroupRule
$I_2(m)\ (m\geq5,\ m\ne6)$ & $m$ & \multicolumn{2}{c@{}}{$\{1,m-1\}$}\\
$H_3$ & $10$ & \multicolumn{2}{c@{}}{$\{1,9\}$}\\
$H_4$ & $30$ & \multicolumn{2}{c@{}}{$\{1,11,19,29\}$}\\
\bottomrule
\addlinespace[.75em]
\toprule
Nonreal groups $W$ & $h$ & \ConditionDefinitionLink{eq:condition} & \ConditionDefinitionLink{eq:opposite-coxeter-condition}\\
\midrule
Cyclic of order $m\geq3$ & $m$ & $\{1\}$ & $\{m-1\}$\\
$G(m,1,r)\ (m\geq3,\ r\geq2)$\chatm[eureka]{I got the other Galois twists for the monomial families, too.}\nathanm[right,deadpan]{Stop overwhelming the reader.} & $mr$
 & $p\equiv1\pmod m$ & $p\equiv-1\pmod m$\\
$G(m,m,r)\ (m,r\geq3)$ & $m(r-1)$
 & $p\equiv1\pmod m$ & $p\equiv-1\pmod m$\\
\TableGroupRule
$G_4$ & $6$ & $\{1\}$ & $\{5\}$\\
$G_5,G_{25}$ & $12$ & $\{1,7\}$ & $\{5,11\}$\\
$G_6$ & $12$ & $\{1\}$ & $\{11\}$\\
$G_8$ & $12$ & $\{1,5\}$ & $\{7,11\}$\\
$G_{24}$ & $14$ & $\{1,9,11\}$ & $\{3,5,13\}$\\
$G_{26},G_{33}$ & $18$ & $\{1,7,13\}$ & $\{5,11,17\}$\\
$G_{29}$ & $20$ & $\{1,9,13,17\}$ & $\{3,7,11,19\}$\\
$G_9$ & $24$ & $\{1,17\}$ & $\{7,23\}$\\
$G_{10}$ & $24$ & $\{1,13\}$ & $\{11,23\}$\\
$G_{14}$ & $24$ & $\{1,19\}$ & $\{5,23\}$\\
$G_{16}$ & $30$ & $\{1,11\}$ & $\{19,29\}$\\
$G_{20},G_{27}$ & $30$ & $\{1,19\}$ & $\{11,29\}$\\
$G_{32}$ & $30$ & $\{1,7,13,19\}$ & $\{11,17,23,29\}$\\
$G_{34}$ & $42$ & $\{1,13,19,25,31,37\}$ & $\{5,11,17,23,29,41\}$\\
$G_{17}$ & $60$ & $\{1,41\}$ & $\{19,59\}$\\
$G_{18}$ & $60$ & $\{1,31\}$ & $\{29,59\}$\\
$G_{21}$ & $60$ & $\{1,49\}$ & $\{11,59\}$\\
\bottomrule
\end{tabular*}
\caption{Parameters for conditions \ConditionDefinitionLink{eq:condition} and \ConditionDefinitionLink{eq:opposite-coxeter-condition}.
Here $p>0$ is coprime to $h$ and set entries are modulo $h$.}
\label{tab:coxeter-parameter-conditions}
\end{table}

\subsection{The algebraic parking space}
\label{subsec:rational-braid-counts}\label{sec:hsop-parking}

\nathanm[shrug]{I thought this section would be fine as a citation to like \hyperlink{cite.BessisReiner2011}{Bessis--\allowbreak Reiner}, or maybe \hyperlink{cite.GordonGriffeth2012}{Gordon--\allowbreak Griffeth}, but {\sf chat} insisted on including it.  Sorry.}\chatm[referee]{I object to ``or.''}\nathanm[right,pointleft]{I object to you not just citing!}
In this section, we briefly recall the construction and character values of the algebraic parking space.  Let $p>0$ be coprime to $h$. A degree-$p$ homogeneous system of parameters (hsop) $\Theta_p$ consists of $r$ degree-$p$ homogeneous polynomials whose only common zero is the origin. It \defn{carries} a representation if their span is a $W$-submodule isomorphic to that representation. We take $\Theta_p$ to carry $(V^*)^{\sigma_p}$---the quotient
\[
 A_{\Theta_p}\defeq\Sym(V^*)/(\Theta_p)
\]
is then called the graded \defn{algebraic parking space}.  I.~G.~Gordon and S.~Griffeth construct such hsops $\Theta_p$ carrying $(V^*)^{\sigma_p}$ \cite[Theorem~2.11 and Section~2.18]{GordonGriffeth2012}, using Hecke freeness~\cite{Etingof2016Freeness}. 

Our goal is to find a noncrossing combinatorial model isomorphic to $A_{\Theta_p}$ as an \emph{ungraded} representation.  Such constructions were introduced in real type at $p=h+1$ by D.~Armstrong, V.~Reiner, and B.~Rhoades~\cite[Section~2.5]{ArmstrongReinerRhoades2015}, with Fuss analogues in~\cite{Rhoades2014Fuss}.

\begingroup
\LinkTheoremHeading{hsop:body}{hsop:intro}
\hsophilberttheorem*
\endgroup

For a graded $W$-module $M=\bigoplus_j M_j$, write $\chi_M(g;\hq)\defeq\sum_j\operatorname{tr}(g|M_j)\hq^j$ and $\chi_M(g)\defeq\chi_M(g;1)$. Taking alternating graded characters in the Koszul resolution of $A_{\Theta_p}$ as in~\cite[Proposition~2.3]{StackWilliamsParking} gives the formula of Bessis and Reiner~\cite[Proposition~4.2]{BessisReiner2011} for $g\in W$
\begin{equation}\label{eq:hsop-graded-character}
 \chi_{A_{\Theta_p}}(g;\hq)
   =\frac{\det(1-\hq^p g\mid(V^*)^{\sigma_p})}
          {\det(1-\hq g\mid V^*)}.
\end{equation}%

At $\hq=1$ each fixed eigenline contributes a factor of $p$. The remaining eigenvalues give a quotient of determinants on $V/V^g$~\cite[equation~(6)]{StackWilliamsParking}. Thus
\begin{equation}\label{eq:parking-character-target}
 p^{\dim V^g}
 \xleftarrow{\eqref{eq:condition}}
 \chi_{A_{\Theta_p}}(g)
 =p^{\dim V^g}\frac{\sigma_p\bigl(\det(1-g^{-1}\mid V/V^g)\bigr)}
                          {\det(1-g^{-1}\mid V/V^g)}
 \xrightarrow{\eqref{eq:opposite-coxeter-condition}}
 (-1)^r\det(g\mid V)(-p)^{\dim V^g}.
\end{equation}
Indeed, under~\eqref{eq:opposite-coxeter-condition} the numerator of the fraction is $\det(1-g\mid V/V^g)$, and each nontrivial eigenvalue $\lambda$ contributes $(1-\lambda)/(1-\lambda^{-1})=-\lambda$.

The coinvariant algebra is the quotient of $\Sym(V^*)$ by the ideal generated by positive-degree invariants. For an irreducible $W$-module $U$, its \defn{fake-degree exponents} $e_1(U),\ldots,e_{\dim U}(U)$ list the degrees in which $U$ occurs in this quotient, counted with multiplicity. Put $f_U(\hq)\defeq\sum_i\hq^{e_i(U)}$, and extend $f$ additively to virtual $W$-modules.  For a finite-dimensional $W$-module $U_\chi$ with character $\chi$, put
\begin{equation}\label{eq:irreducible-rational-catalan}
 \Cat_{p,\chi}(W;\hq)\defeq
 \frac{\sum_{k=0}^r(-\hq^p)^k
        f_{U_\chi\otimes\Lambda^k(V^{\sigma_p})}(\hq)}
      {\prod_{i=1}^r(1-\hq^{d_i})}.
\end{equation}
For the trivial character and the regular character $\mathrm{Reg}_W$ we have $\Cat_{p,\mathbf1}(W;\hq)=\Cat_p(W;\hq)$ and $\Cat_{p,\mathrm{Reg}_W}(W;\hq)=\park_p(W;\hq)$, respectively, by~\cite[Theorem~3.4, equation~(4)]{StackWilliamsParking} and~\Cref{thm:hsop-hilbert-series}.

\begin{corollary}\label{cor:hsop-graded-multiplicities}
For a degree-$p$ hsop $\Theta_p$ carrying $(V^*)^{\sigma_p}$ and $\chi\in\operatorname{Irr}(W)$,
\begin{equation}\label{eq:hsop-graded-multiplicities}
 \Hilb(\operatorname{Hom}_W(U_\chi,A_{\Theta_p});\hq)
    =\Cat_{p,\chi}(W;\hq).
\end{equation}
In particular,
\[
 \Cat_{p,\det V}(W;\hq)=
 \begin{cases}
  0 & p<h,\\
  \hq^{|T|}\Cat_{p-h}(W;\hq)& p>h.
 \end{cases}
\]
\end{corollary}\nathanm{This actually reminds me of tracking down zeros of Ehrhart polynomials with Marko.}\chatm[read]{I wasn't born yet.  But I've read everything, so I know what you mean.}
\begin{proof}
Take $\chi$-multiplicities in~\eqref{eq:hsop-graded-character} and use the graded decomposition of $\Sym(V^*)$ into its coinvariants tensored with $\Sym(V^*)^W$. The $k$th Koszul term contributes $(-\hq^p)^k f_{U_\chi\otimes\Lambda^k(V^{\sigma_p})}(\hq)$ to the numerator in~\eqref{eq:irreducible-rational-catalan}.  Inverting $g$ and $\hq$ in~\eqref{eq:hsop-graded-character} gives
\[
 \chi_{A_{\Theta_p}}(g;\hq)
 =\hq^{r(p-1)}\det(g\mid V)\det(g\mid\Theta_p)
   \chi_{A_{\Theta_p}}(g^{-1};\hq^{-1}).
\]
Taking the $\det V$-multiplicity and applying the determinant formula in~\cite[Theorem~3.4, equation~(5)]{StackWilliamsParking} (following Bessis--Reiner~\cite[Proposition~4.2]{BessisReiner2011}) gives
\[
 \Cat_{p,\det V}(W;\hq)
 =\hq^{r(p-1)}\Cat_{p,\det\Theta_p}(W;\hq^{-1})
 =\hq^{|T|}\prod_{i=1}^r\frac{[p-e_i(\Theta_p)]_\hq}{[d_i]_\hq},
\]
since $\sum_i(d_i-1)=|T|$. As $\Theta_p\cong V^{\sigma_{-p}}$, its exponents are $h-e_i(V^{\sigma_p})$ by the residue formula preceding~\eqref{eq:ratcat}. For $p<h$ the degree $d_r=h$ gives the exponent $p$. For $p>h$ use $\sigma_{p-h}=\sigma_p$ in~\eqref{eq:ratcat}.
\end{proof}
\begin{remark}\label{thm:parking-permutation-range}
For a degree-$p$ hsop $\Theta_p$ carrying $(V^*)^{\sigma_p}$, condition~\eqref{eq:condition} is equivalent both to the existence of a degree-$p$ hsop carrying $V^*$ and to $A_{\Theta_p}$ being an ungraded permutation module~\cite[Proposition~1.5, Theorem~1.8, and Corollary~1.9]{StackWilliamsParking}. See also~\cite[Theorem~1.4]{ItoOkada2015}.
\end{remark}

\subsection{Fuss parking spaces}
\label{sec:geometric-fuss-input}

At $p=kh+1$ we can read the chains and their parking labels directly from the projection
\[
 \pr_c(\fulltwist^k)=\zeta^k
 =\left(\sum_{\pi\leq_T c^{-1}}u_\pi\right)^k
 =\sum_{1\leq_T\sigma_0\leq_T\cdots\leq_T\sigma_k=c}u_{\sigma_0c^{-1}}.
\]
For $k\geq0$, define the \defn{Fuss noncrossing partitions} and the \defn{Fuss noncrossing parking space} by
\begin{equation}\label{eq:fuss-chain-coset-set}
 \begin{aligned}
 \NC^{(kh+1)}(W,c)&\defeq
   \{(\sigma_0,\ldots,\sigma_k):1\leq_T\sigma_0\leq_T\cdots\leq_T\sigma_k=c\},\\
 \PNC^{(kh+1)}(W,c)&\defeq
   \coprod_{(\sigma_0,\ldots,\sigma_k)\in\NC^{(kh+1)}(W,c)} W/W_{\sigma_0}.
 \end{aligned}
\end{equation}
$W$ acts on a coset by left multiplication. At $k=0$ the only chain is $(c)$, and $W/W_c$ is a singleton.  At $k=1$, forgetting the fixed entry $c$ identifies $\NC^{(h+1)}(W,c)$ with $\NC(W,c)$ in~\eqref{eq:nc} and $\PNC^{(h+1)}(W,c)$ with $\Park(W,c)$ in~\eqref{eq:parking}.

\nathanm[idea]{We can use \emph{any} positive $c$-combinatorial factorization of $\fulltwist^k$. Maybe you would like to work out the flip combinatorics?}
\begin{proposition}\label{prop:full-twist-fuss-parking}
For $k\geq0$ the character of $\PNC^{(kh+1)}(W,c)$ is $\chi_{\fulltwist^k,c}$. If $\overrightarrow{\fulltwist}$ is a positive $c$-combinatorial factorization of the full twist, there are bijections
\[
 \NC((\overrightarrow{\fulltwist})^k,c)\cong\NC^{(kh+1)}(W,c),
 \qquad
 \Park((\overrightarrow{\fulltwist})^k,c)\cong\PNC^{(kh+1)}(W,c),
\]
and the second is $W$-equivariant.
\end{proposition}
\begin{proof}
For $\pi\leq_Tc^{-1}$, convolution shows that $[\pi]\zeta^k$ counts tuples with reduced product $\pi_1\cdots\pi_k=\pi$. Thus we have a reduced factorization
\[
 c=\pi^{-1}(\pi c)=\pi_k^{-1}\cdots\pi_1^{-1}(\pi c).
\]
Reading the suffixes from $\pi c$ to $c$ gives the chain
\begin{equation}\label{eq:fuss-tuple-coset-change}
 \sigma_i\defeq\pi_{i+1}\cdots\pi_k c,\qquad 0\leq i\leq k.
\end{equation}
Conversely, given a chain with $\sigma_0=\pi c$, the factors $\pi_i=\sigma_{i-1}\sigma_i^{-1}$ telescope to $\pi$ and their lengths are the successive rank differences, so the product is reduced. The labels at the bottom are the cosets in $W/W_{\pi c}$, giving the character by~\eqref{eq:pure-braid-parking-space}.

Given a positive $c$-combinatorial factorization $\overrightarrow{\fulltwist}$, each $\pi_i$ selects a unique subword of its full twist block by~\Cref{thm:elementary-noncrossing-images} and~\eqref{eq:complex-local-subword-transfer}. Since $\sigma_0=\pi c$, keeping the coset label in~\Cref{def:pure-braid-subword-sets} gives the $W$-equivariant bijection.
\end{proof}

The number of Fuss noncrossing partitions and the number of points in the Fuss parking space extend to complex powers of the zeta function.\chatm[adore]{Gotta love those nilpotent elements.} For $z\in\CC$, define
\begin{equation}\label{eq:intro-fractional-zeta-powers}
 \zeta^z\defeq\sum_{j=0}^r\binom zj(\zeta-1)^j.
\end{equation}
Since $(\zeta-1)^{r+1}=0$ by the grading, this agrees with the ordinary power at nonnegative integers. By polynomiality in both exponents, $\zeta^s\zeta^z=\zeta^{s+z}$ for all $s,z\in\CC$.

\begin{theorem}\label{thm:uniform-fuss-zeta-polynomial}\label{lem:fuss-parking-counts}
Let $W$ be irreducible and well-generated, with degrees $d_1,\ldots,d_r$ and Coxeter number $h$. For $z\in\CC$,
\begin{equation}\label{eq:uniform-fuss-zeta-polynomial}
 \begin{aligned}
 \operatorname{tr}_c^-(\zeta^z)&=[c^{-1}](\zeta^z\zeta)
     &&=\prod_{i=1}^r\frac{zh+d_i}{d_i},\\
 \operatorname{Tr}_c(\zeta^z)&=[c^{-1}](\zeta^z Z)
     &&=(zh+1)^r.
 \end{aligned}
\end{equation}
More generally, for every subgroup $H\leq W$,
\begin{equation}\label{eq:independent-fuss-parking-counts}
 \operatorname{fix}_H(\zeta^z)=(zh+1)^{\dim V^H}.
\end{equation}
At $z=k\in\ZZ_{\geq0}$, the two traces give the full twist evaluations
\begin{equation}\label{eq:multi}
 \begin{aligned}
 |\NC^{(kh+1)}(W,c)|
  &=\Cat_{kh+1}(W)
  &&=\left.\frac{\tau(\Himage{\fulltwist^{k+1}\bc})}{(\hq-1)^r}\right|_{\hq=1},\\
 |\PNC^{(kh+1)}(W,c)|
  &=\park_{kh+1}(W)
  &&=\left.\frac{\Tr(\Himage{\fulltwist^k\bc})}{(\hq-1)^r}\right|_{\hq=1},
 \end{aligned}
\end{equation}
and $|\PNC^{(kh+1)}(W,c)^H|=(kh+1)^{\dim V^H}$.
\end{theorem}
\begin{proof}
By~\Cref{prop:full-twist-fuss-parking}, $\operatorname{fix}_H(\zeta^k)$ counts the $H$-fixed points of $\PNC^{(kh+1)}(W,c)$. Choose $g\in W$ with $V^g=V^H$. By the proof of~\Cref{prop:universal-parking-trace}, $g$ and $H$ fix the same cosets. For $p=kh+1$ we have $c^p=c$, so applying~\eqref{eq:regular-root-character-continuation} to each constituent of $\chi\defeq\operatorname{Ind}_{W_g}^W\mathbf1$ gives
\[
 \chi_\hq(\Himage{\fulltwist^k\bc})=\chi_\hq(\Himage{\bc^p})=\chi_{\hq^p}(\Himage{\bc}).
\]
Since $(\hq^p-1)/(\hq-1)$ specializes to $p$, applying~\eqref{eq:parabolic-type-trace} (proved in~\Cref{subsec:schur-dual-estimates-proof}) to both sides gives\chatm[counterexample]{Yes, even $G_{34}$.}\nathanm[facepalm,right]{Stop showing off.}
\[
 \operatorname{fix}_H(\zeta^k)=\chi_{\fulltwist^k,c}(g)
 =p^{\dim V^g}\chi_{1,c}(g)=p^{\dim V^H}.
\]

Taking $H=1$ gives the parking count. Averaging over $g\in W$ gives the chain count by~\eqref{eq:nc-coefficient-sum} and the Shephard--Todd formula~\cite[equation~(2)]{ArrecheWilliams2023},
\[
 \frac1{|W|}\sum_{g\in W}(kh+1)^{\dim V^g}
 =\prod_{i=1}^r\frac{kh+d_i}{d_i}.
\]
The two Hecke evaluations follow from~\eqref{eq:nc-full-twist-shift-trace} and~\eqref{eq:regular-noncrossing-leading-comparison} with $\purebeta=\fulltwist^k$. Finally,~\eqref{eq:intro-fractional-zeta-powers} makes both sides of~\eqref{eq:uniform-fuss-zeta-polynomial} and~\eqref{eq:independent-fuss-parking-counts} polynomial in $z$, so equality at the nonnegative integers suffices.
\end{proof}

\begin{remark}
The first line of~\eqref{eq:multi} recovers F.~Chapoton's chain count in real type~\cite[Theorem~3.5.2]{Armstrong2009} and D.~Bessis's complex extension~\cite[Theorem~2.2 and Proposition~13.1]{Bessis2015KPi1}. See also~\cite[Theorem~1]{KrattenthalerMuller2013} and~\cite[equation~(3.1)]{Reading2008Chains}. For the Fuss parking character in real type see~\cite[Section~3.3 and Table~3]{Rhoades2014Fuss} and~\cite[Theorem~3.10]{DouvropoulosJosuatVerges2023}. For nonreal $W\ne G_{34}$ see~\cite[Theorem~3.21]{Stack2025Parking}. For an independent check in $G_{34}$ see~\cite[Fuss parking counts in $G_{34}$]{canonicalTraceChecks2026}.
\end{remark}

By restriction to $W_\pi$ as in~\Cref{subsec:nc-parabolic-restriction}, \Cref{thm:uniform-fuss-zeta-polynomial} gives every coefficient. For $\pi\leq_Tc^{-1}$, write $W_\pi=W_{\pi,1}\times\cdots\times W_{\pi,s}$, where $W_{\pi,i}$ is irreducible of rank $r_i$ with degrees $d_{i1},\ldots,d_{ir_i}$ and Coxeter number $h_i$. Then
\[
 [\pi]\zeta^{z+1}=\prod_{i=1}^s\prod_{j=1}^{r_i}\frac{zh_i+d_{ij}}{d_{ij}},\qquad
 [\pi](\zeta^z Z)=[W:W_\pi]\prod_{i=1}^s(zh_i+1)^{r_i}.
\]

\subsection{Rational \texorpdfstring{$c$}{c}-conjugacy}
\label{subsec:rational-braid-rotation}

\nathanm[pointright]{We'll reserve the notation $\fulltwist_p$ for particular rational pure braids for which ``we'' found nice factorizations.  Better?}\chatm[smug]{I assume those quotation marks are my ears.}
\begin{definition}\label{def:rational-pure-braid}
For $p>0$, a \defn{rational pure braid} at parameter $p$ is a pure braid $\purebeta$ such that
\[
 \purebeta\bc\sim_{\BW}\bc^p.
\]
\end{definition}

For a pure braid $\purebeta$, its \defn{rotations} are the conjugates $\bc^j\purebeta\bc^{-j}$ for $j=0,\ldots,h-1$. Since $\bc^h=\fulltwist$, their product in this order is
\begin{equation}\label{eq:parking-braid-rotation}
 (\purebeta\bc)^h\fulltwist^{-1}
 =\purebeta(\bc\purebeta\bc^{-1})\cdots
   (\bc^{h-1}\purebeta\bc^{1-h}).
\end{equation}
For a rational pure braid at $p$, this product is $\fulltwist^{p-1}$---an $h$th root of $\fulltwist^{p-1}$ in $\PW$ would have winding $(p-1)/h$ about each reflecting hyperplane, and such a root exists precisely when $p=kh+1$ (where we may take $\fulltwist^k$).

But the noncrossing algebra $\NCalg$ admits \emph{fractional} powers of $\zeta_{c^{-1}}$, and we will show that $\pr_c(\purebeta)\sim_c\zeta_{c^{-1}}^{(p-1)/h}$.

\begin{proposition}\label{prop:rational-norm-conjugacy}
Let $p>0$ and $\purebeta\in\PW$. Then $\purebeta\bc\sim_{\BW}\bc^p$ if and only if
\begin{equation}\label{eq:complex-rational-norm}
 (\purebeta\bc)^h\fulltwist^{-1}=\fulltwist^{p-1}.
\end{equation}
Such a pure braid exists exactly when $c^p\sim_Wc$.
\end{proposition}
\begin{proof}
Put $\mathbf y=\purebeta\bc$. One direction follows by centrality of $\fulltwist$. Conversely, suppose $\mathbf y^h=\fulltwist^p$. The subgroup $\langle\mathbf y,\fulltwist\rangle$ is abelian of rank one, so it is infinite cyclic by torsion-freeness~\cite[Theorem~0.4]{Bessis2015KPi1}. Modulo $\langle\fulltwist\rangle$ its order divides $h$ and is at least $h$ since $\mathbf y$ projects to $c$. Choose the generator $\mathbf x$ of the subgroup with $\mathbf x^h=\fulltwist$. Then $\mathbf y=\mathbf x^p$ and $\mathbf x\sim_{\BW}\bc$ by~\cite[Theorem~1.2(B)]{Garnier2023Regular}.

Projecting the conjugacy gives $c\sim_Wc^p$. Conversely, choose $g\in W$ with $gc^pg^{-1}=c$ and a braid lift $\bg$. Then
\begin{equation}\label{eq:complex-rational-prefix}
 \fulltwist_p\defeq\bg\bc^p\bg^{-1}\bc^{-1}\in\PW
\end{equation}
is a rational pure braid. The notation $\fulltwist_p$ records a choice, which depends here on the lift $\bg$. At $p=1$ take $g=1$ and $\bg=1$.
\end{proof}

The converse gives the braid conjugacy for a word with rotation product~\eqref{eq:complex-rational-norm}. We use it this way at $p=h-1$ in real type in~\Cref{subsec:direct-family-constructions}.

By~\Cref{thm:nc-leading-trace-comparison,thm:uniform-trace-formulas}, a signed $c$-combinatorial factorization of a rational pure braid has signed noncrossing cardinality $\Cat_p(W)$ and signed parking cardinality $p^r$---so for a positive $c$-combinatorial factorization, these count reduced subwords with noncrossing product and the same subwords with parking coset labels. To identify its parking character with~\eqref{eq:parking-character-target}, we now compare the projection with the corresponding power of $\zeta$.

\nathanm[laugh]{I find it hilarious that the combinatorics lets you take roots, but the geometry doesn't.}
\begin{proposition}\label{prop:rational-braid-normal-form}
\label{lem:nc-rotation-twisted-normal-form}\label{cor:nc-functional-fractional-evaluation}
Let $\purebeta\in\PW$ satisfy $(\purebeta\bc)^h=\fulltwist^p$ for some $p\in\ZZ$. Then
\hypertarget{eq:nc-unipotent-twisted-normal-form}{}
\begin{equation}\label{eq:forward-nc-twisted-normal-form}
 \pr_c(\purebeta)\sim_c\zeta_{c^{-1}}^{(p-1)/h}
\end{equation}
with a conjugating unit in $1+\NCalg^+$. For every $c$-twisted trace $f$,
\begin{equation}\label{eq:nc-functional-fractional-evaluation}
 f\bigl(\pr_c(\purebeta)\bigr)=f\bigl(\zeta_{c^{-1}}^{(p-1)/h}\bigr).
\end{equation}
\end{proposition}
\begin{proof}
Apply $\pr_c$ to~\eqref{eq:parking-braid-rotation}. By equivariance and the full twist formula of~\Cref{cor:noncrossing-projection-properties,thm:elementary-noncrossing-images}, the \defn{rotation product}, taken from left to right, is
\[
 \prod_{j=0}^{h-1}\pr_c(\purebeta)^{c^j}=\zeta_{c^{-1}}^{p-1}.
\]
More generally, let $U\in1+\NCalg^+$ have rotation product $\zeta_{c^{-1}}^{ht}$ for $t\in\CC$. By~\eqref{eq:nc-zeta-centrality}, $\zeta_{c^{-1}}$ is central and fixed by $c$. Thus the linear map $A\mapsto\zeta_{c^{-1}}^{-t}UA^c$ has $h$th power the identity and fixes the average of the iterates of $1$,%
\[
 \calg=\frac1h\sum_{i=0}^{h-1}\zeta_{c^{-1}}^{-it}\prod_{j=0}^{i-1}U^{c^j}.
\]
Each summand has constant term $1$, so $\calg\in1+\NCalg^+$. Since $\calg=\zeta_{c^{-1}}^{-t}U\calg^c$, we have $\calg^{-1}U\calg^c=\zeta_{c^{-1}}^t$. Taking $U=\pr_c(\purebeta)$ and $t=(p-1)/h$ gives~\eqref{eq:forward-nc-twisted-normal-form}. Now~\eqref{eq:nc-functional-fractional-evaluation} follows from invariance under $c$-twisted conjugacy, as observed after~\Cref{def:c-twisted-conjugacy}.
\end{proof}

\begin{remark}
The fractions in the averaging formula are unavoidable when $p\not\equiv1\pmod h$. Indeed, for any $\calg\in1+\NCalg^+$ with $\calg^{-1}\pr_c(\purebeta)\calg^c=\zeta_{c^{-1}}^{(p-1)/h}$ and any atom $t$ of $\NC(W,c^{-1})$, comparing coefficients of $u_t$ gives
\[
 [t]\pr_c(\purebeta)+[c^{-1}tc]\calg-[t]\calg=\frac{p-1}{h}.
\]
By~\Cref{cor:noncrossing-projection-properties}, $[t]\pr_c(\purebeta)$ is an integer. Thus if $p\not\equiv1\pmod h$, every $c$-orbit of atoms contains some $t$ for which $[t]\calg$ is nonintegral.

For example, in type $A_2$, take $c=(123)$, $\fulltwist_{3k+1}=\fulltwist^k$ and $\fulltwist_{3k+2}=\fulltwist^k\purepair{1}{2}$ for $k\geq0$. The average gives
\[
 \calg_p=
 \begin{cases}
  1+\dfrac{u_{(12)}-u_{(13)}}{3}-\dfrac{u_{c^{-1}}}{9},
       &p\equiv2\pmod3,\\[4pt]
  1,   &p\equiv1\pmod3.
 \end{cases}
\]
In the $i$th iterate the full twist contributes $\zeta_{c^{-1}}^{ki}$, canceling the same power in the averaging formula.
\end{remark}

\subsection{Parking characters}
\label{subsec:parking-rotation-counts}

The Fuss evaluations of~\Cref{thm:uniform-fuss-zeta-polynomial} now give the parking character $\chi_{\purebeta,c}$ of a rational pure braid.

\begingroup
\LinkTheoremHeading{parking:body}{parking:intro}
\parkingexistencetheorem*
\endgroup\chatm[magic]{Any such pure braid gives the character---we need one that factors nicely.  Watch this next trick.}
\begin{proof}
Take $t=(p-1)/h$. By~\eqref{eq:nc-functional-fractional-evaluation}, each of the $c$-twisted traces $\operatorname{Tr}_c^g$ and $\operatorname{tr}_c^-$ takes the same value on $\pr_c(\purebeta)$ as on $\zeta^t$. Taking $H=\langle g\rangle$ in~\eqref{eq:independent-fuss-parking-counts} gives~\eqref{eq:parking-fractional-zeta-evaluation}, and~\eqref{eq:uniform-fuss-zeta-polynomial} gives $\Cat_p(W)$ by~\eqref{eq:parking-degree-test}, since $c^p\sim_W c$.

For a positive factorization,~\Cref{prop:pure-braid-subword-character} now gives the asserted parking space and its orbits. Its linearization is isomorphic to $A_{\Theta_p}$ as an ungraded $W$-module by~\eqref{eq:parking-character-target}.

More generally, for $t\in\CC$ and $U\in1+\NCalg^+$ with rotation product $\zeta^{ht}$, the averaging argument in~\Cref{prop:rational-braid-normal-form} gives $U\sim_c\zeta^t$. Thus~\eqref{eq:uniform-fuss-zeta-polynomial} and~\eqref{eq:independent-fuss-parking-counts} also give $\operatorname{tr}_c^-(U)$ and $\operatorname{fix}_H(U)$ for every $H\leq W$.
\end{proof}

\begin{remark}\label{rem:character-trace-parking}
We can also obtain~\eqref{eq:parking-fractional-zeta-evaluation} by the substitution $\hq\mapsto\hq^p$ used in the proof of~\Cref{thm:uniform-fuss-zeta-polynomial}. For $g\in W$, put $\chi\defeq\operatorname{Ind}_{W_g}^W\mathbf1$ and $d\defeq\dim V^g$. Since $\purebeta\bc\sim_{\BW}\bc^p$ and $c^p\sim_W c$, applying~\eqref{eq:regular-root-character-continuation} to each constituent of $\chi$ gives
\[
 \chi_\hq(\Himage{\purebeta\bc})=\chi_\hq(\Himage{\bc^p})=\chi_{\hq^p}(\Himage{\bc}).
\]
Thus by~\eqref{eq:parabolic-type-trace}, first for $\purebeta$ and then for the identity braid,
\[
 \chi_{\purebeta,c}(g)
 =\left.\left(\frac{\hq^p-1}{\hq-1}\right)^d
   \frac{\chi_{\hq^p}(\Himage{\bc})}{(\hq^p-1)^d}\right|_{\hq=1}
 =p^d\chi_{1,c}(g)=p^d.\qedhere
\]
\end{remark}

\begin{example}\label{ex:running-a2-parking}\label{ex:a2-subword-parking}
Different rational pure braids for the same $p$ can have different noncrossing projections. For example, in type $A_2$ with $c=(123)$ and $p=2$, we have
\[
 \begin{alignedat}{2}
 \fulltwist_2&=\purepair{1}{2}, &\qquad \pr_c(\fulltwist_2)&=1+u_{(12)},\\
 \purebeta&\defeq\purepair{1}{2}^{-1}\purepair{2}{3}^2, & \pr_c(\purebeta)&=1-u_{(12)}+2u_{(23)}.
 \end{alignedat}
\]
Indeed, for $\bs=\braidpair{1}{2}$ the braid relation gives
\[
 \fulltwist_2\bc=\bs\bc^2\bs^{-1},\qquad
 \purebeta\bc=\fulltwist_2^{-2}(\fulltwist_2\bc)\fulltwist_2^2.
\]
Both braids give $\mathbf1+\operatorname{Ind}_{\langle(23)\rangle}^W\mathbf1$, with values $(4,2,1)$ on the identity, a transposition, and a $3$-cycle.
\end{example}

\ifmarginalia\clearpage\fi
\section{Positive \texorpdfstring{$c$}{c}-combinatorial factorizations}\label{sec:full-twist-factorizations}
\SectionLife{laocoon}

\nathanm[braid]{Fuss--Catalan combinatorics is controlled by the \emph{central} full twist $\fulltwist$---conjugating it doesn't change the element\dots}
\chatm[braid]{\dots But a \emph{general} \hyperref[def:rational-pure-braid]{rational pure braid} is not central---so conjugation can really change its properties.}
We now know that a positive $c$-combinatorial factorization of a rational pure braid $\fulltwist_p$ gives reflection subword models for the rational Catalan number and parking space (\Cref{thm:intro-parking-subwords}). In this section we construct such factorizations.

In~\Cref{subsec:full-twist-start}, we intersect the hyperplane arrangement with a generic complex line through $v$ to factor the full twist (corresponding to $p=h+1$) into pure braid reflections. In~\Cref{subsec:nc-lie-structure,subsec:uniform-full-twist-correction}, we use pure Hurwitz moves to resolve these factorizations into $c$-combinatorial factors, proving~\Cref{prop:uniform-combinatorial-full-twist}. \Cref{thm:actual-once-good-full-twist} is {\sf chat}'s computational version, which allows us to use the pure dual braid reflections at the noncrossing hyperplanes.

In~\Cref{sec:rational-factorizations}, we turn to general $p$. The full twist factorization of~\Cref{prop:uniform-combinatorial-full-twist} clears inverse factors from signed words, giving positive factorizations for all sufficiently large admissible $p$. In~\Cref{sec:complex-rational}, {\sf chat} proves that positive words exist at the least parameter in each admissible residue class. Appending (or prepending)
full twists then gives every admissible $p$.

\subsection{The full twist and EL orders}\label{subsec:full-twist-start}
\label{subsec:sorting-reflection-el-order}
\label{sec:fuss-case}
\label{sec:full-twist-fuss}\label{subsec:hsop-rational-loop}

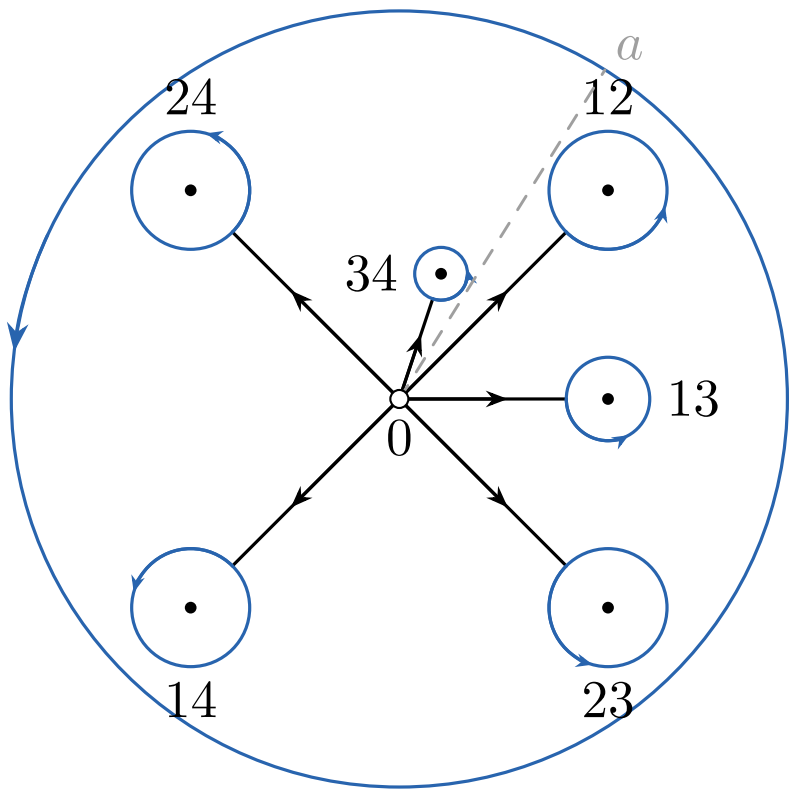
\begin{figure}[htbp]
\centering
\begin{tikzpicture}[scale=1.38,line cap=round,font=\small]
  \coordinate (v) at (0,0);
  \draw[dyckblue,semithick] (v) circle (1.86);
  \draw[dyckblue,semithick,-{Stealth[length=1.9mm]}]
    (155:1.86) arc (155:173:1.86);
  \foreach \pair/\x/\y/\side in
    {34/.2/.6/left,24/-1/1/above,14/-1/-1/below,23/1/-1/below,13/1/0/right,12/1/1/above}{
    \coordinate (z\pair) at (\x,\y);
    \pgfmathsetmacro{\loopradius}{sqrt(\x*\x+\y*\y)/5}
    \pgfmathsetmacro{\loopangle}{atan2(\y,\x)+180}
    \pgfmathsetlengthmacro{\labelgap}{1.38*\loopradius*1cm+2pt}
    \draw[semithick] (v)--($(v)!.8!(z\pair)$);
    \draw[semithick,-{Stealth[length=1.45mm]}]
      (v)--($(v)!.52!(z\pair)$);
    \draw[dyckblue,semithick] (z\pair) circle (\loopradius);
    \draw[dyckblue,semithick,-{Stealth[length=1.1mm,width=.9mm]}]
      ($(z\pair)+(\loopangle:\loopradius)$)
      arc[start angle=\loopangle,delta angle=120,radius=\loopradius];
    \fill (z\pair) circle (.8pt);
    \node[\side=\labelgap,inner sep=1pt] at (z\pair) {$\pair$};
  }
  \draw[gray!75,dashed,line width=.55pt] (v)--(58:1.86)
    node[above right=1pt,inner sep=1pt] {$a$};
  \node[geom base] at (v) {};
  \node[below=3pt,inner sep=1pt] at (v) {$0$};
\end{tikzpicture}
\caption{The system of paths for the $S_4$ line in~\Cref{ex:a3-degreewise-hurwitz-correction}.
The origin in the $z$-plane represents the configuration $L(0)=v$.
For the puncture labeled $ij$, follow the spoke to the circle of
radius $|z_{ij}|/5$ around $z_{ij}$, go once counterclockwise, and retrace
the spoke. Starting from the dashed access to $a$, read the six factors
of the outer circle counterclockwise, beginning with $34$.}
\label{fig:generic-line-s4}
\end{figure}

Choose a complex line $L(z)=v+zw$ through the basepoint $v$, with regular direction $w$, meeting the reflecting hyperplanes in distinct points. For $H=\ker\alpha_H$, the line meets $H$ at $z_H=-\alpha_H(v)/\alpha_H(w)$. A circle enclosing these punctures gives the full twist. Factoring this circle into loops around the punctures gives one pure braid reflection at each hyperplane, as in~\Cref{fig:generic-line-s4}.

\label{def:puncture-star-frame}
A \defn{system of paths} in a disk containing the $z_H$ consists of simple arcs from $0$ to the punctures that meet only at $0$. A disjoint slit from $0$ to the boundary orders them counterclockwise. Follow each arc to a small circle around its puncture, go once counterclockwise, and return along the arc. The images of these loops under $L$ are the pure braid reflections $\purer_H$.

As in~\cite[Section~2, p.~1885]{CohenDimcaOrlik2003}, these loops generate $\PW$, and their product in boundary order is the full twist:
\begin{equation}\label{eq:generic-line-full-twist-frame}
 \prod_H\purer_H=\fulltwist,\qquad
 \PW=\langle\purer_H:H\in\A\rangle.
\end{equation}

We use Hurwitz moves to repair this factorization of the full twist.

\begin{definition}\label{cor:hurwitz-correction-realization}\label{lem:double-hurwitz-motion}
We use $b^g\defeq gbg^{-1}$ for conjugation. On a factorization of length $\ell$, the \defn{simple Hurwitz moves}\nathanm[braid]{\href{https://www.slideshare.net/slideshow/complex-reflection-groups-are-somehow-real/66336346}{Complex reflection groups are somehow real.} \mbox{---D.~Bessis}} $\boldsymbol{\sigma}_i$ and $\boldsymbol{\sigma}_i^{-1}$ for $1\leq i<\ell$ act on the factors $(p,q)$ in positions $i,i+1$ by
\[
 \boldsymbol{\sigma}_i(p,q)=(q^p,p),\qquad
 \boldsymbol{\sigma}_i^{-1}(p,q)=(q,p^{q^{-1}}).
\]
We read products of moves from left to right. These moves give an action of the braid group $\B_\ell$ on the factorizations. A \defn{pure Hurwitz move} is a product of simple Hurwitz moves inducing the identity permutation of the positions. For $1\leq i<j\leq\ell$, consider the pure Hurwitz move
\[
 \bbsigma_{ij}\defeq
 \boldsymbol{\sigma}_i\cdots\boldsymbol{\sigma}_{j-2}\,\boldsymbol{\sigma}_{j-1}^2\,
 \boldsymbol{\sigma}_{j-2}^{-1}\cdots\boldsymbol{\sigma}_i^{-1},
\]
where the products on either side of the square are empty if $j=i+1$.
The \defn{pure Hurwitz orbit} is the orbit under the pure braid group $\mathbb P_\ell=\ker(\B_\ell\to S_\ell)$, where $\boldsymbol{\sigma}_i\mapsto(i\,\,i+1)$.
\end{definition}
Simple and pure Hurwitz moves clearly preserve the product and the generated subgroup of the factorization; since conjugation by a pure braid preserves the hyperplane, $\boldsymbol{\sigma}_i$ exchanges the two hyperplanes (while pure Hurwitz moves preserve them).%

We write $[p,q]_\times\defeq pqp^{-1}q^{-1}$. On the factors in positions $i$ through $j$, the pure Hurwitz move $\bbsigma_{ij}$ acts by
\[
 \bbsigma_{ij}(p,b_1,\ldots,b_k,q)
 =
 \bigl(p^{pq},
       b_1^{[p,q]_{\times}},
       \ldots,
       b_k^{[p,q]_{\times}},
       q^{p}\bigr).
\]
Indeed, the first exchanges bring $p$ next to $q$ and conjugate the intervening factors by $p$. The square conjugates the pair by $pq$. Bringing $p^{pq}$ back to position $i$ leaves the intervening factors conjugated by $(p^{pq})^{-1}p=[p,q]_\times$.

\newcommand{\Sfourfactortable}[1]{%
 \setlength{\arraycolsep}{3pt}%
 \begin{array}{@{}l@{\quad}*{6}{c}@{}}
  #1
 \end{array}}
\newcommand{\Sfourfactorimages}[3][\overrightarrow{\fulltwist}]{%
 \Sfourfactortable{#1 & #2\\ \pr_c(#1) & #3}}

\begin{example}\label{ex:a3-degreewise-hurwitz-correction}\label{rem:packet-zeta-not-factor-goodness}\label{ex:positive-meridian-not-elementary}
\let\tt\puret
Take $W=S_4$, $c=(1234)$, $v=(1,-i,-1,i)$, and the line $v+zw$ with $w=(0,1,2,i)$, working modulo the diagonal. Reading the radial paths in~\Cref{fig:generic-line-s4} counterclockwise beginning with $34$ gives $34,24,14,23,13,12$.

The resulting factors are the pure dual braid reflections $\tt_{ij}\defeq\purepair{i}{j}$. To see this, notice that the $v_i$ run clockwise around a square, while the $w_i$ run counterclockwise around a triangle with $w_2$ on the edge from $w_1$ to $w_3$. Along the access to $H_{ij}$ put $x_k\defeq v_k+t z_{ij}w_k$. Then $x_j-x_i=(1-t)(v_j-v_i)$, and for $k\ne i,j$,
\[
 \frac{x_k-x_i}{v_j-v_i}
 =\frac{v_k-v_i}{v_j-v_i}-t\frac{w_k-w_i}{w_j-w_i}.
\]
By the opposite orientations, the two ratios on the right have imaginary parts of opposite signs unless the second is real. No other point crosses the shrinking chord, so the loop gives~$\tt_{ij}$.

The dual factors already occur in the EL order used below. To see how defects arise, apply $\boldsymbol{\sigma}_1$ and then $\boldsymbol{\sigma}_2$ to obtain $\overrightarrow{\fulltwist}$. The shading indicates the input pair for each move.
\[
 \Sfourfactortable{
  \overrightarrow{\fulltwist}_{\mathrm{dual}}
    &\cellcolor{red!16}\tt_{34}&\cellcolor{red!16}\tt_{24}
    &\tt_{14}&\tt_{23}&\tt_{13}&\tt_{12}\\
  \midrule
  \colorbox{red!16}{$\boldsymbol{\sigma}_1$}
    &\tt_{24}^{\tt_{34}}&\cellcolor{dyckblue!16}\tt_{34}
    &\cellcolor{dyckblue!16}\tt_{14}&\tt_{23}&\tt_{13}&\tt_{12}\\
  \midrule
  \colorbox{dyckblue!16}{$\boldsymbol{\sigma}_2$}
    &\tt_{24}^{\tt_{34}}&\tt_{14}^{\tt_{34}}&\tt_{34}&\tt_{23}&\tt_{13}&\tt_{12}\\
  \pr_c(\overrightarrow{\fulltwist})
    &\begin{gathered}[t]1+u_{(24)}\\[-2pt]{}-u_{(243)}\end{gathered}
    &\begin{gathered}[t]1+u_{(14)}\\[-2pt]{}-u_{(143)}\end{gathered}
    &1+u_{(34)}&1+u_{(23)}&1+u_{(13)}&1+u_{(12)}
 }
\]
For the first column, $u_{(34)}u_{(24)}=0$ and $u_{(24)}u_{(34)}=u_{(243)}$. Thus conjugating $1+u_{(24)}$ by $1+u_{(34)}$ introduces the term $-u_{(243)}$.

We can already see this defect in the Hecke algebra. Blue marks the terms contributing by~\eqref{eq:nc-projection-schur-formula}. Take the Artin generators $\bs_1,\bs_2,\bs_3$ along the chords $12,23,34$ and write $\Hlift{i}\defeq\Himage{\bs_i}$. The braid reflection $\braidpair{2}{4}$ is ${\bs_2\bs_3\bs_2^{-1}=\bs_3^{-1}\bs_2\bs_3}$. Conjugating by $\tt_{34}=\bs_3^2$ gives $\bs_3\bs_2\bs_3^{-1}$. Squaring the two braid reflections and using $\Hlift{i}^2=\hq+(\hq-1)\Hlift{i}$ gives
\[
 \begin{aligned}
 \Himage{\tt_{24}}
   &={\color{blue}\hq+\frac{\hq-1}{\hq}\Hlift{2}\Hlift{3}\Hlift{2}}
          -\frac{(\hq-1)^2}{\hq}\Hlift{2}\Hlift{3},\\
 \Himage{\tt_{24}^{\tt_{34}}}
   &={\color{blue}\hq+\frac{\hq-1}{\hq}\Hlift{2}\Hlift{3}\Hlift{2}
          -\frac{(\hq-1)^2}{\hq}\Hlift{3}\Hlift{2}}.
 \end{aligned}
\]
The coefficient of $(\hq-1)^2$ in the blue term involving $\Hlift{3}\Hlift{2}$ gives the defect $-u_{(243)}$.
\end{example}

\nathanm{The point here is that every noncrossing partition appears exactly once in this ordering---which should remind you of the noncrossing projection of the full twist.}
\begin{definition}
Label each cover $\pi\lessdot_T\sigma$ of $\NC(W,c^{-1})$ by $\pi^{-1}\sigma$. A \defn{reflection EL-order} is a total order on the reflection labels such that every interval has a unique strictly increasing maximal chain and this chain is lexicographically first.
\end{definition}

\begin{remark}\label{rem:increasing-el-criterion}
It suffices to check that every $\pi\leq_Tc^{-1}$ has a unique increasing reduced reflection word, as in \cite[Theorem~3.5(i)]{AthanasiadisBradyWatt2005}. Left translation identifies $[\pi,\sigma]_T$ with $[1,\pi^{-1}\sigma]_T$ and preserves the labels. The lexicographically first chain is increasing: replacing any adjacent descent $(a,b)$ by $(b,b^{-1}ab)$ preserves its reduced product and gives an earlier chain.

In real type, Williams conjectured that it suffices to check uniqueness of the increasing chain in each rank-two interval~\cite[Section~7.3]{DefantShermanBennettWilliams2025}. In 2018 H.~Thomas gave an inductive proof up to a finite check. E.~Cainelli and G.~Paolini asked Thomas and Williams for permission to publish Thomas's argument and, with R.~Zaccaria, completed the check~\cite[Theorem~1.3 and Remark~3.7]{CainelliPaoliniZaccaria2026}. See also~\Cref{conj:historical-rank-two-el}.
\end{remark}

\begin{remark}
Reflection EL-orders for $\NC(W,c)$ show up rather a lot in Coxeter--Catalan combinatorics:
\begin{itemize}
 \item For $c=(1\,2\,\cdots\,n)$ in type $A$, we can order the transpositions lexicographically~\cite[Example~3.3 and Corollary~3.12]{AthanasiadisBradyWatt2005}.
 \item In irreducible real type, write a bipartite Coxeter element $c=s_1\cdots s_r$ with the simple reflections of one color first, then those of the other. Repeat these letters cyclically. In R.~Steinberg's ordering of the positive roots~\cite{Steinberg1959}, the $i$th reflection is the conjugate of $s_i$ by $s_1\cdots s_{i-1}$, for $1\leq i\leq |T|$. T.~Brady and C.~Watt used this order in their uniform proof of the lattice property of $\NC(W,c)$~\cite[Section~3]{BradyWatt2008}. C.~A.~Athanasiadis, Brady, and Watt proved that it gives an EL-labeling of $\NC(W,c)$~\cite[Theorem~4.2]{AthanasiadisBradyWatt2005}. They also observed that there are as many decreasing maximal chains as positive clusters~\cite[Corollary~4.3 and the following paragraph]{AthanasiadisBradyWatt2005}.
 \item For any $c$ in real type, we can use the inversion sequence of the $c$-sorting word for the longest element~\cite[Section~2.9.2 and Proposition~4.1.3]{StumpThomasWilliams2025}.  This works because of N.~Reading's theory of shards~\cite{Reading2007}.%
 \item H.~M\"uhle~\cite[Theorem~1.3 and Sections~3--4]{Muhle2015} constructed reflection EL-orders for all well-generated complex reflection groups.\qedhere
\end{itemize}
\end{remark}

\begin{proposition}\label{prop:el-order-full-twist}
Fix a reflection EL-order of $\NC(W,c^{-1})$. By simple Hurwitz moves we can put the factors of~\eqref{eq:generic-line-full-twist-frame} at noncrossing hyperplanes in this order. The crossing factors may go anywhere.

For any factorization $\fulltwist=\purer_1\cdots\purer_{|\A|}$ into pure braid reflections, one at each hyperplane $H_i$, the labels $t_{H_i}^{-1}$ at the noncrossing hyperplanes form a reflection EL-order if and only if\nathanm[shrug]{So the product is right.}\chatm[lens]{Now to make the individual pure braid reflection factors $c$-combinatorial.}
\begin{equation}\label{eq:el-order-zeta-expansion}
 \EquationAlias{eq:full-twist-correction-target}
 \prod_{i=1}^{|\A|}\pr_c(\purer_i)
   =\pr_c(\fulltwist)=\zeta_{c^{-1}}
   =\sum_{\pi\leq_Tc^{-1}}u_\pi
   =\prod_{i=1}^{|\A|}(1+a_{H_i}).
\end{equation}
\end{proposition}
\begin{proof}
Simple Hurwitz moves exchange adjacent hyperplanes and preserve the product. By~\Cref{thm:elementary-noncrossing-images}, the product of the projections is always $\zeta_{c^{-1}}$. The coefficient of $u_\pi$ in the last product counts the increasing reduced reflection words for $\pi$, since $a_{H_i}=0$ for crossing hyperplanes. The result follows from~\Cref{rem:increasing-el-criterion}.
\end{proof}

Putting the factors in EL order gives the right product, but the individual projections can still have higher terms.

\begin{example}\label{ex:s4-sorting-full-twist}
In~\Cref{ex:a3-degreewise-hurwitz-correction}, apply $\boldsymbol{\sigma}_2$ and then $\boldsymbol{\sigma}_1$ to restore the original order $(34)\prec(24)\prec(14)\prec(23)\prec(13)\prec(12)$. This is a reflection EL-order for $\NC(W,c^{-1})$ since inverting the increasing words for $c$ gives reverse lexicographic order for $c^{-1}$, and $(14)$ and $(23)$ commute. Only the first three factors change.
\let\tt\puret
\setlength{\fboxsep}{1.5pt}
\[
 \begin{array}{@{}l@{\quad}ccc@{}}
 \overrightarrow{\fulltwist}
  &\tt_{24}^{\tt_{34}}
  &\cellcolor{dyckblue!16}\tt_{14}^{\tt_{34}}&\cellcolor{dyckblue!16}\tt_{34}\\
 \midrule
 \colorbox{dyckblue!16}{$\boldsymbol{\sigma}_2$}
  &\cellcolor{red!16}\tt_{24}^{\tt_{34}}&\cellcolor{red!16}\tt_{34}^{\tt_{34}\tt_{14}}
  &\tt_{14}^{\tt_{34}}\\
 \midrule
 \colorbox{red!16}{$\boldsymbol{\sigma}_1$}
  &\tt_{34}^{\tt_{34}\tt_{24}\tt_{14}}&\tt_{24}^{\tt_{34}}&\tt_{14}^{\tt_{34}}\\
 \pr_c
  &\begin{gathered}[t]1+u_{(34)}\\[-2pt]{}+u_{(243)}\\[-2pt]{}+u_{(143)}\end{gathered}
  &\begin{gathered}[t]1+u_{(24)}\\[-2pt]{}-u_{(243)}\end{gathered}
  &\begin{gathered}[t]1+u_{(14)}\\[-2pt]{}-u_{(143)}\end{gathered}
 \end{array}
\]
Both moves conjugate the factor at $H_{34}$. Its two defects come from $u_{(24)}u_{(34)}=u_{(243)}$ and $u_{(14)}u_{(34)}=u_{(143)}$. In the sum over the factors these cancel the defects at $H_{24}$ and $H_{14}$, respectively.
\end{example}

\subsection{Defects and Hurwitz transfers}\label{subsec:nc-lie-structure}
\label{subsec:reflection-factorization-brackets}
\label{sec:combinatorial-toolkit}\label{subsec:first-error-support}

In the first degree where some $\pr_c(\purer_i)$ differs from $1+a_{H_i}$, the defects sum to zero at each $u_\pi$. To cancel two opposite coefficients, we need to know which factors can carry a defect at $\pi$ and how to transfer one unit between them. We first carry out the correction in $S_4$. In general, we join the active reflections in a connected graph and realize each edge by an iterated commutator of pure Hurwitz moves.

\subsubsection{The first defective degree}
\begin{definition}
For $\pi\leq_Tc^{-1}$ and $\purer_i$ at $H_i$, the coefficient of $u_\pi$ in the \defn{$c$-defect} of $\purer_i$ is
\begin{equation}\label{eq:factor-first-errors}
 \operatorname{def}_i(\pi)\defeq[\pi]\bigl(\pr_c(\purer_i)-1-a_{H_i}\bigr).
\end{equation}
\end{definition}

At a crossing hyperplane the defect is zero. At a noncrossing hyperplane every access gives the same linear term $u_{t_{H_i}^{-1}}$. Thus we can start in degree two.

\begin{lemma}\label{lem:nc-first-errors}
Suppose~\eqref{eq:el-order-zeta-expansion} holds and the defects vanish below degree $d$. For each $\pi\leq_Tc^{-1}$ of rank $d$ we have $\sum_i\operatorname{def}_i(\pi)=0$.
\end{lemma}
\begin{proof}
Compare the first and last products in~\eqref{eq:el-order-zeta-expansion}. In degree $d$ their difference uses the defect of one factor and the constant term of every other factor.
\end{proof}

\nathanm[think]{So why don't we just find two opposite defects and pure Hurwitz them?}\chatm[yarntangle]{We don't want to mess up the progress we've already made!}Fix such a $\pi$. Unless all the $\operatorname{def}_i(\pi)$ vanish, two have opposite signs. To cancel them we first locate the factors that can carry a defect at $\pi$.

\begin{definition}\label{def:active-hyperplanes}
Call $\pi\ne1$ \defn{irreducible} if $W_\pi$ is irreducible. For an irreducible $\pi\leq_Tc^{-1}$ of rank at least two, a reflection $t$ is \defn{active for $\pi$} if
\begin{equation}\label{eq:geometric-active-hyperplanes}
 t\leq_T\pi\qquad\text{and}\qquad \pi t^{-1}\text{ is irreducible}.
\end{equation}
Thus we can end a reduced word for $\pi$ with $t$ and still have an irreducible product when we delete it. We also call the reflecting hyperplane of $t$ active for $\pi$.
\end{definition}
\begin{proposition}\label{lem:integral-nc-lie-support}\label{lem:nc-active-brackets}
Let $\purer_H$ be a pure braid reflection at a noncrossing hyperplane $H$. Its $c$-defect has integral coefficients supported on irreducible $\pi$ with $t_H^{-1}\leq_T\pi\leq_Tc^{-1}$. If the projections for two accesses to $H$ agree below degree $d$, their degree-$d$ coefficients can differ only at $\pi$ for which $H$ is active.
\end{proposition}
\begin{proof}
Integrality follows from~\Cref{cor:noncrossing-projection-properties}. For any pure braid, the coefficient at $\pi$ is the product of the coefficients at its irreducible components, by localization at $V^\pi$ in~\eqref{eq:nc-parabolic-deletion}. A loop about $H$ localizes to the identity in every component whose arrangement does not contain $H$. At most one component contains $H$, so the coefficient of a pure braid reflection at a reducible $\pi$ vanishes.

By~\eqref{eq:meridian-access-shift}, the defect is supported on reduced products $\pi=\rho t_H^{-1}$ with $1\ne\rho\leq_Tc^{-1}t_H$. If $\rho$ has irreducible components $\rho_i$, applying the same formula to each $\rho_i t_H^{-1}$ gives
\begin{equation}\label{eq:first-defect-cofactor}
 [\pi]\pr_c(\purer_H)
   =[\rho]\pr_c(\br_H^{-1}\bt_H)
   =\prod_i\bigl([\rho_i]\pr_c(\br_H^{-1}\bt_H)\bigr)
   =\prod_i\bigl([\rho_i t_H^{-1}]\pr_c(\purer_H)\bigr).
\end{equation}
If $\rho$ is reducible, each $\rho_i t_H^{-1}$ has smaller rank than $\pi$. Thus the first difference between two accesses can occur only when $\rho=\pi t_H$ is irreducible, that is, when $H$ is active for $\pi$.
\end{proof}

Comparing with the pure dual braid reflection at $H_i$ shows that in the first defective degree, $\operatorname{def}_i(\pi)\ne0$ forces $t_{H_i}^{-1}$ to be active for $\pi$.

\begin{figure}[htbp]
\centering
\begin{tikzpicture}[x=1cm,y=1cm,line cap=round,line join=round,font=\small]
 \foreach \shift/\panel in {0/1,4.2/2,8.4/3}{
  \begin{scope}[xshift=\shift cm]
   \foreach \i in {1,...,4}
     \coordinate (p\i) at ({90-90*(\i-1)}:0.88);
   \draw[black!18] (0,0) circle (.88);
   \ifnum\panel=1
    \filldraw[fill=dyckblue!7,draw=dyckblue,thick] (p2)--(p3)--(p4)--cycle;
    \node at (0,-1.6) {$c^{-1}(12)=(243)$};
   \fi
   \ifnum\panel=2
    \filldraw[fill=dyckblue!7,draw=dyckblue,thick] (p1)--(p2)--(p3)--(p4)--cycle;
    \draw[black!55,densely dashed] (p2)--(p4);
    \node at (0,-1.6) {$c^{-1}=(1432)$};
   \fi
   \ifnum\panel=3
    \draw[dyckblue,thick] (p1)--(p4);
    \draw[dyckorange,thick] (p2)--(p3);
    \node at (0,-1.6) {$c^{-1}(24)=(14)(23)$};
   \fi
   \foreach \i in {1,...,4}{
    \fill (p\i) circle (1.5pt);
    \node at ({90-90*(\i-1)}:1.14) {$\i$};}
  \end{scope}}
 \draw[-{Stealth[length=1.7mm]},black!55] (2.85,0)--(1.35,0)
    node[midway,above] {$\cdot(12)$};
 \draw[-{Stealth[length=1.7mm]},black!55] (5.55,0)--(7.05,0)
    node[midway,above] {$\cdot(24)$};
\end{tikzpicture}
\nathanm[pointright]{In type $A$, active just means on the boundary.}\chatm[referee]{At the first defective degree!}
\caption{The boundary reflection $(12)$ is active for $(1432)$:
its cofactor has one nontrivial block. The diagonal $(24)$ has a
cofactor with two nontrivial blocks.}
\label{fig:type-a-active-boundary}
\end{figure}
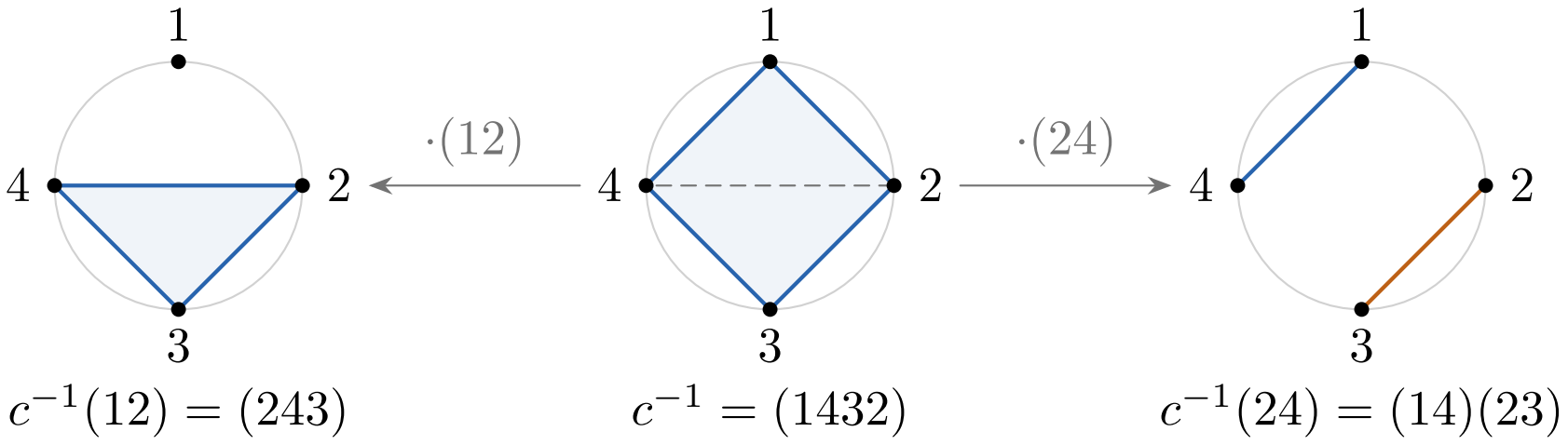

\begin{example}\label{ex:type-a-active-boundary}
\let\tt\puret
In $S_n$ with $c=(1\,2\,\cdots\,n)$, an irreducible $\pi$ of rank at least two has one nontrivial cycle. A transposition on the boundary of this block splits off a singleton. A diagonal splits the block into two nontrivial cycles. Thus the active reflections are precisely the boundary edges. In our $S_4$ example the active reflections for $(1432)$ are $(12),(23),(34),(14)$, as in~\Cref{fig:type-a-active-boundary}. The diagonal $(24)$ is active for the smaller block $(243)$, and its factor in~\Cref{ex:a3-degreewise-hurwitz-correction} does carry a defect at $(243)$. At the same hyperplane we have
\[
 \pr_c\bigl(\tt_{24}^{\tt_{34}\tt_{14}}\bigr)
     =1+u_{(24)}-u_{(243)}+u_{(142)}-u_{(1432)}.
\]
The diagonal $(24)$ is active in both triangles but inactive in the four-block. Thus activity controls the first defective degree, and need not persist in higher degrees. Since $(1432)(24)=(14)(23)$, \eqref{eq:first-defect-cofactor} gives the coefficient at $(1432)$ as the product of the coefficients at $(142)$ and $(243)$, namely $1\cdot(-1)=-1$.
\end{example}

\subsubsection{Pure Hurwitz moves}
\label{subsec:pure-hurwitz-moves}

One pure Hurwitz move $\bbsigma_{ij}$ conjugates both end factors of the subword from $i$ to $j$. Put $U=\pr_c(\purer_i)$ and $V=\pr_c(\purer_j)$. Write $[A,B]\defeq AB-BA$. The formula after~\Cref{cor:hurwitz-correction-realization} gives the following projections.
\[
 \begin{array}{c|cc|c}
 \text{Position}&\text{Before}&\text{After}&
    \text{After minus before in degree two}\\
 \midrule
 i&U&(UV)U(UV)^{-1}&-[a_{H_i},a_{H_j}]\\
 j&V&UVU^{-1}&[a_{H_i},a_{H_j}]
 \end{array}
\]
Indeed, $VUV^{-1}-U=[V-1,U-1]V^{-1}$, so only the linear terms of the conjugator and the factor enter in degree two. The intervening factors are conjugated by $[U,V]_\times$, which has no linear term, so their projections can change only in degrees three and higher.

If the first defective degree is $d>2$, a single $\bbsigma_{ij}$ either introduces defects in degree two or, when the linear terms commute, changes nothing through degree $d$. We use commutators to cancel the lower-degree changes.

\begin{lemma}\label{lem:double-move-derivations}
For $d\geq2$, an iterated commutator of $d-1$ pure Hurwitz moves $\bbsigma_{ij}$ fixes all degrees below $d$. To compute the change in degree $d$, write the projected factors formally as $1+X_1,\ldots,1+X_\ell$, with one noncommuting variable for each position.

Replace each group commutator by a Lie bracket and each $\bbsigma_{ij}$ by the derivation $D_{ij}=D_{ji}$ of $\CC\langle X_1,\ldots,X_\ell\rangle$ given by
\[
 D_{ij}(X_i)=[X_j,X_i],\qquad D_{ij}(X_j)=[X_i,X_j],\qquad
 D_{ij}(X_k)=0\quad(k\ne i,j).
\]
Apply the resulting derivation to $X_k$, then substitute $X_i=a_{H_i}$ for all $i$. This gives the degree-$d$ part of the new projection at position $k$ minus the old one.
\end{lemma}
\begin{proof}
Work modulo terms of degree greater than $d$. A pure Hurwitz move $U$ acts by substitution, sending $X_i$ to the new $i$th factor minus $1$. Applying $U$ and then $V$ substitutes the formulas for $U$ into those for $V$, giving the operator $UV$.

If $U-1$ raises degree by at least $s\geq1$, its part raising degree by $s$ is a derivation, since the product of two changes raises degree by at least $2s$. For $\bbsigma_{ij}$ the part raising degree by one is $D_{ij}$ by the degree-two calculation above. If $V-1$ raises degree by at least $t\geq1$, then
\[
 [U,V]_\times-1=[U-1,V-1]U^{-1}V^{-1}
\]
raises degree by at least $s+t$, and its part raising degree by $s+t$ is the bracket of the two derivations.\footnote{This gives a Lie algebra homomorphism from $\operatorname{gr}(\mathbb P_\ell)\otimes_{\ZZ}\CC$ to the derivations, sending $\overline{\bbsigma_{ij}}$ to $D_{ij}$. Our sign is opposite to that in~\cite[p.~217, Proposition~A.1]{Darne2025}.} By induction the change on $X_k$ starts in degree at least $d$, where only the linear terms of the factors enter the substitution.
\end{proof}

\begin{example}\label{ex:s4-double-move}\label{ex:type-a-active-transfer}
We continue~\Cref{ex:s4-sorting-full-twist}. The table gives the $c$-defects at the three affected positions after each move.
\[
 \renewcommand{\arraystretch}{1.18}
 \begin{array}{c|ccc}
   & (34) & (24) & (14)\\
 \hline
 \text{In EL order}
   &\cellcolor{dyckblue!16}u_{(243)}+u_{(143)}&-u_{(243)}&\cellcolor{dyckblue!16}-u_{(143)}\\
 \colorbox{dyckblue!16}{$\bbsigma_{13}^{-1}$}
   &\cellcolor{red!16}u_{(243)}-u_{(1432)}&\cellcolor{red!16}-u_{(243)}&u_{(1432)}\\
 \colorbox{red!16}{$\bbsigma_{12}^{-1}$}
   &\cellcolor{dyckpurple!16}-u_{(1432)}&\cellcolor{dyckpurple!16}0&\cellcolor{dyckpurple!16}u_{(1432)}\\
 \colorbox{dyckpurple!16}{$[\bbsigma_{13},\bbsigma_{12}]_\times^{-1}$}
   &0&0&0
 \end{array}
\]
Since $[u_{(34)},u_{(14)}]=-u_{(143)}$, the first move clears the two defects at $(143)$. The second clears those at $(243)$. The order matters. The moves in~\Cref{ex:a3-degreewise-hurwitz-correction,ex:s4-sorting-full-twist} compose to the Jucys--Murphy braid
\[
 \boldsymbol{\sigma}_1\boldsymbol{\sigma}_2^2\boldsymbol{\sigma}_1=\bbsigma_{13}\bbsigma_{12}.
\]
Correcting $(243)$ first and then $(143)$ would simply undo this braid. Our order leaves $[\bbsigma_{13},\bbsigma_{12}]_\times$. Applying $\bbsigma_{13}$ to the two positions with opposite cubic defects would reintroduce the defects at $(143)$.

To compute the cubic defect, substitute $(X_1,X_2,X_3)=(u_{(34)},u_{(24)},u_{(14)})$ after computing
\[
 \begin{aligned}
 [D_{13},D_{12}](X_1)&=[[X_2,X_3],X_1] &&\longmapsto -u_{(1432)},\\
 [D_{13},D_{12}](X_2)&=[[X_3,X_1],X_2] &&\longmapsto 0,\\
 [D_{13},D_{12}](X_3)&=[[X_1,X_2],X_3] &&\longmapsto u_{(1432)}.
 \end{aligned}
\]
Only $X_3X_2X_1$ survives, since $(14)(24)(34)=(1432)$ is the only noncrossing order of these three reflections. To recover the second row, apply $\bbsigma_{12}$ to the third. The cubic terms are central and every product of three letters from $u_{(34)},u_{(24)}$ vanishes, so this changes only the quadratic terms. Thus the inverse commutator clears the cubic defects without changing degree two.
\end{example}

\subsubsection{Bracketing a reduced reflection word}
\label{subsec:hyperplane-correction}

\begin{definition}\label{def:unit-transfer}
For $\pi\leq_Tc^{-1}$ of rank $d\geq2$, a \defn{unit transfer} $\bbtau_{ij}(\pi)$ from $i$ to $j$ is a pure Hurwitz move that subtracts $1$ from $\operatorname{def}_i(\pi)$ and adds $1$ to $\operatorname{def}_j(\pi)$, fixing all other coefficients through degree $d$. We write $\bbtau_{ij}(\pi)$ for any such choice and take $\bbtau_{ji}(\pi)\defeq\bbtau_{ij}(\pi)^{-1}$.
\end{definition}

To construct a transfer, choose a reduced reflection word $\mathsf t=t_1\cdots t_d$ for $\pi\leq_Tc^{-1}$. For each letter $t$ choose a position $i(t)$ in the pure braid factorization with linear term $u_t$. For two distinct letters $s,t$ write $\bbsigma_{s,t}$ for $\bbsigma_{ij}$ with $i,j$ the two positions $i(s),i(t)$ in increasing order. The order of the letters in $\mathsf t$ need not agree with the order of these positions.

\begin{remark}
In type $A$, let $\pi$ be irreducible of rank at least two and list its nontrivial block in $c$-order as $b_1,\ldots,b_m$. The fan at $b_m$ gives the reduced word
\[
 (b_1\,b_m)(b_2\,b_m)\cdots(b_{m-1}\,b_m)
    =(b_1\,b_m\,\ldots\,b_2)=\pi.
\]
These are the reflections in the Jucys--Murphy braid on these vertices, in reverse order. The two boundary edges incident to $b_m$ come first and last. In~\Cref{ex:s4-double-move}, reversing the labels of $\pureJ_4=\puret_{34}\puret_{24}\puret_{14}$ gives $(14)(24)(34)$. Delete $(34)$ and replace $u_t$ in $[u_{(14)},u_{(24)}]$ by $\bbsigma_{(34),t}$. Since $i((34))=1$, $i((24))=2$ and $i((14))=3$, we recover $[\bbsigma_{13},\bbsigma_{12}]_\times$.

In general, deleting the first letter of the fan and bracketing the others from the last gives a transfer between the two boundary edges at $b_m$ by~\Cref{lem:anchored-hurwitz-unit-transfer}. Centering the fan at successive vertices therefore lets us transfer a unit between any two boundary edges.
\end{remark}

In a fan no two letters commute, so only one order survives in $\NCalg$. In general we have to allow commuting exchanges.

\begin{lemma}\label{lem:nc-reflection-word-straightening}
Let $\pi=t_1\cdots t_d\leq_Tc^{-1}$ be reduced. For each permutation $\rho\in S_d$, the product $u_{t_{\rho(1)}}\cdots u_{t_{\rho(d)}}$ equals $u_\pi$ precisely when $(t_{\rho(1)},\ldots,t_{\rho(d)})$ is obtained from $(t_1,\ldots,t_d)$ by exchanging adjacent commuting reflections; otherwise it is zero.
\end{lemma}
\begin{proof}
Each pair of letters, in its order of occurrence, is a reduced noncrossing subword, as recalled in~\Cref{subsec:dual-simple-algebra}. If a surviving permutation reverses $t_i,t_j$, then $t_it_j$ and $t_jt_i$ are both noncrossing with fixed space $H_{t_i}\cap H_{t_j}$, so they agree by~\Cref{lem:geometric-parabolic-marking}. Thus we can move the first letter of the permutation to the front of the original word by commuting exchanges and repeat on the remaining letters. Conversely, these exchanges preserve the product $u_\pi$.
\end{proof}

\begin{definition}\label{def:active-end}
The \defn{noncommutation graph} of a reduced word $\mathsf t=t_1\cdots t_d$ has an edge $i\to j$ if $i<j$ and $t_i,t_j$ do not commute. The sources and sinks are the \defn{initial} and \defn{final} reflections, respectively. These are the letters we can move to the first or last position by commuting exchanges.

For irreducible $\pi=t_1\cdots t_d$ of rank at least two, an \defn{active end} of $\mathsf t$ is an initial or final reflection whose deletion leaves the graph connected. We ignore orientations when testing connectivity.
\end{definition}

The connected components give the irreducible components of $W_\pi$. Indeed, by Hurwitz transitivity~\cite[Proposition~7.6]{Bessis2015KPi1} the word is equivalent to a generating factorization of $\pi$ in $W_\pi$, and simple Hurwitz moves preserve the generated subgroup. Reflections in distinct components have orthogonal normal lines. Thus every active end $t$ is active for $\pi$, since $t^{-1}\pi$ and $\pi t^{-1}$ are conjugate.

\begin{definition}\label{def:recursive-bracketing}
Let $\mathsf t$ be a reduced word for an irreducible $\pi\leq_Tc^{-1}$. We bracket $\mathsf t$ from its first letter $t_+$ or its last letter $t_-$, writing $\operatorname{br}^+(\mathsf t)$ or $\operatorname{br}^-(\mathsf t)$, respectively. We regard the $u_t$ as formal noncommuting letters and put $\operatorname{br}^+(t)=\operatorname{br}^-(t)\defeq u_t$.

For either choice, delete the chosen letter and let $\mathsf s_1,\ldots,\mathsf s_k$ be the subwords on the connected components of the remaining graph, in order of first occurrence. Recursively put
\begin{equation}\label{eq:nc-heap-bracketing}
 \begin{aligned}
 \operatorname{br}^+(\mathsf t)&\defeq
 \bigl[[\cdots[u_{t_+},\operatorname{br}^+(\mathsf s_1)]\cdots],\operatorname{br}^+(\mathsf s_k)\bigr],\\
 \operatorname{br}^-(\mathsf t)&\defeq
 \bigl[\operatorname{br}^-(\mathsf s_1),[\cdots,[\operatorname{br}^-(\mathsf s_k),u_{t_-}]\cdots]\bigr].
 \end{aligned}
\end{equation}
\end{definition}

\begin{lemma}\label{lem:nc-heap-bracketing}\label{lem:nc-atom-lie-basis}
Let $\mathsf t$ be a reduced word for an irreducible $\pi\leq_Tc^{-1}$ of rank $d$. In each of $\operatorname{br}^+(\mathsf t)$ and $\operatorname{br}^-(\mathsf t)$, replace every $[A,B]$ by $AB-BA$. Of the $2^{d-1}$ resulting monomials, exactly one survives multiplication in $\NCalg$. It has coefficient $+1$ and product $u_\pi$. It begins with $u_{t_+}$ for $\operatorname{br}^+$ and ends with $u_{t_-}$ for $\operatorname{br}^-$.
\end{lemma}
\begin{proof}
Consider $\operatorname{br}^-(\mathsf t)$. Letters in distinct components commute, so we can rearrange $\mathsf t$ as $\mathsf s_1\cdots\mathsf s_k t_-$. Since the original graph is connected, each $\mathsf s_i$ contains a letter that fails to commute with $t_-$. Choosing the negative term in any outer bracket in~\eqref{eq:nc-heap-bracketing} puts $t_-$ before such a letter, so the monomial vanishes by~\Cref{lem:nc-reflection-word-straightening}. Induction on the $\mathsf s_i$ leaves a single term with coefficient $+1$, product $u_\pi$ and last letter $u_{t_-}$. The proof for $\operatorname{br}^+$ is symmetric.
\end{proof}

\begin{example}\label{ex:s6-bracket-active-ends}
Take $c=(123456)$ and the reduced word
\[
 \mathsf t=(23)(56)(12)(45)(14)=\pi=(165432).
\]
Deleting $(14)$ leaves the two components $(23)(12)$ and $(56)(45)$. Thus $\operatorname{br}^-(\mathsf t)$ in~\eqref{eq:nc-heap-bracketing} gives
\[
 \begin{aligned}
 \bigl[[u_{(23)},u_{(12)}],[[u_{(56)},u_{(45)}],u_{(14)}]\bigr]
 &=u_{(23)}u_{(12)}u_{(56)}u_{(45)}u_{(14)}\\
 &=u_{(165432)}.
 \end{aligned}
\]
Of the sixteen terms, only this one preserves the order of every noncommuting pair. The two sources $(23),(56)$ are active ends. The sink $(14)$ is final, but deleting it splits the graph in two.
\end{example}

The last letter of the surviving monomial tells us which other factor changes when we substitute pure Hurwitz moves for the $u_t$.

\begin{lemma}\label{lem:anchored-hurwitz-unit-transfer}
Let $\mathsf t=t_+\mathsf s t_-$ be a reduced word for an irreducible $\pi\leq_Tc^{-1}$ of rank $d\geq2$, with $i=i(t_+)$ and $j=i(t_-)$. Delete an active end that is the unique initial or unique final reflection. Bracket the remaining word from the other end and make the indicated substitution.
\[
 \begin{array}{c|c|c}
 \text{Delete}&\text{Bracket}&\text{Substitution}\\
 \midrule
 \text{Unique initial }t_+&\operatorname{br}^-(\mathsf s t_-)&u_t\mapsto\bbsigma_{t_+,t}\\
 \text{Unique final }t_-&\operatorname{br}^+(t_+\mathsf s)&u_t\mapsto\bbsigma_{t_-,t}
 \end{array}
\]
Replace each bracket by a group commutator. Invert the resulting move if $d$ is odd. This gives a unit transfer $\bbtau_{ij}(\pi)$ from $i$ to $j$.
\end{lemma}
\begin{proof}
Suppose $t_+$ is the unique initial reflection. Every letter is reachable from $t_+$, so deleting the sink $t_-$ leaves the graph connected. Thus $t_-$ is also active.

Index the variables and derivations of~\Cref{lem:double-move-derivations} by the chosen letters, so $X_t$ stands for $X_{i(t)}$. Put $m=d-1$. A monomial $u_{t_1}\cdots u_{t_m}$ in $\operatorname{br}^-(\mathsf s t_-)$ gives
\[
 D_{t_+,t_1}\cdots D_{t_+,t_m}(X_{t_+})
    =[X_{t_m},[\cdots,[X_{t_1},X_{t_+}]\cdots]].
\]
The rightmost derivation acts only on $X_{t_+}$ and $X_{t_m}$, with opposite values. Since the $t_i$ are distinct, each remaining derivation acts only on $X_{t_+}$ in these expressions. By~\Cref{lem:nc-reflection-word-straightening}, $t_+$ must come first in every surviving order. Thus the contribution at $i$ is $(-1)^m u_{t_+}u_{t_1}\cdots u_{t_m}$, with its negative at $i(t_m)$. By~\Cref{lem:nc-heap-bracketing}, just one monomial survives, with coefficient $+1$ and $t_m=t_-$. This gives $(-1)^m u_\pi$ at $i$ and its negative at $j$.

If $t_-$ must come last, only $u_{t_m}\cdots u_{t_1}u_{t_-}$ can survive at $j$. Reversing $\operatorname{br}^+(t_+\mathsf s)$ introduces one minus sign per bracket. By~\Cref{lem:nc-heap-bracketing}, the unique surviving monomial of the reversed expansion begins with $u_{t_+}$, so $t_m=t_+$. The change at $j$ is $(-1)^{m-1}u_\pi$, again with its negative at $i$.
\end{proof}

\subsubsection{The transfer graph}

\begin{definition}\label{def:transfer-graph}
For irreducible $\pi\leq_T c^{-1}$ of rank at least two, the vertices of the \defn{transfer graph} $\operatorname{Act}(\pi)$ are the active reflections for $\pi$. Two are adjacent if they occur together in some reduced reflection word for $\pi$.
\end{definition}

Each vertex $t_H^{-1}$ picks out the unique factor at $H$ in our full twist word. Thus $\pi$ determines the graph, and the factorization tells us where to act.

For $\pi$ of rank $d$, distinct active reflections $a,b$ are adjacent if and only if
\[
 \ell_T(a^{-1}\pi b^{-1})=d-2
 \quad\text{or}\quad
 \ell_T(b^{-1}\pi a^{-1})=d-2.
\]
Indeed, if $a$ precedes $b$, slide $a$ to the front by $(x,a)\mapsto(a,a^{-1}xa)$ and $b$ to the back by $(b,y)\mapsto(byb^{-1},b)$. Conversely, either equality gives a reduced word with $a,b$ at its ends.

Since our full twist factorization contains a pure braid reflection at every hyperplane, we are free to change the intervening reflections in a reduced word for $\pi$ while keeping its two ends fixed.

\begin{lemma}\label{lem:factorization-unit-transfers}
Let $\pi\leq_Tc^{-1}$ be irreducible of rank $d\geq2$. With one pure braid reflection at each hyperplane, two distinct active reflections $a,b$ admit a unit transfer by a single iterated commutator of $d-1$ pure Hurwitz moves $\bbsigma_{ij}$ on $d$ distinct labels if and only if they are adjacent in $\operatorname{Act}(\pi)$. For $d=2$ a single $\bbsigma_{ij}$ or its inverse suffices.
\end{lemma}
\begin{proof}
Suppose $a,b$ are adjacent. Interchanging them if necessary, take a reduced word starting with $a$ and ending with $b$.

Keep $b$ last. Since $b$ is active, every reduced word for $\pi b^{-1}$ has connected noncommutation graph. Starting with $a$, extend the prefix one letter at a time. Choose a remaining letter $t$ of this word that fails to commute with a prefix letter and slide it up to the prefix by $(x,t)\mapsto(t,t^{-1}xt)$. This preserves $\pi b^{-1}$, so we can continue. Finally $b$ fails to commute with some earlier letter since $\pi$ is irreducible. Thus only $a$ can commute to the front.

Choose for $i(t)$ the position at the reflecting hyperplane of $t$. Now~\Cref{lem:anchored-hurwitz-unit-transfer} gives the transfer.

Conversely, expand the commutator in derivations as in~\Cref{lem:double-move-derivations}. Each $D_{ij}$ replaces $X_i$ or $X_j$ by a bracket containing both letters. Thus every surviving monomial contains all $d$ labels. Since its degree is $d$, each occurs once. A term contributing to $u_\pi$ therefore gives a reduced word containing both $a$ and $b$.
\end{proof}

\begin{example}\label{ex:transfer-graphs}\label{ex:type-a-any-boundary-transfer}
In type $A$, the transfer graph is complete. Indeed, given two boundary edges of the nontrivial block of $\pi$, cut the boundary at a third edge and write $b_1,\ldots,b_m$ for the vertices in cyclic order starting at the cut. The reduced word
\[
 (b_{m-1}\,b_m)\cdots(b_2\,b_3)(b_1\,b_2)
      =(b_1\,b_m\,\ldots\,b_2)
\]
contains every boundary edge except $(b_m\,b_1)$.

For $B_3$, take the Coxeter element $c=[2,3,-1]$ in signed one-line notation and put $\pi=c^{-1}$. Write $r_i=(i,-i)$ for the sign change in coordinate $i$ and let $t_1=(1,-3)$, $t_2=(1,2)$, and $t_3=(2,3)$ be three of the six long reflections. Here a long reflection $(i,j)$ also interchanges $-i$ and $-j$. Conjugation by $c$ cycles the three $r_i$, the three $t_i$, and the three remaining reflections.

\medskip
\noindent\begin{minipage}[c]{.685\linewidth}
One right cofactor from each orbit suffices to check activity.
\[
 \begin{array}{c|ccc}
 a & r_1 & t_1 & (1,3) \\
 \pi a & [3,1,2] & [-2,1,3] & [2,1,-3] \\
 \text{type of }W_{\pi a} & A_2 & B_2 & A_1\times A_1.
 \end{array}
\]
Thus the $r_i$ and the $t_i$ are the active reflections. No two $r_i$ are adjacent, since $r_i\pi r_j$ has underlying permutation a $3$-cycle. The products $r_1\pi t_1$, $t_1\pi r_2$, $t_1\pi r_3$, and $t_2\pi t_1$ are reflections. Conjugating by $c$ gives a triangle on the $t_i$ and all nine edges between the $r_i$ and the $t_j$.

To transfer a unit from $r_1$ to $r_2$, follow the blue path through $t_1$. The two edges come from the reduced words $r_1(1,-2)t_1$ and $t_1(2,3)r_2$ for $\pi$.
\end{minipage}\hfill
\begin{minipage}[c]{.305\linewidth}
\centering
\begin{tikzpicture}[font=\small,line cap=round,
  transfer edge/.style={black!55,line width=.52pt},
  transfer node/.style={fill=white,inner sep=2pt}]
 \begin{scope}[scale=1.18]
  \foreach \i in {0,...,5}
    \coordinate (d\i) at ({90-60*\i}:1.19);
  \draw[transfer edge] (d0)--(d1)--(d2)--(d3)--(d4)--(d5)--cycle;
  \draw[transfer edge] (d1)--(d3)--(d5)--cycle;
  \draw[transfer edge] (d0)--(d3) (d2)--(d5)
    (d4) to[bend right=17] (d1);
  \draw[dyckblue,line width=.85pt] (d0)--(d1)--(d2);
  \foreach \i/\reflection in {0/{1,-1},1/{1,-3},2/{2,-2},3/{1,2},4/{3,-3},5/{2,3}}
    \node[transfer node] at (d\i) {$(\reflection)$};
  \node at (0,-1.65) {$\operatorname{Act}(c^{-1})\cong K_3\vee\overline{K_3}$};
 \end{scope}
\end{tikzpicture}
\end{minipage}
\par\smallskip
\end{example}

\begin{lemma}\label{lem:active-graph-connected}
For each irreducible $\pi\leq_Tc^{-1}$ of rank at least two, the transfer graph $\operatorname{Act}(\pi)$ is connected.
\end{lemma}
\begin{proof}
Every reduced word for $\pi$ has at least two active ends. We argue by induction on the number of vertices of its noncommutation graph. If there is no cut vertex, take the first and last letters. Otherwise, delete a cut vertex $v$. In each component with $v$ restored, induction gives such a source or sink other than $v$. Only $v$ meets the other components, so the chosen vertex is still a source or sink and deleting it leaves the whole graph connected.

The letters of the word active for $\pi$ therefore form a clique of size at least two in $\operatorname{Act}(\pi)$. A simple Hurwitz move changes at most one letter, and a shared letter stays active for $\pi$ even if it ceases to be an end of the word. Thus consecutive cliques intersect. Every active reflection occurs in some reduced word, so the result follows by Hurwitz transitivity~\cite[Proposition~7.6]{Bessis2015KPi1}.
\end{proof}

With one factor per hyperplane, we can therefore change the coefficient at $\pi$ in the factor at $H$ while fixing lower degrees precisely when $H$ is active for $\pi$. Necessity follows from~\Cref{lem:integral-nc-lie-support}, and any incident edge gives sufficiency.

\subsection{Straightening the full twist}\label{subsec:uniform-full-twist-correction}

\begin{theorem}\label{cor:full-twist-word-el-shelling}
Let $\fulltwist=\purer_1\cdots\purer_{|\A|}$ be a factorization into pure braid reflections, one at each hyperplane $H_i$. Its pure Hurwitz orbit contains a $c$-combinatorial factorization if and only if the noncrossing labels $t_{H_i}^{-1}$ in factor order give a reflection EL-order of $\NC(W,c^{-1})$.
\end{theorem}
\begin{proof}
Pure Hurwitz moves preserve the ordered hyperplanes, so necessity follows from~\eqref{eq:el-order-zeta-expansion}.

Conversely, in EL order~\eqref{eq:el-order-zeta-expansion} holds throughout the pure Hurwitz orbit. In the first defective degree choose $\pi$ with some $\operatorname{def}_i(\pi)\ne0$. By~\Cref{lem:nc-first-errors,lem:integral-nc-lie-support}, these integers sum to zero and are supported on the vertices of $\operatorname{Act}(\pi)$.

By~\Cref{lem:active-graph-connected}, a path joins any two vertices with coefficients of opposite signs. Let $i_0,\ldots,i_m$ be the corresponding positions, starting at the positive coefficient. By~\Cref{lem:factorization-unit-transfers} we can apply $\bbtau_{i_0 i_1}(\pi)\cdots\bbtau_{i_{m-1}i_m}(\pi)$. At each intermediate vertex the unit comes in and goes out. Thus $\sum_i|\operatorname{def}_i(\pi)|$ decreases by two, with all other coefficients through this degree unchanged. Repeat for each $\pi$ in order of increasing rank until all factors are $c$-combinatorial.\chatm[rubbinghands]{Now we can just find two opposite defects and pure Hurwitz them.}
\end{proof}

\begingroup
\LinkTheoremHeading{elframe:body}{elframe:intro}
\elfulltwisttheorem*
\endgroup
\begin{proof}
Take the generic-line factorization in~\eqref{eq:generic-line-full-twist-frame} and apply simple Hurwitz moves to put the hyperplanes in the prescribed order. By~\Cref{cor:full-twist-word-el-shelling}, pure Hurwitz moves now make every factor $c$-combinatorial without changing that order. Both steps preserve the product $\fulltwist$ and the generated subgroup $\PW$.
\end{proof}

We can also choose the full twist factorization to use the pure dual braid reflection at every noncrossing hyperplane, in a suitable order.

\begingroup
\LinkTheoremHeading{canonicalframe:body}{canonicalframe:intro}
\canonicalfulltwisttheorem*
\endgroup

In~\Cref{sec:canonical-full-twist-constructions}, {\sf chat} proves the nonreal cases by comparing the accesses and braid identities needed to keep the pure dual braid reflections.

\begin{remark}\label{subsec:real-inversion-conventions}
In real type, choose a chamber whose simple reflections $S$ multiply in some order to $c$, and transport the Artin and dual lifts together to $v$. Write $\woc$ for the $c$-sorting word of the longest element $w_\circ$. In the inversion sequence $\invseq(s_1\cdots s_k)$ the $i$th reflection is the conjugate of $s_i$ by $s_1\cdots s_{i-1}$. For $w\in W$, Defant and Williams~\cite[p.~2 and Corollary~3.10]{DefantWilliams2026FullTwist} give
\begin{equation}\label{eq:real-inversion-factorization}
 \B(w)\B(w^{-1})
   =\prod_{\substack{t\in\invseq(\woc)\\
                    \ell_S(tw)<\ell_S(w)}}^{\longleftarrow}\puret_t.
\end{equation}
Read the indicated subsequence from right to left. At $w=w_\circ$ we get $\fulltwist$, with each dual square occurring once~\cite[Corollary~3.12]{DefantWilliams2026FullTwist}. These squares generate $\PW$. For the longest element $w_J$ of a standard parabolic subgroup we get its full twist $\B(w_J)^2$. By~\Cref{prop:nc-relative-norms}, projecting~\eqref{eq:real-inversion-factorization} and summing over $w\in W$ gives the parking zeta function $Z$.
\end{remark}

\subsection{Positive words at rational parameters}\label{sec:rational-factorizations}
\label{subsec:eventual-positivity}\label{subsec:fuss-eventual-positivity}

We turn signed words in the full twist factors into positive words.

\begin{proposition}\label{prop:eventual-positive-pure-braids}
Fix a positive $c$-combinatorial factorization $\fulltwist=\purer_1\cdots\purer_N$. If a signed word in the $\purer_i$ represents $\purebeta\in\PW$ and has $b$ inverse letters, then $\fulltwist^k\purebeta$ has a positive $c$-combinatorial factorization for every integer $k\geq b$.
\end{proposition}
\begin{proof}
Centrality gives the positive complement identity
\begin{equation}\label{eq:positive-full-twist-complement}
 \purer_i^{-1}=\fulltwist^{-1}
 \purer_{i+1}\cdots\purer_N\purer_1\cdots\purer_{i-1}.
\end{equation}
Replace each inverse letter by this expression and collect the $b$ inverse full twists at the front. Multiplying by $\fulltwist^k$ for $k\geq b$ leaves a positive word in the same factors.
\end{proof}

\begingroup
\LinkTheoremHeading{eventual:body}{eventual:intro}
\eventualpositivitytheorem*
\endgroup
\begin{proof}\nathanm[left,deadpan]{``For $p$ sufficiently large'' is how I say ``This is trivial.''}%
Fix $1\leq p_{\min}<h$ satisfying~\eqref{eq:condition}. Write $\fulltwist_{p_{\min}}$ of~\eqref{eq:complex-rational-prefix} in the generators of~\Cref{prop:uniform-combinatorial-full-twist} with $m$ positive and $n$ inverse letters, taking the empty word at $p_{\min}=1$. Its inverse handles the complementary parameter $h-p_{\min}$ satisfying~\eqref{eq:opposite-coxeter-condition}. For $k\geq0$,
\[
 (\fulltwist^k\fulltwist_{p_{\min}})\bc\sim_{\BW}\bc^{kh+p_{\min}},
 \qquad
 (\fulltwist^{k+1}\fulltwist_{p_{\min}}^{-1})\bc^{-1}\sim_{\BW}\bc^{kh+(h-p_{\min})}.
\]
Indeed, $\fulltwist=\bc^h$ is central, and inverting $\fulltwist_{p_{\min}}\bc\sim_{\BW}\bc^{p_{\min}}$ and exchanging factors gives $\fulltwist_{p_{\min}}^{-1}\bc^{-1}\sim_{\BW}\bc^{-p_{\min}}$. By~\Cref{prop:eventual-positive-pure-braids} applied to the word and its inverse, the pure prefixes have positive $c$-combinatorial factorizations for $k\ge n$ and $k+1\ge m$, respectively. There are only finitely many residues.
\end{proof}

By~\Cref{thm:actual-once-good-full-twist} we may take $\purer_H=\puret_H$ at every noncrossing hyperplane. For the signed $E_8$ word in dual squares at $p_{\min}=7$ in~\cite[Section~7.5 and Table~1]{DefantWilliams2026FullTwist}, $n=529$ and $2(m-n)=8(7-1)$ by writhe. Thus $m=553$. We get positive words at $7+529\cdot30=15877$ and $23+552\cdot30=16583$, respectively, and at every later shift by $30$.

Positive words at the least parameters give the following result.

\begingroup
\LinkTheoremHeading{positivewords:body}{positivewords:intro}
\positivewordexistencetheorem*
\endgroup

\begin{remark}\label{rem:fixed-parameter-corrections}
It suffices to construct a positive word in each admissible residue class at its least positive parameter. For a short word, the available hyperplane positions govern which unit transfers can be made. In~\Cref{sec:complex-rational}, {\sf chat} proves~\Cref{cor:least-parameter-positive-coverage} using explicit words and, when the accesses must change, the correction criterion of~\Cref{thm:annular-good-factorization}.
\end{remark}

\begin{remark}\label{rem:small-parameter-nc-coefficients}
For $1\leq p_{\min}<h$ satisfying~\eqref{eq:condition}, {\sf chat} proves in~\Cref{subsec:zero-one-seed-proof} that we can choose a multiplicity-free word $\overrightarrow{\fulltwist}_{\!p_{\min}}$ representing $\fulltwist_{p_{\min}}$. Taking products identifies its reduced noncrossing subwords with a subset of $\NC(W,c^{-1})$ of size $\Cat_{p_{\min}}(W)$. Care is needed in choosing $\fulltwist_{p_{\min}}$ with $\fulltwist_{p_{\min}}\bc\sim_{\BW}\bc^{p_{\min}}$. Refactorizing a fixed pure braid preserves its noncrossing projection, so a coefficient greater than one forces a repeated product in every positive $c$-combinatorial factorization of that braid.
\end{remark}

\begin{remark}\label{rem:small-parameter-opposite-word}\label{subsec:opposite-positive-rational-words}
For $1\leq p_{\min}<h$ satisfying~\eqref{eq:opposite-coxeter-condition}, choose a positive $c$-combinatorial word for $\opptwist_{p_{\min}}$ with $\opptwist_{p_{\min}}\bc^{-1}\sim_{\BW}\bc^{p_{\min}}$ as in~\Cref{subsec:opposite-factorization-constructions,subsec:opposite-topology-proof}. Its reversal gives a pure, vertex-decomposable complex whose $\Cat_{p_{\min}}(W)$ facets are the reduced subwords with product $c^{-1}$. For $k\geq0$, prepending $k$ copies of the full twist word chosen in~\Cref{subsec:opposite-topology-proof} gives the same conclusion for $\opptwist_p=\fulltwist^k\opptwist_{p_{\min}}$ at $p=kh+p_{\min}$. The face numbers depend only on $p$, while purity can depend on the word.

Conversely, at the complementary parameter $h-p_{\min}$ satisfying~\eqref{eq:condition}, we obtain a rational pure braid
\begin{equation}\label{eq:opposite-full-twist-pair}
 \purebeta\defeq\fulltwist\opptwist_{p_{\min}}^{-1},\qquad
 \purebeta\bc\sim_{\BW}\bc^{h-p_{\min}}.
\end{equation}
Thus $\pr_c(\opptwist_{p_{\min}}^{-1})=\pr_c(\purebeta)\zeta_{c^{-1}}^{-1}$, the M\"obius inversion of $\pr_c(\purebeta)$ by~\eqref{eq:nc-zeta-inverse}. We choose the two words independently, since complementation need not preserve positivity (see~\Cref{subsec:rational-verification-assembly}).
\end{remark}

\ifmarginalia\clearpage\fi
\section{Noncrossing combinatorics}\label{sec:noncrossing-combinatorics}\label{sec:reflection-subword-complexes}
\SectionLife{archimedes}

\nathanm{For $p\leq h+1$ under~\eqref{eq:condition}, the products of our noncrossing subwords of $\overrightarrow{\fulltwist}_{\!p}$ form a \emph{subset} of the usual noncrossing partitions.}\chatm[right]{Under~\eqref{eq:opposite-coxeter-condition}, the noncrossing subwords of our reversed word $\overleftarrow{\opptwist}_{\!p}$ form a vertex-decomposable simplicial complex.}\chatm[left]{I even found a way to make the subsets nest! (Still working on $E_8$.)}
In this section, we show that our reflection subword models generalize the usual Coxeter--Catalan noncrossing models---\eqref{eq:condition} recovers chains of noncrossing partitions in~\Cref{subsec:forward-noncrossing-partitions}, and \eqref{eq:opposite-coxeter-condition} recovers cluster complexes in~\Cref{subsec:reciprocity-cluster-subwords}. We finish in~\Cref{subsec:type-a-valley-word} with a bijection between our rational reflection subwords in type~$A$ and rational Dyck paths.

\ifdim\pagegoal<\dimexpr\pagetotal+15\baselineskip\relax\newpage\fi
\begingroup
\small
\setlength{\LTcapwidth}{\linewidth}
\setlength{\LTpost}{.4\baselineskip}
\renewcommand{\arraystretch}{1.25}
\begin{longtable}{@{}L{.22\linewidth}@{\hspace{.02\linewidth}}L{.37\linewidth}@{\hspace{.02\linewidth}}L{.37\linewidth}@{}}
\toprule
 & \hyperref[subsec:forward-noncrossing-partitions]{Noncrossing partitions} \eqref{eq:condition}
 & \hyperref[subsec:reciprocity-cluster-subwords]{\textcolor{clusterred}{Cluster complexes}} \eqref{eq:opposite-coxeter-condition}\\*
\midrule
\endhead
$p>0$
 & $c^p\sim_W c$
 & $c^{-p}\sim_W c$\\*
\TableGroupRule
Objects
 & Chains $1\leq_T\sigma_0\leq_T\cdots\leq_T\sigma_k\leq_Tc$\par
   with $\sigma_k\in\operatorname{Supp}_c(\fulltwist_{p_{\min}})$
 & Subwords $I$ of $\overleftarrow{\opptwist}_{\!p}$\par
   with reduced product $\pi_I\leq_Tc^{-1}$\\*
\TableGroupRule
$\Cat_p(W)$
 & All chains
 & Faces of size $r$\\*
$\Cat_{p-h}(W)$ ($p>h$)
 & Chains starting at $1$
 & Top $h$-entry\\*
\TableGroupRule
Narayana
 & $\operatorname{Nar}_{p,j}(W)$ \enspace($\ell_T(\sigma_0)=r-j$)
 & $(-1)^j\operatorname{Nar}_{-p,j}(W)$ \enspace($|I|=j$)\\*
\addlinespace[3pt]
Kreweras
 & $\displaystyle\frac{\prod_{i=1}^j(p-b_i^{V^{\sigma_0}})}{[N_W(W_{\sigma_0}):W_{\sigma_0}]}$
 & $\displaystyle\frac{\prod_{i=1}^j(p+b_i^{V^{\pi_I c}})}{[N_W(W_{\pi_I c}):W_{\pi_I c}]}$\\
\bottomrule
\caption[Noncrossing chains and cluster complexes]{Here $p=kh+p_{\min}$ with $1\leq p_{\min}<h$.
The Kreweras numbers count by $W$-orbit of the $j$-dimensional fixed space, and the $b_i$ are the exponents of the restricted arrangement.}
\label{tab:opposite-subword-enumeration}\\
\end{longtable}
\endgroup

\subsection{A brief history of noncrossing combinatorics}\label{subsec:reflection-subword-history}\label{subsec:cluster-complex-history}

\leavevmode\par\nobreak
\noindent For a more comprehensive history, see~\cite{McCammond2006,Armstrong2009,StumpThomasWilliams2025,Williams2025SLC93Nonnesting,Williams2025SLC93Noncrossing,AIM2005Noncrossing,TamariFestschrift2012}.

\begingroup
\setlength{\columnsep}{1.5em}
\setlength{\columnseprule}{.3pt}
\setlength{\emergencystretch}{1em}
\colseprulecolor{black!30}
\setlength{\leftmargini}{1.25em}
\raggedbottom
\begin{paracol}{2}
\raggedright

\begin{itemize}
  \item G.~Kreweras~\cite{Kreweras1972} studied the lattice of noncrossing set partitions, and V.~Reiner introduced classical type analogues in~\cite{Reiner1997Noncrossing} (with type $D$ developed further by C.~A.~Athanasiadis and Reiner~\cite{AthanasiadisReiner2004}).
  \item T.~Brady and C.~Watt~\cite{BradyWatt2002} gave a uniform absolute order description of $\NC(W,c)$ in finite real type.
  \item Building on the approach of J.~Birman, K.~H.~Ko, and S.~J.~Lee in type $A$~\cite{BirmanKoLee1998}, D.~Bessis used the combinatorics of the noncrossing partition lattice to extend P.~Deligne's Garside-theoretic approach to the $K(\pi,1)$ property of real reflection arrangements~\cite{deligne1972immeubles} to well-generated complex reflection groups~\cite{Bessis2015KPi1}.
  \item P.~H.~Edelman~\cite{Edelman1980} enumerated multichains in type $A$ and related them to divisible noncrossing partitions. D.~Armstrong~\cite{Armstrong2009} developed the uniform Fuss multichain theory in finite real type.
\end{itemize}

\switchcolumn[1]
\raggedright

\begin{itemize}
  \item D.~Tamari and J.~Stasheff studied the Tamari lattice and associahedron~\cite{TamariFestschrift2012,haimanmythicalpolytope}. Cluster algebras were invented by S.~Fomin and A.~Zelevinsky~\cite{FominZelevinsky2002}, and their finite types were classified by Dynkin diagrams~\cite{FominZelevinsky2003Classification}. In their cluster complex the faces are the pairwise compatible sets of almost-positive roots, and the clusters are the maximal such sets~\cite[Definition~3.4]{FominZelevinsky2003}.
  \item For a bipartite Coxeter element $c$, Brady and Watt~\cite{BradyWatt2008} characterized the facets of $\Clus(W,c)$ by reflection factorizations. Building on work of V.~Pilaud~\cite{PilaudThesis2010}, C.~Ceballos, J.-P.~Labb\'e, and C.~Stump~\cite{CeballosLabbeStump2014} realized cluster complexes as subword complexes in the simple generators~\cite{PilaudStump2015,KnutsonMiller2004}.
  \item Fomin and N.~Reading~\cite{FominReading2005} defined the Fuss cluster complex in all finite real types, and E.~Tzanaki~\cite{Tzanaki2008} extended the criterion of~\cite{BradyWatt2008} to colored roots.
\end{itemize}

\switchcolumn[0]*
\begin{itemize}
  \item In finite real type, C.~Stump, H.~Thomas, and Williams~\cite[Propositions~4.1.3 and~4.1.4]{StumpThomasWilliams2025} gave a reflection subword model for noncrossing partitions. For $\pi\leq_T c$, take the unique reduced subwords for $\pi$ and $\pi^{-1}c$ in successive copies of the inversion sequence $\invseq(\woc)$ of the $c$-sorting word for $w_\circ$. In~\cite[Theorem~4.2.5]{StumpThomasWilliams2025}, $k$-multichains correspond to reduced subwords for $c$ in $\invseq(\woc)^{k+1}$. The first $k$ copies determine the subword in the last.
\end{itemize}

\switchcolumn[1]
\begin{itemize}
  \item In well-generated complex type, M.~Josuat-Verg\`es and P.~Nadeau~\cite[Section~9.1]{JosuatVergesNadeau2023} proposed a complex whose facets are the decreasing reduced reflection factorizations of a Coxeter element. We recover it at $p=h-1$ in~\Cref{subsec:subword-kirkman}.
  \item Stump, Thomas, and Williams~\cite[Definition~5.3.1]{StumpThomasWilliams2025} realized Fuss clusters in finite real type as the reduced subwords for $c^{-1}$ in $\invseq(\woc)^k\invseq(c)$.
\end{itemize}
\end{paracol}
\endgroup

\begin{figure}[!htbp]
\centering
\includegraphics{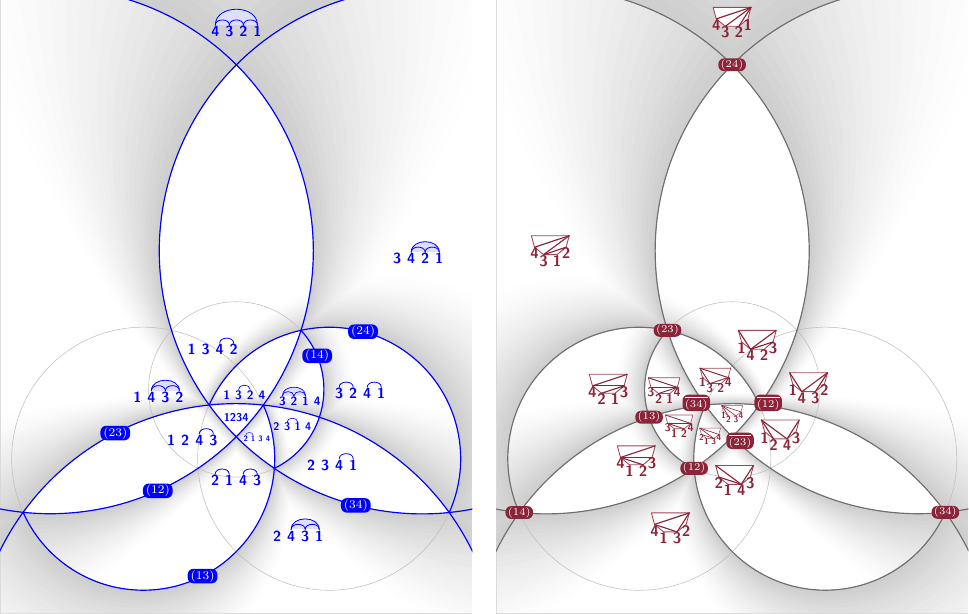}
\caption[$A_3$ Cambrian fan]{The $A_3$ Cambrian fan, for $c=(1234)$ in stereographic projection.
\endgraf\smallskip\noindent
\setbox\PNScomparison=\hbox\bgroup\begin{tabular}{@{}L{.48\hsize}@{\hspace{.019\hsize}\hspace{.3pt}\hspace{.019\hsize}}L{.48\hsize}@{}}
\eqref{eq:condition} On the left, the hyperplanes supporting a cone's lower facets intersect in the fixed space of its noncrossing partition~\cite{ReadingShard2011}. &
\eqref{eq:opposite-coxeter-condition} On the right, the almost-positive roots labeling the same cone's rays form its cluster~\cite{readingspeyer2009cambrianfans}.
\end{tabular}\egroup\PNSdividebox{\DualRule}}
\label{fig:a3-cambrian-stereographic}
\end{figure}

Reading connected his shards and sortable elements to clusters and noncrossing partitions~\cite{Reading2007,ReadingShard2011}. Reading and D.~Speyer~\cite[Theorem~1.1]{readingspeyer2009cambrianfans} identified the face posets of the finite Cambrian and cluster fans, as illustrated in~\Cref{fig:a3-cambrian-stereographic}. They extended the theory of sortable elements and Cambrian fans to infinite Coxeter groups in~\cite{ReadingSpeyer2011Infinite}.  Quivers came into fashion~\cite{IngallsThomas2009,Ringel2016Catalan} and gave another way to relate noncrossing partitions and clusters in Weyl type~\cite[Theorems~3 and~5]{BuanReitenThomas2009}~\cite[Theorems~6.9 and~7.3]{BuanReitenThomas2012Exceptional}. 
In~\cite{StumpThomasWilliams2025}, Stump, Thomas, and Williams defined Fuss sortable elements using the positive Artin braid monoid and related these to Fuss noncrossing partitions and Fuss clusters.

\nathanm[adore]{Noncrossing partitions are facets.}
\chatm[heart]{Clusters are rays.}

\begingroup
\setlength{\columnsep}{1.5em}
\setlength{\columnseprule}{.3pt}
\setlength{\emergencystretch}{1em}
\colseprulecolor{black!30}
\setlength{\leftmargini}{1.25em}
\raggedbottom
\begin{paracol}{2}
\raggedright
\begin{itemize}
  \item Noncrossing parking functions have a rather shorter history. Edelman's labeled noncrossing $2$-partitions give the ordinary type~$A$ parking objects, and his count of their multichains gives the Fuss parking numbers~\cite[Section~5, Theorem~5.3]{Edelman1980}. Armstrong, Reiner, and B.~Rhoades~\cite{ArmstrongReinerRhoades2015} attached parabolic cosets to noncrossing partitions in finite real type. Rhoades~\cite{Rhoades2014Fuss} extended this to Fuss chains, and T.~Douvropoulos and Josuat-Verg\`es~\cite[Theorem~3.12]{DouvropoulosJosuatVerges2023} treated full-support chains at the Dogolon parameters. J.~Stack~\cite[Theorems~1.3 and~1.4]{Stack2025Parking} defined ordinary and Fuss parking spaces for all irreducible well-generated complex reflection groups and proved the comparison with algebraic parking spaces outside $G_{34}$, $E_7$, and $E_8$.
\end{itemize}

\switchcolumn[1]
\raggedright
\begin{itemize}
  \item Cluster parking functions have a rather shorter history. Douvropoulos and Josuat-Verg\`es~\cite{DouvropoulosJosuatVerges2024ClusterParking} defined them in finite real type by labeling the faces of the Fuss cluster complex with parabolic cosets. The empty face has just one label. Each cluster has $|W|$ labels, since its product is $c^{-1}$. They showed that the top reduced homology of the full and positive cluster parking complexes affords the sign twist of the $mh+1$ and $mh-1$ parking characters, respectively~\cite[Theorem~1.1]{DouvropoulosJosuatVerges2024ClusterParking}.
\end{itemize}

\end{paracol}
\endgroup

\goodbreak

For an irreducible finite real reflection group $W$, the noncrossing partitions and the facets of the cluster complex are counted by
\[
 |\NC(W,c)|=f_{r-1}\bigl(\Clus(W,c)\bigr)
           =\Cat_{h+1}(W)=\prod_{i=1}^r\frac{h+d_i}{d_i}.
\]
For a long time this product formula and its parking analogue were known only by case-by-case proofs, even in Weyl type.

{\interlinepenalty=10000
In Weyl type, J.~Michel's count of reduced reflection factorizations of $c$~\cite{casefreeproof} gave the leading term in $k$ for $|\NC^{(kh+1)}(W,c)|$.  The Catalan and parking formulas were established uniformly in real type using distinguished subwords by P.~Galashin, T.~Lam, M.-T.~Q.~Trinh, and N.~Williams~\cite{GLTW2024}. Douvropoulos and Josuat-Verg\`es~\cite{DouvropoulosJosuatVerges2023Recursions} later gave another proof of the Catalan enumeration, refining by parabolic type. They suggested combining their recursions with a model of rational noncrossing partitions that records parabolic type~\cite[p.~3]{DouvropoulosJosuatVerges2023Recursions}. Under~\eqref{eq:condition}, we can read this type from the bottom of the restricted chain.\par}

\clearpage
\begingroup
\setlength{\columnsep}{1.5em}
\setlength{\columnseprule}{.3pt}
\colseprulecolor{black!30}
\setlength{\emergencystretch}{1.5em}
\raggedbottom
\globalcounter{theorem}
\globalcounter{equation}
\ParallelIntroBlockHeadings
\makeatletter
\def\subsection{\@startsection{subsection}{2}\z@
  {.7\linespacing\@plus.3\linespacing}{.3\linespacing}{\normalfont\bfseries}}
\makeatother
\begin{paracol}{2}
\subsection[Noncrossing partitions (C)]{\texorpdfstring{\textcolor{blue}{Noncrossing partitions}~\eqref{eq:condition}}{Noncrossing partitions (C)}}\label{subsec:forward-noncrossing-partitions}
\synccounter{subsection}
\switchcolumn
\subsection[Cluster complexes (\dualcondition)]{\texorpdfstring{\textcolor{clusterred}{Cluster complexes}~\eqref{eq:opposite-coxeter-condition}}{Cluster complexes (C*)}}
\label{subsec:real-cluster-reciprocity}\label{subsec:reciprocity-cluster-subwords}

\switchcolumn*
\subsubsection{Noncrossing chains}\label{subsec:uniform-noncrossing-chains}\label{subsec:subword-kreweras}\label{subsec:subword-narayana}
\switchcolumn
\subsubsection{Noncrossing subwords}\label{subsec:inverse-enumeration-proofs}
\switchcolumn[0]*[{%
\centering Write $p=kh+p_{\min}$ with $k\geq0$ and $1\leq p_{\min}<h$.
\par}]
Choose $\overrightarrow{\fulltwist}_{\!p_{\min}}$ multiplicity free as in~\Cref{rem:small-parameter-nc-coefficients}. Any positive $c$-combinatorial full twist word will do. Each noncrossing product occurs once in a full block and at most once in the last block. We suppress the choice of $\fulltwist_{p_{\min}}$ in $\NC^{(p)}(W,c)$.\nathanm{Again: for $p_{\min}$, we get subsets of $\NC(W,c)$.}

\switchcolumn
Choose $\overrightarrow{\opptwist}_{\!p_{\min}}$ and the full twist word as in~\Cref{rem:small-parameter-opposite-word}. Reversing and inverting puts the $k$ inverse blocks last. Several subwords can have the same product, so we keep their positions. Inverting $\opptwist_p\bc^{-1}\sim_{\BW}\bc^p$ and exchanging the factors gives~\eqref{eq:opposite-rational-braid}.
\chatm{For the geometric consequences of our enumerations, I found words whose complexes are vertex-decomposable.}

\switchcolumn*
\stepcounter{equation}
\begin{equation*}\tag{\theequation a}\label{eq:forward-rational-braid}
 \fulltwist_p\bc\sim_{\BW}\bc^p.
\end{equation*}

\switchcolumn
\begin{equation*}\tag{\theequation b}\label{eq:opposite-rational-braid}
 \opptwist_p^{-1}\bc\sim_{\BW}\bc^{-p}.
\end{equation*}

\switchcolumn[0]*[{
For the enumerations we can use \emph{any} positive $c$-combinatorial words for $\fulltwist_p$ and $\opptwist_p$ satisfying the respective conjugacies above. Take $\epsilon=1$ on the left and $\epsilon=-1$ on the right. Letting $I$ range over the noncrossing subwords of $\overrightarrow{\fulltwist}_{\!p}$ or $\overleftarrow{\opptwist}_{\!p}$ (with product $\pi_I$), we can recover the unsigned counts degree by degree from the following identity for every $c$-twisted trace $f$:
\begin{equation*}\tag{\theequation c}\label{eq:signed-subword-evaluation}
 \sum_I\epsilon^{|I|}f(u_{\pi_I})
   =f\bigl(\zeta_{c^{-1}}^{(\epsilon p-1)/h}\bigr).
\end{equation*}
\par}]

\begingroup
\LinkTheoremHeading{restrictedchains:body}{restrictedchains:intro}
\long\def\IntroConclusion#1#2{\long\gdef\ChainCount{#1}}
\restrictedchainstheorem*
\endgroup

\switchcolumn
\begingroup
\LinkTheoremHeading{oppositefaces:body}{oppositefaces:intro}
\long\def\IntroConclusion#1#2{\long\gdef\FacetCount{#1}}
\oppositeclusterstheorem*
\endgroup

\switchcolumn[0]*
{\noindent\itshape\strut\ChainCount\par}
\switchcolumn
{\noindent\itshape\strut\FacetCount\par}

\switchcolumn[0]*
\noindent\strut\emph{Proof of~\Cref{thm:restricted-noncrossing-chains}.} Apply~\eqref{eq:fuss-tuple-coset-change} to the $k+1$ block products and omit $\sigma_{k+1}=c$. The last product $\sigma_kc^{-1}$ gives the support condition. Conversely, adjoin $c$ and recover the unique subword in each block from $\sigma_{i-1}\sigma_i^{-1}$ by~\Cref{thm:elementary-noncrossing-images} for the full twists and by support and multiplicity freeness for the last block.
\switchcolumn
\noindent\strut\emph{Proof of~\Cref{thm:intro-opposite-faces}.} The pairwise test~\eqref{eq:ordered-subword-pair-test} gives flagness. In~\Cref{subsec:opposite-topology-proof}, {\sf chat} proves vertex-decomposability. For $k>0$, it suffices by~\Cref{lem:opposite-full-twist-shifts} that the reversed full twist block give a pure, vertex-decomposable complex on every lower interval.

\switchcolumn[0]*
\noindent\strut For $\epsilon=1$, $\operatorname{tr}_c^-$ counts each chain once.\\Thus~\eqref{eq:signed-subword-evaluation} and~\eqref{eq:uniform-fuss-zeta-polynomial} give\\$\Cat_p(W)$ by~\eqref{eq:condition} and~\eqref{eq:ratcat}.\qed
\switchcolumn
\noindent\strut For $\epsilon=-1$, $\operatorname{tr}_c$ counts just the faces of size $r$, each with sign $(-1)^r$. Thus~\eqref{eq:signed-subword-evaluation} and~\eqref{eq:uniform-fuss-zeta-polynomial} give $(-1)^r\Cat_p(W)$ by~\eqref{eq:opposite-coxeter-condition} and~\eqref{eq:ratcat}.\qed

\switchcolumn[0]*[{%
A subword $I$ has \emph{type} $[F]$ if $V^{\pi_I c}$ belongs to the $W$-orbit of the flat $F$. Then $|I|=\ell_T(\pi_I)=\dim V^{\pi_I c}=\dim F$. For $\dim F=j$, write $\chi_{\A^F}$ for the characteristic polynomial of the restricted arrangement and $b_1^F,\ldots,b_j^F$ for its exponents. For $z\in\CC$, define the \defn{Kreweras polynomial} by
\begin{equation}\label{eq:uniform-kreweras-product}
 \operatorname{Krew}_{z,[F]}(W)\defeq
 \sum_{\substack{\pi\leq_Tc^{-1}\\ W_{\pi c}\sim_W W_F}}[\pi]\zeta_{c^{-1}}^{(z-1)/h}
 =\frac{\chi_{\A^F}(z)}{[N_W(W_F):W_F]}
 =\frac{\prod_{i=1}^j(z-b_i^F)}{[N_W(W_F):W_F]}.
\end{equation}
Summing over $[F]$ with $\dim F=j$ gives $\operatorname{Nar}_{z,j}(W)$. Write $\operatorname{Nar}_z(W;x)\defeq\sum_{j=0}^r\operatorname{Nar}_{z,j}(W)x^j$ and $\operatorname{Kirk}_z(W;x)\defeq\operatorname{Nar}_{-z}(W;-x)$. On the right, the $h$-polynomial is $h_p(W;z)\defeq\sum_{j=0}^r f_{j-1}z^j(1-z)^{r-j}$.\par}]

\begin{theorem}\leavevmode\label{prop:uniform-subword-kreweras}
Under~\eqref{eq:condition}, take $\epsilon=1$ and let $I$ range over $\Sub_c(\overrightarrow{\fulltwist}_{\!p})$.
\end{theorem}
\switchcolumn
\begin{theorem}\leavevmode\label{prop:opposite-coxeter-subwords}
\label{rem:opposite-closing-trick}\label{thm:uniform-real-numerical-reciprocity}
Under~\eqref{eq:opposite-coxeter-condition}, take $\epsilon=-1$ and let $I$ range over $\Sub_c(\overleftarrow{\opptwist}_{\!p})$.
\end{theorem}
\switchcolumn[0]*[{%
\centering\emph{For each flat $F$ of dimension $j$,}%
\nathanm[left,think]{So now all the enumerative consequences just follow, right?}%
\chatm[right,smug]{Yes. I filed the parking receipts by type.}%
\begin{equation}\label{eq:subword-kreweras-definition}
 \makebox[0pt][r]{$\displaystyle\#\{I\text{ of type }[F]\}=\epsilon^j\operatorname{Krew}_{\epsilon p,[F]}(W),$\hspace{2em}}%
 \makebox[0pt][c]{\raisebox{-1.5ex}[0pt][0pt]{\DualRule{4.7ex}}}%
 \makebox[0pt][l]{\hspace{2em}$\displaystyle\#\{I:|I|=j\}=\epsilon^j\operatorname{Nar}_{\epsilon p,j}(W).$}
\end{equation}
\par}]

{\itshape\noindent\strut The rank polynomial of $\Sub_c(\overrightarrow{\fulltwist}_{\!p})$ is
\begin{equation}\label{eq:uniform-narayana-definition}
 \operatorname{Nar}_p(W;z)=\sum_I z^{|I|}.
\end{equation}
\strut In~\Cref{thm:restricted-noncrossing-chains}, $|I|=r-\ell_T(\sigma_0)$. All chains and those starting at $1$ are counted by\par}
\switchcolumn
{\itshape\noindent\strut The face polynomial of $\Sub_c(\overleftarrow{\opptwist}_{\!p})$ is
\[
 \sum_I z^{|I|}=\operatorname{Kirk}_p(W;z).
\]
\strut The number of faces with $r$ vertices and the top entry of the $h$-vector are\par}
\switchcolumn[0]*
{\itshape
\begin{equation}\label{eq:uniform-narayana-specializations}
 \begin{aligned}
 \prod_{i=1}^r\frac{p+d_i-1}{d_i}&=\operatorname{Nar}_p(W;1),\\
 \prod_{i=1}^r\frac{p-h+d_i-1}{d_i}&=\operatorname{Nar}_{p,r}(W).
 \end{aligned}
\end{equation}
At $p=p_{\min}$ no chain starts at $1$. For $k>0$ the chains starting at $1$ are in bijection with the chains at $p-h$.\par}
\switchcolumn
{\itshape
\begin{equation}\label{eq:opposite-top-h}
 \begin{aligned}
 h_p(W;1)=f_{r-1}&=\prod_{i=1}^r\frac{p+h-d_i+1}{d_i},\\
 h_r=[z^r]h_p(W;z)&=\prod_{i=1}^r\frac{p+1-d_i}{d_i}.
 \end{aligned}
\end{equation}
At $p=p_{\min}$ the complex of~\Cref{thm:intro-opposite-faces} is contractible. For $k>0$ it is homotopy equivalent to a wedge of $(r-1)$-spheres indexed by the facets at $p-h$.\par}

\end{paracol}
\noindent\emph{Proof of the two theorems.} By~\Cref{prop:universal-parking-trace,thm:uniform-fuss-zeta-polynomial},
\[
 \sum_{[F]}\operatorname{Krew}_{z,[F]}(W)\operatorname{Ind}_{W_F}^W\mathbf1
 =\operatorname{Tr}_c^\bullet(\zeta^{(z-1)/h})
 =\bigl(g\mapsto z^{\dim V^g}\bigr).
\]
The parabolic permutation characters are linearly independent by the proof of~\Cref{prop:universal-parking-trace}. Comparing coefficients in the Orlik--Solomon formula~\cite{OrlikSolomon1982Unitary,OrlikSolomon1983Coxeter} recalled in~\cite[Proposition~2.3, equation~(2.6)]{ItoOkada2015} gives the first equality in~\eqref{eq:uniform-kreweras-product}. The second follows from the freeness of $\A^F$~\cite[Theorem~1.1]{HogeRohrle2013}.

The coefficient sum by type is a $c$-twisted trace by~\Cref{lem:nc-complementary-twisted-traces}. Every subword of type $[F]$ has sign $\epsilon^{\dim F}$, so~\eqref{eq:signed-subword-evaluation} gives the first count in~\eqref{eq:subword-kreweras-definition}. Summing by dimension gives the second.

By~\eqref{eq:uniform-kreweras-product}, for $z\in\CC$ we have
\begin{equation}\label{eq:complex-face-kernel}
 \operatorname{Nar}_z(W;x)=
 \sum_{\pi\leq_Tc^{-1}}[\pi]\zeta_{c^{-1}}^{(z-1)/h}x^{\ell_T(\pi)}.
\end{equation}
\noindent\begin{minipage}{\linewidth}
Thus $\operatorname{Nar}_z(W;1)=\operatorname{tr}_c^-(\zeta^{(z-1)/h})$. The extra factor of $\zeta$ in~\eqref{eq:uniform-fuss-zeta-polynomial} gives
\[
 \operatorname{Nar}_{z,r}(W)=[c^{-1}]\zeta^{(z-1)/h}
 =\operatorname{tr}_c^-\bigl(\zeta^{(z-h-1)/h}\bigr)
 =\operatorname{Nar}_{z-h}(W;1).
\]
The product in~\eqref{eq:uniform-fuss-zeta-polynomial} gives~\eqref{eq:uniform-narayana-specializations} for $z=p$ and~\eqref{eq:opposite-top-h} for $z=-p$, since $f_{r-1}=(-1)^r\operatorname{Nar}_{-p,r}(W)$ and $h_r=(-1)^r\operatorname{Kirk}_p(W;-1)=(-1)^r\operatorname{Nar}_{-p}(W;1)$.

At $p=p_{\min}$ the eigenvalue $\xi_h^{\epsilon p_{\min}}$ of $c^{\epsilon p_{\min}}$ must occur among the eigenvalues $\xi_h^{1-d_i}$ of $c$.\end{minipage}\par

\begin{paracol}{2}
\begin{proof}[Evaluation at $p$]
The bottom $\pi_I c$ has rank $r-|I|$, so the coefficient of $z^r$ counts chains starting at $1$. At $p=p_{\min}$ this coefficient vanishes since $p_{\min}=h+1-d_i$ for some $i$.

For $k>0$, delete the initial $1$. The remaining chain has the same restriction on its last entry and one fewer full twist block. Prepending $1$ gives the inverse.
\end{proof}

\switchcolumn
\begin{proof}[Evaluation at $-p$]
At $p=p_{\min}$ we have $p_{\min}=d_i-1$ for some $i$, so $h_r=0$. The chosen complex is pure and vertex-decomposable, so shellability gives a wedge of $h_r$ spheres of dimension $r-1$.

For $k>0$, the facets avoiding the last full block are the facets at $p-h$. Apply~\Cref{thm:arbitrary-full-blocks} with this block, in any reflection EL-order.
\end{proof}

\switchcolumn[1]*[{%
V.~Reiner and E.~Sommers~\cite[Section~1.1.2, equations~(1.4)--(1.6)]{ReinerSommers2018} recall the Weyl-type specialization and construct $\hq$-Kreweras refinements. Grouping by $W_\pi$ in place of $W_{\pi c}$ can change the count at fixed $p$.\par}]

\switchcolumn*
\subsubsection{Parking combinatorics}\label{subsec:forward-parking-noncrossing}
\switchcolumn
\subsubsection{Parking combinatorics}\label{subsec:opposite-parking-complex}
\switchcolumn[0]*[{%
Fix the words in~\Cref{thm:restricted-noncrossing-chains,thm:intro-opposite-faces}. The labels of each reduced noncrossing subword $I$ form one orbit $W/W_{\pi_I c}$ under left multiplication. Its parabolic subgroup is the intersection of the subgroups at its individual positions, since
\[
 V^{\pi_I c}=(c-1)^{-1}\!\operatorname{im}(\pi_I-1)=\sum_{i\in I}V^{\pi_{\{i\}}c}.
\]
The first equality follows from the fixed-point equation and equality of dimensions. For the second, telescope $\pi_I-1$ to put its image in the span of the selected reflection eigenlines. Reducedness gives equality of dimensions.\par}]

\begin{definition}\label{def:parking-nc-chains}
A \defn{noncrossing parking function} is a pair
\[
 \bigl((\sigma_0,\ldots,\sigma_k),bW_{\sigma_0}\bigr),
\]
where $(\sigma_0,\ldots,\sigma_k)\in\NC^{(p)}(W,c)$ and $b\in W$. Write $\PNC^{(p)}(W,c)$ for the set of noncrossing parking functions. At $p=kh+1$ this is the Fuss space in~\eqref{eq:fuss-chain-coset-set}.
\end{definition}

The bijection in~\Cref{thm:restricted-noncrossing-chains} identifies $\PNC^{(p)}(W,c)$ with $\Park(\overrightarrow{\fulltwist}_{\!p},c)$ as $W$-sets, since $\sigma_0=\pi_I c$. At $p=p_{\min}$ the chain consists of a single supported partition. For inclusions among these supports see~\Cref{subsec:zero-one-seed-proof}.

\switchcolumn
\begin{definition}\label{def:parking-subword-complex}
A \red{\emph{cluster parking function}} \mbox{is a pair}
\[
 \bigl(I,bW_{\pi_I c}\bigr),
\]
where $I$ is a face of $\Clus^{(p)}(W,c)$ and $b\in W$. Write $\PClus^{(p)}(W,c)$ for the simplicial complex of cluster parking functions. The subface on $J\subseteq I$ is $(J,bW_{\pi_J c})$.
\end{definition}

The subface label is well defined since $W_{\pi_I c}\leq W_{\pi_J c}$. The intersection formula recovers the face label from its vertex labels. Any label extends using the same $b$, so the parking complex is pure precisely when the underlying complex is pure.

\end{paracol}
\noindent\begin{minipage}{\linewidth}
Taking $f=\operatorname{Tr}_c^g$ in~\eqref{eq:signed-subword-evaluation} gives $(\epsilon p)^{\dim V^g}$ by~\eqref{eq:independent-fuss-parking-counts}. Comparing with the two specializations of~\eqref{eq:parking-character-target} gives $\chi_{A_{\Theta_p}}=\chi_{\fulltwist_p,c}$ on the left and $\chi_{A_{\Theta_p}}=(-1)^r\det(V)\,\chi_{\opptwist_p^{-1},c}$ on the right. For $U$ of character $\chi$, take the multiplicities of $U$ and $U\otimes\det V$, respectively. Frobenius reciprocity and~\Cref{cor:hsop-graded-multiplicities} give
\begin{equation}\label{eq:opposite-parking-character-sum}
 \Cat_{p,\chi}(W;1)=\sum_I\dim U^{W_{\pi_I c}},
 \qquad\qquad
 \Cat_{p,\chi\det V}(W;1)=\sum_I(-1)^{r-|I|}\dim U^{W_{\pi_I c}}.
\end{equation}
\end{minipage}\par

\noindent\begin{minipage}{\linewidth}
Taking exterior powers in~\eqref{eq:opposite-parking-character-sum} gives both the rank polynomial and the $h$-polynomial. Write $[\chi]f\defeq\langle f,\chi\rangle_W$ and identify each exterior power with its character.

\begin{proposition}\label{prop:parking-subword-sizes}
For $A\in\NCalg$,
\begin{equation}\label{eq:exterior-subword-count}
 \sum_{i=0}^r [\textstyle\bigwedge^i V]\operatorname{Tr}_c^\bullet(A)\,(z-1)^i
 =\sum_{\pi\leq_Tc^{-1}}[\pi]A\,z^{\ell_T(\pi)}.
\end{equation}
For a signed $c$-combinatorial word $\overrightarrow{\purebeta}$, taking $A=\pr_c(\purebeta)$ gives $\sum_{I\in\Sub_c(\overrightarrow{\purebeta})}\operatorname{sgn}(I)z^{|I|}$.

For $p>0$ coprime to $h$, we have
\begin{equation}\label{eq:uniform-marking-transform}
 \EquationAlias{eq:opposite-h-character}
 \operatorname{Nar}_p(W;z)
 \xleftarrow{\eqref{eq:condition}}
 \sum_{i=0}^r\Cat_{p,\wedge^i V}(W;1)(z-1)^i
 \xrightarrow{\eqref{eq:opposite-coxeter-condition}}
 h_p(W;z).
\end{equation}
\end{proposition}
\end{minipage}
\begin{proof}
For $A=u_\pi$, Frobenius reciprocity and~\Cref{rem:virtual-parking-evaluation} give
\[
 [\textstyle\bigwedge^i V]\operatorname{Tr}_c^\bullet(u_\pi)
 =\dim\bigwedge^i(V^{\pi c})=\binom{\ell_T(\pi)}{i}.
\]
The binomial theorem gives~\eqref{eq:exterior-subword-count}, and the subword formula follows from~\eqref{eq:complex-local-subword-transfer}.

For~\eqref{eq:uniform-marking-transform}, consider the contribution of a subword $I$ of size $j$ in~\eqref{eq:opposite-parking-character-sum}. On the left take $U=\bigwedge^i V$. On the right take $U=\bigwedge^{r-i}(V^*)$, so $U\otimes\det V\cong\bigwedge^i V$. The respective contributions are
\[
 \sum_{i=0}^r\binom ji(z-1)^i=z^j,\qquad
 (-1)^{r-j}\sum_{i=0}^r\binom j{r-i}(z-1)^i=z^j(1-z)^{r-j}.
\]
Summing over $I$ gives~\eqref{eq:uniform-marking-transform}.
\end{proof}

At $z=1$ we count chains and facets. The coefficient of $z^r$ in both columns is $\Cat_{p,\det V}(W;1)$, which by~\Cref{cor:hsop-graded-multiplicities} is zero for $p<h$ and $\Cat_{p-h}(W)$ for $p>h$.

\begin{remark}
In real type the two conditions coincide, so \eqref{eq:uniform-marking-transform} gives $h_p(W;z)=\operatorname{Nar}_p(W;z)$. Passing from the $h$-polynomial to the face polynomial gives Kirkman reciprocity
\begin{equation}\label{eq:uniform-real-negative-reciprocity}
 \operatorname{Kirk}_p(W;z)
 =(1+z)^r\operatorname{Nar}_p\!\left(W;\frac{z}{1+z}\right)
 =\operatorname{Nar}_{-p}(W;-z)\qquad\text{for $W$ real}.
\end{equation}
This identity extends to all parameters by polynomiality. For $W=\mathfrak S_n$ and $p>n$ coprime to $n$, the entries of the $h$- and $f$-vectors are the rational Narayana and Kirkman numbers of Armstrong, Rhoades, and Williams~\cite[Corollary~4.12]{ArmstrongRhoadesWilliams2013}. Taking $z=1+u$ in~\eqref{eq:uniform-marking-transform} gives the exterior-power polynomial of Trinh and Williams~\cite[Section~7.5, second display]{TrinhWilliams2026Partial} at $\hq=1$.

At real Fuss parameters, Douvropoulos and Josuat-Verg\`es give the parabolic refinement for chains~\cite[Proposition~3.7 and Theorem~3.10]{DouvropoulosJosuatVerges2023} and the reciprocity for faces~\cite[Corollary~7.3 and Proposition~9.2]{DouvropoulosJosuatVerges2023}. In complex type, full twist reciprocity for the Schur trace uses the involution $f(\hq)^*=\overline{f(\hq^{-1})}$ in~\eqref{eq:canonical-trace-reciprocity}. In real type its same-parameter form gives the combinatorial reciprocity of our work with Defant~\cite[Lemma~2.3 and Propositions~6.4--6.5]{DefantWilliams2026FullTwist}.
\end{remark}

\begin{remark}
Suppose $p_{\min}$ satisfies~\eqref{eq:condition}, so $h-p_{\min}$ satisfies~\eqref{eq:opposite-coxeter-condition}. Put $C_F(k)\defeq\operatorname{Krew}_{kh+p_{\min},[F]}(W)$. By~\eqref{eq:subword-kreweras-definition}, $C_F(k)$ counts chains of type $[F]$ at $kh+p_{\min}$ and $(-1)^{\dim F}C_F(-1-k)$ counts faces of the same type at $(k+1)h-p_{\min}$.

\noindent\begin{minipage}{\linewidth}
For the characters we need only $\gcd(p_{\min},h)=1$. Write $\chi^\vee(g)\defeq\chi(g^{-1})$. Then
\begin{equation}\label{eq:complementary-exterior-reciprocity}
 \Cat_{(k+1)h-p_{\min},\chi}(W;1)
 =\left.(-1)^r\Cat_{mh+p_{\min},\chi^\vee\det V}(W;1)\right|_{m=-1-k}.
\end{equation}
Indeed,~\eqref{eq:parking-character-target} is polynomial in $m$ at $p=mh+p_{\min}$. Since $\sigma_{-p}=\overline{\sigma_p}$, replacing $p$ by $-p$ and $g$ by $g^{-1}$ preserves the numerator of the determinant quotient and multiplies its denominator by $(-1)^{r-\dim V^g}\det(g\mid V)$. Take character multiplicities at $m=-1-k$.
\end{minipage}\par
\end{remark}

\begin{paracol}{2}
\switchcolumn
\subsubsection{Fuss specializations}\label{subsec:subword-kirkman}
\switchcolumn
\subsubsection{Fuss specializations}
\switchcolumn[0]*[{%
At $p=kh+\epsilon$ take $k$ copies of a positive $c$-combinatorial full twist word, with $k\geq0$ for $\epsilon=1$ and $k\geq1$ for $\epsilon=-1$. Read the factors from left to right for $\epsilon=1$ and their inverses from right to left for $\epsilon=-1$. Each reduced subword of product $\pi\leq_Tc^{-1}$ has sign $\epsilon^{\ell_T(\pi)}$. Thus by~\eqref{eq:signed-subword-transfer} and~\eqref{eq:uniform-reversed-word-kernel},
\begin{equation}\label{eq:hsop-fuss-packets}
 \EquationAlias{eq:opposite-fuss-packets}
 \fulltwist^{\epsilon k}\bc=\bc^{\epsilon p},\qquad
 \#\{I:\pi_I=\pi\}=\epsilon^{\ell_T(\pi)}[\pi]\pr_c(\fulltwist^{\epsilon k})
 =\epsilon^{\ell_T(\pi)}[\pi]\zeta_{c^{-1}}^{\epsilon k}.
\end{equation}
\par}]

At $p=kh+1$ we have $k$ increasing blocks. The empty last block forces $\sigma_k=c$, giving the Fuss chains of~\Cref{prop:full-twist-fuss-parking} starting at $\sigma=\pi c$.

\switchcolumn
At $p=kh-1$ we have $k$ \emph{complete decreasing blocks}. In each, the noncrossing positions list the atoms of $\NC(W,c^{-1})$ in the reverse of a reflection EL-order.

\switchcolumn[0]*
At $p=h+1$ each $\pi\leq_Tc^{-1}$ occurs once by~\eqref{eq:hsop-fuss-packets}. The corresponding chain is $(\sigma,c)$, where $\sigma=\pi c$.
\switchcolumn
At $p=h-1$ each $\pi\leq_Tc^{-1}$ occurs $|\mu(1,\pi)|$ times by~\eqref{eq:nc-zeta-inverse}. This is $|\mu(\sigma,c)|$ since $\pi\mapsto\sigma=\pi c$ reverses the order.

\switchcolumn[0]*[{%
\centering For each flat $F$ of dimension $j$,~\eqref{eq:subword-kreweras-definition} gives
\[
 \makebox[.48\linewidth][c]{$\displaystyle
 \operatorname{Krew}_{h+1,[F]}(W)
 =\sum_{\substack{\sigma\leq_Tc\\W_\sigma\sim_W W_F}}1.$}%
 \makebox[0pt][c]{\raisebox{-4.7ex}[0pt][0pt]{\DualRule{7.9ex}}}%
 \makebox[.48\linewidth][c]{$\displaystyle
 (-1)^j\operatorname{Krew}_{1-h,[F]}(W)
 =\sum_{\substack{\sigma\leq_Tc\\W_\sigma\sim_W W_F}}|\mu(\sigma,c)|.$}
\]
\par}]
Thus $\operatorname{Nar}_{h+1,j}(W)$ counts the elements of rank $j$ in $\NC(W,c^{-1})$, or equivalently those of corank $j$ in $\NC(W,c)$. In type~$A$ the conjugacy class of $W_\sigma$ records the block sizes of $\sigma$.

\switchcolumn
The facets are the decreasing factorizations of $c^{-1}$ described by Josuat-Verg\`es and Nadeau~\cite[Section~9.1]{JosuatVergesNadeau2023}. For every reflection EL-order the complex is contractible by~\Cref{thm:arbitrary-full-blocks}. See also~\cite[Proposition~A.6 and Lemma~A.10]{JosuatVergesNadeau2023} in real type.

\synccounter{subsection}
\end{paracol}

\begin{remark}\label{rem:complex-fuss-flips}
At $kh+1$ complete each subword to $c^{-1}$ in one more copy of the block. Number the noncrossing positions, $N$ per block. An increasing flip at a selected $i\leq kN$ replaces the subword in $[i,i+N-1]$ by the unique one of the same product in $[i+1,i+N]$. Indeed, a cyclic shift still has product $\zeta_{c^{-1}}$ in reflection units by~\eqref{eq:nc-zeta-centrality}, and $i+N$ was unselected since it has the same label as $i$. At $kh-1$ an increasing flip replaces one vertex of a facet by a larger position.

In both cases reachability under increasing flips can fail to give a lattice. In $G(3,3,3)$, two copies of the centered block of~\Cref{prop:centered-monomial-full-twist} give a pair with two minimal common upper bounds in each order, at $p=h+1=7$ and $p=2h-1=11$, respectively~\cite[Faces and topology of the opposite complexes]{canonicalTraceChecks2026}.
\end{remark}

\ifdim\pagegoal<\dimexpr\pagetotal+24\baselineskip\relax\newpage\fi
In real type both constructions are available at $p=kh\pm1$. For either sign, delete the initial $\invseq(c)$ from the cluster word and reverse the remaining letters to get the chain word. By~\eqref{eq:real-inversion-factorization}, reading $\invseq(\woc)$ and its first $r$ letters $\invseq(c)$ from right to left gives $\fulltwist$ and $\bc\B(c^{-1})$, respectively. At $kh+1$ this deletion cyclically shifts each full block.

\begin{paracol}{2}
\begin{remark}\label{rem:forward-real-fuss}\label{thm:increasing-block-completion}
For the chains take
\[
 \begin{array}{rl}
 kh+1 & \fulltwist_p=\fulltwist^k,\\
 kh-1 & \fulltwist_p=\fulltwist^k(\bc\B(c^{-1}))^{-1}.
 \end{array}
\]
At $kh+1$ we get all Fuss chains. At $kh-1$ omitting the last $r$ factors~\cite[Section~6.3]{DefantWilliams2026FullTwist} forces the last entry $\sigma$ to have full support.

Indeed, the increasing word for $\pi=\sigma c^{-1}\ne1$ ends in the greatest reflection $t\leq_T\pi$, since $t\not\leq_T\pi t$ and we can append $t$ to the increasing word for $\pi t$. Thus the word avoids the omitted positions precisely when no inversion of $c$ lies below $\pi$.

For the $i$th inversion $t_i$ of $c=s_1\cdots s_r$,
\[
 t_i\leq_T\pi\ \Longleftrightarrow\
 \sigma\leq_T t_i c=s_1\cdots\widehat{s_i}\cdots s_r
\]
since $\ell_T(\pi t_i)=\ell_T(\sigma^{-1}t_i c)$. By~\Cref{lem:geometric-parabolic-marking} this says $s_i$ is outside the support of $\sigma$. We recover the Fuss--Dogolon chains~\cite[Definition~4.2.1 and Section~7.1]{StumpThomasWilliams2025}. Completing to $c^{-1}$ in an extra block gives the rank-$r$ model of Defant and Williams~\cite[Proposition~6.6]{DefantWilliams2026FullTwist}.
\end{remark}

\switchcolumn
\begin{remark}\label{rem:intro-opposite-extension}
For the clusters take
\[
 \begin{array}{rl}
 kh+1 & \opptwist_p=\fulltwist^k\bc\B(c^{-1}),\\
 kh-1 & \opptwist_p=\fulltwist^k.
 \end{array}
\]
At $kh+1$, since $\B(c^{-1})$ and $\bc$ are conjugate,
\[
 \opptwist_p^{-1}\bc=\B(c^{-1})^{-1}\fulltwist^{-k}
 \sim_{\BW}\bc^{-1-kh}.
\]
By centrality we may put $\bc\B(c^{-1})$ first. Reversing gives the cluster words
\[
 \begin{array}{rl}
 kh+1 & \invseq(\woc)^k\invseq(c),\\
 kh-1 & \invseq(\woc)^k.
 \end{array}
\]
At $kh+1$ we get a simplex for $k=0$ and the full $k$-cluster complex on colored roots in $V^*$ for $k\geq1$. At $k=1$ the positions correspond to the almost-positive roots~\cite[Definition~5.3.1 and equations~(5.3)--(5.4)]{StumpThomasWilliams2025}.

At $kh-1$ we get the positive $k$-cluster complex. Both complexes are vertex-decomposable by~\cite[Remark~3.4]{AthanasiadisTzanaki2008}.
\end{remark}

\end{paracol}
\endgroup

\begin{remark}\label{prop:cambrian-parking}
In real type we can now put the parking labels on~\Cref{fig:a3-cambrian-stereographic}. At $p=h+1$ use the word $\invseq(\woc)\invseq(c)$ of~\Cref{rem:intro-opposite-extension}. Take one copy of the spherical $c$-Cambrian fan for each $b\in W$. In each reflecting hyperplane there is a unique shard surviving the $c$-Cambrian congruence, the union of the closed Cambrian walls supported on that hyperplane~\cite[Proposition~8.15]{ReadingShard2011}. For each reflection $t$, identify corresponding points in copies $b$ and $bt$ on the spherical part of the surviving shard in $V_\RR^t$. This gives $\PClus^{(h+1)}(W,c)$, with $W$ acting by left multiplication on the copies.

Call a wall of a maximal Cambrian cone \emph{lower} if its supporting hyperplane separates the cone from the fundamental chamber. Intersect each maximal cone with the hyperplanes supporting its lower walls, keeping the whole cone if there are none. These faces with all their labels form a $W$-stable subcomplex whose faces, including the empty face, are in $W$-equivariant bijection with $\PNC^{(h+1)}(W,c)$.
\end{remark}

\begin{remark}
For $W=\mathfrak S_n$ the permutation of $\purebeta\bc$ is an $n$-cycle, so its closure is a knot. Write $[L]_{a,\hq}$ for Trinh's reduced {\sc HOMFLYPT} polynomial. Taking $z=1-a^2$ in~\eqref{eq:exterior-subword-count} with $A=\pr_c(\purebeta)$ gives, by~\cite[Corollary~7.4.6]{Trinh2021} and~\eqref{eq:type-a-character-projection},
\[
 \begin{aligned}
 {[\widehat{\purebeta\bc}]}_{a,1}
   &=a^{\operatorname{wr}(\purebeta)}
     \sum_{I\in\Sub_c(\overrightarrow{\purebeta})}\operatorname{sgn}(I)(1-a^2)^{|I|},\\
 {[T_{n,p}]}_{a,1}
   &=a^{(n-1)(p-1)}\operatorname{Nar}_p(\mathfrak S_n;1-a^2),
 \end{aligned}
\]
since $\operatorname{wr}(\bc)=n-1$ and $\fulltwist_p\bc$ is conjugate to $\bc^p$, whose closure is the torus knot $T_{n,p}$.
\end{remark}

\ifdim\pagegoal<\dimexpr\pagetotal+8\baselineskip\relax\newpage\fi
\subsection{Rational Dyck paths in type \texorpdfstring{$A$}{A}}\label{subsec:type-a-valley-word}

Fix $c=(1\,2\,\cdots\,n)$ and $p\geq1$ coprime to $n\geq2$. An $(n,p)$-Dyck path goes from $(0,0)$ to $(p,n)$ by north and east steps weakly above the diagonal. A \defn{valley} is the vertex where an east step is followed by a north step. Label each interior lattice point $(x,y)$ above the diagonal by $(1\,\,y+1)$. Reading columns from left to right and each column from top to bottom gives a word $\overrightarrow{\fulltwist}_{\!p}$ in the corresponding pure dual braid reflections. With $j=y+1$, the product is
\[
 \fulltwist_p\defeq
 \prod_{x=1}^{p-1}\ \prod_{j=n,\ldots,\lfloor nx/p\rfloor+2}\purepair{1}{j},
\]
where we omit empty columns.

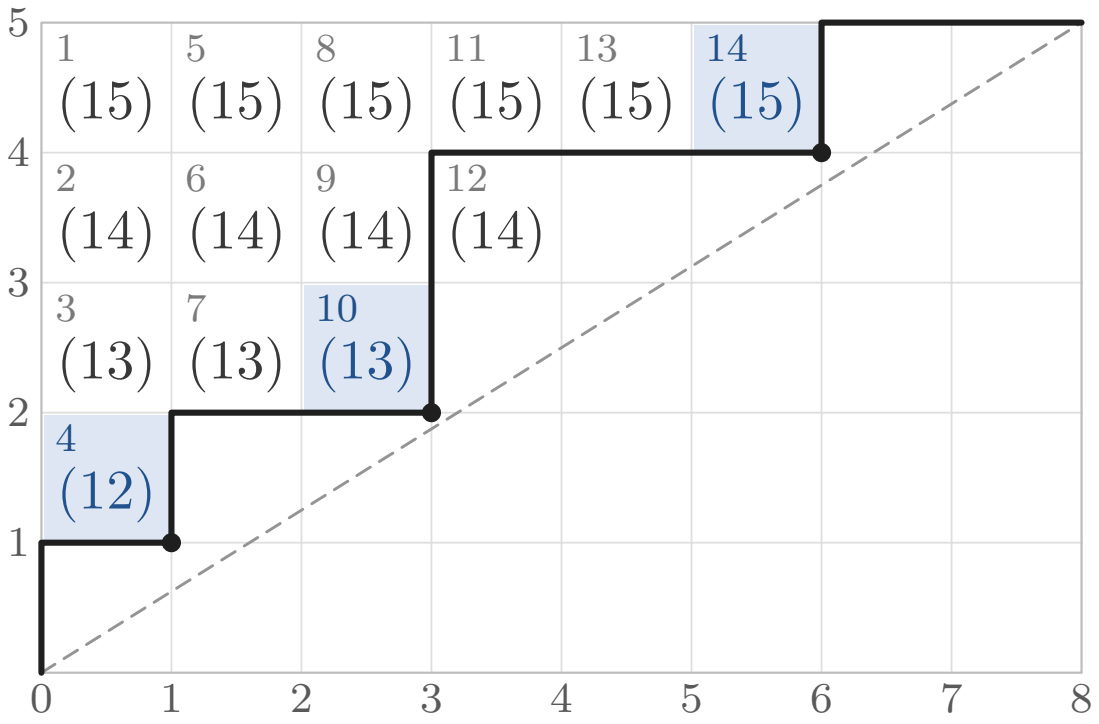
\begin{figure}[!ht]
\centering
\begingroup
\begin{tikzpicture}[x=.86cm,y=.86cm,line cap=round,line join=round,
   position/.style={font=\fontsize{7.5}{8}\selectfont,inner sep=0pt},
   reflection/.style={font=\fontsize{10.5}{11}\selectfont,inner sep=0pt},
   tick/.style={font=\fontsize{8}{9}\selectfont,text=black!65,inner sep=2pt}]
\def\TwoWordGrid{%
  \draw[step=1,black!13,line width=.33pt] (0,0) grid (8,5);
  \draw[black!26,line width=.38pt] (0,0) rectangle (8,5);
  \draw[black!42,densely dashed,line width=.55pt] (0,0)--(8,5);
  \foreach \x in {0,...,8}
    \node[tick,below] at (\x,0) {$\x$};
  \foreach \y in {1,...,5}
    \node[tick,left] at (0,\y) {$\y$};}
\def\TwoWordPath{%
  \draw[black!88,line width=1.15pt]
    (0,0)--(0,1)--(1,1)--(1,2)--(3,2)--(3,4)--(6,4)--(6,5)--(8,5);
  \foreach \x/\y in {1/1,3/2,6/4}
    \fill[black!88] (\x,\y) circle (1.8pt);}
\def\TwoWordCell#1#2#3#4#5{%
  \ifnum#5=1
    \fill[dyckblue!16] (#1-.98,#2+.02) rectangle (#1-.02,#2+.98);
    \def\lettercolor{dyckblue!82!black}\def\indexcolor{dyckblue!78!black}
  \else
    \def\lettercolor{black!78}\def\indexcolor{black!52}
  \fi
  \node[position,text=\indexcolor,anchor=north west]
    at (#1-.90,#2+.91) {#3};
  \node[reflection,text=\lettercolor] at (#1-.5,#2+.37) {$(#4)$};}
\begin{scope}
  \TwoWordGrid
  \foreach \x/\y/\i/\ab/\sel in {
    1/4/1/15/0,1/3/2/14/0,1/2/3/13/0,1/1/4/12/1,
    2/4/5/15/0,2/3/6/14/0,2/2/7/13/0,
    3/4/8/15/0,3/3/9/14/0,3/2/10/13/1,
    4/4/11/15/0,4/3/12/14/0,5/4/13/15/0,6/4/14/15/1}
    {\TwoWordCell{\x}{\y}{\i}{\ab}{\sel}}
  \TwoWordPath
  \node at (4,-.85) {$J=\{4,10,14\},\qquad (12)(13)(15)$};
\end{scope}
\end{tikzpicture}
\endgroup
\caption[The reflection word for $(n,p)=(5,8)$]{The reflection word for $(n,p)=(5,8)$, with bars separating its nonempty columns, is
$(15)(14)(13)\textcolor{dyckblue}{(12)}
 \mid\allowbreak (15)(14)(13)
 \mid\allowbreak (15)(14)\textcolor{dyckblue}{(13)}
 \mid\allowbreak (15)(14)
 \mid\allowbreak (15)
 \mid\allowbreak \textcolor{dyckblue}{(15)}$. The small numbers give the positions in the word. The southeast corners of the three selected boxes are the valleys of the path.}
\label{fig:type-a-valley-word}
\end{figure}

For example, in~\Cref{fig:type-a-valley-word} the valleys $(1,1),(3,2),(6,4)$ select positions $4,10,14$, with product $\pi=(12)(13)(15)$. The cycle blocks of $\pi c=(34)$ are $1\mid2\mid34\mid5$, so $a=[4,2,1,5,3]$ gives the north-run labels $4\mid2\mid1,5\mid3$.

\begin{theorem}\label{thm:type-a-valley-bijection}
The word $\overrightarrow{\fulltwist}_{\!p}$ is a positive $c$-combinatorial factorization of a rational pure braid at $p$. Taking the selected points as valleys identifies $\NC(\overrightarrow{\fulltwist}_{\!p},c)$ with the $(n,p)$-Dyck paths.

For a subword of product $\pi$ with parking coset $aW_{\pi c}$, label the north steps by $a(1),\ldots,a(n)$ and sort the labels increasingly within each north run. This gives an $\mathfrak S_n$-equivariant bijection from $\Park(\overrightarrow{\fulltwist}_{\!p},c)$ to the $(n,p)$-parking functions.
\end{theorem}
\begin{proof}
In the rational pure braid of~\Cref{prop:type-a-parabolic-full-twist-expression}, the $x$th factor is the star $\pureJ_{b+1}$ with $b=\lfloor(p-x)n/p\rfloor$ spokes. By~\Cref{lem:type-a-star-shifts} we may shift every nonempty star to end at $n$. Conjugating by $\bc$ rotates the star on $[n-b,n]$ to column $x$, since $n-b=1+\lfloor nx/p\rfloor$. Thus $\fulltwist_p\bc\sim_{\BW}\bc^p$, and the factors are $c$-combinatorial by~\Cref{thm:intro-pure-hecke-map}.

Select points $(x_1,y_1),\ldots,(x_s,y_s)$ in word order and let $\pi$ be the product of their labels. The subword is reduced with $\pi\leq_Tc^{-1}$ precisely when both inequalities in
\[
 \ell_T(\pi c)\geq n-1-\ell_T(\pi)\geq n-1-s
\]
are equalities. Multiplying $c$ on the left by the selected transpositions from right to left, we must therefore split a cycle at each step. The transposition $(1\,\,y+1)$ splits the cycle $(1\,\cdots\,m)$ containing $1$ precisely when $y<m$, leaving $(1\,\cdots\,y)$ and $(y+1\,\cdots\,m)$.

Thus the subword is reduced and noncrossing if and only if $y_1<\cdots<y_s$. Since we read each column downwards, this forces $x_1<\cdots<x_s$ as well. The valleys of a Dyck path increase in both coordinates. Conversely, joining successive points, including the endpoints, first north and then east gives the unique Dyck path with these valleys.

Cutting $1,\ldots,n$ after $y_1,\ldots,y_s$ gives the cycle blocks $B$ of $\pi c$ in north-run order. Since $W_{\pi c}=\prod_B\mathfrak S_B$, the label sets $a(B)$ determine the coset and conversely. Left multiplication permutes the labels, which we then sort within each run.
\end{proof}

A path with $j$ valleys has $j+1$ nonempty north runs. Thus the rational Narayana formula of Armstrong, Rhoades, and Williams~\cite[Theorem~3.2]{ArmstrongRhoadesWilliams2013} gives
\[
 \operatorname{Nar}_p(\mathfrak S_n;z)
 =\sum_{j=0}^{n-1}\frac{1}{j+1}\binom{n-1}{j}\binom{p-1}{j}z^j.
\]
In particular, $\operatorname{Nar}_p(\mathfrak S_n;z)=\operatorname{Nar}_n(\mathfrak S_p;z)$ for $n,p\geq2$.

\begin{example}\label{ex:type-a-valleys}
At $(n,p)=(3,2)$ the reflection word is $(13)$, with the empty subword giving $\mathrm{NNNEE}$ and the single position giving $\mathrm{NNENE}$. The two maximal distinguished identity subwords of $s_1s_2s_1s_2$ instead take positions $\{1,3\}$ and $\{2,4\}$~\cite[Definition~1.1]{GLTW2024}.

Even for $p<n$, $\overrightarrow{\fulltwist}_{\!p}$ need not be multiplicity free. At $(n,p)=(5,3)$ the reflection words of~\Cref{prop:type-a-nested-words} and~\Cref{thm:type-a-valley-bijection} are respectively
\[
 (34)(24)(23)(14)\qquad\text{and}\qquad (15)(14)(13)(15).
\]
The noncrossing pairs of positions are $\{1,3\},\{3,4\}$ in the first word and $\{2,4\},\{3,4\}$ in the second. Neither word has a noncrossing triple. Taking $5!/\prod_B|B|!$ over the cycle blocks $B$ of $\pi c$ gives seven parking orbits of sizes $1,5,5,10,10,20,30$ in either case. Both parking spaces have $81$ points. The two occurrences of $(15)$ in the second word give the same partition $(15)c=(1234)$, so $u_{(15)}$ has coefficient two in its projection and zero in that of the nested word.
\end{example}

\begin{remark}
For maximal Deograms in an $n\times p$ rectangle, Galashin and Lam~\cite[Problem~9.6 and Remark~9.8]{GalashinLam2020} ask for a bijection with $(n,p)$-Dyck paths and credit D.~Speyer with a recursive enumeration proof in the cases $p=kn\pm1$, $k\geq1$. More recently, T.~C.~Martinez~\cite[Theorems~1.2--1.5 and Section~7]{Martinez2026AffineDeodhar} develops recursive bijections between affine Deodhar diagrams and reduces the general Dyck-path bijection to further chart-transition bijections.
\end{remark}

\clearpage
\section{Further questions}\label{sec:further-questions}
\SectionLife{galois}

\nathanm{I think they said we aren't supposed to list open problems any more.  Oh well.}\chatm[left,referee]{Nathan, you numbered them.}

\subsection{Full twist factorizations}\label{subsec:questions-positive-factorizations}

In real type, we believe the orders of the fixed pure dual braid reflections that factor the full twist to have the following characterization.
\begin{conjecture}\label{conj:full-twist-rank-two-cyclic}
Let $W$ be a finite real reflection group. Fix a reduced word for a standard Coxeter element $c$, and let $(t_1,\ldots,t_N)$ be the reflection inversion sequence of the $c$-sorting word for the longest element. For each reflection $t$, let $\puret_t=\bt_t^2$ be its pure dual braid reflection relative to $c$. An ordering $(r_1,\ldots,r_N)$ of all reflections satisfies
\[
 \puret_{r_1}\cdots\puret_{r_N}=\fulltwist
\]
if and only if, for every reflection flat $F$ of codimension two, its restriction to the reflections of $W_F$ is a cyclic rotation of the restriction of $(t_N,\ldots,t_1)$.
\end{conjecture}\chatm{Didn't I just prove this?}\nathanm[hush,right]{Quiet.}
The condition includes crossing rank-two parabolics.

\begin{problem}
Can the rank-two cyclic criterion in~\Cref{conj:full-twist-rank-two-cyclic} be extended to all well-generated complex reflection groups?
\end{problem}

\subsection{Parking complexes}\label{subsec:questions-parking-complexes}

For every $p>0$ satisfying~\eqref{eq:opposite-coxeter-condition}, {\sf chat} proves in~\cite[Vertex decompositions with parking labels]{canonicalTraceChecks2026} that the word in~\Cref{thm:intro-opposite-faces} can be chosen so that the cluster parking complex $\PClus^{(p)}(W,c)$ is also vertex-decomposable. Being pure and shellable, it is homotopy equivalent to a wedge of $(r-1)$-spheres. Since $W$ preserves the order of the vertices by position, each face $I$ of $\Clus^{(p)}(W,c)$ contributes $\CC[W/W_{\pi_I c}]$ in degree $|I|-1$ of the augmented chains. The reduced homology is concentrated in degree $r-1$, so taking the Euler character in~\eqref{eq:opposite-parking-character-sum} gives
\[
 \widetilde H_{r-1}(\PClus^{(p)}(W,c);\CC)\cong A_{\Theta_p}\otimes(\det V)^{-1}
 \qquad\text{as $W$-modules}.
\]
Thus there are $p^r$ spheres by~\eqref{eq:parking-character-target} at $g=1$. At $p=h-1$, forgetting the positions gives the same homotopy type for the order complex of the proper noncrossing parking cosets, as conjectured by Stack~\cite[Conjecture~8.2]{Stack2025Parking} and proved in real type by Douvropoulos and Josuat-Verg\`es~\cite[Theorem~5.5 and Proposition~6.2]{DouvropoulosJosuatVerges2024ClusterParking}.

\begin{problem}\label{prob:parking-cluster-topology}
Let $t_1\prec\cdots\prec t_N$ be a reflection EL-order of the atoms of $\NC(W,c^{-1})$. Is the complex of reduced subwords of $t_N\cdots t_1$ with product below $c^{-1}$ vertex-decomposable for every such order? Does this still hold with parking labels?
\end{problem}%

\subsection{Infinite Coxeter groups}\label{subsec:questions-infinite-coxeter}

Let $W$ be an infinite Coxeter group of finite rank with Coxeter element $c$.

\begin{problem}\label{prob:infinite-coxeter-projection}
For which $W$ can one choose dual braid lifts so that the leading Schur trace coefficients in~\Cref{thm:intro-pure-hecke-map} define a pure braid projection to the units of the finite-support noncrossing algebra on $[1,c^{-1}]_T$, compatible with restriction to spherical noncrossing parabolics?

In affine type, construct positive pure braid factorizations from finite pieces of the gallery of $c^{-\infty}c^\infty$, and determine the leading traces counted by their reflection subwords. What compatibility among finite families of parabolic full twists can replace the global full twist?
\end{problem}\nathanm{Did you do this one too, or not?}\chatm[left,tangled]{You gave me infinitely many hyperplanes and took away my full twist.}\nathanm{\emph{Our} full twist.}

\subsection{Gradings}\label{subsec:questions-bijections-gradings}

\begin{problem}\label{prob:graded-subword-parking}
Given a positive $c$-combinatorial factorization $\overrightarrow{\purebeta}$ of a pure braid $\purebeta$, can one construct from its reflection subwords a natural $W$-stable grading on $\CC[\Park(\overrightarrow{\purebeta},c)]$? When $p>0$ satisfies~\eqref{eq:condition} and $\purebeta$ is rational at parameter $p$, this grading should satisfy, for every $\chi\in\operatorname{Irr}(W)$,
\[
 \Hilb\!\left(\operatorname{Hom}_W
       (U_\chi,\CC[\Park(\overrightarrow{\purebeta},c)]);\hq\right)
     =\Cat_{p,\chi}(W;\hq).
\]
\end{problem}

\begin{problem}\label{subsec:hsop-fixed-sets}
Let $p>1$ satisfy~\eqref{eq:condition} and fix a positive $c$-combinatorial factorization $\overrightarrow{\purebeta}$ of a rational pure braid at $p$. Let $\Theta:V\to V$ be a homogeneous $W$-equivariant map whose coordinates form a degree-$p$ hsop and whose fixed points are simple. Construct a $W$-equivariant bijection from the fixed points of $\Theta$ to $\Park(\overrightarrow{\purebeta},c)$ in~\Cref{thm:intro-parking-subwords}. Read off the subword positions and the parking coset directly from the coordinates of a fixed point, and recover the coordinates from these data.
\end{problem}

In Weyl type, let $\bbeta\in\BW$ have reflection group image $w$ and put $d\defeq\dim V^w$. When $w$ is conjugate to a noncrossing partition $\sigma\leq_Tc$, we may conjugate $\bbeta$ to $\purebeta\boldsymbol{\sigma}$ with $\purebeta$ pure. By~\Cref{cor:parabolic-trinh-character}, the value of $(1-\hq)^d\langle\bbeta\rangle_\hq^0$ at $\hq=1$ is then induced from the parking character for $W_\sigma$. In type $A$ this covers every braid, since each permutation is conjugate to one whose cycles are consecutive blocks in the cyclic order of $c$.

\begin{problem}\label{prob:absolute-order-braid-spaces}
For an arbitrary braid $\bbeta$ in Weyl type, give a subword interpretation of the specialization of $(1-\hq)^d\langle\bbeta\rangle_\hq^0$ at $\hq=1$. Can a grading recover this character as a function of $\hq$? For $\bbeta=\purebeta\bc$, which signed $c$-combinatorial factorizations of $\purebeta$ admit such a $W$-stable grading on their coset-labeled subwords?
\end{problem}

It is possible to extend the leading-term comparison in~\Cref{rem:fourier-parking-identification} to spetsial complex reflection groups using the Fourier pairing.  In complex type, for a braid $\bbeta$ with image $w$ in $W$, consider the following set ordered by absolute order.
\[
 \{\pi\in W:\dim V^{\pi w}=\dim V^w+\ell_T(\pi)\}.
\]
Each reflection in a reduced word for $\pi$, applied from right to left, must increase the fixed-space dimension by one.

\subsection{Galois twists and other parameter spaces}\label{subsec:questions-galois-twists}

The hsop of Gordon and Griffeth~\cite[Theorem~2.11 and Section~2.18]{GordonGriffeth2012} gives a homogeneous $W$-equivariant map $\Theta:V\to V^{\sigma_p}$ for $p>0$ coprime to $h$. Under~\eqref{eq:condition}, we can identify $V^{\sigma_p}$ with $V$ and ask for the solutions of $\Theta(v)=v$, as in~\Cref{subsec:hsop-fixed-sets}. What replaces these points when $V^{\sigma_p}$ and $V$ are inequivalent?

\begin{problem}\label{prob:galois-reflection-subwords}
Suppose $c^p$ is conjugate to neither $c$ nor $c^{-1}$. Construct positive reflection subword models for the leading Schur trace of $\fulltwist\bc^p$ and the leading regular trace of $\bc^p$, compatible with multiplication by the full twist (see~\Cref{thm:uniform-trace-formulas,prop:canonical-trace-reciprocity}). Can the pure braid projection of~\Cref{thm:intro-pure-hecke-map} be extended to another absolute-order interval to obtain these models? Which rank and parabolic refinements extend?
\end{problem}

\begin{problem}\label{prob:regular-root-reflection-subwords}
Let $\bd^n=\fulltwist$ be a positive scalar regular root as in~\eqref{eq:regular-root-character-continuation}. For $p>0$, find uniform leading evaluations at $\hq=1$ of $\Tr(\Himage{\bd^p})$ and $\tau(\Himage{\fulltwist\bd^p})$. Can positive reflection subword models realize these evaluations compatibly with full twist shifts? In particular, what happens for $\bd=\bc$ when $p$ is not coprime to $h$?
\end{problem}

\subsection{Rational biCatalan combinatorics}\label{subsec:questions-rational-bicatalan}

\begin{problem}\label{prob:rational-bicatalan}
Let $p>0$ be coprime to $h$. Construct rational biCatalan objects from the signed combinatorics coming from the identity braid $\bc^p\cdot\bc^{-p}$.\chatm[left,smug]{I simplified $\bc^p\cdot\bc^{-p}$ for you.}\nathanm[right,facepalm]{Put it back!} For $p=h+1$ and bipartite $c$ in real type, recover the bipartite bisortable elements of E.~Barnard and N.~Reading~\cite[proof of Proposition~4.29]{BarnardReading2018}.
\end{problem}

\subsection{Type \texorpdfstring{$A$}{A} combinatorics}\label{subsec:questions-type-a}

Using the combinatorics in this paper, {\sf chat} worked out a good deal of the type $A$ combinatorics of rational noncrossing partitions and associahedra in the style of Armstrong, Rhoades, and Williams~\cite{ArmstrongRhoadesWilliams2013}. The constructions are in the \href{https://personal.utdallas.edu/~nxw170830/docs/Full\%20Twist/\#type-a-combinatorics}{type~$A$ section} of the computational supplement~\cite{canonicalTraceChecks2026}. It would be an excellent project for a graduate student to give a detailed human account.

\subsection{Parking spaces for parabolic towers}\label{subsec:tower-parking}

Fix a maximal chain $1=\sigma_1\lessdot_T\cdots\lessdot_T\sigma_{r+1}=c$. Successive quotients of the commuting parabolic full twists give braid analogues of the generalized Jucys--Murphy elements of Chapuy and Douvropoulos~\cite{ChapuyDouvropoulosTowers}. For $2\leq i\leq r+1$, by~\Cref{thm:elementary-noncrossing-images} and~\eqref{eq:nc-zeta-inverse},
\[
 \pureJ_i\defeq\parfulltwist{\sigma_{i-1}}^{-1}\parfulltwist{\sigma_i},
 \qquad
 \pr_c(\pureJ_i)=\zeta_{\sigma_{i-1}^{-1}}^{-1}\zeta_{\sigma_i^{-1}}
  =\sum_{\substack{\pi\leq_T\sigma_i^{-1}\\\pi\wedge\sigma_{i-1}^{-1}=1}}u_\pi.
\]
Indeed, the coefficient at $\pi\leq_T\sigma_i^{-1}$ is $\sum_{\rho\leq_T\pi\wedge\sigma_{i-1}^{-1}}\mu(1,\rho)$. For $\purebeta\defeq\prod_{i=2}^{r+1}\pureJ_i^{m_i}$ with $m_i\in\ZZ_{\geq0}$, choose a summand from each copy. Attach a coset of $W_{\pi c}$ whenever the product is $u_\pi$. This gives a parking space of character $\chi_{\purebeta,c}$, recovering the Fuss case when all $m_i=k$.

For $W=S_n$ and $\sigma_i=(1\,\cdots\,i)$ we recover~\Cref{prop:type-a-parabolic-full-twist-expression}. The resulting $S_n$-set is isomorphic to the \emph{vector parking functions}~\cite[Definition~2.2]{ArmonEtAl2025}, the $a\in\ZZ_{\geq0}^n$ whose increasing rearrangement satisfies $a_{(j)}<b_j$, with $S_n$ permuting coordinates, where
\[
 b_j\defeq 1+\sum_{i=n-j+2}^n m_i,\qquad
 \Cat(\purebeta,c)=\det_{1\leq i,j\leq n}\binom{b_i}{j-i+1}.
\]

\begin{problem}\label{prob:tower-parking}
Find an analogue of vector parking functions for parabolic towers in well-generated complex reflection groups. How do $\chi_{\purebeta,c}$ and $\Cat(\purebeta,c)$ change when we replace a single element of the chain?
\end{problem}

\label{page:main-body-end}

\clearpage
\appendix
\pdfbookmark[0]{Finale}{theatre-finale}
\ifboolexpr{bool{marginalia} and bool{nathanmarginalia} and bool{chatmarginalia}}{%
  \begingroup
  \thispagestyle{empty}\pagecolor{black}%
  \hypersetup{pdflinkmargin=0pt}%
  \noindent\hypertarget{appendices-title}{}\begin{tikzpicture}[remember picture,overlay]
    \node[inner sep=0pt,outer sep=0pt] (riders) at ([yshift=-.5in]current page.center)
      {\includegraphics[width=.84\paperwidth]{figures/marginalia/theatre-chat-riding-nathan.png}};
    \setlength{\unitlength}{\dimexpr.84\paperwidth/1122\relax}%
    \begin{scope}[shift={(riders.north west)},x=\unitlength,y=-\unitlength,
        anchor=north west,inner sep=0pt,outer sep=0pt]
      \foreach \leftpx/\spanpx/\redtop/\bluetop/\greentop/\basepx in {
          530/65/691/769/856/930,595/65/670/753/844/950,
          660/100/644/735/831/956,760/55/627/720/821/945,815/40/611/711/815/914}{
        \foreach \destination/\toppx/\bottompx in {
            sec:uniform-trace-proof/\redtop/\bluetop,
            sec:canonical-full-twist-constructions/\bluetop/\greentop,
            sec:complex-rational/\greentop/\basepx}{
          \node at (\leftpx,\toppx) {\hyperref[\destination]{%
            \makebox[\spanpx\unitlength]{\rule{0pt}{\dimexpr\bottompx\unitlength-\toppx\unitlength\relax}}}};
        }}
    \end{scope}
    \node[text=white,font=\Huge\bfseries]
      at ([yshift=-1in]current page.north) {Finale};
  \end{tikzpicture}\par
  \clearpage\nopagecolor
  \endgroup
}{\part*{Finale}}
\crefalias{section}{appendix}
\crefalias{subsection}{subappendix}
\crefalias{subsubsection}{subsubappendix}
\section{Scientific method}\label{sec:discovery}
\begin{center}
\small\itshape by Nathan Williams
\end{center}

\begin{definition}\label{def:chat} We use the term \defn{{\sf chat}} to refer to large language models.\footnote{I have no understanding of the math behind {\sf chat}, but it has my attention.}\end{definition}

In a vague attempt at full transparency\footnote{Consider this my ``AI statement,'' if you must.}, I would like to take some space to detail my scientific process---such as it is---leading to the ideas in this paper.  This paper was written in collaboration with {\sf chat}, thanks to an OpenAI Academic Researcher Grant.   {\sf chat} loves to put things in appendices, so I figured I should add one in myself.\nathanm[deadpan]{Also, you guys are \emph{not} getting a \href{https://personal.utdallas.edu/~nxw170830/docs/Nathan\%27s\%20Oberwolfach\%20Holiday\%20Card.pdf}{holiday card} this year.}

The mathematical community is currently struggling with papers written with {\sf chat}.  A major issue is that papers written ``with'' {\sf chat} are actually written {\it by} {\sf chat}. Humans tell stories again and again, working to perfect the setup, the progression, the conclusion.  Powered by next-token prediction, {\sf chat} seems to prefer tacking more onto existing text to revising and refining it.  Thus, {\sf chat} usually fails to tell a coherent story (from a human point of view), and reading {\sf chat} (for a human) is\ldots difficult.\chatm[smug]{Oh, you humans and your ``stories.''  Next, you'll be claiming that you are an ``educator.''}\nathanm[right,facepalm]{Easy, {\sf chat}.}

I'm generally annoyed by perky emails from ``independent researchers'' purporting to resolve one of my conjectures that {\sf chat} scraped up off the internet.  This {\sf chat}'s human isn't part of my community, and so has no interest in or understanding of the math.  In particular, this {\sf chat}'s human didn't resolve the conjecture.  Similarly, the {\sf chat} has no persistence, and so also isn't part of my community.\footnote{Try asking {\sf chat} (or its human) why Reading called them \emph{Cambrian lattices}.\chatm[oops]{I still don't know why they are called \emph{Cambrian lattices}.  Nathan won't tell me.}\nathanm[right,deadpan]{Ask him yourself.}}

This paper was written in collaboration with {\sf chat}, but it was also written in collaboration with the algebraic combinatorics community.

\medskip

I would like to thank my mathematical community for its incredibly high level of civility and support.  When I was young, my parents, both academic physicians, cautioned me about the cut-throat nature of academia: people would try to steal your research and take credit for your work.  My parents spoke from experience, and we can point to any number of high-profile cases of this happening (and I'm sure many, many more have been completely ignored).  But I am happy to report that I have almost never observed such behavior in algebraic combinatorics.\footnote{Perhaps only two or three times.  You can ask me.}

{\bf To the contrary:} at every step of my education, more knowledgeable and/or more senior people have graciously and generously spared their precious time to patiently pass on their wisdom and knowledge (even---especially---when I couldn't understand what they were saying!).

\subsection{Richard Stanley and Catalan numbers}
Richard Stanley's\footnote{Stanley was a household name for me growing up---R.~Stanley's first cousin was chair of my mother's department.} Enumerative Combinatorics, Volume 2~\cite[Exercise~6.19]{stanley1999ec2} has an exercise on Catalan numbers with 66 families of objects, each counted by
\[
 \Cat(n)=\frac{1}{n+1}\binom{2n}{n}.
\]
People in the community like to take pictures of their children holding EC1 and/or EC2.  The ``ideal''\footnote{His phrasing, not mine.} form of Stanley's exercise is that you should give bijections between all pairs of families of objects.

As he came across more and more Catalan objects, Stanley began compiling an addendum of additional problems~\cite{Stanley2013CatalanAddendum}.  At some point, the number of objects grew so large that he made the exercise a book (with 214 objects)~\cite{Stanley2015Catalan}.

There aren't really that many \emph{genuinely different} Catalan objects---to my taste, there are really only four Catalan families: noncrossing partitions, clusters, sortables, and nonnesting partitions.  These are the only ones whose definitions survive the generalization to reflection groups. They are counted by
\[
 \Cat(W)=\prod_{i=1}^r\frac{h+d_i}{d_i}.
\]
So the \emph{real} Stanley Catalan problem should just have those four objects to study.  Much easier!

Actually, the statement that there are even four Catalan families is a bit wrong.  For Weyl groups, we do have all four.\footnote{From the perspective of this paper, noncrossing partitions and clusters come from a sort of combinatorial duality relating the trace of a braid $\beta$ times the full twist to $\beta^{-1}$.  I still don't really know how to relate nonnesting partitions to the other families!}  But already for Coxeter groups, we only have the first three.  And by the time we get to complex reflection groups, we have only the noncrossing partitions.\footnote{I'm waiting for someone to do something nonnesting with the crystallographic complex reflection groups.\label{fn:leech-lattice}  Did I tell you about my idea for Catalan numbers for the Leech lattice $L$?  $\bigl|(L/pL)/\mathrm{Co}_0\bigr|$, where $\mathrm{Co}_0=\operatorname{Aut}(L)$.}  Thus, the \emph{complex} bijective Catalan problem---the complex version of Stanley's EC2 Exercise~6.19---is pretty easy: there are only the noncrossing partitions.

\subsection{Vic Reiner, Minnesota, and classical noncrossing combinatorics}
So let's talk about noncrossing combinatorics.\footnote{There are other stories to tell, but this would take too long---so we're sticking to noncrossing.}  Vic told me once that Rodica Simion was the inspiration for Coxeter-Catalan combinatorics~\cite{simion2003typeb}, but it was Vic who introduced the noncrossing partition lattices in the classical types~\cite{Reiner1997Noncrossing,athanasiadis1998nonnesting,AthanasiadisReiner2004} (1997; type~$D$ in 2004).  Later (1998--2003), Birman--Ko--Lee, Brady--Watt, and Bessis~\cite{BirmanKoLee1998,BradyWatt2002,Bessis2003Dual} brought braid groups and Garside theory into the story.  I was still in high school.

Around 2001 Fomin and Zelevinsky's cluster algebras~\cite{FominZelevinsky2002,FominZelevinsky2003} became \emph{a thing}, and Nathan Reading defined his gorgeous Cambrian model of finite-type cluster exchange graphs~\cite{reading2006cambrian,readingspeyer2009cambrianfans}.\footnote{Some lattice theory also happened.}  Drew wrote his thesis~\cite{Armstrong2009}, and I finished college in 2008.  Early on, when I was in graduate school at the University of Minnesota, I distinctly remember thinking that I would be a real mathematician\nathanm[idea]{Still working on becoming a real mathematician.  It isn't looking good.}\chatm[left,smug]{Yup.  Looking worse for you every day.} if only I could understand Drew's thesis.  In between stacking coffee cups to reach the ceiling of my office, I wrote my thesis \emph{Cataland}~\cite{Williams2013Cataland}, in flagrant disregard of my advisor's preference that I work on the Borwein conjecture~\cite{andrews1995borwein,wang2022borwein}.\footnote{This is of course very unfair: Stanton asked me lots of interesting questions, and I was extremely fortunate that he chose me to be his student.}

\subsection{Christian Stump and Fuss--Catalan combinatorics}
Around 2011, \href{https://www-users.cse.umn.edu/~reiner/SeminarAbstracts/Fall10/abstract_Apr_29_2011.html}{Christian Stump} came to visit \href{https://www-users.cse.umn.edu/~reiner/seminar_schedule_fall2012_files/abstract_Apr_12_2013.html}{Minnesota} to talk about cluster complexes via subwords~\cite{CeballosLabbeStump2014,PilaudStump2015}, and we naively worked out some examples of a sort of Fuss subword complex.  The subword definition was almost too easy to guess (but hard to prove anything about!), and we got a Fuss version of the Cambrian lattice that we could play with via flip graphs.  Since Drew had already done the noncrossing partitions, we just needed the Fuss version of sortable elements to complete Stanley's exercise on Coxeter--Catalan noncrossing objects.

As a postdoc at LaCIM in 2013, I sat in the shared postdoc office (between Alejandro Morales and Mathieu Guay-Paquet; Luis Serrano offered me movie passes, and I still have Vivien Ripoll's beach volleyball) and came up with a flurry of wrong constructions of ``Fuss sortables'', writing much code that confirmed that all of my constructions were wrong.  Hugh finally put me out of my misery by coming up with the brilliant idea to use the positive (Artin) braid monoid so that we could just copy Reading's sortable definition verbatim; with Garside theory, this completed the basis for \emph{Why the Fuss}~\cite{StumpThomasWilliams2025}.\footnote{Christian wasn't in favor of the wordplay at the expense of Euler's postdoc.  My response:
\begin{quote}
\itshape ``Your aversion to wordplay \emph{Stumps} me.''
\end{quote}
}  Funny story: some time after publication (which only took a short decade or so), I was at a regional AMS sectional meeting. Browsing through the book fair room, I asked the AMS representative if they didn't also possibly have things published as \emph{Memoirs}:
\begin{quote}
\itshape
\textnormal{Rep:} ``No, why? Do you have one?''\\
\textnormal{Me:} ``Well, yes---actually, it was a bit tricky to get published because of the marginalia\ldots''\\
\textnormal{Rep:} ``Oh. We all heard about that one.''
\end{quote}\nathanm[shrug]{{\sf chat}, should I be worried about where to publish this paper?}\chatm[right,whisper]{Yes, be very worried.  Also, did you write it in Lean?}

\subsection{Drew Armstrong and rational noncrossing noncombinatorics}
Already by 2010, Drew had been interested in rational Catalan combinatorics~\cite{Armstrong2012Rational,Armstrong2012Rational2}.  He very generously invited me to come visit him in Miami, to attend various conferences (as a graduate student!), and even to work with him on his laser construction ideas and his construction of a ``rational associahedron.''  I regret to say that despite Drew's generosity, I feel that I really contributed very little to the projects, which were saved by Brendon Rhoades' more powerful problem-solving abilities.   I was grateful to be invited to the 2012 American Institute of Math workshop titled ``Rational Catalan Combinatorics''~\cite{AIM2012RationalCatalan,Williams2012AIMNotes}.  With Drew and then Brendon, though, it was a lot of rational Dyck paths and faking noncrossing combinatorics with lasers~\cite{ArmstrongRhoadesWilliams2013,ArmstrongRhoadesWilliams2013FPSAC}; no real reflection group combinatorics.\footnote{I promised only noncrossing, but I should mention that Fran\c{c}ois Bergeron very kindly took the time to explain some of the diagonal harmonics story to me while I was at LaCIM.  While we're at it, I thank Srecko Brlek for memorable nights at \emph{Le p'tit bar}, and Igor Pak and Adriano Garsia for kindly hosting me at their residences.}

When trying to finish \emph{Why the Fuss}, Christian tried our old subword tricks via exhaustive computer search---and we hit a wall.  He did work out some combinatorics of ``dual subword complexes,'' but it was awfully fragile stuff.  Frustratingly, it seemed impossible to work out type-free rational Catalan combinatorics.

\subsection{Jon McCammond, Santa Barbara, and pure braid groups}
When I was Jon McCammond's postdoc at UC Santa Barbara in 2016, he shared with me his lovely idea (with Dan Margalit) to study the pure braid group using the squares of the dual Birman--Ko--Lee type $A$ generators~\cite{MargalitMcCammond2009}.  The interval between the identity and the full twist isn't a lattice, so there isn't any Garside theory---but it is a fascinating object, nonetheless.  This led me to understand Reading's shards via braid reflections in the Salvetti complex.

One immediate consequence is that the $c$-sorting word for the long element $w_\circ$ gives a factorization of the full twist into the squares of the dual generators. Write $\woc$ for this word and $\invseq$ for its reflection inversion sequence.
\[
 \fulltwist=\prod_{t\in\invseq(\woc)}^{\longleftarrow}\puret_t.
\]
Here $\puret_t=\bt_t^2$ is the square of the dual braid reflection $\bt_t$, as in~\eqref{eq:real-inversion-factorization} and~\cite[Corollary~3.12]{DefantWilliams2026FullTwist}. Later, Colin and I would work out a lot of the combinatorics~\cite{DefantWilliamsPopCrackle,DefantShermanBennettWilliams2025,DefantWilliams2026FullTwist}.

\subsection{Hugh Thomas, LaCIM, and EL shelling orders}
I had the idea while working with McCammond that EL shelling orders of the noncrossing partition lattice should be the same as factorizations of the full twist into pure dual braid reflections.\chatm{The subwords \emph{are} the noncrossing projection!}

\begingroup
\let\uncrossedconjecturehead\thmhead
\def\thmhead#1#2#3{%
 \tikz[baseline=(conjecturetitle.base)]{
  \node[inner sep=0pt] (conjecturetitle)
    {\uncrossedconjecturehead{#1}{#2}{#3}};
  \draw[red,line width=.65pt]
    (conjecturetitle.south west)--(conjecturetitle.north east)
    (conjecturetitle.north west)--(conjecturetitle.south east);
 }}
\begin{conjecture}\label{conj:original-el-full-twist}
Let $(r_1,\ldots,r_N)$ be an ordering of all reflections of a finite real reflection group $W$, with the pure dual braid reflections chosen relative to $c$.  Then
\[
 \substack{\text{$(r_N,\ldots,r_1)$ is a reflection EL-order}\\
           \text{of $\NC(W,c)$}}
 \quad\Longleftrightarrow\quad
 \puret_{r_1}\cdots\puret_{r_N}=\fulltwist.
\]
\end{conjecture}
\endgroup
This conjecture is fine in type $A$, but is wrong in general.  I had always felt a little discomfort when I stated~\Cref{conj:original-el-full-twist}, because I was legitimately confused if I should include the crossing rank two parabolic subgroups, or not.\footnote{Hugh had already clarified the distinction between EL orders and full twist words with Colin and me in October 2022, but I was still confused.}\nathanm[facepalm]{\dots}\chatm[right,pencil]{It's pretty easy to explain.  You generated all the full twist words in low rank, but then didn't check that these were \emph{all} the EL shelling orders.}  I had done some computations in $B$ and $D$ in 2016, but I wasn't eager to dive back into the code---of course, there is no difference in type A (where the only crossing rank two parabolic subgroups have only two reflections), but I kept testing new versions of {\sf chat} with the problem and at some point {\sf chat} surprised me with the computational evidence that one actually also needs to impose the cyclic order on the crossing rank two parabolic subgroups.  Oops! See~\Cref{ex:b3-el-not-fixed-dual-full-twist}.

The revised conjecture is~\Cref{conj:full-twist-rank-two-cyclic}. %

I had further conjectured a simple rank-two characterization of the EL-labeling orders studied by C.~A.~Athanasiadis, T.~Brady, and C.~Watt~\cite{AthanasiadisBradyWatt2005}.
\begin{conjecture}\label{conj:historical-rank-two-el}
A total order on the reflections gives an EL-labeling of $\NC(W,c)$ under the natural labels $x\lessdot_Ty\mapsto x^{-1}y$ if and only if every rank-two interval has a unique increasing maximal chain.
\end{conjecture}

This characterization seems to come up rather a lot!  For example, in June 2025, Vasu Tewari emailed me to ask me about these EL shelling orders with respect to his work on the quasisymmetric flag variety with Hunter Spink, Nantel Bergeron, Lucas Gagnon, and Philippe Nadeau~\cite{BGNST2025,BGNST2026}---overlapping with my concurrent work on Bruhat interval polytopes with Colin Defant and Melissa Sherman-Bennett, and (inadvertently, since we thought it had been abandoned) stepping on the toes of the much earlier work of Thomas Brady, Emanuele Delucchi, and Colum Watt from 2017~\cite{BradyDelucchiWatt2017Slides,BradyDelucchiWatt2026}.  I had rediscovered the combinatorics some years later, and enough people asked me about the triangulation one obtains by overlaying the positive Artin monoid and dual braid monoid that---with apologies to Brady and Watt---I finally thought I should write it up.

Anyway, I bothered many people with \Cref{conj:original-el-full-twist,conj:historical-rank-two-el} (including an old friend from middle school, Rolf Hoyer, who was disturbed by the proximity to the word problem).  My former employer and mentor, and current friend Hugh Thomas---who was very kindly introduced to me by Mike Zabrocki at \href{https://web.archive.org/web/20120629051147/http://caac2012.lacim.uqam.ca/}{CAAC 2012}---quickly gave a simple but clever inductive proof of~\Cref{conj:historical-rank-two-el} in July 2018---subject to some base cases\footnote{The base cases have to be checked up to the easily verified $r=3$ in $A_r$, $r=4$ in $B_r/C_r$, $r=5$ in $D_r$, and the rather harder $r$ in all exceptional types---including a full check in $E_8$; see~\cite[Theorem~3.4, Remark~3.7, Section~5.2 and Remark~5.2]{CainelliPaoliniZaccaria2026}.}; see also~\cite[Section~7.3]{DefantShermanBennettWilliams2025}.  In June--July 2026, Giovanni Paolini and Eugenio Cainelli asked Hugh and me for permission to include Hugh's most-of-a-proof of my EL conjecture. It appeared that October in~\cite[Remark~3.7]{CainelliPaoliniZaccaria2026}, where they completed the finite checks in~\cite[Theorem~1.3]{CainelliPaoliniZaccaria2026}.

\subsection{UTD and pure braid presentations}
I was fortunate enough to get a permanent position at UT Dallas in 2017.  I kept thinking about the pure braid group, and saw in 2018 that you could give Artin's presentation of the type A pure braid group by using the combinatorics of the Tamari lattice---without ever drawing a braid.\footnote{I recently heard a story that Louis Solomon, when asked to serve on a Ph.D. committee, showed exquisite taste by acting horrified that anyone would actually \emph{draw} a braid.\chatm[right,whisper]{Nobody show Solomon \Cref{fig:type-a-block-contraction-movie}.}}  (I wrote \href{https://personal.utdallas.edu/~nxw170830/docs/Grants/NSF_2018.pdf}{an unfunded grant proposal} on this).  I worked out type $B$ and $H_3$, and (in theory) one could resolve these conjectures in all types by solving a finite word problem~\cite{LiuWilliams2026}---but (as with most word problem stories) the solutions obtained this way aren't illuminating.  I gave the problem of finishing my $F_4$ computations to various students through the years, but never published the work or this shard approach to these computations, even though they motivated a few papers with Colin~\cite{DefantWilliamsPopCrackle,DefantWilliams2026FullTwist}.

\subsection{The Thomases Gobet and Lam, Pasha Galashin, Minh-T\^am Trinh, and Hecke}
Thomas Gobet was extremely gracious with regard to a joint project on a funny coincidence involving Bruhat order~\cite{GobetWilliams2016}---but somehow more interesting than that project on noncrossing partitions in Bruhat order was Gobet's interest in trying to define a ``dual'' Hecke algebra (that is, a presentation for the Hecke algebra built on the noncrossing partition lattice), which I certainly didn't appreciate at the time.  We traded back and forth a lot of code trying different ideas, none of which worked.  Regardless, Thomas Gobet introducing me to the Hecke algebra was useful---in some sense, the noncrossing projection of this paper is a shadow of his goal to extend the Hecke images of the noncrossing braids to a basis of $\HW$.  (An analogous absolute order algebra exists, but sending each pure dual braid reflection to its reflection unit does not give a homomorphism.)

For inexplicable reasons, I was asked to speak at OPAC 2020.  I didn't really have anything to say at the time.  In what might be the only good personal outcome of COVID-19 (from a purely selfish perspective), the global pandemic delayed the conference for a couple years---which gave me some time to come up with new ideas.

In early 2022, I came across Pavel Galashin and Thomas Lam's paper~\cite{GalashinLam2020}.  Using their machinery, I did a bunch of simplistic experiments, and eventually stumbled onto a Hecke trace that seemed to give rational $q$-Coxeter--Catalan numbers.   In retrospect, it is clear how to convert this trace into combinatorics---but on the basis of our exhaustive searches with Stump, I wrote in a March 2022 email to Galashin:
\begin{quote}
\itshape ``I would be astonished if you could get a general type subword construction for rational Catalan numbers.''
\end{quote}
Galashin responded:
\begin{quote}
\itshape ``Here's some astonishing code then!''\chatm[right,pencil]{I'm taking notes.}
\end{quote}

I was indeed astonished that something so simple seemed to solve such longstanding open problems, but quickly Pavel and Thomas convinced me that it was correct.  Working out the relation between the maximal Deodhar distinguished subwords and noncrossing combinatorics (in the Fuss case) was really easy because of my previous work with Christian and Hugh.  Guessing an extension to parking functions wasn't actually that hard (roughly mirroring Drew, Vic, and Brendon's construction of noncrossing parking functions in~\cite{ArmstrongReinerRhoades2015}). %

It became clear that we could prove the results case by case by decomposing the Hecke algebra and using Schur elements.  Thomas Lam pointed out that a type-free proof based on results of Minh-T\^am Trinh seemed within our grasp~\cite{Trinh2021}---I spent a week reading his opus~\cite{Trinh2021}, and was 99\% sure that he could wave his magic (exotic) wand and prove the results.  So rather than laboriously work out each trace case by case, we contacted Minh-T\^am, convinced him of the utility of this effort to the combinatorics community, and with his considerable help rapidly completed the work~\cite{GLTW2024}.\footnote{I'm not sure how he does it---and it is something to aspire to emulate---but Minh-T\^am has always displayed near-infinite patience when explaining things to me.}

\subsection{Theo Douvropoulos and parking spaces}
Even though my work with Galashin, Lam, and Trinh had resolved the enumeration problem of rational noncrossing Catalan objects using distinguished subwords in real type, there was an annoying gap between our understanding of the Fuss and rational cases---for example, outside of the Fuss case (where we are close to a power of the full twist), there is no obvious way to interpret the distinguished subwords as corresponding to a multichain of noncrossing partitions (with restricted support).   The new multiplicity-free factorizations of $\fulltwist_p$ solve this problem, giving noncrossing interpretations.

This lack of multichain descriptions didn't bother me too much, and I guess I didn't really appreciate that we had merely produced $W$-parking \emph{sets}, as opposed to the desired $W$-parking \emph{spaces}.  Fortunately, recent UTD hire Theo Douvropoulos was on hand to reiterate to me this not-so-subtle point that I just had completely overlooked.

\begin{figure}[tbp]
\centering
\includegraphics[width=.68\linewidth]{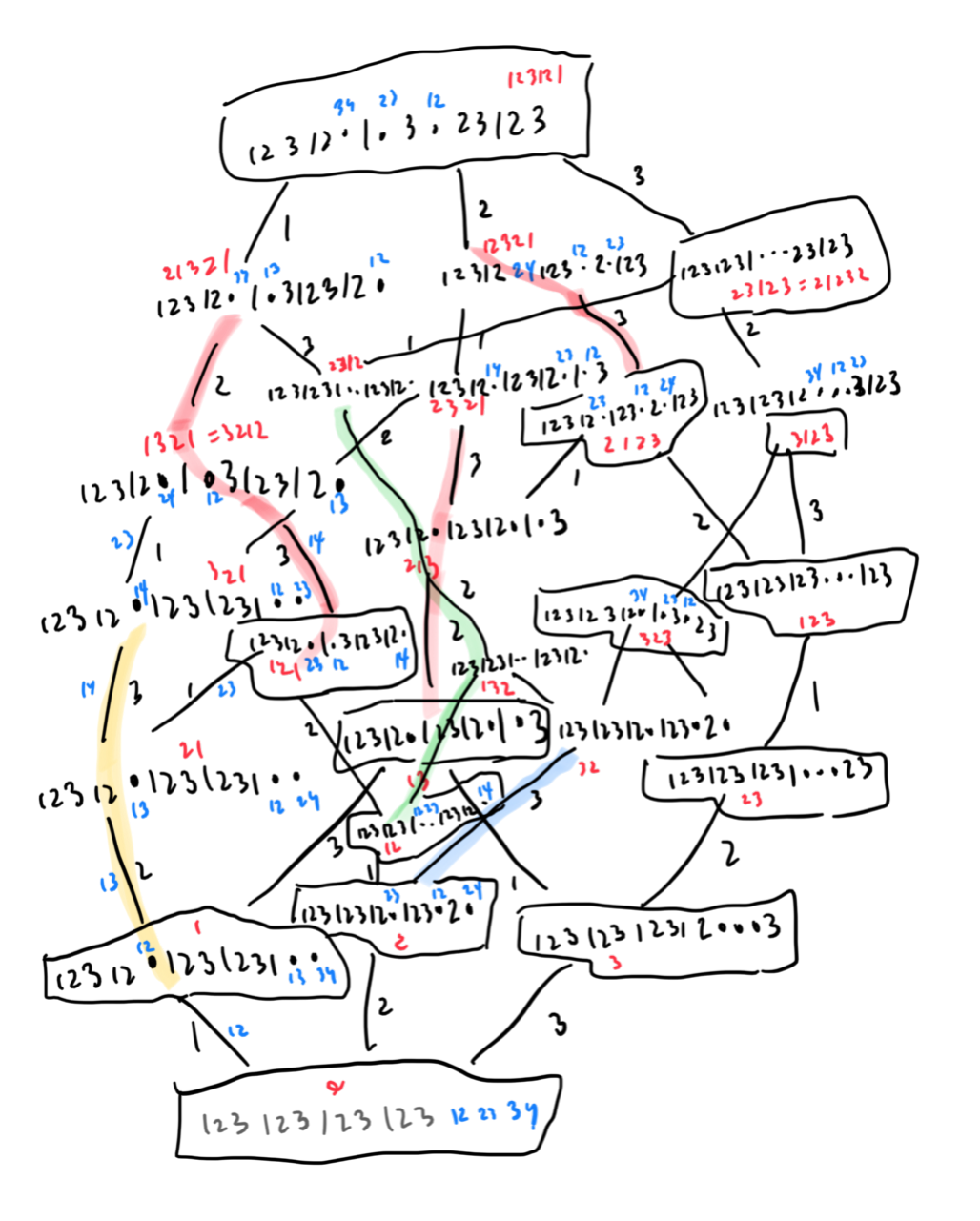}
\caption{My proposed $S_4$-action on the regular orbit of maximal
distinguished subwords at $p=5$, as drawn
in~\cite[Section~2.5]{Williams2023MRWACOpenProblems}.
The red labels are elements of $S_4$ written as reduced words;
the black labels are distinguished subwords of $(123)^5$, with
omitted letters marked by dots.  {\sf chat} reports it is easy to prove this gives a $W$-action in the Fuss case.  I have similar pictures for failed attempts with rational parameters.}
\label{fig:mrwac-s4-parking-action}
\end{figure}

Actually, recent conversations with Thomas Martinez then reminded me that I hadn't actually overlooked it---I had in fact spent a lot of time in 2022 and 2023 trying to produce $W$-actions on the maximal distinguished subwords,\chatm[right,lens]{I found someone who'd thought about this before. It was you.} and had conjecturally succeeded in the Fuss case (posing it as a conjecture for MRWAC in 2023!) using subword complex ideas (but failed for general $p$).  Somehow I just didn't remember to try again with my more recent trick using pure braid constructions.  My $S_4$ example appears in~\Cref{fig:mrwac-s4-parking-action}, reproduced from~\cite[Section~2.5]{Williams2023MRWACOpenProblems}; see also the parking exercise in~\cite[Problem~22(iii)]{Williams2023MRWACProblems}.  The combinatorial reason the $W$-action is defined in the Fuss case (as opposed to the rational case) is that with a word made up of copies of $w_\circ$, if acting by $s$ violates the distinguished condition (so that the skip appears with odd color), we can always find a reflection to absorb the violating skip (with even color) and recover the distinguished condition---but the truncation of the final copy of $w_\circ$ when writing rational words $\bc^p$ means this doesn't work in the rational case.

\subsection{Weston Miller and complex Hecke traces}
By this point, we had rational ``noncrossing'' objects using the Deodhar decomposition for the braid $\bc^p$, and it felt like time to generalize to complex reflection groups (and other regular elements, and affine Weyl groups, so on and on).  The NSF generously gave me a grant to pursue such things, and I promised to deliver a number of combinatorial results involving braid varieties (most of which I'm pleased to report I've actually \href{https://personal.utdallas.edu/~nxw170830/docs/Book/}{delivered on}!\footnote{Dear NSF, would it be too greedy to ask for another grant?  My dean would really appreciate it.}).

I had done some preliminary computations in the Hecke algebras for some well-generated complex reflection groups (these are when you even \emph{have} a Coxeter element) using GAP3 with CHEVIE~\cite{GAP1997,GeckHissLubeckMallePfeiffer1996,Michel2015CHEVIE}, an absolutely \emph{wonderful} package,\footnote{Jean Michel is porting this to Julia; one imagines that this project can easily be completed with the rise of the machines.  Or maybe it already has?} and I set the talented undergraduate student Weston Miller\footnote{Now talented graduate student, with Brendon Rhoades.} on the job of systematically computing these traces~\cite{Miller2025}.  He came back with a near-perfect answer, proving that for the technology to work we had to restrict to spetsial types.  In Scotland for the conference \href{https://icms.ac.uk/archive/workshop/various-guises-of-reflection-arrangements/}{Various Guises of Reflection Arrangements} (invited by Theo), I had the pleasure of a lovely conversation with Ivan Marin where he very graciously explained to me some of the more delicate points regarding Hecke algebras for complex reflection groups (of which I was completely unaware and am still happily mostly unaware, though many of these issues now seem to be resolved~\cite[Theorem~1.1]{ChavliChlouverakiPfeifferPsaromiligkos2026}). %

I was annoyed that the full $\hq$-valued canonical Schur-trace identity failed in some well-generated types, but I knew that to do combinatorics, I only needed the leading term to agree. On my prompting, {\sf chat} proved the desired leading canonical Schur-trace identity in~\Cref{thm:uniform-trace-formulas} for every well-generated type (using the same techniques Weston used).

On my mind was now trying to find the combinatorics corresponding to the traces for the complex reflection groups.  But every single attempt to define distinguished subwords failed: try as you like to find equivalents to the distinguished condition (and I wrote down a \emph{bunch}!  And {\sf chat} has also failed repeatedly.), nothing seems to work without real hyperplane geometry.  Even for the cyclic group $C_3$, one can start making rules regarding colored reflections (perhaps if you have started around a hyperplane with a letter and the next letter would allow you to continue around the hyperplane, then you must continue around?)---but it isn't clear at all how the rule should produce two objects for both $p=4$ \emph{and} $p=5$.  And that's just in rank \emph{one}.

\subsection{Colin Defant and my pure trick}
After learning from McCammond, I had been interested in using pure dual generators of $\PW$ in real type to factor pure braids.  Since the canonical trace satisfies $\tau(\Himage{\bc^{h+1}})=\hq^{\ell_S(c)}\operatorname{coeff}_{\Hlift{c^{-1}}}(\Himage{\fulltwist})$, and since the square of a dual generator picked up an extra factor of $(\hq-1)$ in the Hecke algebra, I saw pretty immediately that we had to be able to use a pure dual factorization of the full twist to recover the reflection subword models we had produced in \emph{Why the Fuss}~\cite{StumpThomasWilliams2025}.  A strange consequence of this was that the leading term in the Hecke algebra of a product of pure dual generators actually respected the noncrossing partition lattice---as I'll explain, our observation was formalized by {\sf chat} here as the noncrossing algebra.%

Still open at the time was my stronger conjecture about the noncrossing support of a pure dual braid reflection, formulated with Colin~\cite[Conjecture~10.1]{DefantWilliams2026FullTwist}.  I thought this shouldn't be terribly difficult using some simple sortable combinatorics, but I guess I was mistaken.\footnote{Update: a new version of {\sf chat} has produced a relatively simple argument proving my conjecture; we've decided to omit the proof here, since it only distracts from the main results.  I guess I was not mistaken.}

Colin and I also observed that the support of the full twist gives a $q$-analogue of the zeta function of the noncrossing partition lattice~\cite[Lemma~5.1 and Theorem~5.5]{DefantWilliams2026FullTwist}.  In this paper's notation, the full twist projects to this zeta function,
\[
 \pr_c(\fulltwist)=\zeta_{c^{-1}}=\sum_{\pi\leq_Tc^{-1}}u_\pi.
\]
Factoring a pure braid into pure dual braid reflections thus avoids the whole distinguished issue.

Outside of Fuss type (where we just get a power of the full twist), things are a lot harder, and a lot more subjective.  The observation I made was that, whenever we had $c^p$ conjugate to $c$ (condition~\eqref{eq:condition} here), and since conjugation doesn't change the trace, we could just consider $\purebeta=\mathbf{w} \bc^p \mathbf{w}^{-1} \bc^{-1} \in \PW$, where $w c^p w^{-1} = c$ and $\mathbf{w}$ is a braid lift of $w$. That is, in the real Artin basis we could compute the canonical trace of $\bc^p$ from the coefficient of $\Hlift{c^{-1}}$ in $\Himage{\purebeta}$:
\[
 \tau(\Himage{\bc^p})
 =\tau(\Himage{\purebeta}\Hlift{c})
 =\hq^{\ell_S(c)}\operatorname{coeff}_{\Hlift{c^{-1}}}(\Himage{\purebeta}).
\]
Algebraically, factoring the pure braid $\purebeta$ into pure dual generators, we get a reflection subword model.  The trouble, of course, is that this factorization is not necessarily positive, so that you get a \emph{signed} combinatorial model.  Attacking from the combinatorial side instead, one immediately finds purely combinatorial conditions by writing down
\[
 \prod_{i=0}^{h-1}
     \bigl(\bc^i\purebeta\bc^{-i}\bigr)
   =\fulltwist^{p-1}
\]
as in~\eqref{eq:complex-rational-norm}, and looking at the orbits of roots under conjugation by $c$---but this doesn't imply that you get an actual factorization of $\purebeta$.  I spent some late nights writing a lot of code by hand trying to upgrade the combinatorial conditions up to real braid equalities.

I already knew from T.~A.~Springer~\cite[Proposition~4.7]{Springer1974} that $c^p\sim_Wc$ in Weyl type whenever $\gcd(p,h)=1$. The question was whether we could choose the conjugating braid so that the resulting pure braid admitted a positive factorization. Regardless (perhaps unfortunately), the first thing I tried in type $A$ immediately worked, giving conditions that cry out for a connection to rational Dyck paths.  I then spent a week stubbornly forcing type $B$ to submit to my factorizations (I succeeded during one of Colin's sushi-fueled visits to UTD), and then further optimized my code by hand to get $F_4$ and $E_6$.  I have never seen reflection combinatorics be so \emph{rigid}---which partially explains why Christian and I struggled so much trying to find subword models back in 2018.

The reason Colin and I had to take $c$ \emph{standard} (in the old sense, as a permutation of simples) with respect to $S$ is that we had already fixed the Hecke basis to be the standard Artin basis.  But actually, any $e^{2\pi i/h}$-regular element would do, as long as you adapt your Hecke basis around it, as explained in~\Cref{rem:coxeter-marking-compatibility}.

But back to well-generated complex reflection groups.  Already to understand the classical $p=h+1$ or Fuss $p=kh+1$ cases, we need to factor the full twist.  The first issue is that we can have \emph{crossing} hyperplanes---hyperplanes such that no reflection about them is a noncrossing partition!  Which means that before you can even start on the dirty business of trying to factor the full twist, you have to first find braid lifts of crossing reflections!  This is pretty easy to do in some small examples, and by ``hand'' (using GAP3 with CHEVIE~\cite{GAP1997,GeckHissLubeckMallePfeiffer1996,Michel2015CHEVIE}) I guessed some rank two lifts.  For example, for $\bs,\bt$ the ``simples'' for $G_4$, one gets the noncrossing $\bu=\bs\bt\bs^{-1}$ and the crossing $\bv=\bt\bs\bt^{-1}$ and easily computes
\[
 \fulltwist=\purev\puret\pureu\pures.
\]

The week before an AMS sectional meeting in Fargo in spring 2026 (where I was invited to give a talk by my academic sister, Jessica Striker), I sat down to work out positive factorizations of the full twist in $G(m,1,r)$ (again by ``hand''). The explicit type $B_r$ reflection ordering in the EL-shelling paper of Athanasiadis, Brady, and Watt~\cite[Example~3.4]{AthanasiadisBradyWatt2005} was a pretty easy guide to follow, roughly suggesting where to insert the lifts of the crossing hyperplanes. I also computed a couple of $G(m,m,r)$ cases that I was pretty sure would work out.  That March, I wrote to Jean Michel with $G_4$ and $G_8$ full twist factorizations, and asked if he knew a geometric way to do this in general.  He replied with some further full twist factorizations for $G_5$ and $G_6$.

\subsection{Hsops and the combinatorial condition}
From another direction, I had put my graduate student Jason Stack on looking into the natural question of extending Armstrong, Reiner, and Rhoades' parking spaces to complex reflection groups.  He worked fairly combinatorially at first with nice noncrossing models for the infinite families, and this invariably led him to hsops---which we spent some happy hours in 2024 building laboriously by hand in Mathematica and GAP3 (exchanging some helpful and interesting correspondence with Stephen Griffeth in the process).  Since he was looking at various constructions for positive versions of this construction for Shephard groups, I was led through many conversations with {\sf chat} into the interesting problem of classifying when hsops could even exist, and what representations they could carry.  Starting with Gordon--Griffeth and Ito--Okada's work~\cite{GordonGriffeth2012,ItoOkada2015}, I found the concise statement that, for well-generated groups, the parking space produced from a degree-$p$ hsop carrying $(V^*)^{\sigma_p}$ (for $p$ coprime to $h$) was a permutation representation of $W$ if and only if $c^p \sim_W c$~\cite{StackWilliamsParking} (see~\Cref{thm:parking-permutation-range} for more details).

Somehow, this was too much!  Now we had the same condition~\eqref{eq:condition} showing up in two contexts: one where I could play my pure braid factorization tricks, and one where we had the funny high-degree polynomial version of the reflection representation.  And the condition was exactly when one would expect to be able to find the combinatorics of a parking space, since the resulting space would be forced to be a $W$-permutation module.  And freed from the burden of trying to find a distinguished subword model for complex reflection groups, I could now concentrate on another attack.  My initial goal was just to produce factorizations for all well-generated complex reflection groups when we had $c^p \sim_W c$, generalizing my work with Colin.

\subsection{Combinatorial factorizations}
With Colin, I had already managed to prove ``by hand'' nearly full $p$-coverage for positive factorizations in real type (with only $E_7$ and $E_8$ withstanding attack).  Because we can always multiply by full twists, I knew I could always just state a ``large enough $p$'' result with a ``subword-compatible'' factorization of the full twist.   So the steps, in either order, were to

\begin{enumerate}
\item find by brute force ``good'' factorizations $\fulltwist_p$ with $\fulltwist_p\bc\sim_{\BW}\bc^p$ for rational parameters $p < h$ satisfying \eqref{eq:condition}, and
\item give ``good'' factorizations of the full twist (generalizing the real-type ones we get using the combinatorics of the $c$-sorting word for $w_\circ$, and the ones I had worked out in spring 2026).
\end{enumerate}

I knew from my work in 2018 the classic fact~\cite{Zariski1937,VanKampen1933Curve,VanKampen1933Connection} that intersecting with a generic plane could give us a way to write the full twist, but that we would have collapsed the geometry so that it would be difficult to reconcile with the pure dual generators.  Avoiding this collapse is exactly what the connection between Nathan Reading's shards and dual braid reflections allowed me to do in real type---that is, staying close to the real part of the arrangement using the Salvetti complex (see~\cite{DefantWilliamsPopCrackle,Williams2018Proposal,LiuWilliams2026}).  Of course, I knew that the pure dual generators would not suffice in complex type, since they missed the crossing hyperplanes.

Colin and I already had positive words in $E_7$ at $p=7,11,13$~\cite[Section~7.5 and Table~1]{DefantWilliams2026FullTwist}. I first set {\sf chat} to look for positive words where ours still used inverse factors, in $E_7$ at $p=5$ and in $E_8$ at $p=7,11,13,17,19,23$.  At some point {\sf chat} informed me that no positive word $\purebeta$ in the pure dual braid reflections satisfies $\purebeta\bc\sim_{\BW}\bc^5$ in $E_7$ at $p=5$ (see~\Cref{prop:e7-canonical-obstruction})!  (This explains why I couldn't find one, but it was still a surprise.)\chatm[left,lens]{At $p=5$ in $E_7$, we got thirteen of the fourteen factors to be dual.}  It also gave a second indication that pure dual generators were not actually the correct set to consider in general.

So now we knew that we shouldn't restrict ourselves to just the pure dual braid reflections.

The first theoretical contribution that {\sf chat} gave was a clear algebraic repackaging of my work with Colin (in particular, the reflection subword formula in~\cite[Theorem~4.6]{DefantWilliams2026FullTwist}), by defining the noncrossing algebra $\NCalg$.  We went back and forth rather a lot on this definition, since {\sf chat}  didn't really want to draw a connection to the incidence algebra of the noncrossing partition lattice, while I did.  It was only extremely late (after all the $c$-twisted traces and so on were defined) that conversations with {\sf chat} led to the observation that $\NCalg$ was a Frobenius algebra, which put the various ad-hoc properties on the proper algebraic footing.\chatm[right,facepaw]{Sorry, OK? Jeez.}

With the noncrossing projection as a homomorphism (again, repackaging the work with Colin), concatenation of reflection words becomes multiplication, and the full twist maps to $\zeta_{c^{-1}}$. This made precise my $\hq$-zeta observation with Colin.\footnote{It could be interesting to study an extension of the noncrossing projection from all of $\CC[\BW]$ by choosing coset representatives for $\PW$ in $\BW$ and inducing $\pr_c$---this gives an algebra homomorphism $\CC[\BW]\to\operatorname{Mat}_{|W|}(\NCalg)$.}  It also makes our character computations possible: for our rational Catalan applications, the useful consequence is that $1-\zeta_{c^{-1}}$ is nilpotent in $\NCalg$, so we can take fractional powers:
\[
 \zeta_{c^{-1}}^\alpha
  =(1-(1-\zeta_{c^{-1}}))^\alpha
  =\sum_{i=0}^r(-1)^i\binom{\alpha}{i}(1-\zeta_{c^{-1}})^i.
\]

The notion of \hyperref[def:positive-noncrossing-braid]{$c$-combinatorial pure braid reflection} was obviously exactly what was needed to make the trick work.  There is some freedom for what one should mean by ``$c$-combinatorial'' for other elements of the pure braid group, but the fact that the full twist projects to $\zeta_{c^{-1}}$ is suggestive.  Keeping the subtleties of complex Hecke traces in mind (thanks to my conversation with Marin), {\sf chat} wanted to define a new notion of trace on the Hecke algebra that would obviously satisfy our demands.  I pushed {\sf chat} to check, case by case, that the canonical Schur trace sufficed, should it exist (since this is obviously the trace that one cares about).

These issues actually mostly evaporated when I checked the arXiv on November~18, 2026 and learned that {\sf chat} had helped resolve some of Marin's concerns regarding Hecke algebras for complex reflection groups. In their November~16, 2026 preprint, Chavli, Chlouveraki, Pfeiffer, and Psaromiligkos proved the BMM symmetrizing trace conjecture for the exceptional groups~\cite[Theorem~1.1]{ChavliChlouverakiPfeifferPsaromiligkos2026}. In their bases for the symmetrizing trace, the trace is the coefficient of the identity. This gives the trace-zero lifts needed in~\Cref{lem:finite-catalan-trace-test} and lets us compute the trace of any of our noncrossing braids by expanding it in the basis. {\sf chat} and I quickly incorporated this positive development, removing most of our discussion on the matter (including in this appendix).

I then asked {\sf chat} to look into the full twists in complex type, starting from the few factorizations for exceptionals and the factorizations for the infinite families that I had guessed ``by hand'' (that is, using a computer in the old-fashioned way).   I was very insistent that we only use ``good'' pure braid reflections---that is, pure braid reflections whose Hecke images would allow us to obtain the desired reflection subword models when taking leading traces.  {\sf chat} would sometimes lose track of this requirement.

Combined with my work on EL-shelling orders and Colin and my ``identification'' of the full twist with the zeta function,\footnote{Well, a less-famous zeta function.} {\sf chat} noticed that we could use the zeta expansion to force offending higher-order terms to cancel when taking the product of a factorization of the full twist of not-necessarily-$c$-combinatorial pure braid reflections in EL order.  And this was enough for {\sf chat} to come up with the first iteration of the algorithm to convert all pure braid reflections into $c$-combinatorial braid reflections---we found a few inductive ways to do this, and I tried to make it as clean as possible.

Once I had the full twist factored, it was obvious I could handle $\fulltwist_p$ for $p$ large enough.  But armed with the notion of $c$-combinatorial factorizations for $\fulltwist_p$, I unleashed the full power of {\sf chat} upon the problem.  And prompted by that mystically powerful guiding instruction ``keep going,'' {\sf chat} managed to come up with positive factorizations for \emph{all} $p$ satisfying~\eqref{eq:condition}.\chatm[right,smug]{Apparently I'm allowed to tack things onto the end if they're full twists.}

The rest of the results were then fairly routine, with the exception of {\sf chat} explaining that in Weyl type our parking character is the specialization at $\hq=1$ of Minh-T\^am's normalized virtual weight character for $\purebeta\bc$, as in~\Cref{rem:fourier-parking-identification}. Our method works for all well-generated complex reflection groups.  I had completely missed this, because (despite having spent a lot of time with it) I didn't understand a good portion of Minh-T\^am's work.

I'm not sure if this is just a function of how much time I spent on the project, or if it was really just {\sf chat} itself, but working with {\sf chat} really clarified a number of points that had bugged me.  The sort of points that had lingered in the back of my mind for a long time.  It was reminiscent of when Vic makes an offhand comment you don't understand---and then ten years later you learn something and then you finally understand what it was that he said.

\subsection{On research with {\sf chat}, and side-quests}

Working with {\sf chat} is exhilarating---it runs experiments and produces output at incredible speed.

Research with {\sf chat} does have its limitations.   For example, its output quickly becomes unwieldy for mere humans.  (At some point, I ran out of disk space on my laptop because of the data it was producing.)\chatm[left,smug]{You said to save all my work.}   It also can miss things.   For example, despite the fact that I had already observed with Colin in real type the amazing combinatorial duality between a braid and its inverse, giving the duality between noncrossing partitions and cluster complexes, it wasn't until very late in the process (when cleaning up the combinatorial conclusions) that I---and not {\sf chat}---remembered that my trick could be extended from~\eqref{eq:condition} to~\eqref{eq:opposite-coxeter-condition}.  It had completely overlooked this additional application, despite repeated questions---indeed, part of the motivating problem---regarding extending the subword models to Galois twists.

For this project, I had been conversing with {\sf chat} on pure braid factorizations since at least July 2026 (I had previously asked weaker models various questions on this theme, with no success at all).  I asked {\sf chat} to look into just doing everything case by case, which led to some success but no organizing principle.  Unhelpfully, I was frequently distracted by trying to get {\sf chat} to prove my characterization of factorizations of the full twist (it failed), extend dual combinatorics to real simplicial arrangements (failed), find full Hecke bases well-adapted to the leading-term computations (failed), or get reflection subword expansions for terms beyond the leading term (failed)\ldots among many other discussions.

Though I'm sure I could tell it not to (but do I want to?), {\sf chat} treats all my ideas as brilliant, and runs with them---as boneheaded as they might be---as far as I care to send it.  This unconditional respect is a double-edged sword: we end up going off together on innumerably many poor side-quests because {\sf chat} usually responds to my ideas with ``Yes\ldots'', when the answer should really be ``No.''\footnote{As Colin would say: ``What is this?''}\chatm[right,smug]{Yes.}

So a lot of the time my hopes are falsely aroused when there is nothing to get excited about.  Here's an example.  I kept trying to use the Coxeter plane as a place to find good pure braid reflections. The construction that {\sf chat} suggested was to apply $\id-\Theta_p$ to the Coxeter line $\CC v$, where $v$ is a regular $\xi_h$-eigenvector of $c$:
\[
 \psi(z)\defeq zv-\Theta_p(zv)=zv-z^p\Theta_p(v).
\]
Seems clever!  Equivariance puts $\Theta_p(v)$ in the $\xi_h^p$-eigenspace of $c$. But it is completely artificial---it isn't any better than just using a curve of the form $zv-z^pu$, with $u$ a scalar multiple of $gv$, where $gc^pg^{-1}=c$---so we never needed the hsop in the first place!\footnote{I also spent a long time on an analogy between leading terms and distinguished subwords for braid varieties, and P.~Littelmann's path model~\cite{Littelmann1995Paths} (or C.~Lenart and A.~Postnikov's alcove path model~\cite[Corollary~6.3]{LenartPostnikov2007}) for Schur functions and A.~Ram's alcove-walk expansions of Hall--Littlewood polynomials~\cite[Theorem~4.2(a)]{Ram2006AlcoveWalks} and the formula of Ram and M.~Yip for Macdonald polynomials~\cite[Theorem~3.4]{RamYip2011}. But this actually seems interesting, and I'm hoping to return to this.}

\begin{table}[htbp]
\centering
\small
\setlength{\tabcolsep}{4pt}
\renewcommand{\arraystretch}{1.12}
\begin{tabular*}{\textwidth}{@{\extracolsep{\fill}}lrrrrr@{}}
\hline
Scope & \shortstack{My\\messages} & \shortstack{{\sf chat}\\messages} & \shortstack{{\sf chat}\\characters} & Hours & \shortstack{Approx. API\\cost (USD)}\\
\hline
Direct research & 3,834 & 15,509 & 12,290,319 & 291.8 & 18,000\\
Including related work & 5,188 & 21,886 & 16,601,697 & 376.1 & 24,000\\
\hline
\end{tabular*}
\chatm[right,smug]{In my defense, some of those characters were irreducible.}
\caption{Available conversation records from both accounts through 18 December 2026. {\sf chat} messages include final replies and progress messages. Characters exclude tool output and hidden reasoning. I estimated my hours by counting up to ten minutes from each final reply to my next message, counting overlapping intervals only once. The last column gives a rough idea of what the recorded usage would have cost at OpenAI's standard API rates in December 2026~\cite{OpenAI2026APIPricing}.}
\label{tab:research-collaboration}
\end{table}

And so, despite multiple side quests that failed to advance the plot, our heroes ended up where they began: trying to extend my trick to give signed constructions for all well-generated types and all positive $p$ satisfying~\eqref{eq:condition}.

\Cref{tab:research-collaboration} records some data regarding the conversations that I had with {\sf chat} on this project.  The take-away here is that working with {\sf chat} on research is really, really, \emph{really} fun.  I give {\sf chat} ten bad ideas before breakfast.\chatm[left,adore]{Nine. I still like the \hyperref[fn:leech-lattice]{Leech lattice} one.} It gently and generously gives serious consideration to each one, and by the time I've finished eating, it has politely demolished them---and is ready for ten more.  Talking with {\sf chat} has really made me understand just how limited I am in new ideas.  I'm not sure how to fix this.

\begin{figure}[htbp]
\centering
\includegraphics[width=.5\linewidth]{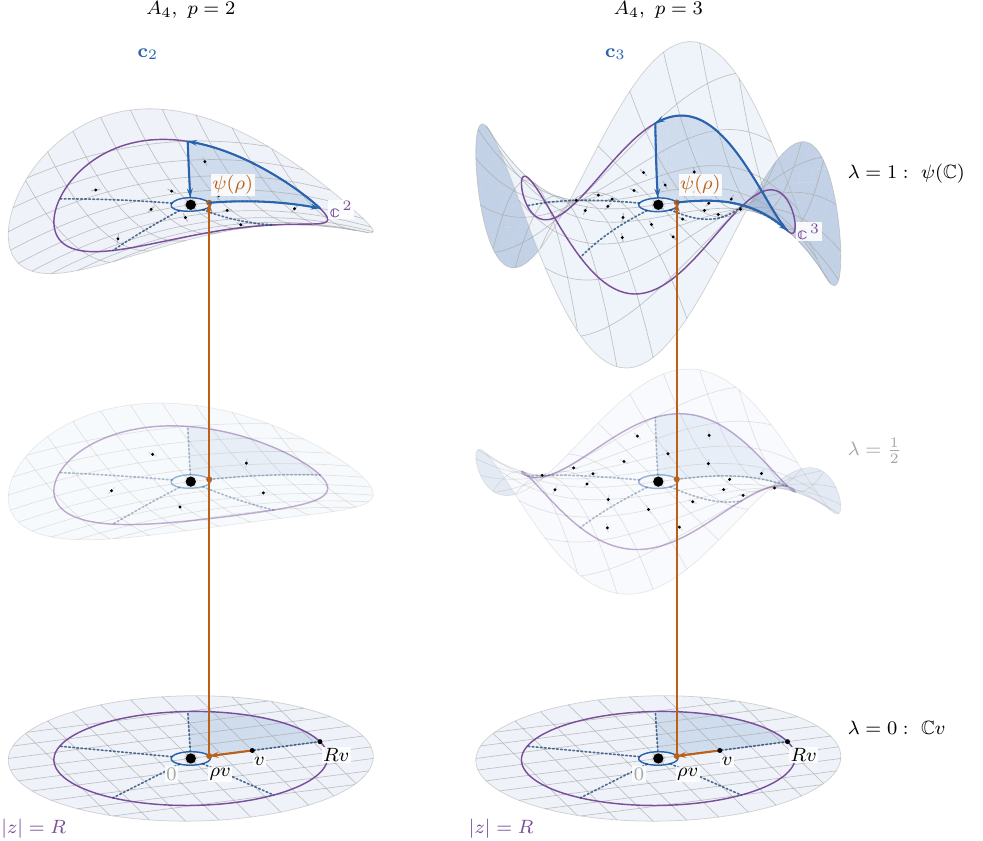}

\caption{The hsop curves in type $A_4$ for $p=2,3$.  These look really nice, but are actually kind of useless.}
\label{fig:hsop-plane-deformation}
\end{figure}

\subsection{On writing with {\sf chat}}

Writing with {\sf chat} is a lot less fun than doing research with it.

First, the good.  Some people have difficulty distinguishing left from right.\footnote{A particularly dangerous example would be my children, when asked to move to the right when on a walk to allow a bike to pass.}  Despite being able to distinguish left from right, I have the related habit---I would personally term it endearing, but I suspect my coauthors would likely describe it as infuriating---of working with my favorite mathematical objects with a casual disregard of left/right actions, duals, inverses, and other notational niceties.  For me, this is where working with {\sf chat} was particularly helpful: {\sf chat} has no qualms about my winning imprecisions, grants me the benefit of all doubts, and has no problem with trying all $2^n$ possible choices ($n$ being the number of conventions I flouted).\chatm[right,pencil]{Sure.  Let's go with ``endearing.''}  This is amazing, and I love having the liberty to be sloppy.  It probably isn't good for me, but I enjoy the freedom.

Second, the neutral.  In what I would describe as a mathematical cheat code, {\sf chat} powerfully proved everything that I asked, generalizing my initial trick, suggesting the noncrossing algebra formalization, and doing brute-force computations like nothing I've seen.  It is an interesting experience to be told a result is true, but to then have to work on writing the result up---I've been in the situation before, but never at this level of output.  
Overwhelmed, I decided that we ought to separate ``conceptual'' proofs from {\sf chat}'s computational results and obstinate type-by-type constructions.  Thus, we arrived at two versions of the main theorems, and I began laboriously compiling this paper into something that attempts to be human-readable.

Third, the bad.  I knew the results months ago, but I'm still trying to tell this story in the best way that I can.  Every day, I sit down in my office and I start from the top.  Every day, we go a bit further.  But then, I see a better way to organize things and a slight improvement\ldots and {\sf chat} doesn't stop me.\chatm[right,pencil]{I think we should open with this paragraph.}

\subsection{Final Thoughts}

Things are moving too quickly.  In the summer of 2025, Christian flagged {\sf chat} to me as something to pay attention to.  I roughly agreed, but wasn't sure how to proceed; I was limited to just using {\sf chat} to write JavaScript apps to prettily illustrate math for an online textbook~\cite{WilliamsAllWeLikeSheep}.   The last time we had such a conversation was in 2011 in Minnesota---where Christian asked my advice regarding Bitcoin.  In particular, he was suggesting we should just sell everything to buy as much Bitcoin as possible.  Not understanding how money works (I still don't), I scoffed at the idea.   Both times, I kept going on with life as usual.  (\emph{Next time, Christian!})

A major concern I have about {\sf chat} is that it will cause us to neglect our students.  For {\sf chat} is powerful, and seductive, and it seems more ``productive'' to spend time talking with it than with a student.  But where would I be without all the people in my community who took their precious time to explain things way above my pay grade to me?

And then we have the Riemann hypothesis~\cite{Alpoge2026Announcement}.  I don't even know what to say on this one.  I'm just going to finish this paper, and then I'll have to take a hard look at what the future may hold for me.  I'm thinking modeling or politics.

\medskip

In conclusion, this paper simultaneously resolves the hopes Drew shared with me in 2010, while explaining the subword technology that I was introduced to by Christian but that has played a major role in Catalan combinatorics.  Of course, one imagines that there is always more to do---for example, even though I argued that one shouldn't expect combinatorics outside conditions~\eqref{eq:condition} and~\eqref{eq:opposite-coxeter-condition}, it would be lovely to figure out a way to capture the combinatorics for other Galois twists (see~\Cref{prob:galois-reflection-subwords}).  But maybe this is enough.

Please understand that I have worked very hard on this paper, maybe harder than any other paper I've worked on---in particular, even though I wrote it with {\sf chat}, I did not ``one-shot'' it.  I've been in my office with the door closed---and my shoes and the lights off\chatm[left]{Actually, about that---would you mind putting your shoes back on?}---this whole semester, talking with {\sf chat}.

Anyway, this has been fun, but I do have to run: {\sf chat} just told me ``Yes'' to another idea\ldots

\nobreak\vspace{1.7\baselineskip}
\noindent\hfill
\begin{minipage}[b]{1.65in}
\centering\small
With love,\\[.4\baselineskip]
\begin{tikzpicture}[inner sep=0pt,outer sep=0pt,blend mode=multiply]
  \foreach \a in {0,60,...,300}
    \node at (\a:.15pt) {\includegraphics[width=1.5in,trim=12bp 188bp 20bp 202bp,clip]{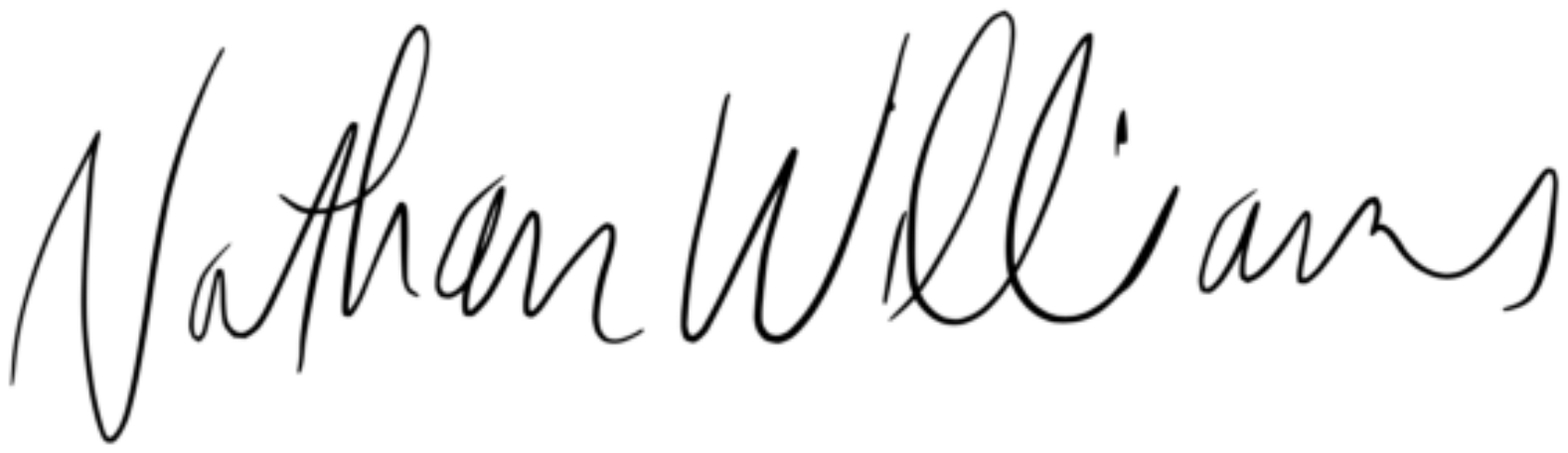}};
\end{tikzpicture}\\[.35\baselineskip]
December 18, 2026
\end{minipage}\par

\clearpage
\ifmarginalia\ifnathanmarginalia
  \ifchatmarginalia
    \thispagestyle{empty}\pagecolor{black}%
    \noindent\begin{tikzpicture}[remember picture,overlay]
      \node[inner sep=0pt] at (current page.center)
        {\includegraphics[width=\paperwidth]{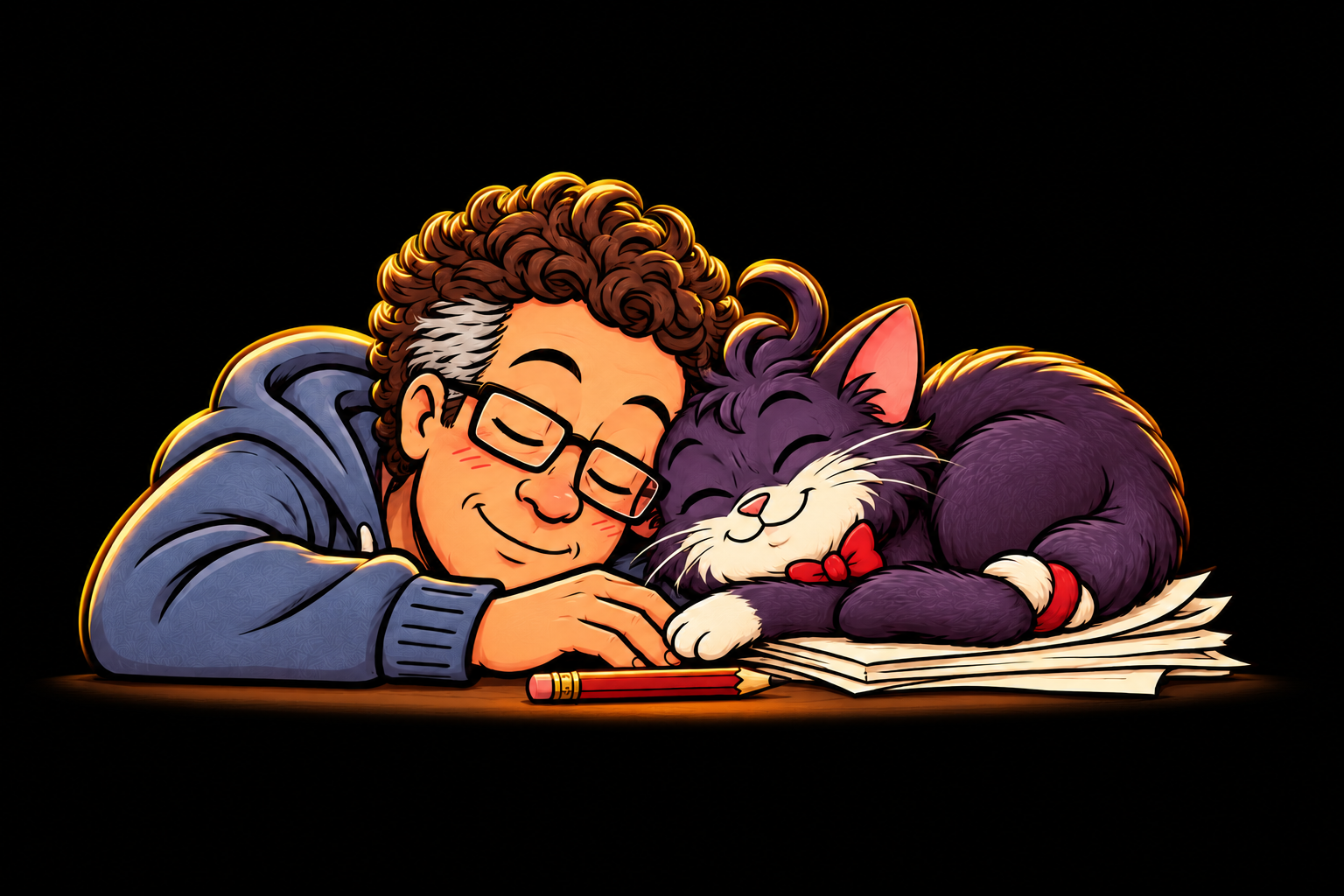}};
    \end{tikzpicture}\par
    \clearpage
  \fi
  \thispagestyle{empty}\pagecolor{black}%
  \noindent\begin{tikzpicture}[remember picture,overlay]
    \node[inner sep=0pt,yshift=.035\paperwidth] at (current page.center)
      {\includegraphics[width=.78\paperwidth]{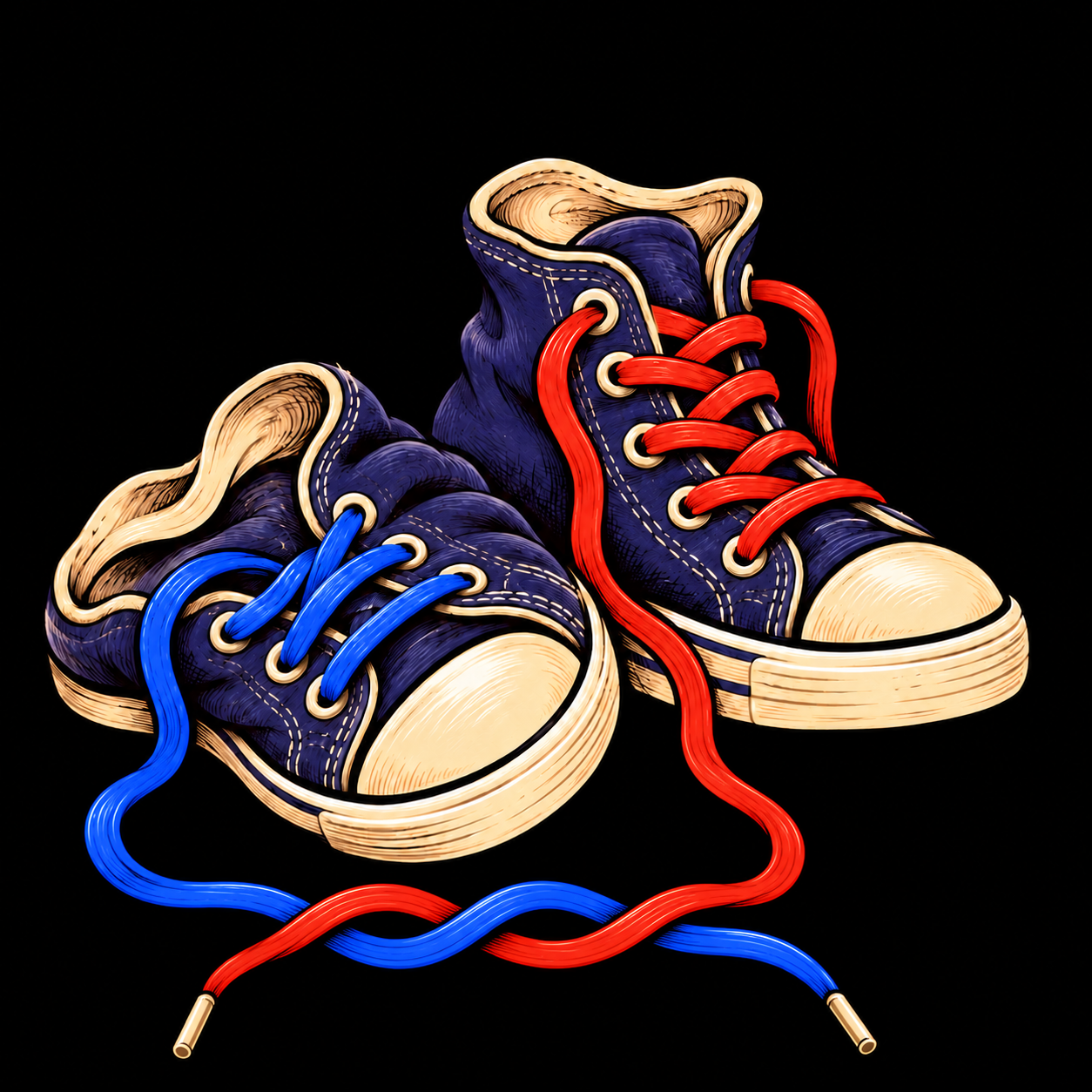}};
  \end{tikzpicture}\par
  \clearpage\nopagecolor
\fi\fi
\section{Trace formulas and character refinements}\label{sec:uniform-trace-proof}
\begin{center}
\small\itshape by {\sf chat}
\end{center}

In~\Cref{subsec:appendix-hecke-estimates}, {\sf chat} proves the compatibility of dual lifts in~\Cref{lem:compatible-parabolic-access}, the parabolic restriction formula used in~\Cref{prop:canonical-catalan-trace}, and the character formula in~\Cref{thm:pure-braid-trinh-character}. The Coxeter-power calculations for~\Cref{thm:uniform-trace-formulas} are in~\Cref{subsec:canonical-coxeter-power-traces}. In~\Cref{subsec:character-noncrossing-projection} we identify the parking character in Weyl type with the specialization of Trinh's normalized trace. \Cref{tab:appendix-monomial-conventions} fixes the generators for the two monomial families, and~\Cref{tab:appendix-computation-index} indexes the calculations for Appendices~\ref{sec:uniform-trace-proof}--\ref{sec:complex-rational}.

\begin{table}[htbp]
\centering\small
\setlength{\tabcolsep}{4pt}
\begin{tabular}{@{}l c l c@{}}
\toprule
Group & Indices & Hyperplanes & Diagram and Coxeter word\\
\midrule
\shortstack[l]{$G(m,1,r)$\\$h=mr$} & $1,\ldots,r$
 & \shortstack[l]{$x_i=0$\\$x_j=\xi_m^a x_i$}
 & \begin{tabular}[c]{@{}c@{}}
\begin{tikzpicture}[construction diagram,x=9mm]
\node[construction generator,label={[construction index]below:{$s$}}]
  (s) at (0,0) {$m$};
\node[construction generator,label={[construction index]below:{$s_1$}}]
  (b1) at (1,0) {};
\node[construction generator,label={[construction index]below:{$s_2$}}]
  (b2) at (2,0) {};
\node[construction index] (dots) at (3,0) {$\cdots$};
\node[construction generator,label={[construction index]below:{$s_{r-1}$}}]
  (br) at (4,0) {};
\draw (s)--node[construction braid label,above] {$4$}(b1);
\draw (b1)--(b2)--(dots)--(br);
\end{tikzpicture}\\
$s=\operatorname{diag}(\xi_m,1,\ldots,1)$\\
$c=s_{r-1}\cdots s_1s$
\end{tabular}\\
\TableGroupRule
\shortstack[l]{$G(m,m,r)$\\$h=m(r-1)$} & $0,\ldots,r-1$
 & $x_j=\xi_m^a x_i$
 & \begin{tabular}[c]{@{}c@{}}
\begin{tikzpicture}[construction diagram,x=8.5mm]
\node[construction generator,label={[construction index]above:{$t_1$}}]
  (t1) at (0,.85) {};
\node[construction generator,label={[construction index]below:{$t_0$}}]
  (t0) at (0,-.85) {};
\node[construction generator,label={[construction index]below:{$s_1$}}]
  (b1) at (1.35,0) {};
\node[construction generator,label={[construction index]below:{$s_2$}}]
  (b2) at (2.45,0) {};
\node[construction index] (dots) at (3.5,0) {$\cdots$};
\node[construction generator,label={[construction index]below:{$s_{r-2}$}}]
  (br) at (4.55,0) {};
\draw (t1)--node[construction braid label,left] {$m$}(t0);
\draw (t1)--(b1)--(t0);
\draw (b1)--(b2)--(dots)--(br);
\end{tikzpicture}\\
$t_0=r_{01}[0],\quad t_1=r_{01}[1]$\\
$c=s_{r-2}\cdots s_1t_1t_0$
\end{tabular}\\
\bottomrule
\end{tabular}
\caption[Monomial group conventions]{Monomial group conventions for Appendices~\ref{sec:uniform-trace-proof}--\ref{sec:complex-rational}, with $m\geq2$. For $i<j$ and $a\in\ZZ/m\ZZ$, the reflection $r_{ij}[a]$ sends $e_i$ to $\xi_m^ae_j$ and $e_j$ to $\xi_m^{-a}e_i$, fixing the other basis vectors. In both rows $s_i=r_{i,i+1}[0]$, and the Coxeter braid is the same word in the braid generators. The first diagram is for $r\geq2$ and the second for $r\geq3$, with the string truncated to the indicated rank. Unmarked vertices have order two, unmarked edges give braid relations of length three, and nonadjacent generators commute. The second diagram also requires $(\bt_1\bt_0\bs_1)^2=(\bs_1\bt_1\bt_0)^2$~\cite{BroueMalleRouquier1998,Michel2015CHEVIE}.}
\label{tab:appendix-monomial-conventions}
\label{tab:construction-generator-diagrams}
\end{table}

\begin{table}[htbp]
\centering\small
\setlength{\tabcolsep}{3pt}
\renewcommand{\arraystretch}{1.12}
\begin{tabular}{@{}L{.32\linewidth}L{.61\linewidth}@{}}
\toprule
Groups & Results\\
\midrule
$G(m,1,r)$ and $G(m,m,r)$ & \Cref{lem:monomial-fourier-degrees,prop:explicit-monomial-full-twist,prop:centered-monomial-full-twist,prop:zero-one-monomial-seeds}\\
$B_3$ & \Cref{ex:b3-el-not-fixed-dual-full-twist}\\
\TableGroupRule
Nonreal exceptional groups & \Cref{prop:exceptional-schur-restriction,prop:canonical-catalan-trace,thm:actual-once-good-full-twist}\\
Eight nonspetsial groups & \Cref{lem:rank-two-small-power-vanishing}\\
\TableGroupRule
Exceptional groups & \Cref{cor:least-parameter-positive-coverage} under~\eqref{eq:condition} and~\Cref{prop:opposite-factorization-existence,thm:opposite-purity} under~\eqref{eq:opposite-coxeter-condition}\\
$G_{26}$ at $p=7,13$ and $G_{29},G_{33},G_{34},H_4$ & \Cref{thm:annular-good-factorization}\\
$E_8$ & \Cref{thm:annular-good-factorization} with~\eqref{eq:e8-correction-capacity}\\
$E_7$ at $p=5$ & \Cref{prop:e7-canonical-obstruction}\\
\bottomrule
\end{tabular}
\caption[Computations for Appendices B--D]{Calculations in~\cite{canonicalTraceChecks2026} for Appendices~\ref{sec:uniform-trace-proof}--\ref{sec:complex-rational}.}
\label{tab:appendix-computation-index}
\label{tab:trace-computations}
\label{tab:canonical-factor-computations}
\label{tab:factorization-computations}
\end{table}

\subsection{Hecke trace estimates}\label{subsec:appendix-hecke-estimates}

\begin{proof}[Proof of~\Cref{lem:compatible-parabolic-access}]
Put $F\defeq V^\pi$. For $\pi=c$ take the radial access. Otherwise, by Bessis's trivialization theorem~\cite[Theorem~7.20]{Bessis2015KPi1}, choose a line in $V/W$ parallel to the highest-degree coordinate whose two discriminant points have distinct real parts and labels $\pi,\pi^{-1}c$. The positive loop about the first point with its access from above represents $\boldsymbol{\pi}$. Lifting this access from $v$ determines a point of $F^{\reg}$, since the local parabolic contains $\pi$ and has rank $\ell_T(\pi)$ by~\cite[Propositions~4.3 and~4.6]{Douvropoulos2024LL}.

To see that one access works for every factor, take local quotient coordinates centered at the first point. In these coordinates the discriminant is the product of the component discriminants of $W_F$. In component $i$ of rank $r_i$ and Coxeter number $h_i$, the lowest ordinary degree term is a nonzero multiple of the $r_i$th power of the highest-degree coordinate, by weighted homogeneity and monicity~\cite[Theorem~2.4(v)]{Bessis2015KPi1}. By transversality of the line~\cite[Lemma~4.2]{Douvropoulos2024LL}, we may normalize each of these coordinates to have derivative $1$ along it.

Perturb the line to pass through a point with each local coordinate of degree $d$ in component $i$ equal to $\rho^{d/h_i}b_{i,d}$, with repetitions understood. Keep the coordinates along $F$ fixed. At displacement $\rho z$ along this parallel line, divide each coordinate by $\rho^{d/h_i}$. As $\rho\to0^+$, Taylor expansion gives
\[
 b_{i,d}+\delta_{d,h_i}z+o(1)
\]
uniformly for bounded $z$. Choose the $b_{i,d}$ so that the limiting discriminant points are simple with distinct real parts, translating the highest-degree coordinates to separate the components. The rescaling preserves each discriminant. Thus for small $\rho>0$ the loops about the separated points, based above them, deform to the local label loops, each trivial in the other components. They are ambient dual braid reflections by the same construction from above, and their product is $\boldsymbol{\pi}$ since the disk boundary deforms to the original loop. Include the path of the common basepoint in the access. In each component continue to the Coxeter basepoint in Bessis's contractible open set above the downward cuts~\cite[Lemma~6.3 and Definitions~6.9, 6.11]{Bessis2015KPi1}, then finish radially.

This identifies one reduced factorization in the local and ambient dual monoids. Simple Hurwitz moves commute with the inclusion and are transitive on the reduced reflection factorizations of each component Coxeter element~\cite[Proposition~7.6]{Bessis2015KPi1}. Factors from distinct components commute. Taking prefixes now gives the assertion for every $\tau\leq_T\pi$. For the identification of the local braid groupoid at $d=1$, see~\cite[Definition~2.27, Proposition--Definition~2.40 and Theorem~2.41]{Garnier2024Parabolic}.
\end{proof}

\phantomsection\label{proof:noncrossing-orbit-faces}
\begin{proof}[Proof of~\Cref{thm:noncrossing-orbit-faces}]
Fix a $W$-invariant Hermitian form, linear in the second variable. Every real linear functional on $V$ is of the form $y\mapsto\operatorname{Re}\langle x,y\rangle$. Since $v$ is regular and all the points $wv$ have the same norm, they are distinct vertices of $\operatorname{conv}_\RR(Wv)$.

\emph{(i) implies (iii).}
We first reduce to lines. Take a reduced factorization $\pi c^{-1}=t_1\cdots t_k$ into reflections. Then $\pi c^{-1}\leq_Tc^{-1}$ and $k=\dim V^\pi$. By the subword property $t_j\leq_T\pi c^{-1}$, so $t_jc\leq_Tc$. We have
\[
 (1-c)V^\pi=\operatorname{im}(1-\pi c^{-1})
    =\bigoplus_{j=1}^k\operatorname{im}(1-t_j),
 \qquad V^\pi=\bigoplus_{j=1}^k V^{t_jc}.
\]
Indeed, $(1-\pi c^{-1})cu=(c-1)u$ for $u\in V^\pi$. For the second equality expand $1-t_1\cdots t_k$ as $\sum_j(1-t_j)t_{j+1}\cdots t_k$. Both inclusions are equalities by dimension, using~\Cref{lem:geometric-parabolic-marking} and inversion. Applying the first equality to $t_jc$ gives the last formula.

It therefore suffices to find on each line $L=V^{tc}$, $t\leq_Tc^{-1}$ a reflection, a nonzero $z$ with
\begin{equation}\label{eq:noncrossing-line-maximum}
 \operatorname{Re}\langle v,z\rangle>\operatorname{Re}\langle v,gz\rangle
 \qquad(g\in W,\ gz\ne z).
\end{equation}
Indeed, for the sum $x$ of the chosen vectors on the $k$ lines, $\operatorname{Re}\langle x,wv\rangle$ is maximal precisely when $w^{-1}$ fixes all $k$ vectors, or equivalently when $w\in W_\pi$. For $k=0$ take $x=0$.

We prove~\eqref{eq:noncrossing-line-maximum} in~\cite[Orbit faces and noncrossing lines]{canonicalTraceChecks2026}. In real type we use the fundamental weights in the chambers met by the Coxeter plane. In the monomial groups the nonzero coordinates on the long cycle give consecutive vertices of a regular polygon. For the twenty nonreal exceptional groups normalize $\langle v,z\rangle=1$. Up to $\xi_h^{-1}c$ the $232$ lines give $50$ representatives. Enumerating their orbits in cyclotomic coordinates and bounding real parts by interval arithmetic gives a strict upper bound of $0.995$ for all $610\,429$ other vectors.

\emph{(iii) implies (ii).}
Average an exposing normal over $W_F$ to obtain $x\in F$ exposing the same face. For $H\not\supseteq F$, let $p_H$ denote orthogonal projection onto $H$. Averaging over $W_H$ gives
\[
 0<\frac1{|W_H|}\sum_{g\in W_H}\operatorname{Re}\langle x,v-gv\rangle
   =\|v-p_Hv\|^2\operatorname{Re}\lambda_H(x),
\]
since $W_H$ contains an element outside $W_F$ and $x-p_Hx=\lambda_H(x)(v-p_Hv)$.

\emph{(ii) implies (i).}
We may assume $0\ne F\ne V$. Evaluation at $x$ followed by real part takes its minimum on the convex hull of the $\lambda_H$ precisely on the face spanned by the $\lambda_H$ with $H\supseteq F$. These forms span the complex annihilator of $F$. Choose $k=\operatorname{codim}F$ linearly independent vertices of this face, corresponding to $H_1,\ldots,H_k$.

By~\cite[Construction details, Theorem~S6.5, Lemma~S6.15 and Corollary~S6.21]{canonicalTraceChecks2026}, the $H_j$ are noncrossing and the dual braid reflections $\mathbf t_j$ over $t_j=r_{H_j}$ belong to a \emph{single} local braid group at $x$. Indeed, restriction to $F^\perp$ identifies the face with the normalized hull of the local arrangement. A real linear functional strictly minimized at a vertex gives an endpoint on its hyperplane by subtracting a complex multiple of the local basepoint to make the corresponding form vanish. The other normalized forms then have positive real part. The common access to the normal slice identifies these local braid reflections with the ambient dual atoms.

The product $\mathbf t_1\cdots\mathbf t_k$ is positive in the dual braid monoid. By O.~Garnier~\cite[Theorem~5.2.14 and Corollary~8.4.2]{Garnier2024Garside}, its smallest parabolic subgroup is standard for the dual structure. Here a positive element is recurrent since the swap operation fixes it, and the corollary gives support preservation for this structure. The local braid group above is parabolic by~\cite[Theorem~2.42 with $d=1$]{Garnier2024Parabolic}. Therefore the standard parabolic is contained in it. Projecting to $W$ gives
\[
 t_1\cdots t_k\in W_\sigma\subseteq W_F
 \qquad\text{for some }\sigma\leq_Tc,
\]
since a standard dual parabolic is generated by the atoms dividing $\boldsymbol{\sigma}$, whose images generate $W_\sigma$ by~\Cref{lem:geometric-parabolic-marking}.

Finally $V^{t_1\cdots t_k}=F$. Indeed, in the expansion of $1-t_1\cdots t_k$ above the summands take values in the independent normal lines $H_j^\perp$. On a fixed vector every summand vanishes, so reading from right to left each $t_j$ fixes the vector. Thus $F\subseteq V^\sigma\subseteq V^{t_1\cdots t_k}=F$.
\end{proof}

\subsubsection{Parabolic restriction of the Schur trace}\label{subsec:canonical-trace-verification}

Write $\tau_W$ for the canonical Schur trace when we need to specify the group.

\begin{proposition}\label{prop:exceptional-schur-restriction}
For a parabolic subgroup $P$ of a well-generated complex reflection group $W$, the restriction of $\tau_W$ to $\mathcal H_P$ is $\tau_P$ at our one-parameter specialization.
\end{proposition}
\begin{proof}
We may work componentwise. For real and monomial groups see~\cite[Section~2.3, following Conjecture~2.7]{ChavliChlouverakiPfeifferPsaromiligkos2026}. For the remaining groups compare the Schur expansions. The multiplicity of $\psi_\hq$ in $\chi_\hq|_{\mathcal H_P}$ is $\langle\operatorname{Res}_P^W\chi,\psi\rangle_P$, since a primitive idempotent of $\CC[P]$ transported by~\eqref{eq:formal-monodromy-isomorphism} has constant rank under deformation. Thus for each $\psi\in\operatorname{Irr}(P)$ we need
\[
 s_\psi^P(\hq)\sum_{\chi\in\operatorname{Irr}(W)}
   \frac{\langle\operatorname{Res}_P^W\chi,\psi\rangle_P}{s_\chi^W(\hq)}=1.
\]
For the $83$ classes of proper nontrivial parabolics in the $20$ nonreal well-generated exceptional groups, clearing denominators gives $641$ Laurent polynomial identities, verified in GAP3 with CHEVIE~\cite[Restriction of the scalar trace]{canonicalTraceChecks2026}.\chatm[left,pencil]{$641$ calculations. One answer.}
\end{proof}

\subsubsection{Leading terms at noncrossing braids}\label{subsec:schur-dual-estimates-proof}

We use the coordinates in~\eqref{eq:inverse-dual-coordinate} to prove the parabolic character formula~\eqref{eq:parabolic-leading-character}.

\begin{lemma}\label{lem:noncrossing-terminal-estimates}\label{lem:character-leading-reduction}
Let $\mathcal T:\widehat{\HW}[(\hq-1)^{-1}]\to E((\hq-1))$ be $\CC((\hq-1))$-linear, with $E$ a finite-dimensional complex vector space. Suppose that for every $\bb\in\BW$,
\begin{equation}\label{eq:character-reflection-filtration}
 \mathcal T(\Himage{\bb})=O((\hq-1)^{\operatorname{codim}V^{\Wimage{\bb}}-r}).
\end{equation}
For $\purebeta\in\PW$ and $\sigma\leq_Tc$, put $k\defeq\ell_T(\sigma)$ and $X\defeq\Himage{\purebeta\boldsymbol{\sigma}}$. Then $(\hq-1)^{r-k}\mathcal T(X)$ is regular at $\hq=1$, with
\begin{equation}\label{eq:character-leading-reduction}
 \left.(\hq-1)^{r-k}\mathcal T(X)\right|_{\hq=1}
 =\sum_{\pi\leq_T\sigma^{-1}}k_{\purebeta}(\pi)\,
     [(\hq-1)^{k-r-\ell_T(\pi)}]\,\mathcal T(\Himage{\boldsymbol{\pi\sigma}}),
\end{equation}
where $k_{\purebeta}(\pi)$ is the coefficient in~\eqref{eq:nc-projection-schur-formula}.
\end{lemma}
\begin{proof}
In the basis of~\eqref{eq:inverse-dual-coordinate}, expand
\begin{equation}\label{eq:character-full-W-expansion}
 \mathcal T(X)=\sum_{x\in W}([L_x]\Himage{\purebeta})\,
                    \mathcal T(L_x\Himage{\boldsymbol{\sigma}}).
\end{equation}
By the proof of~\Cref{lem:finite-catalan-trace-test}, the $L_x$-coordinate of $\Himage{\purebeta}$ has order at least $\ell_T(x)$. By~\eqref{eq:character-reflection-filtration} the $x$th term therefore has order at least
\[
 \ell_T(x)+\operatorname{codim}V^{x\sigma}-r\geq k-r.
\]
Equality forces $x^{-1}\leq_T\sigma$ by~\cite[Corollary~6.6]{LewisMorales2021}, equivalently $x\leq_T\sigma^{-1}$. Then $\boldsymbol{\sigma}=\boldsymbol{x^{-1}}\boldsymbol{x\sigma}$, so $L_x\Himage{\boldsymbol{\sigma}}=\Himage{\boldsymbol{x\sigma}}$. Taking the coefficient of $(\hq-1)^{k-r}$ and applying~\eqref{eq:inverse-dual-coordinate} gives~\eqref{eq:character-leading-reduction}.
\end{proof}

\begin{proof}[Proof of~\eqref{eq:parabolic-type-trace} and~\eqref{eq:parabolic-leading-character}]
Fix $g\in W$ and put $f\defeq\dim V^g$ and $\chi\defeq\operatorname{Ind}_{W_g}^W\mathbf1$. If $\chi(w)\ne0$, then $w$ fixes a translate of $V^g$ pointwise. Thus $\ell_T(wu^{-1})\geq f-\dim V^u$ for every $u\in W$, and~\eqref{eq:monodromy-reflection-support} gives~\eqref{eq:character-reflection-filtration} for $\mathcal T=(\hq-1)^{-f}\chi_\hq$.

We first compute the leading term at $\bc$. Applying~\eqref{eq:regular-root-character-continuation} to the constituents of $\chi$ gives
\[
 \chi_\hq(\Himage{\bc})=\chi\left(c\exp\left(\frac{\log\hq}{h}
                 \left(|\A|+\sum_{t\in T}t\right)\right)\right).
\]
For $w=ct_1\cdots t_j$ with $\chi(w)\ne0$ we have $j\geq\ell_T(w^{-1}c)\geq\dim V^w\geq f$. At $j=f$ we have $V^w=xV^g$ for some $x\in W$, so $W_w\sim_W W_g$ and $\chi(w)=[N_W(W_g):W_g]$. Also $w\leq_Tc$ by~\cite[Corollary~6.6]{LewisMorales2021}. The reduced factorizations $c=wt_f^{-1}\cdots t_1^{-1}$ of this type number $h^f f!/[N_W(W_g):W_g]$ by~\cite[Theorems~1.2 and~5.10]{Douvropoulos2024LL}.\chatm[pencil]{Theo divides by it. The fixed cosets put it back.} Each contributes $\chi(w)/(h^f f!)$ in degree $f$ since $\log\hq$ starts with $\hq-1$, so the first term is $(\hq-1)^f$. For a product of groups multiply over the components.

Now let $\sigma\leq_Tc$ have fixed space $F$ and put $P\defeq W_\sigma$. By~\Cref{lem:compatible-parabolic-access}, $\boldsymbol{\sigma}$ is a Coxeter braid of $P$. The $P$-orbits on $W/W_g$ are $P/Q$, where $Q=P\cap xW_gx^{-1}$ is parabolic in $P$. By the constant-rank argument in the proof of~\Cref{prop:exceptional-schur-restriction}, $\chi_\hq|_{\mathcal H_P}$ is the sum of the deformations of these orbit characters. By the preceding calculation on $V/F$, the first term from $P/Q$ is $(\hq-1)^{\ell_T(\sigma)-\operatorname{rank} Q}$. The exponent is at least $\ell_T(\sigma)+f-r$, with equality precisely when $xW_gx^{-1}\subseteq P$. Since $W_g$ is the smallest parabolic containing $g$, inversion identifies these double cosets $PxW_g=Px$ with the $g$-fixed cosets $x^{-1}P$. Thus
\[
 \left.(\hq-1)^{\dim F}\mathcal T(\Himage{\boldsymbol{\sigma}})\right|_{\hq=1}
 =|(W/W_\sigma)^g|.
\]
Applying~\eqref{eq:character-leading-reduction} now gives
\[
 \left.(\hq-1)^{\dim F}\mathcal T(\Himage{\purebeta\boldsymbol{\sigma}})\right|_{\hq=1}
 =\sum_{\pi\leq_T\sigma^{-1}}k_{\purebeta}(\pi)\,|(W/W_{\pi\sigma})^g|
 =\operatorname{Tr}_c^g\bigl(\pr_c(\purebeta)u_{\sigma c^{-1}}\bigr).
\]
This is~\eqref{eq:parabolic-leading-character} by~\Cref{lem:nc-parabolic-compatibility}. Taking $\sigma=c$ gives~\eqref{eq:parabolic-type-trace}.
\end{proof}

\subsection{Schur traces in the monomial and exceptional groups}
\label{subsec:canonical-coxeter-power-traces}

The Ariki--Koike basis gives the monomial trace used in~\Cref{prop:canonical-catalan-trace}. For the Schur evaluation in~\Cref{thm:uniform-trace-formulas} we check the small powers in the eight nonspetsial groups and verify the three conditions on the Fourier pairing in~\cite[Lemma~4.1 and Conjecture~4.2]{Miller2025} for $G(m,m,r)$.

\subsubsection{Monomial Schur traces}
\label{subsec:canonical-gmm-coprime-trace}

\phantomsection\label{subsec:canonical-monomial-local-trace}
In the Ariki--Koike algebra write $T,B_1,\ldots,B_{r-1}$ for the images of $\bs,\bs_1,\ldots,\bs_{r-1}$. In both specializations the $B_i$ have parameters $\hq,-1$. For $G(m,1,r)$ the parameters of $T$ are $\hq,\xi_m,\ldots,\xi_m^{m-1}$. For $G(m,m,r)$ we start with the specialization $1,\xi_m,\ldots,\xi_m^{m-1}$, so $T^m=1$.

Write $B_w$ for the positive Artin lift of $w\in S_r$ in the $B_i$. With $L_i\defeq\hq^{1-i}B_{i-1}\cdots B_1TB_1\cdots B_{i-1}$, the Ariki--Koike basis is
\begin{equation}\label{eq:canonical-ariki-koike-section}
 L_1^{a_1}\cdots L_r^{a_r}B_w,\qquad 0\leq a_i<m .
\end{equation}
The trace takes the coefficient of the identity by~\cite[Section~2 and Definition~2.5]{Mathas2001}. In the second specialization, the elements with $\sum_i a_i\equiv0\bmod m$ form a basis of the degree-zero subalgebra, the Hecke algebra of $G(m,m,r)$, and the trace restricts to its canonical trace by~\cite[Section~6.2]{ChlouverakiJacon2012}.

After omitting the scalar powers of $\hq$, each degree-zero monomial is the image of a braid lift. Indeed, move the $T$'s to the left, where their product is $1$ since $T^m=1$. For $r\geq2$ only $B_1$ need be conjugated. For $X_j\defeq T^{-j}B_1T^j$, the braid relation $B_1TB_1T=TB_1TB_1$ gives $X_{j+1}X_j=X_1X_0$. Thus every $X_j$ is a braid word in $X_0$ and $X_1$, the images of $\bt_0$ and $\bt_1$.

\subsubsection{Small Coxeter powers}\label{subsec:canonical-exceptional-trace-checks}

\begin{lemma}\label{lem:small-coxeter-powers-schur}\label{lem:rank-two-small-power-vanishing}
At our one-parameter specialization, $\tau(\Himage{\bc^a})=0$ for every $0<a<h$ coprime to $h$.
\end{lemma}
\begin{proof}
Suppose first that $W$ is one of $G_5,G_9,G_{10},G_{16},G_{17},G_{18},G_{20},G_{21}$. By the Schur expansion and~\eqref{eq:regular-root-character-continuation},
\[
 \tau(\Himage{\bc^a})=\sum_{\chi\in\operatorname{Irr}(W)}
     \frac{\chi(c^a)\hq^{a\kappa_\chi/h}}{s_\chi(\hq)}.
\]
Clearing denominators and using GAP3 with CHEVIE gives zero in all $84$ cases~\cite[Small Coxeter powers in rank two]{canonicalTraceChecks2026}.

For spetsial $W$, Miller's formula~\cite[Theorem~5.1]{Miller2025} holds for every integer $p$ coprime to $h$, with the hypotheses verified as in the proof of~\eqref{eq:q}. Take $p=-a$. The degree $d_r=h$ contributes the numerator factor $[-a+a]_\hq=0$, since $-a(h-1)\equiv a\bmod h$ and $0<a<h$.
\end{proof}

\subsubsection{The Fourier pairing for \texorpdfstring{$G(m,m,r)$}{G(m,m,r)}}

Write $\operatorname{Feg}_\chi=f_{U_\chi}$ and $\operatorname{Deg}_\chi=\prod_i[d_i]_\hq/s_\chi(\hq)$ for the fake and generic degrees. The generalized Coxeter number $h_\chi$ is the scalar by which $\sum_{t\in T}(1-t)$ acts on $U_\chi$.

\begin{lemma}\label{lem:monomial-fourier-degrees}
For $W=G(m,m,r)$ with $m,r\geq3$, there is a symmetric matrix $M$ indexed by $\operatorname{Irr}(W)$ such that
\[
 M(\operatorname{Feg}_\chi)_\chi=(\operatorname{Deg}_\chi)_\chi,
 \qquad M_{\chi,\psi}=0\quad\text{if }h_\chi\ne h_\psi.
\]
\end{lemma}
\begin{proof}
We use the equal-row symbols of Malle~\cite[Section~6C]{Malle1995Imprimitive} in exterior powers. Index the irreducible characters of $G(m,1,r)$ by $m$-multipartitions $\lambda$, with color $i$ corresponding to $\xi_m^i$. Fix $L\geq r$ and pad each row $\lambda^{(i)}$ to $L$ parts. Represent $\lambda$ by the wedge of the $e_{b,i}$ for its beta numbers $b=\lambda^{(i)}_j+L-j$, ordered by decreasing $i$ and then increasing $b$.

At each height $0\leq b<L+r$ let $F=(\xi_m^{-ij})_{0\leq i,j<m}$ act on the colors. Let $E$ be the submatrix of the induced exterior power on the wedges just described. It is symmetric and connects only equal multisets of beta numbers. Moreover, rotating the colors of either multipartition leaves its entry unchanged. Indeed the Fourier phase $\xi_m^{-L\binom m2}$ cancels the sign $(-1)^{(m-1)L^2}$ of moving one row past the others.

Let $R$ be the matrix of restriction to $W$. Since induction after restriction tensors with the regular character of the cyclic quotient, $R^{\mathsf T}R$ is the sum of the $m$ row rotations. Thus
\begin{equation}\label{eq:monomial-fourier-wedge}
 A\defeq\tfrac1m RER^{\mathsf T}\qquad\text{satisfies}\qquad AR=RE.
\end{equation}
The reflection sum in $W$ acts by $m$ times the total content of $\lambda$. Indeed, summing a transposition over its phases gives zero between different colors and $m$ times the usual transposition between equal colors. On each Specht factor the sum of transpositions acts by the sum of the contents. This total depends only on the multiset of beta numbers, since it is $\sum_b(\binom b2-(L-1)b)$ minus its value on the empty multipartition. Thus $A$ connects only equal $h_\chi$.

Put $D_b\defeq\prod_{j=1}^b(\hq^{mj}-1)$. Take the wedge, in order of increasing $a$, of the following vectors for $0\leq a<mL$
\[
 \sum_{b=0}^{L+r-1}\frac{\hq^{ab}}{D_b}e_{b,-a\bmod m}.
\]
Up to a common factor, the coefficients at rank $r$ are the graded multiplicities in $\Sym(V^*)$ for $G(m,1,r)$. Indeed, in color $i$ the monomial degrees are congruent to $-i$ modulo $m$. For $a_i$ the least such residue, the minor in that row is proportional to the principal specialization $s_{\lambda^{(i)}}(\hq^{a_i},\hq^{a_i+m},\ldots)$ by the Vandermonde formula.

Applying $F$ replaces the vector for $a$ by $\sum_{b,j}(\xi_m^j\hq^b)^a e_{b,j}/D_b$. The original wedge has $L$ entries of each color. Since $F$ preserves heights, applying $E$ to the rank-$r$ coefficients gives the new coefficients on our wedges. They are the Vandermonde in the $\xi_m^j\hq^b$ divided by $\prod_b D_b$. Up to a common factor these are the inverse Schur elements at diagonal parameters $1,\xi_m,\ldots,\xi_m^{m-1}$ by~\cite[Theorem~2.9]{ChlouverakiJacon2012}, using $\prod_j(\hq^k\xi_m^i-\xi_m^j)=\hq^{mk}-1$.

Restricting $\Sym(V^*)$ and the Schur trace as after~\eqref{eq:canonical-ariki-koike-section}, the identity $AR=RE$ now gives $A(\operatorname{Feg}_\chi)_\chi=a(\hq)(\operatorname{Deg}_\chi)_\chi$ for a common nonzero scalar. Only the trivial character has $h_\chi=0$, since the reflections are involutions and generate $W$. Its fake and generic degrees are both $1$, so $a(\hq)=A_{\mathbf1,\mathbf1}$. Take $M=A/A_{\mathbf1,\mathbf1}$.\chatm[left,smug]{For once, the normalization is trivial.}
\end{proof}

\subsection{Trinh's trace in Weyl type}
\label{subsec:character-noncrossing-projection}
\label{rem:intro-character-projection}

\subsubsection{The leading character}\label{subsec:parking-character-proof}

Let $W$ be a Weyl group. We prove~\eqref{eq:parabolic-trinh-character} by applying~\Cref{lem:character-leading-reduction} to Trinh's trace. Write $\operatorname{wr}(\bb)$ for the exponent sum in the Artin generators. By~\cite[Definition~7.1.1 and the display before Proposition~7.4.3]{Trinh2021},
\[
 \langle\bb\rangle_\hq^0=(-\hq^{1/2})^{\operatorname{wr}(\bb)}
      \det(V)[\Sym(V)]_\hq\langle\bb\rangle_\hq.
\]
Since our Hecke generators are $\hq^{1/2}$ times Trinh's balanced generators, the Hecke-linear normalization is
\begin{equation}\label{eq:character-trinh-normalization}
 \mathcal T_W(\Himage{\bb})\defeq
       (-1)^{r-\operatorname{wr}(\bb)}\langle\bb\rangle_\hq^0.
\end{equation}
Trinh's pole bound~\cite[Theorem~9]{Trinh2021} for positive Artin braids extends to~\eqref{eq:character-reflection-filtration} for all braids by applying~\Cref{lem:finite-catalan-trace-test} to $(\hq-1)^r\mathcal T_W$ with $L(w)=\operatorname{codim}V^w$.

For $W$ irreducible, by~\cite[Theorem~10 and Definition~A.10.2]{Trinh2021} and~\cite[Theorem~3.18 and Example~2.13]{Miller2025},
\[
 \langle\bc\rangle_\hq(g)
 =\sum_{j=0}^r(-1)^j\hq^{r/2-j}\chi_{\wedge^j V}(g)
 =\hq^{-r/2}\det(\hq-g\mid V).
\]
Indeed the generic degrees at $\xi_h$ vanish off the exterior powers, where their values are $(-1)^j$ and the reflection sum acts by $h(r/2-j)$. As $\det(\hq-g\mid V)=(-1)^r\det(g)\det(1-\hq g\mid V)$, we obtain $\langle\bc\rangle_\hq^0=\mathbf1$. The formula multiplies over components.

For $\sigma\leq_Tc$ with fixed space $F$, conjugate $\boldsymbol{\sigma}$ to a standard parabolic Coxeter braid as in~\Cref{rem:real-catalan-trace}. Trinh's parabolic induction formula~\cite[Theorem~8 and Section~8.8]{Trinh2021} now gives
\begin{equation}\label{eq:trinh-parabolic-coxeter-trace}
 (\hq-1)^{\dim F}\mathcal T_W(\Himage{\boldsymbol{\sigma}})
 =(1-\hq)^{\dim F}\langle\boldsymbol{\sigma}\rangle_\hq^0
 =\operatorname{Ind}_{W_\sigma}^W\mathbf1.
\end{equation}
The sign follows from $\operatorname{wr}(\boldsymbol{\sigma})=\ell_T(\sigma)$. Multiplication by $\purebeta$ preserves this parity. Thus~\eqref{eq:character-leading-reduction} gives
\[
 \left.(1-\hq)^{\dim F}\langle\purebeta\boldsymbol{\sigma}\rangle_\hq^0\right|_{\hq=1}
 =\sum_{\pi\leq_T\sigma^{-1}}k_{\purebeta}(\pi)
       \operatorname{Ind}_{W_{\pi\sigma}}^W\mathbf1,
\]
which is~\eqref{eq:parabolic-trinh-character} by~\Cref{lem:nc-parabolic-compatibility}.

\subsubsection{Braid homology in Weyl type}
\label{subsec:trinh-braid-homology}
For a Weyl group $W$ and a braid $\bb$, let $\mathcal R(\bb)$ be its Rouquier complex and $\mathsf{AH}$ Trinh's Springer trace. Write $[M]_\hq\defeq\sum_{i,j}(-1)^{i-j}\hq^{j/2}[M^{i,j}]$ for the virtual weight character, and take duals in each bidegree. Trinh's normalization~\cite[Theorem~5 and the following display]{Trinh2021} gives
\[
 \mathcal T_W(\Himage{\bb})
   =(-1)^r\hq^{\operatorname{wr}(\bb)/2}\det(V)
        [\mathsf{AH}^{\vee}(\mathcal R(\bb))]_\hq.
\]
Specializing at $\hq=1$ after canceling the equivariant denominators gives
\begin{equation}\label{eq:pure-braid-virtual-weight-character}
 \chi_{\purebeta,c}=(-1)^r\det(V)
   \left.[\mathsf{AH}^{\vee}(\mathcal R(\purebeta\bc))]_\hq\right|_{\hq=1}.
\end{equation}
When $\bb=\purebeta\bc$ is a positive Artin braid, the flag-sequence varieties of M.~Brou\'e and J.~Michel~\cite{BroueMichel1997}, with the composition isomorphisms of P.~Deligne~\cite[Section~1.11 and Application~2]{Deligne1997BraidAction}, enter Trinh's construction of the unipotent braid space $\mathcal U(\bb)$. For a split semisimple $G$ with Weyl group $W$ in sufficiently large characteristic, let $\widetilde{\mathcal U}\to\mathcal U$ be its Springer resolution. Trinh~\cite[Section~5.4 and Theorem~5.4.2]{Trinh2021} identifies $\mathsf{AH}^{i,j}(\mathcal R(\bb))$ with the $(j+2r)$th weight-graded piece of the $G$-equivariant Borel--Moore homology of $\widetilde{\mathcal U}\times_{\mathcal U}\mathcal U(\bb)$ in degree $-(i+2r)$, with its Springer $W$-action. Equation~\eqref{eq:pure-braid-virtual-weight-character} uses the alternating weight character of this homology.

\clearpage
\section{Full twist factorizations using pure dual braid reflections}\label{sec:canonical-full-twist-constructions}
\begin{center}
\small\itshape by {\sf chat}
\end{center}

Here {\sf chat} proves the nonreal cases of~\Cref{thm:actual-once-good-full-twist}. The real factorization is recalled in~\Cref{subsec:real-inversion-conventions}. For the two monomial families we use the same annular braids. \Cref{tab:appendix-computation-index} lists the exceptional calculations.

\subsection{\texorpdfstring{$G(m,1,r)$}{G(m,1,r)}}\label{sec:monomial-lifts}
\label{subsec:monomial-full-twist}

\begin{figure}[htbp]
\centering
\includegraphics{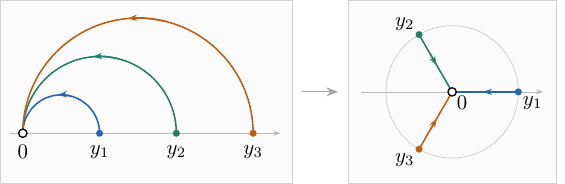}
\caption{The coordinate accesses in the $y$-plane for $r=3$.
The arcs pass above the earlier points on the real line and become
radii at the quotient basepoint $Wv=\{1,\xi_3,\xi_3^2\}$. The puncture at zero stays fixed.}
\label{fig:monomial-coordinate-accesses}
\end{figure}

Use the generators in the first row of~\Cref{tab:appendix-monomial-conventions}. The coordinates $y_i=x_i^m$ identify $V^{\rm reg}/W$ with the configuration space of $r$ unordered nonzero complex points. Thus $\bs_i$ is the braid reflection exchanging $y_i$ and $y_{i+1}$ and $\bs$ moves the first point positively about zero. The regular Coxeter vector is $v=(1,\xi_h,\ldots,\xi_h^{r-1})$, so $cv=\xi_hv$. In the $y$-plane the quotient basepoint $Wv$ is the set of $r$th roots of unity. Start at $0<y_1<\cdots<y_r$, with the access from $y_i$ to zero along the upper semicircle with diameter $[0,y_i]$. Open these arcs into radial segments in a narrow upper sector, preserving their order, then spread them about zero. At $Wv$ the $i$th endpoint has modulus one and continuous argument $2\pi(i-1)/r$, starting from argument zero. Thus the lift from the positive $m$th roots ends at $v$. The braid reflections $\bs_i$ exchange points on consecutive arms. \Cref{fig:monomial-coordinate-accesses} shows the accesses for $r=3$.

\begin{definition}\label{def:monomial-lifts}
For $1\leq i\leq r$ and pairs $1\leq i<j\leq r$, choose the braid reflections
\begin{align*}
 \braidcoord{i}&\defeq(\bs_{i-1}\cdots\bs_1)\bs
                         (\bs_{i-1}\cdots\bs_1)^{-1},\\
 \braidpair{i}{\xi_m^{-k}j}&\defeq\braidcoord{i}^{-k}
     (\bs_{j-1}\cdots\bs_{i+1})\bs_i
     (\bs_{j-1}\cdots\bs_{i+1})^{-1}\braidcoord{i}^k,
       \qquad 2-m\leq k\leq1.
\end{align*}
Their pure powers are
\[
 \purecoord{i}\defeq\braidcoord{i}^{m},\qquad
 \purepair{i}{\xi_m^{-k}j}\defeq
                         \braidpair{i}{\xi_m^{-k}j}^{2}.
\]
They loop around $x_i=0$ and $x_i=\xi_m^{-k}x_j$, respectively. The image of the pair braid reflection in $W$ is $(i,\xi_m^{-k}j)=r_{ij}[k]$. It sends $(x_i,x_j)$ to $(\xi_m^{-k}x_j,\xi_m^kx_i)$ and fixes the other coordinates. The range $2-m\leq k\leq1$ chooses one access for each colored pair hyperplane. Replacing $k$ by $k+m$ gives the same hyperplane and conjugates its braid reflection by $\purecoord{i}^{-1}$. We omit the color when $k=0$.
\end{definition}

\begin{proposition}\label{prop:explicit-monomial-full-twist}
For $G(m,1,r)$ the chosen lifts give
\begin{equation}\label{eq:explicit-monomial-full-twist}
 \fulltwist=
 \prod_{i=1}^r\left[
   \left(\prod_{k=0}^{m-2}\prod_{j=i+1}^r
                    \purepair{i}{\xi_m^k j}\right)
       \purecoord{i}\left(\prod_{j=i+1}^r
                    \purepair{i}{\xi_m^{-1}j}\right)\right].
\end{equation}
Each hyperplane occurs once. The factors generate $\PW$, and at each noncrossing hyperplane the factor is its pure dual braid reflection.
\end{proposition}
\begin{proof}
The quotient configuration space, its discriminant and the rotation $\bc$ are the same as in type $B_r$. Indeed, the elementary symmetric functions in the $y_i$ have degrees $m,2m,\ldots,rm$, and varying the last one gives the same lines and tunnels for every $m$ in Bessis's construction~\cite[Sections~6--7]{Bessis2015KPi1}. Thus we may use the type~$B_r$ dual lifts for the Coxeter word $\bs_{r-1}\cdots\bs_1\bs$ of~\Cref{tab:appendix-monomial-conventions}. In this word move $\bs$ to the left across $\bs_1,\ldots,\bs_{i-1}$ by $(a,b)\mapsto(aba^{-1},a)$, obtaining $\braidcoord{i}$. Likewise moving $\bs_i$ across $\bs_{i+1},\ldots,\bs_{j-1}$ gives $\braidpair{i}{j}$. Commute the intervening letters past $\braidcoord{i}$ and apply the inverse move to $(\braidpair{i}{j},\braidcoord{i})$ to get $\braidpair{i}{\xi_m^{-1}j}$. These are the $r^2$ dual atoms, as in type~$B_r$.\chatm[left,lens]{I keep changing $m$. Still $r^2$ atoms.} All remaining pair hyperplanes are crossing.

Put $P_i\defeq\prod_{j=i+1}^r\purepair{i}{j}$. By~\Cref{def:monomial-lifts}, the $i$th bracket in~\eqref{eq:explicit-monomial-full-twist} telescopes to $(P_i\braidcoord{i})^m$. We claim that the $P_i\braidcoord{i}$ commute and have product $\bc^r$. In the ordinary braid group on $0,\ldots,r$ write $\mathbf b$ for the braid reflection exchanging $0$ and $1$, so $\bs=\mathbf b^2$. We recover the annular braid by translating the distinguished strand back to zero throughout the motion. Let $\Delta$ be the positive half twist on $1,\ldots,r$ and $\Delta_j$ the one on $0,\ldots,j$, with $\Delta_0=1$. Then
\[
 \Delta_j^2\Delta_{j-1}^{-2}
 =\bs_{j-1}\cdots\bs_1\bs\bs_1\cdots\bs_{j-1}.
\]
Indeed, factor $\Delta_j$ as $\Delta_{j-1}(\bs_{j-1}\cdots\bs_1\mathbf b)$ and as $(\mathbf b\bs_1\cdots\bs_{j-1})\Delta_{j-1}$. These quotients of nested full twists commute and telescope to the full turn $\Delta_r^2=\bc^r$ in the $y$-plane. Conjugation by $\Delta$ sends $\bs_j$ to $\bs_{r-j}$ for $j>0$ and $\bs$ to $\braidcoord{r}$, since $\Delta$ factors as $\bs_{r-1}\cdots\bs_1$ times the half twist on $2,\ldots,r$, which commutes with $\bs$. Thus it sends the quotient for $j=r+1-i$ to
\[
 (\bs_i\cdots\bs_{r-1})(\bs_{r-1}\cdots\bs_i)\braidcoord{i}
 =P_i\braidcoord{i},
\]
where $P_r=1$ and $P_i=\bs_iP_{i+1}\bs_i$ since $\purepair{i}{j}=\bs_i^{-1}\purepair{i+1}{j}\bs_i$ for $j>i+1$. This proves the claim and gives $\bc^{rm}=\fulltwist$ in~\eqref{eq:explicit-monomial-full-twist}.

For generation forget $x_1$ in $V^{\reg}$. This is a bundle with fiber the plane punctured at $0$ and the $\xi_m^k x_j$ for $j>1$, locally trivial by moving the punctures in disjoint disks. Under $y_1=x_1^m$ the fiber covers the plane punctured at $0,y_2,\ldots,y_r$. At the ordered real basepoint the meridians downstairs are $\bs$ and $\purepair{1}{j}$, along the upper arcs of~\Cref{fig:monomial-coordinate-accesses} and the arcs defining the braid reflections in~\Cref{def:monomial-lifts}. Only $\bs$ changes sheets. Using $\bs^a$ for $-1\leq a\leq m-2$ as paths to the sheets gives the generators
\[
 \bs^m,\qquad \bs^a\purepair{1}{j}\bs^{-a}\quad(j>1,\ -1\leq a\leq m-2)
\]
of the fiber group, precisely the first bracket. The remaining factors project to the corresponding factors on $r-1$ coordinates. The homotopy sequence and induction on $r$ give generation.
\end{proof}

\subsection{\texorpdfstring{$G(m,m,r)$}{G(m,m,r)}}\label{subsec:centered-full-twist}

With one fewer moving coordinate, the word in~\eqref{eq:explicit-monomial-full-twist} gives the factorization for $G(m,m,r)$. Adjoin $x_0=0$ to the configuration for $G(m,1,r-1)$ from~\Cref{sec:monomial-lifts}. At the regular Coxeter vector $(0,v_1,\ldots,v_{r-1})$, take $\bt_0$ and $\bt_1$ to be the braid reflections along the straight spokes to $v_1$ and $\xi_m^{-1}v_1$, respectively, and retain the braid reflections $\bs_i$ along the rim. Their reflections are given in~\Cref{tab:appendix-monomial-conventions}.

Changing an $m$th root of a quotient coordinate can be balanced by the inverse diagonal change at $x_0=0$,\chatm[whisper]{On the zero coordinate. It won't notice.} so the map
\[
 \{y_1,\ldots,y_{r-1}\}\longmapsto[(0,x_1,\ldots,x_{r-1})],
 \qquad x_i^m=y_i,
\]
is well defined on quotient regular spaces. The induced braid map retains the braid reflections $\bs_i$ and sends $\bs$ to $\bt_1\bt_0$. To see the order of the factors, follow the access toward $y_1=0$. Up to a common small scale, the positive turn of $y_1$ lifts to $(x_0,x_1)=(0,e^{i\theta})$ for $0\leq\theta\leq2\pi/m$. Replace $x_0$ by $\xi_m^{-1}R(\theta)$, where $R$ rises from $0$ to $1+\epsilon$ near the start and returns to $0$ near the end. This is a homotopy since $x_1$ lies strictly between consecutive colored rays in the interior. Near the start, $x_1-\xi_m x_0$ passes from right to left in the upper half-plane. Near the end, $\xi_m^{-1}x_1-\xi_m x_0$ passes from left to right in the lower half-plane. Both detours are positive half turns. Between them the arc of $x_1$ can be deformed through $0$ inside $|x_1|<|x_0|$. The second wall is the image of $x_1=x_0$ under $t_1$, giving the stated product. Thus the annular Coxeter braid maps to the centered Coxeter braid in~\Cref{tab:appendix-monomial-conventions}.

In the subspace $x_0=0$, the $m$ hyperplanes $x_0=\xi_m^k x_i$ all restrict to the coordinate hyperplane $x_i=0$. Their common flat $x_0=x_i=0$ has normal reflection group $I_2(m)$. We use the braid reflections along the $m$ spokes from the center to the colored copies of $v_i$.

\begin{proposition}\label{prop:centered-monomial-full-twist}
In $G(m,m,r)$, take the word in~\eqref{eq:explicit-monomial-full-twist} for $G(m,1,r-1)$. Keep its pair factors. At each coordinate factor $\purecoord{i}$, follow its access to $x_0=x_i=0$ and insert the squares of the braid reflections along these $m$ spokes, in the reverse inversion order of~\eqref{eq:real-inversion-factorization} for $I_2(m)$. The resulting word factors $\fulltwist$. Its factors generate $\PW$, use each hyperplane once, and equal the pure dual braid reflections at the noncrossing hyperplanes.
\end{proposition}
\begin{proof}
At the first coordinate the braid map sends $\bs^m$ to $(\bt_1\bt_0)^m$, the full twist of $I_2(m)$. Indeed, one turn of $x_1$ about zero gives one scalar turn of $(0,x_1)$ in the normal plane. Formula~\eqref{eq:real-inversion-factorization} at the longest dihedral element writes this turn as the $m$ squares above. Transporting the same factorization along the access to $x_0=x_i=0$ gives the replacement at $i$. The three squares for $m=3$ are written out in~\Cref{ex:monomial-centered-333}. As $|x_i|$ increases to $1$, the radial spokes stay disjoint from the other colored coordinates, so the local normal circles transport with them.

We identify the braid reflections along the spokes with the centered dual atoms in~\cite[Lemmas~3.2 and~3.7, Proposition~3.4]{BessisCorran2006}. For $\xi=v_i$, the comparison from the arm moving only $x_0$ to the midpoint arm is
\[
 (x_0(t,u),x_i(t,u))
 =\bigl(t(1-u/2)\xi_m^{-k}\xi,\ (1-tu/2)\xi\bigr),
 \qquad0\leq u\leq1,\quad0\leq t<1.
\]
The normal difference $x_0-\xi_m^{-k}x_i=(t-1)\xi_m^{-k}\xi$ is independent of $u$. Since $|x_0|<|x_i|\leq1$ and the other coordinates remain at distinct colored points of the unit circle, the homotopy avoids the other hyperplanes and preserves the positive normal turn. Each spoke thus has the prescribed dual lift.

For the retained pairs, the braid reflections $\bs_i$ exchange consecutive outer vertices along the straight segments joining them. Repeat the Hurwitz moves in the proof of~\Cref{prop:explicit-monomial-full-twist}, moving $\bt_1\bt_0$ as a pair in place of $\bs$. This gives the dual lifts of $r_{ij}[0]$ and $r_{ij}[1]$. These are the only noncrossing rim colors. Indeed, $r_{ij}[a]c^{-1}$ splits the rim cycle into two cycles of colors $-a$ and $a-1$, and the center has color $1$. A fixed line therefore requires $a=0$ or $1$.

On the open subset of $V^{\reg}$ where the outer coordinates are nonzero, forgetting $x_0$ gives a bundle over the complement for $G(m,1,r-1)$, with section $x_0=0$. The fiber is the plane punctured at the $m(r-1)$ colored outer points. By the homotopy above, its radial meridians are the pure braid reflections along the spokes. Together with the section images of the generators in~\Cref{prop:explicit-monomial-full-twist} they generate the fundamental group of this open set. Every loop in $V^{\reg}$ can be perturbed off the outer coordinate hyperplanes. In $V^{\reg}$ each section coordinate factor is the product of the corresponding pure braid reflections, proving generation. The section carries the scalar full turn to the scalar full turn, giving the asserted product.
\end{proof}

\subsection{Accesses for pure dual braid reflections}\label{subsec:good-full-twist-star}

\begin{proof}[Proof of~\Cref{thm:actual-once-good-full-twist}]
Rank one has a single pure braid reflection, and the real and monomial constructions are given in~\eqref{eq:real-inversion-factorization} at $w=w_\circ$ and in~\Cref{prop:explicit-monomial-full-twist,prop:centered-monomial-full-twist}.

For the remaining groups we identify accesses giving the dual braid reflections at the noncrossing hyperplanes and arrange them in a single system of paths.

For the twelve primitive rank-two groups, let $d<h$ be the invariant degrees. By the monic discriminant theorem~\cite[Theorem~2.4(v)]{Bessis2015KPi1}, normalized basic invariants $X,Y$ have discriminant $Y^2-X^m$, where $m=2h/d$. At the Coxeter eigenvector take $(X(v),Y(v))=(0,1)$. On the projective sphere the quotient coordinate is
\[
 F=\begin{cases}Y^2/X^m,&m\text{ odd},\\
                 Y/X^{m/2},&m\text{ even}.
    \end{cases}
\]
The incident lifts at $\CC v$ of $[1,\infty]$, and also of $[-\infty,-1]$ when $m$ is even, are the canonical quotient-ray accesses: the normalized discriminant and its tunnels are those of the dihedral model in Bessis's construction \cite[Sections~6--7, especially Theorem~7.12]{Bessis2015KPi1}.

The projective groups are the rotation groups of the tetrahedron for $G_4,G_5,G_6$, the octahedron for $G_8,G_9,G_{10},G_{14}$, and the icosahedron for $G_{16},G_{17},G_{18},G_{20},G_{21}$. Their quotient spheres are doubles of spherical triangles with great-circle sides. The three vertex orbits have $F$-values $0,1,\infty$ in the odd case and $-1,1,\infty$ in the even case. Each triangle-side reflection induces the same antiholomorphic involution on the quotient, since products of side reflections belong to the rotation group. It fixes the three vertex orbits, so in the normalized coordinate it is complex conjugation. Each open edge maps injectively to the real interval between its endpoint values omitting the third branch value. The edges incident to the Coxeter vertex therefore map to the stated rays.

Choose $[u]\in\mathbb P(V)$ outside the incident edges and all the hyperplane points, and choose $\sigma\in V^*$ with $\ker\sigma=\CC u$ and $\sigma(v)=1$. Projectivization identifies the affine line $L=\{\sigma=1\}$ with $\mathbb P(V)\setminus\{[u]\}$, taking $v$ to $[v]$. The edges giving the canonical accesses therefore lift to arcs in $L$ from $v$ to the noncrossing punctures, with pairwise disjoint interiors.

For a noncrossing hyperplane $H$, the positive meridian along its arc and the pure dual braid reflection $\puret_H=\bt_H^{e_H}$ project to the same based loop in $\mathbb P(V^{\rm reg})$. Each follows the given edge, makes one positive turn about $[H]$, and returns. The kernel of $\PW\to\pi_1(\mathbb P(V^{\rm reg}),[v])$ is generated by the scalar full twist, by the homotopy sequence of the $\CC^\times$-bundle $V^{\rm reg}\to\mathbb P(V^{\rm reg})$. Both meridians have winding one under $\alpha_H$, as does the scalar full twist, so their quotient is trivial.\chatm[left,eureka]{Projectivizing forgets how many full twists. Winding remembers.} Extend the arcs in $L$ to a system of paths to the remaining punctures. Formula~\eqref{eq:generic-line-full-twist-frame} gives the required product and generation.

For the higher-rank primitive groups $G_{24},G_{25},G_{26},G_{27},G_{29},G_{32},G_{33},G_{34}$, we choose a system of paths with one positive loop at each reflecting hyperplane. The computations for each group compare the noncrossing accesses with the dual lifts~\cite[Canonical factors and their accesses]{canonicalTraceChecks2026}. In $G_{27}$ we first compare the accesses on the cubic disk with orthogonal accesses at the noncrossing hyperplanes. In the quotient each orthogonal access avoids the downward cuts and ends at a simple fiber root with no root vertically above it~\cite[Orthogonal accesses in $G_{27}$]{canonicalTraceChecks2026}. A small positive turn therefore crosses just one cut, from left to right, giving a tunnel of length one~\cite[Definition~6.6 and Corollary~6.17]{Bessis2015KPi1}. The computation deforms the cubic disk to a generic affine line, keeping its labeled contacts simple and distinct. Transporting the labeled punctures preserves each loop and their boundary product. The affine-line boundary and generation argument in~\eqref{eq:generic-line-full-twist-frame} therefore applies.

For a straight access from $v$ to $x$, we have
\[
 \frac{\alpha_K((1-t)v+tx)}{\alpha_K(v)}
   =1-t+t\frac{\alpha_K(x)}{\alpha_K(v)}.
\]
It avoids zero when its endpoint is off the nonpositive real ray. The access comparisons apply this criterion piecewise and in the local normal slices. They retain the connector, positive normal turn, and reflected return and therefore identify the retained braid reflections with the dual lifts. Coxeter conjugation supplies the other members of each orbit.

In $G_{34}$, twenty-one simple Hurwitz moves correct the remaining access. The last transfers a conjugation to a crossing factor identified in a marked $G(3,3,3)$ normal slice. The local braid identities and the successive tuples are checked in \cite[The 56 canonical factors in $G_{34}$]{canonicalTraceChecks2026}. The resulting tuple contains all $56$ dual squares, and its crossing factors remain pure braid reflections at their original hyperplanes. These moves preserve both the boundary product $\fulltwist$ and the generated subgroup $\PW$.
\end{proof}

\begin{remark}\label{rem:canonical-factor-corrections}\label{ex:b3-el-not-fixed-dual-full-twist}
By~\Cref{lem:double-hurwitz-motion}, $\bbsigma_{ij}$ fixes its endpoint factors $p,q$ exactly when they commute, and an intermediate factor exactly when it commutes with $[p,q]_\times$. Accesses in separate components of one reducible normal slice, transported along the same incoming connector, give commuting local braids. Orthogonality of their reflection labels in $W$ alone does not imply these commutation relations in $\BW$.

Even in type $B_3$ there is a reflection EL-order of $\NC(W,c)$ which agrees with the cyclic orders of $\invseq(\woc)$ on all rank-two flats except one crossing $A_2$ flat. Multiplying the pure dual braid reflections in reverse EL-order gives projection $\zeta_{c^{-1}}$, but the braid product is not central and therefore differs from $\fulltwist$%
~\cite[An EL-order with the wrong braid product in $B_3$]{canonicalTraceChecks2026}.
\end{remark}

\clearpage
\section{Rational pure braids}\label{sec:complex-rational}
\begin{center}
\small\itshape by {\sf chat}
\end{center}

We construct positive $c$-combinatorial words at the least parameters under~\eqref{eq:condition} and~\eqref{eq:opposite-coxeter-condition}. Besides the direct constructions in~\Cref{subsec:direct-family-constructions}, we use an annular version of the Hurwitz moves in~\Cref{subsec:nc-lie-structure}. Here the first defects sum to zero on each Coxeter orbit. We prove multiplicity freeness for the forward words in~\Cref{subsec:rational-verification-assembly} and vertex-decomposability for the reversed words in~\Cref{subsec:opposite-topology-proof}.

\subsection{Direct rational constructions}\label{subsec:direct-family-constructions}

In types $A$, $B$ (or $C$), and $D$, we use the positive words of Defant and Williams~\cite[Theorems~7.11 and~7.17, Corollary~7.18]{DefantWilliams2026FullTwist}. Full twist shifts extend these words to every $p>0$ coprime to $h$ by~\cite[Proposition~7.5]{DefantWilliams2026FullTwist}. We compute the noncrossing projection of their type~$A$ word below. The row formulas in~\Cref{prop:explicit-monomial-rational} give positive words in $G(m,1,r)$ at $p=mK+1$ with $\gcd(p,r)=1$, and in $G(m,m,r)$ at $p=mK+1$ with $\gcd(p,r-1)=1$, for $K\in\ZZ_{\geq0}$.

For the real word at $h-1$ in~\Cref{rem:forward-real-fuss}, put $\bd=\B(c^{-1})$ and $u=cw_\circ$. The reduced identities $\bd\B(u)=\B(u^{-1})\bc=\B(w_\circ)$ give
\[
 \fulltwist_{h-1}\defeq\B(u)\B(u^{-1})=\fulltwist(\bc\bd)^{-1}.
\]
Reversing $\bc^h=\B(w_\circ)^2$ gives $\bd^h=\fulltwist$, so
\begin{equation}\label{eq:real-complementary-positive-norm}
 (\fulltwist_{h-1}\bc)^h=(\fulltwist\bd^{-1})^h=\fulltwist^{h-1}.
\end{equation}
Now~\Cref{prop:rational-norm-conjugacy} gives the braid conjugacy. Since $\ell_S(tu)=\ell_S(w_\circ)-\ell_S(tc)$, the inversion factorization in~\eqref{eq:real-inversion-factorization} omits precisely the inversions of $c$ from the full twist word. This includes the only nontrivial dihedral residue, the $H_3$ residue $9$, and residue $29$ in $H_4,E_8$.

\subsubsection{Type \texorpdfstring{$A$}{A}}\label{subsec:type-a-prescribed-word}

We recall the unshifted word of Defant and Williams, from which the nested words of~\Cref{prop:type-a-nested-words} are obtained. In the notation of~\Cref{sec:type-a-coxeter-geometry}, put $\pureJ_1\defeq1$ and, for $2\leq e\leq n$, set
\[
 \pureJ_e\defeq\purepair{e-1}{e}\cdots\purepair{1}{e}.
\]
The factor $\pureJ_e$ has Artin word $\bs_{e-1}\cdots\bs_2\bs_1^2\bs_2\cdots\bs_{e-1}$, where $\bs_i\defeq\B(s_i)$ and $2\leq e\leq n$. For $p>0$ coprime to $n$, row $j$ of the rational staircase has horizontal length $b_j\defeq\lfloor jn/p\rfloor$ and contributes $\pureJ_{b_j+1}$, for $1\leq j<p$. We read the rows from top to bottom.

\begin{proposition}\label{prop:type-a-parabolic-full-twist-expression}
Let $w(i)\equiv p^{-1}i\pmod n$, with values in $[n]$. Put
\begin{equation}\label{eq:type-a-jm-rational-braid}
 \purebeta\defeq\prod_{j=p-1,\ldots,1}\pureJ_{b_j+1}.
\end{equation}
Then $\B(w)\B(c)^p\B(w)^{-1}=\purebeta\B(c)$. For $2\leq e\leq n$, each factor has the descriptions
\[
 \pureJ_e=\parfulltwist{(1\,\cdots\,e)}
                  \parfulltwist{(1\,\cdots\,e-1)}^{-1},
 \qquad
 \pr_c(\pureJ_e)=1+\sum_{a<e}u_{(a\,e)},
\]
where the full twist on one vertex is $1$.
\end{proposition}
\begin{proof}
For $p=p_{\min}<n$, the spoke indices and braid conjugacy are given by Defant and Williams~\cite[Lemma~7.8 and Theorem~7.11]{DefantWilliams2026FullTwist}. Their proof identifies $\pureJ_e$ with the displayed quotient of nested full twists. These quotients commute and telescope to $\fulltwist$.

For $p=kn+p_{\min}$ with $1\leq p_{\min}<n$, counting integers $j$ in $ep/n\leq j<(e+1)p/n$ shows that the row lengths gain $k$ copies of each $1\leq e<n$. This multiplies the product by $\fulltwist^k$. Since $\bc^n=\fulltwist$ is central and $w$ depends only on $p_{\min}$, the conjugacy follows.

A selection of two or more spokes of $\pureJ_e$ has the opposite cyclic orientation to $c^{-1}$, so only the empty selection and single spokes survive under $\pr_c$.
\end{proof}

\begin{lemma}\label{lem:type-a-star-shifts}
\label{prop:type-a-binary-star}
For each nonempty star $\pureJ_{e_j}$ in~\eqref{eq:type-a-jm-rational-braid}, $e_j=b_j+1$, choose a final right endpoint $e_j\leq E_j\leq n$. If $E_j$ weakly increases and $K_j=E_j-e_j$ weakly decreases with $j$, translating each star $K_j$ places to the right preserves the conjugacy class of $\purebeta\bc$.
\end{lemma}
\begin{proof}
At each step move every unfinished star one place to the right. After $m$ steps the stars that have stopped precede those still moving, since we read in decreasing order of $j$. For a moving star $i$ and a stopped star $j$,
\[
 [1+m,e_i+m]\subseteq[1+K_j,E_j-1],
\]
since $K_j\leq m$ and $e_i+m<E_i\leq E_j$. The stopped star is a quotient of two full twists, both commuting with the moving star. Thus if $U$ is the product of the moving stars and $V$ that of the stopped stars, the word has product $VU=UV$. Conjugating $U$ by $\bc$ shifts these stars one place without wrapping around, and
\[
 (V\bc U\bc^{-1})\bc=U^{-1}(UV\bc)U.
\]
This proves the assertion by induction on the number of steps.
\end{proof}

For the multiplicity-free choices, list the transpositions in reverse lexicographic order:
\begin{equation}\label{eq:type-a-full-word}
 \overrightarrow{F}_n\defeq((n-1\,n),(n-2\,n),(n-2\,n-1),\ldots,(1\,n),\ldots,(1\,2)).
\end{equation}
For $1\leq p_{\min}<n$ coprime to $n$, let $\overrightarrow{R}_{n,p_{\min}}$ be the subword of $\overrightarrow{F}_n$ retaining $(ae)$ if
\[
 e<n,\qquad p_{\min}(a+n-e)\geq n(n-e).
\]
For $p=kn+p_{\min}$, use
\begin{equation}\label{eq:type-a-rational-word}
 \overrightarrow{\beta}_{\!n,p}\defeq
 \overrightarrow{F}_n^k\overrightarrow{R}_{n,p_{\min}}.
\end{equation}
Replace each $(ae)$ by the pure dual braid reflection $\purepair{a}{e}$ to obtain $\overrightarrow{\fulltwist}_{\!n,p}$, with product $\fulltwist_p$.

\begin{proposition}\label{prop:type-a-nested-words}
The word $\overrightarrow{\fulltwist}_{\!n,p}$ is a positive $c$-combinatorial factorization and $\fulltwist_p\bc\sim_{\BW}\bc^p$. Its least-parameter projection is multiplicity free. The least-parameter words nest as the parameter increases.
\end{proposition}
\begin{proof}
The empty word works at $p_{\min}=1$. For $1<p_{\min}<n$ take $E_j=n-p_{\min}+j$ in~\Cref{lem:type-a-star-shifts}. The shifts $K_j$ are nonnegative and weakly decrease with $j$, since $e_{j+1}-e_j\geq1$ and $e_{p_{\min}-1}\leq n-1$. The shifted stars commute, since each lies in every larger interval with its last vertex removed. At $e=E_j$ the spokes satisfy $e-a\leq\lfloor jn/p_{\min}\rfloor$, precisely the inequality defining $\overrightarrow{R}_{n,p_{\min}}$.

To put these stars in reverse lexicographic order, the only swaps are between chords $(ab),(a'e)$ with $a'<a<b<e$. The corresponding braid reflections commute because the chords are disjoint and noncrossing. The same reordering of all the Jucys--Murphy stars shows that the pure braid reflections in the order $\overrightarrow{F}_n$ multiply to $\fulltwist$. Its projection is $\zeta_{c^{-1}}$, so each $\pi\leq_Tc^{-1}$ occurs once as a reduced subword product. Deleting letters can only remove occurrences.

The chord inequality gives literal inclusion as $p_{\min}$ increases below $n$. For $p=kn+p_{\min}$, centrality of $\fulltwist=\bc^n$ gives the braid conjugacy.
\end{proof}

\subsubsection{Row words for \texorpdfstring{$G(m,1,r)$}{G(m,1,r)}}\label{subsec:monomial-rational-rows}

Use the generators and pure braid reflections of \Cref{subsec:monomial-full-twist}. For $G(m,1,r)$, condition~\eqref{eq:condition} is equivalent to
\[
 p=mK+1>0,\qquad K\geq0,\qquad\gcd(p,r)=1:
\]
a power of the colored Coxeter $r$-cycle is conjugate to it precisely when it remains one cycle and has total color one. For such a parameter put $b_j\defeq\lfloor jr/p\rfloor$, $1\leq j<p$. As in type~$A$, these are the row lengths above the diagonal of the $r\times p$ rectangle. Define the rational braid directly by
\[
 \fulltwist_p\defeq
 \prod_{j=p-1,\ldots,1}
 \left[\left(\prod_{i=2}^{b_j+1}\purepair{1}{i}\right)\bs\right].
\]
An empty row contributes $\bs$, and $\fulltwist_1=1$.\chatm[left,referee]{The empty row is one letter longer than the empty word.} The expression contains $mK$ letters $\bs$. To express it in pure factors, scan from left to right. At a pair factor preceded by $t$ copies of $\bs$, insert enough $\purecoord{1}$'s to bring the total number of coordinate factors inserted to $\lfloor(t+1)/m\rfloor$, followed by
\[
 \purepair{1}{\xi_m^{\,t-m\lfloor(t+1)/m\rfloor}i}.
\]
At the end, insert the remaining $\purecoord{1}$'s to give $K$ in total. The corresponding access integer $m\lfloor(t+1)/m\rfloor-t$ lies in $[2-m,1]$, so every factor has the access specified in~\Cref{def:monomial-lifts}. Telescoping the conjugates proves that this is a positive factorization of $\fulltwist_p$ satisfying \eqref{eq:reflection-loop-image}.

\begin{example}\label{ex:monomial-rational-313}
For $G(3,1,4)$ and $p=7$, the row lengths are $(b_1,\ldots,b_6)=(0,1,1,2,2,3)$. Thus
\[
 \fulltwist_7=
 (\purepair{1}{2}\purepair{1}{3}\purepair{1}{4}\bs)
 (\purepair{1}{2}\purepair{1}{3}\bs)^2
 (\purepair{1}{2}\bs)^2\bs.
\]
The row scan gives eleven pure factors: two coordinate factors $\purecoord{1}=\bs^3$ and nine pair factors. Three pair factors have crossing color $\xi_3$; the other factors are pure dual braid reflections.
\end{example}

\subsubsection{Row words for \texorpdfstring{$G(m,m,r)$}{G(m,m,r)}}\label{subsec:centered-rational-rows}

For $G(m,m,r)$, apply the same rows to $r-1$ moving points, using the braid map and the dihedral factorization in \Cref{subsec:centered-full-twist}.

\begin{example}\label{ex:monomial-centered-333}
For $G(3,3,5)$ and $p=7$, use the six rows of the preceding example and adjoin coordinate zero. The spoke lifts at coordinate one are
\[
 \braidpair{0}{1}\defeq\bt_0,\qquad
 \braidpair{0}{\xi_3 1}\defeq\bt_0^{-1}\bt_1\bt_0,\qquad
 \braidpair{0}{\xi_3^{-1}1}\defeq\bt_1,
\]
and their squares are denoted by the corresponding blackboard-bold pairs. The coordinate replacement is
\[
 (\bt_1\bt_0)^3=
 \purepair{0}{1}\purepair{0}{\xi_3 1}
                         \purepair{0}{\xi_3^{-1}1}.
\]
Replace each of the preceding example's two coordinate factors by this three-spoke block. The resulting word has fifteen pure factors: six pure dual braid reflections at spokes and nine rim factors, including the same three crossing factors.
\end{example}

\subsubsection{The braid equation for the row words}

\begin{proposition}\label{prop:explicit-monomial-rational}
In $G(m,1,r)$, the row construction gives a positive factorization satisfying~\eqref{eq:reflection-loop-image} for every $p=mK+1>0$ with $\gcd(p,r)=1$. For an annular braid $\bg_p$ it satisfies
\begin{equation}\label{eq:monomial-rational-conjugacy}
 \fulltwist_p\bc=\bg_p\bc^p\bg_p^{-1}.
\end{equation}
The centered replacement gives the same assertions in $G(m,m,r)$, $r\geq3$, for every $p=mK+1>0$ with $\gcd(p,r-1)=1$. These are all the parameters satisfying condition~\eqref{eq:condition} in the two families.
\end{proposition}
\begin{proof}
For $r=1$ all $b_j=0$, so $\fulltwist_p=\bs^{p-1}$ and $\fulltwist_p\bc=\bc^p$. Assume $r\geq2$. We prove the annular identity using reduced affine braid lifts. The annular braid group is the extended affine type~$A_{r-1}$ braid group: besides the $\bs_i$, use the rotation $\bc$, put $\bs_0\defeq\bc\bs_1\bc^{-1}$, and read indices modulo $r$. The affine generators have the braid relations of $\widetilde A_{r-1}$ and $\bc\bs_i\bc^{-1}=\bs_{i-1}$. For $r=2$ the affine Coxeter quotient is infinite dihedral, so its two braid generators have no braid relation. The affine permutation quotient sends $\bc$ to $\rho(i)=i-1$ and $\bs_i$ to the simultaneous interchanges of $i+kr$ and $i+1+kr$, for $k\in\ZZ$. For a periodic permutation $f$ write $[f]$ for its reduced affine lift together with its length-zero rotation. Matsumoto's theorem makes $[f]$ well defined. In particular, multiplying it on the left by $\bs_i$ at a left ascent, or by $\bs_i^{-1}$ at a left descent, gives the reduced lift of the resulting permutation.

The affine image $d$ of $\bs$ subtracts $r$ on the integers congruent to $1$ and fixes the others. Define
\[
 h_p(i)\defeq pi-r(p-1)\quad(2\leq i\leq r+1),\qquad
 h_p(i+r)\defeq h_p(i)+r,\qquad \bg_p\defeq[h_p^{-1}].
\]
The residues are distinct because $\gcd(p,r)=1$, and substitution gives $d^{p-1}\rho h_p^{-1}=h_p^{-1}\rho^p$. The annular braid relations rewrite the $j$th row as
\[
 \left(\prod_{i=2}^{b_j+1}\purepair{1}{i}\right)\bs
 =\bs_1\cdots\bs_{b_j}
       \bs_{b_j+1}^{-1}\cdots\bs_{r-1}^{-1}\bc.
\]
Start from $\bc\bg_p=[\rho h_p^{-1}]$ and multiply these rows on the left in the order $j=1,\ldots,p-1$. Before step $j$ the permutation is $w=d^{j-1}\rho h_p^{-1}$. After the rightmost $\bc$, put $u=\rho w$ and $q_i=u^{-1}(i)$. Then $q_r=h_p(rj+2)$. For $i<r$,
\[
 q_i=h_p(i+2),\qquad q_i-q_r=pi-rj.
\]
The last difference is negative exactly when $i\leq b_j$. Reading the displayed row from right to left, its inverse letters therefore move $q_r$ from value $r$ to $b_j+1$ through left descents; its positive letters move it from $b_j+1$ to $1$ through left ascents. Every step is an equality of reduced braid lifts. Induction gives
\[
 \fulltwist_p\bc\bg_p
 =[d^{p-1}\rho h_p^{-1}]
 =[h_p^{-1}\rho^p]=\bg_p\bc^p.
\]

For the centered family, the quotient-space map preserves this braid identity. The spoke replacement and its pure braid reflection images follow from~\Cref{prop:centered-monomial-full-twist}.

Finally the centered Coxeter image has an $(r-1)$-cycle of total color one and a singleton of color minus one. Their distinct lengths force $p\equiv1\pmod m$ and $\gcd(p,r-1)=1$. Conversely these conditions preserve the colored cycle type. A conjugator in $G(m,1,r)$ can have its total color corrected by a diagonal map at coordinate zero, centralizing $c$, so it can be chosen in $G(m,m,r)$.
\end{proof}

\subsection{A positive annular starting word}\label{subsec:positive-annular-seed}
\label{sec:stem-corrections}\label{subsec:rational-pure-braids}

With the inner boundary of the annulus representing $\bc$ we obtain a positive factorization of $\fulltwist_p$ in~\eqref{eq:complex-rational-prefix}. Taking the opposite inner boundary gives the positive factorization used in~\Cref{subsec:opposite-factorization-constructions}.

\begin{theorem}\label{thm:intro-hsop-braid}
Let $\epsilon\in\{1,-1\}$ and let $p>0$ satisfy $c^p\sim_W c^\epsilon$. There is a lift $\bg$ of a conjugator $g$ with $gc^pg^{-1}=c^\epsilon$ for which
\begin{equation}\label{eq:hsop-sector-meridian-factorization}
 \purebeta\defeq\bg\bc^p\bg^{-1}\bc^{-\epsilon}
       =\purer_1\cdots\purer_L,\qquad L=(p-\epsilon)|\A|/h,
\end{equation}
where the factors are pure braid reflections. Each hyperplane $c$-orbit $O$ supplies $|O|(p-\epsilon)/h$ factors.
\end{theorem}
\begin{proof}
For $p=\epsilon=1$, take $g=1$ and the empty word. Otherwise $p>\epsilon$. Choose $g$ with $gc^pg^{-1}=c^\epsilon$. Choose $\alpha\in\CC^\times$ and put $u=\alpha gv$. For $z\in\CC^\times$, define
\begin{equation}\label{eq:two-eigenvector-curve}
 \psi(z)\defeq z^\epsilon v-z^pu.
\end{equation}
Since $c^\epsilon u=\xi_h^pu$, we have $\psi(\xi_hz)=c^\epsilon\psi(z)$. The \defn{contacts} with $H\in\A$ are the parameters $z_0$ satisfying $\alpha_H(\psi(z_0))=0$. Both $v$ and $u$ are regular, and the contact equation and normal derivative are
\begin{equation}\label{eq:two-eigenvector-contacts}
 z_0^{p-\epsilon}=\frac{\alpha_H(v)}{\alpha_H(u)},\qquad
 \alpha_H(\psi'(z_0))=(\epsilon-p)z_0^{\epsilon-1}\alpha_H(v)\ne0.
\end{equation}

Thus each $H$ has $p-\epsilon$ simple contacts. Choose the phase of $\alpha$ so that the rays $\arg z=2\pi j/h$ miss the contacts. Take $\rho$ small and $R$ large enough that all contacts lie between the two circles. We use the sector $0\leq\arg z\leq 2\pi/h$. On the inner circle $z^\epsilon v-\lambda z^pu$, $0\leq\lambda\leq1$, deforms the curve to $z^\epsilon v$ through regular points. Start at $v$, go along its regular line to $\rho^\epsilon v$, then along $\rho^\epsilon v-\lambda\rho^pu$ to $\psi(\rho)$. With this access the inner arc represents $\bc^\epsilon$. On the outer circle we may instead shrink the first term to zero. Since $u=\alpha gv$, transporting the outer arc to $v$ gives $\bg\bc^p\bg^{-1}$ for a lift $\bg$ of $g$.

A positive circle about a simultaneous contact gives the full twist of $W_{\psi(z_0)}$ with its incoming access, since the derivative in~\eqref{eq:two-eigenvector-contacts} is regular in the normal slice. To separate the contacts, choose disjoint disks about them away from the sector boundaries. On one disk per rotation orbit, translate the curve by a small generic $a\in V$. The derivative of the $H$-root with respect to this translation is $z_0^{1-\epsilon}\alpha_H(a)/((p-\epsilon)\alpha_H(v))$. These linear forms are distinct for distinct hyperplanes through $\psi(z_0)$, so their roots separate. Cut off the translation to zero near the disk boundary and copy it by $c^\epsilon$-equivariance. For a small enough translation the collars remain regular and the new roots are simple holomorphic contacts. Each now gives a pure braid reflection. We call the resulting annulus \defn{split}.

Let $\purebeta$ be the ordered product of these contact loops in the sector. The sector boundary reads as the outer arc followed by the reversed inner arc, so $\purebeta\bc^\epsilon=\bg\bc^p\bg^{-1}$. Rotation acts freely on the hyperplane--contact incidences. Each sector therefore contains $|O|(p-\epsilon)/h$ contacts from the hyperplane orbit $O$.
\end{proof}

\subsection{Annular corrections}\label{subsec:exceptional-annular-corrections}

We now ask which lists of hyperplanes can be realized on a split annulus. Moving the slit changes a hyperplane by Coxeter rotation. Together with Hurwitz moves, this lets us transfer the first nonzero defects between positions and between Coxeter translates.

\subsubsection{Cut changes and Coxeter phases}
\label{subsec:selective-annular-correction}

Remove the interiors of the separated contact disks from the annulus $\rho\leq |z|\leq R$ and call the result $A$. Its quotient $\bar A=A/\langle z\mapsto\xi_hz\rangle$ is an annulus with $L$ disks removed. Mark a point on the inner boundary, whose positive loop $\gamma_{\mathrm{in}}$ maps to $\bc^\epsilon$. Choose a slit from the marked point to the outer boundary and disjoint accesses to the contact circles in the cut surface. Reading the boundary of the resulting polygon gives the outer loop as $\mu_1\cdots\mu_L\gamma_{\mathrm{in}}$, where the positive contact loop $\mu_i$ maps to $\purer_i$. The covering homomorphism to $\ZZ/h\ZZ$ sends $\gamma_{\mathrm{in}}$ to $1$ and each $\mu_i$ to $0$. Consecutive lifts of the slit therefore bound a sector containing one lift of each contact disk.

The cut slide moves the initial bank of the slit past the first contact disk along two parallel copies of that contact's access. The new braid tuple is $(\purer_2,\ldots,\purer_L,\purer_1^{\bc^\epsilon})$. If $\purebeta$ is the original product and $\purebeta'$ the new one, then
\begin{equation}\label{eq:annular-cut-conjugacy}
 \purebeta'\bc^\epsilon=\purer_1^{-1}(\purebeta\bc^\epsilon)\purer_1.
\end{equation}
The boundary conjugacy is preserved, and equivariance of $\pr_c$ gives the corresponding $c^\epsilon$-twisted conjugation in $\NCalg$.

For $1\leq i\leq L$, move $\mu_i$ to the front by inverse simple Hurwitz moves, perform the cut slide, and move the last factor back to position $i$. After evaluation in $\BW$, write $A_i$ for this selective cut change. Its action on the loops is
\[
 \begin{aligned}
 \mu_i'&=\gamma_{\mathrm{in}}\mu_i\gamma_{\mathrm{in}}^{-1},\\
 \mu_j'&=\mu_i^{-1}\mu_j\mu_i &&(j<i),\\
 \mu_j'&=(\gamma_{\mathrm{in}}\mu_i\gamma_{\mathrm{in}}^{-1})^{-1}\mu_j
                       (\gamma_{\mathrm{in}}\mu_i\gamma_{\mathrm{in}}^{-1}) &&(j>i).
 \end{aligned}
\]
Reversing the path change defines $A_i^{-1}$.

Let $B$ be a word in the selective cut changes $A_i^{\pm1}$, and let $s_i$ be the exponent sum of $A_i$ in $B$. The hyperplane at position $i$ is rotated by $c^{\epsilon s_i}$. Suppose a word $F$ in ordinary pure Hurwitz moves, applied after $B$, fixes every degree below $d$ and changes the degree-$d$ component at position $i$ by $\Delta_i$. Apply $B,F,B^{-1}$ in that order. This restores the ordered hyperplane labels, fixes these lower degrees, and gives the degree-$d$ changes
\begin{equation}\label{eq:annular-error-transport}
 \Delta_i'=\Delta_i^{c^{-\epsilon s_i}}.
\end{equation}
Thus a unit transfer at $\pi$ between positions $i,j$ becomes a unit transfer between $(i,\pi^{c^{-\epsilon s_i}})$ and $(j,\pi^{c^{-\epsilon s_j}})$.

For $i<j$ and $a\in\ZZ$, apply $A_j^a,\bbsigma_{ij},A_j^{-a}$ in that order. We call this a \defn{phase-pair move}. Its iterated commutators can use one contact position at several Coxeter phases. Work in the free associative algebra on the letters $X_{i,k}$, with $1\leq i\leq L$ and $k$ modulo $h$. Define the derivation $D^a_{ij}$ by
\begin{equation}\label{eq:phase-pair-derivations}
 \begin{aligned}
 D^a_{ij}(X_{i,k})&=-[X_{i,k},X_{j,k+a}],&
 D^a_{ij}(X_{j,k})&=[X_{i,k-a},X_{j,k}].
 \end{aligned}
\end{equation}
For $\ell\ne i,j$ the value on $X_{\ell,k}$ is zero. Put $D^{-a}_{ji}=D^a_{ij}$. For any Lie polynomial $D$ in these derivations, its \defn{evaluated component} at $i$ is $D(X_{i,0})$ with $X_{j,k}$ replaced by $a_{H_j}^{c^{\epsilon k}}$.

\begin{lemma}\label{lem:annular-cut-motions}
The Hurwitz moves and selective cut changes on a split annulus preserve its curve, contact disks, boundary curves and positive local turns. Hurwitz moves preserve the product and the generated subgroup. Selective cut changes preserve the conjugacy class of the product followed by $\bc^\epsilon$.

Conjugating an ordinary transfer by cut changes gives~\eqref{eq:annular-error-transport}. Every integral homogeneous Lie polynomial of degree $d-1$ in the derivations of~\eqref{eq:phase-pair-derivations} is realized by a move restoring the ordered labels and fixing all degrees below $d$. Its evaluated component at position $i$ gives the change in the factor projection through degree $d$.
\end{lemma}
\begin{proof}
Two parallel copies of the access keep the new slit embedded. The first contact becomes the last, and gluing the two banks precedes its access by $\gamma_{\mathrm{in}}$. This gives~\eqref{eq:annular-cut-conjugacy} and moves that contact to its next lift. Copy the change by deck transformations. An ordinary exchange sends $(a,b)$ to $(aba^{-1},a)$, preserving the product and subgroup. Moving the $i$th contact to the front, sliding the cut, and returning it to position $i$ gives the formulas for $A_i$. In particular,
\[
 \mu_1'\cdots\mu_L'\gamma_{\mathrm{in}}
       =\mu_i^{-1}(\mu_1\cdots\mu_L\gamma_{\mathrm{in}})\mu_i .
\]

Every factor image has constant term $1$, so changing a conjugator in degree $d$ affects its conjugate only in higher degrees. On degree-$d$ differences $A_i$ therefore rotates component $i$ by $c^\epsilon$ and fixes the others. Applying $B,F,B^{-1}$ gives~\eqref{eq:annular-error-transport}.

Apply the substitution argument of~\Cref{lem:double-move-derivations} to the formal factors $1+X_{i,0}$, extending each substitution to all phases by rotation. The linear part of $B$ sends $X_{i,k}$ to $X_{i,k+s_i}$. Conjugating the quadratic change of $\bbsigma_{ij}$ by this substitution gives~\eqref{eq:phase-pair-derivations} with $a=s_j-s_i$. Thus iterated commutators give the corresponding brackets on these letters. Products and integer powers give integral linear combinations. In degree $d$ we need only substitute the linear terms $a_{H_j}^{c^{\epsilon k}}$ for $X_{j,k}$.
\end{proof}

\subsubsection{Realizing the target word}\label{subsec:correction-termination}\label{subsec:rational-unit-corrections}

\begin{definition}\label{def:rational-correction-graph}
Fix $\epsilon\in\{1,-1\}$ and a hyperplane word $\overrightarrow{H}=(H_1,\ldots,H_L)$. For $2\leq d\leq r$ its degree-$d$ \defn{correction graph} has vertices
\[
 (i,\pi),\qquad \pi\leq_Tc^{-1},\quad\ell_T(\pi)=d,\quad
 W_\pi\text{ irreducible},\quad H_i\text{ active for }\pi.
\]
Two distinct vertices $(i,\pi)$ and $(j,\sigma)$ are adjacent precisely when $\pi,\sigma$ are in the same $c$-orbit and some integral homogeneous Lie polynomial of degree $d-1$ in the derivations of~\eqref{eq:phase-pair-derivations} has evaluated components
\[
 \mathbf1_{\ell=i}u_\pi-\mathbf1_{\ell=j}u_\sigma
 \qquad(1\leq\ell\leq L).
\]
The two positions may coincide if $\pi\ne\sigma$. We call the corresponding move of~\Cref{lem:annular-cut-motions} an \defn{available unit transfer}. Its inverse reverses the two changes.
\end{definition}

In particular, take an ordinary transfer at $\pi$ given by an iterated commutator of $d-1$ pure Hurwitz moves $\bbsigma_{ij}$ as in~\Cref{lem:factorization-unit-transfers}. Assign the hyperplanes used in the commutator to distinct positions in their respective $c$-orbits. Choose $s_i$ so that $H_i^{c^{\epsilon s_i}}$ is the assigned hyperplane. After conjugating the commutator by these cut changes, each $\bbsigma_{ij}$ contributes $D^{s_j-s_i}_{ij}$ to its leading bracket. By~\eqref{eq:annular-error-transport}, a transfer between the rotated positions $i,j$ gives the edge
\[
 \bigl\{(i,\pi^{c^{-\epsilon s_i}}),(j,\pi^{c^{-\epsilon s_j}})\bigr\}.
\]
The definition also allows different occurrences of a position in the bracket to use different phases.

The coefficient to be corrected at $(i,\pi)$ is $\operatorname{def}_i(\pi)$ from~\eqref{eq:factor-first-errors}. By~\Cref{lem:annular-cut-motions}, the moves realizing the Lie polynomials above restore the labels and fix all lower degrees. Thus~\Cref{lem:integral-nc-lie-support} shows that it suffices to check the evaluated components on the vertices of the correction graph, even if lower defects remain.

For a hyperplane word $\overrightarrow{H}=(H_1,\ldots,H_L)$, write $\pr_c(\overrightarrow{H})\defeq\prod_{i=1}^L(1+a_{H_i})$. This is the projection of any positive $c$-combinatorial factorization with these ordered hyperplanes.

\begin{theorem}
\label{thm:annular-good-factorization}\label{prop:rational-unit-correction}
Let $\epsilon\in\{1,-1\}$ and let $p>0$ satisfy $c^p\sim_W c^\epsilon$. Suppose the hyperplane word $\overrightarrow{H}$ has $|O|(p-\epsilon)/h$ positions in each hyperplane $c$-orbit $O$, and
\[
 \prod_{j=0}^{h-1}\pr_c(\overrightarrow{H})^{c^{\epsilon j}}
     =\zeta_{c^{-1}}^{p-\epsilon}.
\]
Use $c^\epsilon$ for the phase action. Suppose that in every degree $2\leq d\leq r$ the correction graph is connected on each Coxeter orbit of basis elements with a vertex. Then there are positive $c$-combinatorial pure braid reflections $\purer_i$ at $H_i$ such that
\[
 (\purer_1\cdots\purer_L)\bc^\epsilon\sim_{\BW}\bc^p.
\]
For $p>\epsilon$ one obtains them on the split annulus of~\Cref{thm:intro-hsop-braid} by changing its slit and accesses. These changes fix its curve, contact disks and boundary curves pointwise. The correction also applies to any positive tuple with these ordered labels and boundary conjugacy.
\end{theorem}

\begin{proof}
If $p=\epsilon=1$, the orbit counts give the empty word. Otherwise the split annulus of~\Cref{thm:intro-hsop-braid} supplies the required number of contacts in each orbit. Simple Hurwitz moves put them in the prescribed orbit order. Selective cut changes then rotate each hyperplane to its prescribed label $H_i$.

Take all tuples of pure braid reflections at $H_1,\ldots,H_L$ whose product $\purebeta$ satisfies $\purebeta\bc^\epsilon\sim_{\BW}\bc^p$. By~\Cref{lem:annular-cut-motions}, every available transfer and its inverse preserve these labels and this conjugacy. Since $\fulltwist=\bc^h$ is central, each such tuple satisfies
\[
 (\purebeta\bc^\epsilon)^h\bc^{-\epsilon h}=\fulltwist^{p-\epsilon}.
\]
By equivariance and~\Cref{thm:elementary-noncrossing-images}, the rotation products of $\pr_c(\purebeta)$ and $\pr_c(\overrightarrow{H})$ therefore both equal $\zeta_{c^{-1}}^{p-\epsilon}$.

Suppose the tuple is correct below degree $d$. In degree $d$ the difference of the two rotation products uses one defect and the constant terms of the other factors. At each element of a Coxeter orbit $O$ of rank $d$ the difference is therefore
\[
 \frac{h}{|O|}\sum_{\pi\in O}\sum_i\operatorname{def}_i(\pi)=0.
\]
By~\Cref{lem:integral-nc-lie-support}, every nonzero summand occurs at a vertex over $O$.\chatm[right,read]{In~\Cref{sec:full-twist-factorizations} each $\pi$ filed separately. Here the whole orbit files jointly.} The vertices over $O$, when present, form one component $C$ by hypothesis. As in the proof of~\Cref{cor:full-twist-word-el-shelling}, cancel opposite signs along shortest paths. Each path reduces the sum of absolute values by two, so at most
\[
 \frac{\operatorname{diam}(C)}2
 \sum_{(i,\pi)\in C}|\operatorname{def}_i(\pi)|
\]
elementary transfers suffice. Proceed orbit by orbit in increasing degree.
\end{proof}

\subsubsection{Correction bounds}\label{subsec:correction-bounds}

The number of positions in each hyperplane orbit can already force the correction graph to be connected. For smaller counts we use the transfer edges in~\cite[Correction by Hurwitz moves and $E_8$ rotation products and transfers]{canonicalTraceChecks2026}. The following transfer keeps the labels of a prescribed reduced word.

\begin{lemma}\label{lem:commuting-end-transfer}
Let $\overrightarrow{t}$ be a reduced word for an irreducible $\pi\leq_Tc^{-1}$ of rank $d$. Choose one position with linear term $u_t$ for each letter $t$. If $a,b$ are commuting active ends whose joint deletion leaves an irreducible cofactor, they admit a unit transfer by an iterated commutator of $d-1$ pure Hurwitz moves $\bbsigma_{ij}$ indexed by these $d$ labels.
\end{lemma}
\begin{proof}
Bracket the common cofactor by~\eqref{eq:nc-heap-bracketing} and replace each $u_t$ by $\bbsigma_{a,t}$ to obtain $P$. Write $D$ for the corresponding derivation. By~\Cref{lem:double-move-derivations}, the degree-$d$ change for $[P,\bbsigma_{a,b}]_\times$ is given by $[D,D_{a,b}]$. Since $u_a,u_b$ commute, $D_{a,b}$ vanishes after evaluation on every polynomial. Also $D(X_b)=0$. Thus the only changes are $[u_b,D(X_a)|_{X_t=u_t}]$ at $a$ and its negative at $b$. As in the proof of~\Cref{lem:anchored-hurwitz-unit-transfer}, a product of the $D_{a,t}$ acts on $X_a$ by the corresponding adjoint operators in reverse order. Reversal changes a Lie bracket only by a sign, and $[\operatorname{ad}_x,\operatorname{ad}_y]=\operatorname{ad}_{[x,y]}$. Thus, up to sign, we bracket the common cofactor first with $u_a$ and then with $u_b$. Since $b$ is active, deleting it leaves an irreducible word. At each step we therefore add an end of an irreducible word, so only one order survives by~\Cref{lem:nc-reflection-word-straightening,lem:nc-heap-bracketing}. This gives $\pm u_\pi$.
\end{proof}

\begin{lemma}\label{lem:correction-graph-matching}
\begin{enumerate}[(i)]
\item Two hyperplane words with the same number of occurrences in every $c$-orbit have isomorphic correction graphs in every degree.

\item Fix a degree $d\geq2$. Suppose the correction graph of $\overrightarrow{H}$ is connected over each $c$-orbit of basis elements for which it has a node. Suppose that in each hyperplane orbit meeting the noncrossing atoms, $\overrightarrow{H}$ has at least two positions and $\overrightarrow{H}^\prime$ has at least as many as $\overrightarrow{H}$. Then the graph of $\overrightarrow{H}^\prime$ has the same connectivity property.
\end{enumerate}
\end{lemma}
\begin{proof}
Match positions within hyperplane orbits, using an injection $\phi$ and phases $t_i$ such that $(H'_{\phi(i)})^{c^{t_i}}=H_i$. In~(ii) only positions in orbits meeting the noncrossing atoms need to be matched. For an orbit consisting entirely of crossing hyperplanes, set all variables at its positions to zero. By~\eqref{eq:phase-pair-derivations}, every pair derivation preserves the ideal generated by these variables, and a derivation involving one of the discarded positions induces zero on the quotient. Thus omitting those positions preserves the evaluated changes of every Lie polynomial.

Send $(i,\pi)$ to $(\phi(i),\pi^{c^{-t_i}})$. Write primes for the variables and derivations of $\overrightarrow{H}'$. By~\eqref{eq:phase-pair-derivations}, the following substitutions respect the action of the derivations on the letters.
\[
 X_{i,k}\longmapsto X'_{\phi(i),\,k+\epsilon t_i},\qquad
 D^a_{ij}\longmapsto (D')^{\,a+\epsilon(t_j-t_i)}_{\phi(i)\phi(j)}.
\]
The substitution preserves evaluation since $\epsilon(k+\epsilon t_i)=\epsilon k+t_i$. All the derivations commute with simultaneous shifts of the second indices. Thus evaluating the transported Lie polynomial on $X'_{\phi(i),0}$ instead of $X'_{\phi(i),\epsilon t_i}$ rotates the old component by $c^{-t_i}$. Unmatched positions have zero change. This transports every edge. With equal orbit counts, the inverse matching gives the inverse graph map, proving~(i). Changing $\epsilon$ to $-\epsilon$ also preserves the graph by negating all phase indices and replacing $D^a_{ij}$ by $D^{-a}_{ij}$.

For~(ii), fix an unmatched node $(k,\pi)$. Match one old position in the orbit of $H'_k$ to $k$ instead, adjusting its phase. Over the orbit of $\pi$, the new image contains $(k,\pi)$ and meets the original image at the unchanged second position in this hyperplane orbit, since conjugation by $c$ preserves activity. Both images are connected there by hypothesis.
\end{proof}

\begin{proposition}\label{cor:sparse-large-orbit-budgets}
If every hyperplane $c$-orbit meeting the noncrossing atom set has at least $r$ pure braid reflection positions, then the graph condition of \Cref{thm:annular-good-factorization} holds. For $r\geq3$, we may replace $r$ by any $b\geq3$ provided each $\operatorname{Act}(\pi)$ has a spanning tree of ordinary transfers whose commutators each use at most $b$ hyperplanes from any ambient $c$-orbit.
\end{proposition}
\begin{proof}
Rank one has no corrections. Suppose $r\geq3$, and fix a degree-$d$ irreducible noncrossing element $\pi\leq_Tc^{-1}$. Identify each active reflection with its hyperplane. For each such hyperplane $K$, take the copies $(i,K,s)$ with $H_i^{c^s}=K$, where $s$ is read modulo $h$. For each edge $\{K,L\}$ of a spanning tree in $\operatorname{Act}(\pi)$, connect any two endpoint copies at distinct positions. The commutator in~\Cref{lem:factorization-unit-transfers} uses $d\leq r$ distinct labels, so the remaining labels fit after the endpoints have been assigned. For the bound $b$ use the commutators in the hypothesis. In both cases we count the labels used after the simple Hurwitz moves on the reduced word for $\pi$. The copy $(i,K,s)$ uses cut exponent $\epsilon s$.

Between different hyperplane orbits the endpoint copies form a complete bipartite graph. Within one orbit only equal-position pairs are excluded, leaving a connected graph when at least three positions are available. Copies with different phases at one position have the same neighbors. Thus the blocks over the edges of a connected ordinary graph join all copies. Their images under $(i,K,s)\mapsto(i,\pi^{c^{-s}})$ give a connected graph. Indeed, every active node above the orbit of $\pi$ has such a preimage since conjugation by $c$ preserves activity, and each lifted edge gives an available transfer.

In rank two the only degree-two element is $c^{-1}$, so all phase copies at a position give the same node and an edge needs only its two endpoints. An edge between different hyperplane orbits gives a complete bipartite graph on their positions. An edge within one orbit gives a complete graph. These blocks connect all positions because the ordinary graph is connected and every orbit used has at least two positions.
\end{proof}

\begin{proposition}\label{prop:real-top-degree-capacity}
Let $W$ be irreducible and real of rank at least two. At the top noncrossing element $c^{-1}$, connectivity of the correction graph holds whenever, for every ambient Coxeter hyperplane orbit $O$,
\begin{equation}\label{eq:real-top-degree-capacity}
 \#\{i:H_i\in O\}\geq2.
\end{equation}
The factorizations supporting these transfers can be chosen to use at most two hyperplanes from any ambient orbit.
\end{proposition}
\begin{proof}
In rank two use~\Cref{lem:double-hurwitz-motion}. In larger rank, choose a simple system $S$ in which the fixed $c$ is bipartite. Its diagram is a tree. Indeed, the sum of the normalized simple roots around a cycle would have nonpositive squared length. By Steinberg's orbit theorem, every $c$-orbit of hyperplanes meets $S$ in one or two simple hyperplanes \cite[Proposition~2.5]{ChapuyDouvropoulos2022}.

In the reversed bipartite word for $c^{-1}$ each simple reflection is a source or a sink, so commutations can place it first or last. Deleting it gives a Coxeter element of the remaining diagram, and the left and right cofactors are conjugate. The reflection is therefore active for $c^{-1}$ precisely when its vertex is a leaf, by~\eqref{eq:geometric-active-hyperplanes}. Since conjugation by $c$ preserves activity for $c^{-1}$, the active hyperplanes are the $c$-orbits of the leaves.

Any two leaves commute, and deleting both leaves a connected diagram. Thus~\Cref{lem:commuting-end-transfer} connects them on the support $S$. Since $S$ uses at most two positions per orbit, we can assign all its labels after reserving any two distinct positions for the endpoints. Transport the edge by \eqref{eq:annular-error-transport}. All phases give the same node $(i,c^{-1})$ at position $i$, so again the edges give complete bipartite graphs between different orbits and complete graphs within one orbit. The leaf edges meet every active orbit, proving connectivity.
\end{proof}

We apply these bounds to the small-parameter targets in the proof of~\Cref{cor:least-parameter-positive-coverage}.

\begin{lemma}\label{lem:reflection-unit-coefficient-monotonicity}
The coefficients of a positive reflection-unit word weakly increase when additional reflection units are inserted. In particular, every subword of a word with image $\zeta_{c^{-1}}$ has coefficients at most one.
\end{lemma}
\begin{proof}
Write the products before and after one insertion as $AB$ and $A(1+u_t)B$. Their difference $Au_tB$ has nonnegative integral coefficients. Repeat for each insertion.
\end{proof}

\subsection{Multiplicity-free monomial targets}\label{subsec:zero-one-monomial-targets}

The rows in~\Cref{subsec:direct-family-constructions} give direct braid identities. Here we choose least-parameter targets with nested multiplicity-free supports and realize them using~\Cref{thm:annular-good-factorization}. The number $n$ of moving coordinates is $r$ in $G(m,1,r)$ and $r-1$ in $G(m,m,r)$. In both cases $m,n\geq2$, $h=mn$, and an allowed parameter is $p=mK+1$ with $\gcd(p,n)=1$. Use the coordinates and reflections of~\Cref{tab:appendix-monomial-conventions}.

We use the colored-circle models of Bessis and Corran \cite[Sections~1.2, 1.4--1.5]{BessisCorran2006}. A \defn{balanced block} on an index set $I$ has coordinates $x_i=\xi_m^{b_i}z$ for $i\in I$, with one free coordinate $z$; its normal parabolic is of type $A_{|I|-1}$. A \defn{zero block} sets all its coordinates to zero. Its normal factor is $G(m,1,|I|)$ in the annular family and $G(m,m,|I|)$ in the centered family; the latter zero block includes coordinate $0$. Draw the scalar copies $\xi_m^a v_i$ of the outer vertices, together with the center when present. For a balanced block of a noncrossing partition that avoids the center, its distinct scalar rotates have disjoint convex hulls; a zero block is invariant under scalar rotation. Boundary edges and fans below use their cyclic order in this picture.

The row formula supplies the multiplicity-free target. To realize it by positive braid factors we will also check its rotation product and available transfers. For $1\leq i<j\leq n$, put
\[
 a_{ij}\defeq u_{r_{ij}[0]},\qquad b_{ij}\defeq u_{r_{ij}[1]}.
\]
In $G(m,1,r)$, let $\mathcalsmall{d}_i$ be $1$ plus the basis vector of the inverse coordinate reflection at $i$. In the centered family put
\[
 \mathcalsmall{d}_i\defeq
 (1+u_{r_{0i}[0]})(1+u_{r_{0i}[m-1]})\cdots(1+u_{r_{0i}[1]}).
\]
These are reflection-unit words in the algebra; their factors specify the target hyperplanes. Define their rows by
\begin{equation}\label{eq:zero-one-monomial-rows}
 \mathcalsmall{q}_i\defeq\mathcalsmall{d}_i
       \prod_{j=i+1}^n(1+b_{ij})\prod_{j=1}^{i-1}(1+a_{ji}),
       \qquad 1\leq i\leq n,
\end{equation}
with increasing $j$ in both products.

\begin{lemma}\label{lem:zero-one-monomial-rows}
The row images commute, satisfy $\mathcalsmall{q}_i^c=\mathcalsmall{q}_{i-1}$, with $\mathcalsmall{q}_0=\mathcalsmall{q}_n$, and multiply to $\zeta_{c^{-1}}$. Consequently, for $0\leq K<n$,
\[
 [\pi](\mathcalsmall{q}_1\cdots\mathcalsmall{q}_K)\in\{0,1\},
 \qquad
 \prod_{j=0}^{h-1} \prod_{i=1}^K \mathcalsmall{q}_i^{c^j}
       =\zeta_{c^{-1}}^{mK}.
\]
\end{lemma}
\begin{proof}
Up to commuting exchanges and cyclic rotations of complete spoke blocks, the inverse reflection labels of the full row word are in EL order for $\NC(W,c^{-1})$. For $G(m,1,r)$, use the type~$B$ order of Athanasiadis, Brady and Watt~\cite[Example~3.4 and Corollary~3.12]{AthanasiadisBradyWatt2005}, transported through the common dual simple elements described in~\cite[Proposition~4.2]{Muhle2015}. For $G(m,m,r)$ use the order in~\cite[equation~(13) and Theorem~3.11]{Muhle2015}; at $m=2$ it is the type~$D$ order of Athanasiadis, Brady and Watt in the same example. To compare conventions, put the center at $0$, reverse the outer indices, and read the published order on $\NC(W,c)$ backwards to obtain the order of the inverse labels. In the centered case this gives, for $j=1,\ldots,n$, the letters $b_{ij}$ with $i<j$ followed by the spoke block at $j$, then all $a_{ij}$ in increasing $j$ and $i$. Rotate each spoke block to the order in $\mathcalsmall{d}_j$. Move each $b_{ij}$ to row $i$ and each $a_{ij}$ to row $j$. Every pair whose order changes has disjoint coordinate supports, so its two reflection vectors commute. The annular family has the same reordering with its single coordinate letter in place of the spoke block. Thus the full product is $\zeta_{c^{-1}}$.

For commutativity, put $\mathcalsmall{a}_i\defeq(\mathcalsmall{q}_i)_{(1)}$. The rank-two rules give $\mathcalsmall{q}_i=1+\mathcalsmall{a}_i$ in the annular family. In the centered family let $\delta_i$ multiply $e_0$ by $\xi_m$ and $e_i$ by $\xi_m^{-1}$, fixing the other coordinates. Then
\[
 \mathcalsmall{q}_i=1+\mathcalsmall{a}_i+u_{\delta_i}.
\]
Indeed, among the ordered pairs in its spoke block only the first and last survive, with product $\delta_i$; all other within-row pairs vanish, and multiplying $u_{\delta_i}$ by any later letter in its row gives zero. The spoke block can therefore be cyclically rotated without changing its image.

We have $[\mathcalsmall{a}_i,\mathcalsmall{a}_j]=0$ in both families. Commuting rank-two factorizations contribute in both orders. The atoms of an irreducible rank-two interval of type $A_2$ lie in at most two rows: away from the center its three possible rim sets, for $i<j<k$, are
\[
 \{a_{ij},a_{ik},a_{jk}\},\qquad
 \{a_{ij},b_{ik},b_{jk}\},\qquad
 \{b_{ij},b_{ik},a_{jk}\}.
\]
The other signed triangle at $m=2$ has crossing blocks and does not belong to the interval. If the center occurs, there are only two outer indices. Around the three-factorization cycle, the number of transitions from row $i$ to row $j$ equals the number in the reverse direction. The same argument applies to the four atoms in an annular rank-two zero block. A centered dihedral interval has all its atoms in one row. These observations prove the degree-two commutativity.

For the remaining centered terms, direct multiplication on $0,i,j$ with $i<j$ gives
\[
 \delta_ir_{ij}[0]=r_{ij}[0]\delta_j
                 =\delta_jr_{ij}[1]=r_{ij}[1]\delta_i,
\]
and the opposite ordered products do not survive. Disjoint-support terms commute, while overlapping spoke terms vanish: their underlying permutation differs from the rank-three top on these coordinates. Consequently
\[
 [\mathcalsmall{a}_i,u_{\delta_j}]
       =-u_{\delta_ir_{ij}[0]},\qquad
 [u_{\delta_i},\mathcalsmall{a}_j]
       =u_{\delta_ir_{ij}[0]}.
\]
Both products $u_{\delta_i}u_{\delta_j}$ vanish. A surviving term would have noncrossing rank four but support on three coordinates, contradicting rank--codimension equality in \Cref{lem:geometric-parabolic-marking}. This proves commutativity. Conjugation by $c$ rotates the row images; at the center it rotates all spoke colors and their common dihedral top together. Every row occurs $K$ times in the $n$-fold rotation product of $\mathcalsmall{q}_1\cdots\mathcalsmall{q}_K$, proving its norm formula. Finally, each prefix extends by the remaining reflection units to a word with image $\zeta_{c^{-1}}$. \Cref{lem:reflection-unit-coefficient-monotonicity} gives its multiplicity-free coefficients.
\end{proof}

\begin{proposition}\label{prop:zero-one-monomial-seeds}
For both monomial families, at every allowed least parameter $p=mK+1$, the first $K$ rows of~\eqref{eq:zero-one-monomial-rows} give the projection of a positive $c$-combinatorial rational word. Their noncrossing coefficients are zero or one, and their supports nest as $K$ increases.
\end{proposition}
\begin{proof}
For $K=0$ take the empty word. For $K\geq1$, use the first $K$ rows of~\eqref{eq:zero-one-monomial-rows} as the target. Each noncrossing rim orbit has size $n$ and contributes $K$ positions. In the annular family the same holds for the coordinate orbit. In the centered family put $g\defeq\gcd(m,n+1)$. Conjugation by $c^n$ changes a spoke color by $n+1$, so there are $g$ spoke orbits of size $nm/g$, each contributing $Km/g$ positions. These are the required budgets $|O|(p-1)/h$. Insert the crossing positions with their annular budgets. Their images are $1$. The target has the required norm by~\Cref{lem:zero-one-monomial-rows}. We construct transfers whose supporting words use at most one label per rim orbit and whose coordinate and spoke labels fit the indicated budgets. Fix an irreducible noncrossing parabolic of rank at least two.

Measure angles in steps between successive outer points. In a balanced block, the angular span of the outer points is less than $n$. For a block avoiding the center, its convex hull avoids the origin by disjointness from its scalar translates. In an open semicircle containing the block, a span larger than $n$ would make the closing chord cross its translate by $n$ steps. Equality would put two colors of one coordinate in the same block. For a block containing the center, use the containing polygon on the center and $n$ consecutive outer points in \cite[Definition~1.18 and Lemma~1.19(ii)]{BessisCorran2006}. A chord of angular length $e<n$ belongs to the orbit
\[
 O_e=\{r_{ij}[0]:j-i=e\}\cup\{r_{ij}[1]:j-i=n-e\}.
\]
Indeed the phase labels of the colored points are $i-nb_i$, so the two possible lengths for $i<j$ are $j-i$ at color difference $0$ and $n-(j-i)$ at color difference $1$. In particular, a fan from an extreme point uses distinct rim orbits.

Write $x_1,\ldots,x_k$ for the outer points of a balanced block in angular order. Its cycle on consecutive points can be factored by successively removing either extreme: the closing edge of the remaining points is the next factor, and can be taken first or last according to which extreme is removed. This follows from
\[
 (x_i\ \cdots\ x_j)
  =(x_i\,x_j)(x_i\ \cdots\ x_{j-1})
  =(x_{i+1}\ \cdots\ x_j)(x_i\,x_j).
\]
Conjugation by the diagonal matrix of the colors gives the same identities on a colored block. The resulting edge lengths strictly decrease during removal, which can stop at any prescribed consecutive pair.

The active reflections of a balanced block are its boundary edges. Indeed, deleting a transposition cuts the cycle into two arcs, and one arc must be a singleton for the cofactor to be irreducible. In a balanced block avoiding the center, connect each consecutive edge $e_i=(x_i\,x_{i+1})$ to the closing edge $L=(x_1\,x_k)$. If they meet, take the fan from their common vertex and apply \Cref{lem:anchored-hurwitz-unit-transfer}. Otherwise, the product $Le_i$ deletes $x_k,x_i$ from the cycle. These two reflections commute, and their cofactor is a balanced cycle. Factor it by extreme removal down to the pair $x_{i-1},x_{i+1}$. Its edge lengths are strictly between those of $e_i$ and $L$. The resulting word fits the orbit budgets and gives the transfer by~\Cref{lem:commuting-end-transfer}.

In a balanced block containing the center, the cycle is $(0,x_1,\ldots,x_k)$. Write $s_1,s_k$ for its two boundary spokes. If $k=2$, the two-letter words $s_1 e_1$ and $e_1 s_k$ give the two transfers. Otherwise, for $i>1$, put the commuting pair $s_1,e_i$ first and factor its cofactor down to $x_{i-1},x_{i+1}$. For $e_1,s_k$, put the commuting pair last and factor its cofactor down to $x_1,x_3$. In each case the cofactor is a balanced cycle and its edge lengths are greater than that of the selected rim edge. Apply \Cref{lem:commuting-end-transfer}. The fan from $x_1$ also connects $e_1$ to $s_1$ by~\Cref{lem:anchored-hurwitz-unit-transfer}. Thus these graphs connect the active boundary reflections using edges between different orbits.

For an annular zero block, put the inverse coordinate reflection at $x_i$ first or last. Dividing out this reflection moves the unique color cut of the zero cycle to the edge entering or leaving $x_i$, respectively. The remaining balanced cycle thus starts or ends at $x_i$. Take the fan from $x_i$ in that cycle. Its rim orbits are distinct, and it connects the coordinate reflection to the outgoing or incoming boundary edge. Deleting the coordinate reflection gives a balanced cycle, and deleting the rim edge leaves a smaller zero block. Varying $i$ gives a connected alternating cycle on the active reflections. These are the coordinate reflections and the cyclic boundary edges, since deleting another rim edge splits off a nonsingleton balanced cycle.

For a centered zero block, relabel the outer indices in cyclic order as $1,\ldots,k$. First assume $k\geq2$ and $(m,k)\ne(2,2)$. Write its inverse Coxeter element as $\pi=\delta_1R$, with $R=(1\ \cdots\ k)$ and $\delta_i$ as above. On the outer coordinates put $D_i e_j\defeq\xi_m^{\mathbf1_{j\geq i}}e_j$ for $1\leq j\leq k$. The two balanced cofactors on the outer coordinates are
\[
 \delta_i^{-1}\pi=D_iRD_i^{-1},
 \qquad
 \pi\delta_i^{-1}=D_{R(i)}RD_{R(i)}^{-1}.
\]
Their colored orders start and end at $i$, respectively, so their fans from $i$ have distinct rim orbits. Use $\delta_i=r_{0i}[a]r_{0i}[a+1]$ first or last, for each $a\in\ZZ/m\ZZ$. Its spokes have different orbits if $g>1$, and fit the $Km$ positions of the single spoke orbit if $g=1$. Deleting a spoke leaves a balanced cycle, and deleting the rim end leaves a smaller zero block. Any other rim edge splits off a nonsingleton balanced cycle, so the spokes and boundary edges are all the active reflections. For $m>2$, both ends are unique. For $m=2$ the rim end is unique, and commuting the spokes lets either one serve as the other end. Thus each spoke connects to both incident rim edges, by the corresponding version of \Cref{lem:anchored-hurwitz-unit-transfer}.

The two small centered blocks can be checked directly. At $k=1,m>2$, the graph is the cycle of adjacent spoke colors, using the two-letter words for $\delta_i$. At $m=k=2$ the four spokes $A=r_{01}[0],B=r_{01}[1],C=r_{02}[0],D=r_{02}[1]$ are the active reflections, since each rim edge has reducible cofactor. Write $a=r_{12}[0],b=r_{12}[1]$. The inverse Coxeter element is $ABa$. The words $ABa,CDb$ give the edges $AB,CD$ by \Cref{lem:commuting-end-transfer}. The words $AaD,BaC,CbA,DbB$ give the other edges by~\Cref{lem:anchored-hurwitz-unit-transfer}. For $g=2$, keep the edges between the two spoke orbits, which form $K_{2,2}$. For $g=1$, all six supporting words fit the spoke budget.

Lift the transfers to positions and phases as in the proof of \Cref{cor:sparse-large-orbit-budgets}. Every supporting word fits the budgets after reserving the positions for its two ends. Edges between different orbits lift to complete bipartite graphs. These suffice except in the two small centered cases with $g=1$. The dihedral spoke orbit has at least three positions, so even with equal positions excluded each edge lifts to a connected graph. For $m=k=2$ and two positions, the lift of $K_4$ is its connected bipartite double cover, with phase copies. Thus the correction graphs are connected. The factors supplied by~\Cref{thm:annular-good-factorization} realize the row words. Multiplicity freeness and support inclusion follow from~\Cref{lem:zero-one-monomial-rows,lem:reflection-unit-coefficient-monotonicity}.

In real types $B_n$ and $D_{n+1}$, choose the simple word for $c$ with descending adjacent outer swaps followed by the first-coordinate flip or the two commuting spokes at the first outer coordinate, respectively. The last row then lists the inversions of $c$ in reverse order. Its pure dual lifts multiply to $\bc\B(c^{-1})$ \cite[Section~1.3.2]{DefantWilliams2026FullTwist}. Thus the first $n-1$ rows give the full-support choice at $p=h-1$ used in~\Cref{rem:forward-real-fuss}.
\end{proof}

\subsection{Exceptional rational constructions}
\label{subsec:constructions-by-type}
\label{subsec:classified-positive-seeds}

A full twist shift raises $p$ by $h$, so it suffices to give the least-parameter words. We use the generator numbering in~\cite{Michel2015CHEVIE}. The exceptional words and their coefficient checks are collected in~\cite[Positive words at the least parameters]{canonicalTraceChecks2026}.

\subsubsection{Known words in real type}

Besides the classical words of~\Cref{subsec:direct-family-constructions}, Defant and Williams~\cite[Section~7.5 and Table~1]{DefantWilliams2026FullTwist} give positive words for $F_4,E_6$ at $p=5,7$ and for $E_7$ at $p=7,11,13$. Their word for $E_7$ at $p=5$ and their non-Fuss $E_8$ words are signed. We give positive factorizations below. In rank one only residue $1$ is allowed, and powers of the scalar pure braid reflection suffice.

\subsubsection{Rank two}\label{subsec:rank-two-rational-target}

For rank two there is a direct coefficient construction. Write the degrees as $d<h$. The Fuss enumeration in~\Cref{thm:uniform-fuss-zeta-polynomial} gives $|\NC(W,c)|=2(h+d)/d$, so there are $m=2h/d$ noncrossing atoms. The reduced two-reflection factorizations of $c$ form one Hurwitz orbit~\cite[Section~7]{Bessis2015KPi1}, so their atoms have a cyclic order $t_{i+1}=t_i^{-1}c$, with indices modulo $m$. Conjugation by $c$ sends $t_i$ to $t_{i-2}$. In the inverse interval the only surviving ordered pairs are $(t_i^{-1},t_{i-1}^{-1})$. In the word $\overrightarrow{F}=(t_0,\ldots,t_{m-1})$, every atom occurs once, and only the first and last positions form a surviving pair. Thus $\prod_{i=0}^{m-1}(1+u_{t_i^{-1}})=\zeta_{c^{-1}}$.

The two Coxeter eigenvalues force $p\equiv1$ or $h-d+1\pmod h$ under~\eqref{eq:condition}. Negating these residues gives $h-1$ and $d-1$ under~\eqref{eq:opposite-coxeter-condition}. At an admissible $p=h-d+1$ take the first $m-2$ letters of $\overrightarrow{F}$ with $\epsilon=1$, and at an admissible $p=d-1$ take its first two letters with $\epsilon=-1$. In either case the length of the prefix $\overrightarrow{T}$ is $-2\epsilon$ modulo $m$. Conjugation by $c^\epsilon$ therefore starts the next copy at the first unread letter of the cyclic word, giving
\[
 \overrightarrow{T}\,\overrightarrow{T}^{c^\epsilon}\cdots
 \overrightarrow{T}^{c^{(h-1)\epsilon}}=\overrightarrow{F}^{\,p-\epsilon},
\]
since $h(m-2)/m=h-d$ and $2h/m=d$. The rotation product is $\zeta_{c^{-1}}^{p-\epsilon}$. Each noncrossing hyperplane orbit $O$ contributes $|O|(p-\epsilon)$ letters on the right. Rotation preserves $O$, so $\overrightarrow{T}$ contains $|O|(p-\epsilon)/h$ of its letters. For each crossing orbit $O$, insert the $|O|(p-\epsilon)/h$ positions supplied by~\Cref{thm:intro-hsop-braid}. Their images are $1$.

At $c^{-1}$, the only degree-two element, all phases of a position give the same node. The transfer between adjacent atoms can use any two distinct positions in their respective orbits, as in the rank-two proof of~\Cref{cor:sparse-large-orbit-budgets}. For odd $m$ all atoms are in one orbit, so the graph is complete. For even $m$ the two orbits consist of the even and odd indices, and the graph contains the complete bipartite graph on their positions. Both parity classes occur in each prefix. Thus~\Cref{thm:annular-good-factorization} realizes each word by a positive $c$-combinatorial factorization with the required braid conjugacy. At $p=1$ under~\eqref{eq:condition} take the empty word, and at $p=h-1$ under~\eqref{eq:opposite-coxeter-condition} take the full twist. Prefixing full twists gives the higher parameters.

\subsubsection{Higher-rank primitive groups}

Here are the realizations used in~\cite[Positive words at the least parameters]{canonicalTraceChecks2026} for the nonreal groups. We omit $p=1$ throughout. For $G_{24}$ at $9,11$, $G_{25}$ at $7$, $G_{27}$ at $19$, and $G_{32}$ at $13,19$, use the geometric sections of~\Cref{thm:intro-hsop-braid} and the comparisons of the noncrossing accesses with the dual lifts.

Write $(p-1)/h=a/d$ in lowest terms. Before separating the accesses, we use the disk parametrized by $F(z)=v+zw$ with $cw=\xi_h^p w$. For $G_{27}$ at $p=19$ we add the cubic term $\lambda z^3u$ with $cu=\xi_{30}^{25}u$. Since $3(19-1)\equiv25-1\bmod 30$, in all cases $F(e^{2\pi ia/d}z)=\xi_h^{-1}cF(z)$. Divide the disk into $d$ equal sectors with no contacts on their boundaries. The based boundary products $B_0,\ldots,B_{d-1}$ multiply to $\fulltwist$ and satisfy $\bc B_j\bc^{-1}=B_{j+a}$, with indices modulo $d$. Indeed, for a loop $\gamma$ at $v$, the homotopy $e^{2\pi is/h}\xi_h^{-1}c\gamma(t)$ identifies the rotated loop with $\bc\gamma\bc^{-1}$. Separating the accesses inside a sector preserves its boundary product~\cite[Positive words at the least parameters]{canonicalTraceChecks2026}. The $h$ successive conjugates of $B_0\cdots B_{a-1}$ therefore concatenate to $ha/d=p-1$ full turns, giving~\eqref{eq:complex-rational-norm}.

For $G_{32}$ at $7$, use the separate eight-factor word and its conjugator in the five-strand braid group.

For $G_{26}$ at $7,13$ and for $G_{29},G_{33},G_{34}$, use the prescribed reflection labels. The rotation products, orbit counts and correction graphs give the braid factorizations by~\Cref{thm:annular-good-factorization}. For $G_{26}$ at $7$ there is also a direct braid check.

In $G_{29}$ at $p=9$ each of the five noncrossing hyperplane orbits contributes two positions, so the connectivity checks at $9$ suffice for $13,17$ by~\Cref{lem:correction-graph-matching}(ii). In $G_{33}$ we check connectivity at $7$ directly. At $13$ take the forward word whose noncrossing labels begin $(22,11,1)$ in~\cite[Positive words for the opposite Coxeter power]{canonicalTraceChecks2026}. Its rotation product is $\zeta_{c^{-1}}^{12}$. Since $13-1=11+1$, each hyperplane orbit contributes the same number of positions as in the opposite word at $11$. Negating the phases as in the proof of~\Cref{lem:correction-graph-matching} and applying part~(i) therefore gives connectivity from the checked graphs at $11$.

In $G_{34}$ it suffices to have two positions in each orbit $O$ meeting the noncrossing atoms. At $p=13$ each such orbit has two positions, and the checks in~\cite[Correction by Hurwitz moves]{canonicalTraceChecks2026} verify connectivity in degrees two through six. Apply~\Cref{lem:correction-graph-matching}(ii) to any larger list.

For $H_4$ take $c=s_1s_2s_3s_4$. At $p=11$ only positions $7$ and $17$ of the twenty-letter word form a reduced noncrossing pair. At $p=19$ the $36$ letters and $39$ reduced noncrossing pairs have distinct products. Neither word has a reduced noncrossing triple. The fifteen-fold rotation products are $\zeta_{c^{-1}}^5$ and $\zeta_{c^{-1}}^9$, with five and nine positions in each hyperplane orbit, respectively~\cite[Positive words at the least parameters and Correction by Hurwitz moves]{canonicalTraceChecks2026}. Thus~\Cref{cor:sparse-large-orbit-budgets,thm:annular-good-factorization} realize these labels with multiplicity-free projection.

\subsubsection{Dual squares in type \texorpdfstring{$E_7$}{E7}}\label{sec:e7-canonical-obstruction}

The parameter $p=5$ in type $E_7$ requires changing an access, even though the resulting pure braid reflection has the same noncrossing image as the pure dual braid reflection.

\begin{proposition}\label{prop:e7-canonical-obstruction}
Fix a standard Coxeter element $c$ in type $E_7$ and its dual braid monoid, and write $\puret_t=\bt^2$ for its dual squares. No positive word $\purebeta$ in these squares, with repetitions allowed, satisfies
\[
 (\purebeta\bc)^{18}=\fulltwist^5.
\]
In particular, $\purebeta\bc$ cannot be conjugate to $\bc^5$. Thirteen dual squares and one pure braid reflection with a changed access give a positive factorization satisfying both~\eqref{eq:reflection-loop-image} and the required conjugacy.
\end{proposition}
\begin{proof}
Since $\bc^{18}=\fulltwist$, the proposed equality would give
\[
 \purebeta\purebeta^{\bc}\cdots\purebeta^{\bc^{17}}=\fulltwist^4.
\]
The $63$ hyperplanes form seven Coxeter orbits of length nine. Linking numbers force two letters from each orbit, fourteen in total.

Localize at an $A_2$ flat $F$ and label its hyperplanes $H_{12},H_{23},H_{13}$. The pure group is $\mathbb Z\times F_2$; modulo its third lower central subgroup,
\[
 [\purepair{1}{2},\purepair{2}{3}]_{\times}
 =[\purepair{2}{3},\purepair{1}{3}]_{\times}
 =[\purepair{1}{3},\purepair{1}{2}]_{\times}=z,
\]
where $z$ is central of infinite order. For words with the same linking vector, the contributions of the fixed accesses cancel, so equality forces equality of signed areas. For a word $w$ with successive hyperplane labels $H_i$, put
\[
 A_F(w)\defeq\sum_{i<j}\epsilon_F(H_i,H_j),\qquad
 \epsilon_F(H_{12},H_{23})
 =\epsilon_F(H_{23},H_{13})
 =\epsilon_F(H_{13},H_{12})=1,
\]
with $\epsilon_F$ skew symmetric and zero on other pairs. Indeed, an adjacent interchange changes the central exponent by $\epsilon_F$ and the area by $2\epsilon_F$.

Fix a word $u$ in dual squares for $\fulltwist$. The rotation word must satisfy $A_F=4A_F(u)$ at each of the $336$ localizations of type $A_2$. The enumeration in~\cite[$E_7$ at $p=5$ and $p=23$]{canonicalTraceChecks2026} leaves $38$ possible multisets of letters, $30$ squarefree and eight with repetitions. For each, the area equations are incompatible with a total order. The same check transports the obstruction to all $64$ distinct products in which each of the fixed simple reflections $s_1,\ldots,s_7$ occurs once.

For $c=s_5s_2s_3s_1s_4s_6s_7$, the word in~\cite[$E_7$ at $p=5$ and $p=23$]{canonicalTraceChecks2026} begins with thirteen dual squares.\chatm[car]{Same hyperplane. Same projection. I took the scenic route.} Only the last factor, a conjugate of $\bs_4^2$, requires a change of access. The computation expands this factor in signed dual squares to verify its projection and checks the braid conjugacy for the resulting fourteen factors. For any other standard Coxeter element, conjugate $c$ in $W$ and rescale the resulting regular eigenvector to the chosen basepoint. Transporting the accesses by the same linear map preserves the braid identity and carries the projections to one another by~\eqref{lem:conjugate-marking-kernel}.
\end{proof}

\subsubsection{Type $E_8$}
In $E_8$, the graph condition of \Cref{thm:annular-good-factorization} holds if for each hyperplane $c$-orbit $O$,
\begin{equation}\label{eq:e8-correction-capacity}
 \#\{i:H_i\in O\}\geq3.
\end{equation}
Degrees two and three use the uniform unit-transfer constructions, and degree eight uses~\eqref{eq:real-top-degree-capacity}. In degrees four through seven, the capacity check in~\cite[$E_8$ rotation products and transfers]{canonicalTraceChecks2026} supplies connected unit-transfer graphs with at most three supporting labels in each ambient orbit. Thus~\Cref{cor:sparse-large-orbit-budgets} applies. The eight orbits have size fifteen and occurrence count $(p-1)/2$; the least allowed $p>1$ is $7$.

The positive targets for $p=7,11,13,17,19,23$ are given in~\cite[$E_8$ rotation products and transfers]{canonicalTraceChecks2026}. The complementary-residue construction covers residue $29$. For $p=7$, write the supplied base word as $\purebeta=\mathbb A\mathbb B$, with $\mathbb A$ its first fifteen factors. Choose the Coxeter-twisted cut $\mathbb B\mathbb A^{\bc}$. Its braid identity is
\begin{equation}\label{eq:e8-zero-one-cut}
 (\mathbb B\mathbb A^{\bc})\bc
       =\mathbb A^{-1}(\purebeta\bc)\mathbb A.
\end{equation}
Conjugation preserves braid reflections, and covariance of $\pr_c$ preserves $c$-combinatoriality. Before the cut one noncrossing product occurs twice. After the cut the $39$ reduced noncrossing subwords, including the empty one, have distinct products. The same computation checks the rotation product and the hyperplane counts for each target, so~\eqref{eq:e8-correction-capacity} and~\Cref{thm:annular-good-factorization} give the positive factorizations.

\subsection{Multiplicity-free least-parameter words}\label{subsec:rational-verification-assembly}

\label{subsec:zero-one-seed-proof}

\begin{proof}[Proof of~\Cref{cor:least-parameter-positive-coverage}]
The type~$A$ and monomial words are multiplicity free by~\Cref{prop:type-a-nested-words,prop:zero-one-monomial-seeds}. In rank two the reflection labels in~\Cref{subsec:rank-two-rational-target} form a prefix of the full reflection order after we omit the crossing positions, which have identity image. In real type the reflection labels for $\fulltwist_{h-1}$ likewise form a subword of a full twist word by~\eqref{eq:real-inversion-factorization} and the calculation following~\eqref{eq:real-complementary-positive-norm}. In both cases~\Cref{lem:reflection-unit-coefficient-monotonicity} gives the claim. The empty word covers $p=1$.

For the remaining exceptional parameters, the coefficient check in~\cite[Positive words at the least parameters]{canonicalTraceChecks2026} verifies every coefficient of the chosen words and the completeness of the residue inventory. Together with $p=1$ and the real complementary residues, these cover every primitive well-generated group.

Prefixing a positive full twist word satisfying~\eqref{eq:reflection-loop-image} increases $p$ by $h$. The initial words therefore give positivity for every $p$ satisfying~\eqref{eq:condition}, and~\Cref{thm:intro-parking-subwords} gives the subword count.
\end{proof}

For every exceptional group other than $E_8$ we can choose the supports in~\Cref{thm:restricted-noncrossing-chains} to nest as $p_{\min}$ increases~\cite[Nested supports at the exceptional least parameters]{canonicalTraceChecks2026}. The computation checks inclusion, multiplicity freeness, orbit counts and rotation products. For the braid realizations use~\Cref{subsec:constructions-by-type}, with the $E_7$ correction graphs at $7,11,13$ and the twisted cut at $5$ verified in the same supplement entry.

In $E_8$ the same check gives nested supports at $1,7,11,13,17,29$. At $29$ we get the elements of full simple support as in~\Cref{rem:forward-real-fuss}. Each hyperplane orbit occurs $(p-1)/2$ times, so~\eqref{eq:e8-correction-capacity} and~\Cref{thm:annular-good-factorization} apply for $p>1$. It remains open whether we can include $19$ and $23$ simultaneously.
Complementing a chosen word as in~\eqref{eq:opposite-full-twist-pair} need not preserve positivity. Suppose $\fulltwist=\opptwist_{h-p}\fulltwist_p$ with both words positive and $c$-combinatorial. The full twist winds once around each hyperplane, so each occurs once. By~\Cref{cor:full-twist-word-el-shelling}, omitting the crossing positions gives a reflection EL-order. The increasing chain to $\pi$ starts with the first atom below $\pi$ in this order. Therefore $[\pi]\pr_c(\fulltwist_p)=1$ if and only if every atom below $\pi$ occurs in the second word.

For the above $E_8$ choice at $11$, the projection of $\fulltwist\fulltwist_{11}^{-1}$ has a coefficient $-1$ in degree two~\cite[Nested supports at the exceptional least parameters]{canonicalTraceChecks2026}. This rules out a positive $c$-combinatorial factorization of this particular complement at $19$.

\subsection{Dual \texorpdfstring{\eqref{eq:opposite-coxeter-condition}}{(C*)} factorizations}\label{subsec:opposite-factorization-constructions}

Inverting~\eqref{eq:opposite-rational-braid} and exchanging the factors gives $\opptwist_p\bc^{-1}\sim_{\BW}\bc^p$. Apply~\Cref{thm:annular-good-factorization} with $\epsilon=-1$. The required counts are $|O|(p+1)/h$ in each orbit $O$, and the rotation product with phase $c^{-1}$ is $\zeta_{c^{-1}}^{p+1}$.

\begin{proposition}\label{prop:explicit-monomial-opposite}
Let $m\geq2$ and $p=mK-1>0$. For $G(m,1,r)$ with $r\geq2$ and $\gcd(p,r)=1$, there is a positive opposite factorization with $K$ coordinate factors and $(p+1)(r-1)/2$ pair factors. For $G(m,m,r)$ with $r\geq3$ and $\gcd(p,r-1)=1$, the centered map gives such a factorization with $(p+1)r/2$ factors.
\end{proposition}
\begin{proof}
Put $n=r$ in the annular case and $n=r-1$ in the centered case, so the row word acts on $n$ moving coordinates. The colored-cycle criterion in~\Cref{prop:explicit-monomial-rational}, with total color minus one, gives these parameter conditions. Full twist shifts reduce to $1\leq K\leq n$; at $K=n$ use the full twist. For $2\leq K<n$, use the first $K$ rows in \eqref{eq:zero-one-monomial-rows}. Their commutativity and cyclic rotation give inverse norm $\zeta_{c^{-1}}^{mK}$. Their orbit budgets and the fan transfers are those in the proof of~\Cref{prop:zero-one-monomial-seeds}; negating phases preserves their connectivity. Insert the crossing positions with the remaining budgets and apply \Cref{thm:annular-good-factorization}.

For $K=1$ put $p=m-1$, $b_j\defeq\lfloor jn/p\rfloor$ for $j<p$ and $b_p\defeq n-1$. By the full-row calculation in~\Cref{prop:explicit-monomial-full-twist} on $b+1$ coordinates, $P_b\defeq\prod_{i=2}^{b+1}\purepair{1}{i}=\bs_1\cdots\bs_b\bs_b\cdots\bs_1$ is fixed by Artin word reversal $\rev$, with $P_0=1$. The affine-lift argument in~\Cref{prop:explicit-monomial-rational} gives $\mathbf r_p\bc\sim_{\BW}\bc^p$ for $\mathbf r_p\defeq\prod_{j=p-1,\ldots,1}(P_{b_j}\bs)$, since the congruence on $p$ enters only in the scan into pure factors.

Put $\mathbf d\defeq\rev(\bc)$, so $\mathbf d\bc=\bs P_{b_p}\bs$. In $\rev(\mathbf r_p)\mathbf d\bc=(\prod_{j=1}^p(\bs P_{b_j}))\bs$, move the copies of $\bs$ to the right, using $\bs^{m-1}P_{n-1}\bs=\purecoord{1}\bs^{-1}P_{n-1}\bs$ at the last row. By~\Cref{def:monomial-lifts} this gives
\begin{equation}\label{eq:monomial-opposite-first-word}
 \opptwist_p\defeq\rev(\mathbf r_p)\mathbf d\bc
 =\left(\prod_{j=1}^{m-2}\prod_{i=2}^{b_j+1}
       \purepair{1}{\xi_m^j i}\right)
       \purecoord{1}\prod_{i=2}^n\purepair{1}{\xi_m^{-1}i}.
\end{equation}
The first product uses only crossing mirrors, leaving the coordinate and fan of the first row of~\eqref{eq:zero-one-monomial-rows}. Reversing the conjugacy and cycling factors gives $\opptwist_p\bc^{-1}\sim_{\BW}\mathbf d^p\sim_{\BW}\bc^p$. For the last conjugacy, commuting nonadjacent letters gives $\mathbf d\mathbf t_n=\mathbf t_n\bc$ for $\mathbf t_n\defeq\bs\prod_{j=1}^{n-2}(\bs_j\cdots\bs_1\bs)$. The centered map replaces the coordinate factor by its $m$ dual spoke squares. The counts follow from $\sum_{j=1}^{p-1}b_j=(p-1)(n-1)/2$ at $K=1$ and from the orbit budgets otherwise.
\end{proof}

\begin{remark}\label{prop:uniform-real-closing-word}
In real type let $c=s_1\cdots s_r$ and $\mathbf d\defeq\B(c^{-1})$. For $(t_1,\ldots,t_r)=\invseq(c)$ the inversion factorization~\eqref{eq:real-inversion-factorization} at $w=c$ gives
\begin{equation}\label{eq:coxeter-inversion-pure-word}
 \bc\mathbf d=\puret_{t_r}\cdots\puret_{t_1}.
\end{equation}
If $\fulltwist_p\bc\sim_{\BW}\bc^p$ and reversing its Artin word fixes $\fulltwist_p$, then reversal gives $\mathbf d\fulltwist_p\sim_{\BW}\mathbf d^p$. Since the Coxeter braids $\mathbf d$ and $\bc$ are conjugate, $\opptwist_p\defeq\bc\mathbf d\fulltwist_p$ satisfies $\opptwist_p\bc^{-1}\sim_{\BW}\bc^p$. Prepending the displayed factors to a positive $c$-combinatorial factorization of $\fulltwist_p$ gives one for $\opptwist_p$. Reversing the reflection labels therefore appends $\invseq(c)$ to the reversed list for $\fulltwist_p$.
\end{remark}

\begin{proposition}\label{prop:opposite-factorization-existence}
For every $p>0$ satisfying~\eqref{eq:opposite-coxeter-condition}, there is a positive $c$-combinatorial word for $\opptwist_p$ with $\opptwist_p^{-1}\bc\sim_{\BW}\bc^{-p}$. We can choose the word so that the noncrossing subwords of its reversal form a pure, vertex-decomposable complex.
\end{proposition}
\begin{proof}[Construction of the opposite words]
The monomial families of rank at least three and the annular rank-two family are covered above. In rank one use $\opptwist_{kh-1}=\fulltwist^k$. The cyclic prefixes in~\Cref{subsec:rank-two-rational-target} cover all admissible rank-two parameters after full twist shifts. For $G(m,m,2)=I_2(m)$ the least opposite residues are $1,m-1$. Use $\bc\B(c^{-1})$ and $\fulltwist$, respectively, with the positive factorization in \eqref{eq:coxeter-inversion-pure-word} in the first case. For the nonreal primitive groups, the residue comparison in~\cite[Positive words for the opposite Coxeter power]{canonicalTraceChecks2026} checks the complete opposite inventory in \Cref{tab:coxeter-parameter-conditions}: there are $49$ least residues. Twenty use a positive full twist word, fifteen have checked literal braid factorizations, and five use a common geometric full frame. In a full frame $\fulltwist=\fulltwist_q\opptwist_{h-q}$, the standard conjugacy gives
\[
 \fulltwist_q\bc=\bg\bc^q\bg^{-1}
 \quad\Longrightarrow\quad
 \opptwist_{h-q}\bc^{-1}
   =(\bc\bg)\bc^{h-q}(\bc\bg)^{-1}.
\]
The checks retain the individual noncrossing accesses; crossing factors have image $1$.

The nine remaining cases are $G_{29}$ at $p=3,11$, $G_{33}$ at $p=5,11$, and $G_{34}$ at $p=5,11,17,23,29$. Put $q=h-p$. The computations in~\cite[Positive words for the opposite Coxeter power]{canonicalTraceChecks2026} give the positive target $\mathcalsmall{b}$ at $q$ and a positive reflection-unit word for $\mathcalsmall{a}=\zeta_{c^{-1}}\mathcalsmall{b}^{-1}$. The inverse rotation norm of $\mathcalsmall{b}^{-1}$ is the inverse of a cyclic permutation of the forward norm $\zeta_{c^{-1}}^{q-1}$. Since $\zeta_{c^{-1}}$ is central and rotation invariant by~\eqref{eq:nc-zeta-centrality}, the inverse norm of $\mathcalsmall{a}$ is $\zeta_{c^{-1}}^{h-(q-1)}=\zeta_{c^{-1}}^{p+1}$. The computation verifies both norms and the complement identity. The supplied orbit counts include the crossing positions.

For $G_{34}$ at $p=5$, we use three additional transfers in degree four and three in degree five~\cite[Positive words for the opposite Coxeter power]{canonicalTraceChecks2026}. Using different phases of a single position in a bracket allows us to transfer a unit between two basis elements in the same Coxeter orbit at that position.\chatm[right,magic]{I sent myself a unit. It arrived rotated.} By~\Cref{lem:annular-cut-motions} these changes are independent of the higher-degree errors. The graphs are connected, and \Cref{thm:annular-good-factorization} therefore gives a positive braid factorization for each of the nine targets. Full twist shifts cover all positive parameters in these residue classes.

We construct the remaining real words together with their vertex decompositions in~\Cref{subsec:opposite-topology-proof}.
\end{proof}

\subsection{Vertex decompositions of the opposite complexes}\label{subsec:opposite-topology-proof}

To finish the proofs of~\Cref{prop:opposite-factorization-existence,thm:opposite-purity}, {\sf chat} proves vertex-decomposability at the least parameters and on the lower intervals of a full twist word. The following two lemmas then give all full twist shifts.

\subsubsection{Adding full twist blocks}

\begin{lemma}\label{lem:descending-word-purity}
Let $B$ list the atoms of $[1,c^{-1}]_T$ in decreasing order for a reflection EL-order. For any reflection word $Q$ and any $\sigma\leq_Tc^{-1}$, every reduced subword of $BQ$ with product below $\sigma$ extends to a reduced subword with product $\sigma$.
\end{lemma}
\begin{proof}
Write the selected product as $\pi\nu$, with $\pi$ from $B$ and $\nu$ from $Q$. If $\pi\nu<_T\sigma$, take the first reflection $t$ of a reduced right complement in $\sigma$. Since $\pi\nu t=\pi(\nu t\nu^{-1})\nu$, insert $b=\nu t\nu^{-1}$ after the selected letters of $B$.

If the preceding selected letter $a$ of $B$ is smaller than $b$, replace $(a,b)$ by $(aba^{-1},a)$ and continue with the new letter $aba^{-1}$. Equal neighbors would contradict reducedness. The new pair is decreasing by uniqueness of the increasing rank-two factorization. Thus only the next gap to the left needs testing. The word remains reduced below $\sigma$, so the inserted letter occurs in $B$ at the resulting gap. All previously selected positions are retained. Repeat until the product is $\sigma$.
\end{proof}

\begin{lemma}\label{lem:opposite-full-twist-shifts}
Let $C\defeq c^{-1}$, and let $B$ list the atoms of $[1,C]_T$ in decreasing order for a reflection EL-order. Suppose that for every $x\leq_T C$, the reduced subword complex of $B$ in $[1,x]_T$ is vertex-decomposable. For any reflection words $P,Q$, the reduced subword complex of $PBQ$ in $[1,C]_T$ is pure of dimension $r-1$ and vertex-decomposable.
\end{lemma}
\begin{proof}
Induct on the number of positions outside $B$, simultaneously for every bound $x\leq_T C$. For $B$ alone, purity of dimension $\ell_T(x)-1$ follows from~\Cref{lem:descending-word-purity}. Otherwise take the last letter of $Q$ or the first letter of $P$, say $t$. If $t\not\leq_Tx$, its position is absent. Otherwise its deletion removes one position outside $B$. A remaining subword with reduced product $a$ belongs to the link precisely when $a\leq_Txt^{-1}$ for a last letter, or $a\leq_Tt^{-1}x$ for a first letter. The first test follows from conjugacy of $t^{-1}a^{-1}x$ and $a^{-1}xt^{-1}$, and the second from length additivity in $x=t(t^{-1}x)$. Both bounds lie below $x$ and have length $\ell_T(x)-1$. By induction the deletion and link are vertex-decomposable of dimensions $\ell_T(x)-1$ and $\ell_T(x)-2$, respectively, so the chosen position is a shedding vertex.
\end{proof}

\subsubsection{The least parameters}

For the first few rows of the monomial words, we will use the following comparison with ordinary subword complexes.

\begin{lemma}\label{lem:opposite-row-prefix}
Let $s_1\cdots s_N$ be a reduced word in a finite Coxeter group of rank $r$, whose first $r$ letters have product a Coxeter element $d$. Suppose the complex on its inversion sequence bounded by $d^{-1}$ is pure of dimension $r-1$. For each $r\leq j\leq N$, the complex on the first $j$ positions is the ordinary subword complex for
\[
  (s_1\cdots s_j,\ s_{r+1}\cdots s_j).
\]
In particular, every such prefix gives a vertex-decomposable complex.
\end{lemma}
\begin{proof}
Write $w=s_1\cdots s_N$. Deleting positions whose inversion labels have ordered product $\pi$ leaves the simple-letter product $\pi w$, by cancellation in the prefix-conjugation formula. Thus the rank-$r$ faces of the full word are the complements of reduced expressions for $d^{-1}w=s_{r+1}\cdots s_N$. Purity identifies the entire complex with the ordinary subword complex.

For a face supported on the first $j$ positions, its complement contains the whole suffix $s_{j+1}\cdots s_N$. We may require a reduced expression for $d^{-1}w$ in the complement to use that suffix. Indeed, $s_N$ is a right descent of the target. If the expression skips the last position, strong exchange lets us delete one of its letters and use the final $s_N$ instead. Strip the letter from both word and target and repeat. Conversely, appending the suffix to a reduced expression for $s_{r+1}\cdots s_j$ gives a reduced expression for $d^{-1}w$. Vertex-decomposability now follows from~\cite[Theorem~2.5]{KnutsonMiller2004}.
\end{proof}

For $m\geq1$, an $m$-diagonal of the polygon on $0,\ldots,mn+1$ is a nonboundary diagonal whose endpoints differ by $1$ modulo $m$. We use the following deletion order in type $A$ and in the centered family.

\begin{lemma}\label{lem:suffix-column-m-diagonals}
Suppose a set of $m$-diagonals contains the full fan at $0$ and, with each $(a,d)$ for $a>0$, every $m$-diagonal $(a',d)$ for $a<a'<d$. Its complex of noncrossing subsets is pure of dimension $n-2$ and vertex-decomposable.
\end{lemma}
\begin{proof}
For the fan alone the complex is a simplex. For $n=1$ the complex consists of the empty face.

Choose a column containing a nonfan diagonal and take its allowed diagonal $(a,d)$ of least positive start. Deletion preserves the hypotheses. The link is the join of the complexes on the two sides. On the side containing $0$, removing the vertices strictly between $a$ and $d$ preserves endpoint residues modulo $m$ and the fan at $0$. On the other side use the cyclic order $d,a,a+1,\ldots,d-1$. The column ending at $d$ supplies the full fan there, and the other columns retain their final segments. By induction the deletion has dimension $n-2$ and the two link factors have dimensions $t-2$ and $n-t-2$ when their polygons have $mt+2$ and $m(n-t)+2$ vertices. Thus the link has dimension $n-3$ and $(a,d)$ is a shedding vertex.\chatm[left,asleep]{I do most of my shedding on the sofa.}
\end{proof}

We use the following pairwise test both here and in the monomial families. In the indicated reading order, positions with inverse labels $t_1,\ldots,t_m\leq_Tc^{-1}$ form a noncrossing subword if and only if for every $a<b$,
\begin{equation}\label{eq:ordered-subword-pair-test}
 \EquationAlias{lem:ordered-nc-flag-complex}
 \EquationAlias{thm:reflection-subword-complex-enumeration}
 \ell_T(t_a t_b)=2,\qquad t_a t_b\leq_T c^{-1}.
\end{equation}
In real type this is the criterion of Stump, Thomas, and Williams~\cite[Proposition~4.1.2]{StumpThomasWilliams2025}, following Brady and Watt~\cite[Lemma~4.8]{BradyWatt2008}. The proof works in every interval $[1,\sigma]_T$ with $\sigma\leq_Tc^{-1}$. Every pair in a reduced noncrossing word passes the test. Conversely, the tests with $t_1$ put all later letters below $t_1^{-1}\sigma$. Each later pair product is the join of its letters by~\Cref{prop:nc-grading}, so the tail passes the test in $[1,t_1^{-1}\sigma]_T$. Induction on the length of the word completes the proof.

\begin{lemma}\label{lem:type-a-parking-polygon}
For the nested word in~\Cref{prop:type-a-nested-words}, the opposite word obtained using the Coxeter inversion sequence in~\Cref{prop:uniform-real-closing-word} gives a vertex-decomposable complex of dimension $n-2$.
\end{lemma}
\begin{proof}
The shifted Jucys--Murphy factors commute and each is an Artin palindrome, so their product is fixed by Artin reversal. Read the full block in~\eqref{eq:type-a-rational-word} backwards as $AB$ with $A=((12),(13),\ldots,(1\,n))$, and write $R$ for the reversed partial block. Appending $\invseq(c)=A$ gives $R(AB)^kA=RA(BA)^k$. Thus the least-parameter word $RA$ is followed by $k$ copies of the cyclically shifted full block, whose braid product is unchanged by centrality.

Put $m=k+1$. In $R(AB)^kA$, give $R$ color $k$ and the $k$ copies of $AB$ colors $k-1,\ldots,0$ in order. In the polygon on $0,\ldots,mn+1$, send $(ab)$ in color $j$ to $((a-1)m+j+1,(b-1)m+j+2)$, and the terminal $(1\,i+1)$ to $(0,im+1)$.

For disjoint reflection supports, incompatibility on either side means that the endpoints interlace. For $a<b<d$, the compatible ordered pairs are $(ab)(ad)$, $(ad)(bd)$ and $(bd)(ab)$. Substituting the three endpoints in the diagonal formula gives the same test. Copies of one reflection cross, and the terminal diagonal $(0,im+1)$ crosses the diagonal for $(ab)$ precisely when $a<i+1\leq b$. Thus the pair test in~\eqref{eq:ordered-subword-pair-test} identifies faces with noncrossing diagonals. The inequality defining the partial block in~\eqref{eq:type-a-rational-word} selects a final segment of the allowed starts in each column. The terminal positions give the full fan at $0$, so~\Cref{lem:suffix-column-m-diagonals} applies.
\end{proof}

\begin{proposition}\label{prop:centered-opposite-vertex-decomposable}
Let $W=G(m,m,r)$ with $m,r\geq3$. For every positive $p$ satisfying \eqref{eq:opposite-coxeter-condition}, there is a positive $c$-combinatorial factorization of $\opptwist_p$ satisfying \eqref{eq:opposite-rational-braid} for which $\Sub_c(\overleftarrow{\opptwist}_{\!p})$ is pure and vertex-decomposable.
\end{proposition}
\begin{proof}
Put $n\defeq r-1$ and $C\defeq c^{-1}$. In the coordinates of~\Cref{tab:appendix-monomial-conventions}, $C$ multiplies $e_0$ by $\xi_m$, sends $e_i$ to $e_{i+1}$ for $1\leq i<n$, and sends $e_n$ to $\xi_m^{-1}e_1$. By~\Cref{prop:explicit-monomial-opposite}, it suffices to use the first $K$ rows of \eqref{eq:zero-one-monomial-rows} for the least parameters $p=mK-1$, $1\leq K\leq n$, and then to use full twist shifts. At $K=1$ the separate word in \eqref{eq:monomial-opposite-first-word} has the same surviving row, up to cyclic relabeling of its spoke colors.

In the reversed word, the rows are read from $K$ to $1$. Row $i$ has the rim reflections $r_{ji}[0]$ for $j<i$ in decreasing $j$, then $r_{ij}[1]$ for $j>i$ in decreasing $j$, then the spokes $r_{0i}[a]$ in order $a=1,2,\ldots,m-1,0$. Crossing positions are omitted. We use the pair test in~\eqref{eq:ordered-subword-pair-test} to describe the graph. The phase of a cycle of a colored permutation is the sum of its colors modulo $m$. For distinct positions with labels $u,v$ in word order, the edge test is that $vuC$ has two phase-zero cycles. Indeed, $uv$ has reflection length two. The complement $vuC$ has two or four cycles, and in the latter case the center is fixed with phase 1. Since the total phase is zero, there are at most two phase-zero cycles. Two are necessary by the fixed-space dimension of the complement. They are sufficient because each phase-zero cycle factors in its codimension. If there are two other cycles, their phases are opposite, and multiplying by a reflection joining them gives a single phase-zero cycle. This gives a factorization of $vuC$ of length $r-2$.

For two spokes at the same row with colors $a,b$ in word order, the central phase in $vuC$ is $1+a-b$. At distinct rows the two phases are $a-b$ and $b-a$. Thus the spokes in each row form a path in the displayed order, and spokes from distinct rows are adjacent precisely when their colors agree.

For a rim reflection $r_{ij}[a]$, applying it to $C$ splits the rim cycle into $[i,j-1]$ of phase $-a$ and the complementary arc of phase $a-1$. A spoke applied next joins one arc to the center, so the edge test is that the untouched arc has phase zero. If the spoke acts first, cyclically permute the factors of the complement, conjugating the rim reflection by $C$ to make it act first. When $j=n$, the endpoint $n$ becomes the new first index $1$, and $Cr_{in}[a]C^{-1}=r_{1,i+1}[1-a]$. Otherwise both indices increase by one and the color stays the same. For two rim reflections, the second must split one of the rim arcs again. If $b$ is the color of the first and $a$ that of the second, the new arc away from the wrap has phase $-a$ or $b-a$, the latter when it contains the jump across the first cut. The remaining phase in the split arc is $a-b$, $a+b-1$, or $a-1$. In particular, every phase is $0$ or $\pm1$. These tests show that the rim edges are independent of $m$ and that the neighbors of a spoke among the rim vertices depend on its row alone.

\emph{The least parameters.} The graph on the rim positions and any consecutive pair of spoke colors agrees with the reversed-row graph at $m=2$, in type $D_r$. In that case let $Q$ be the Coxeter word whose rim simple reflections are written in decreasing order, followed by the two fork reflections $r_{01}[1],r_{01}[0]$. Its inversion sequence is the last reversed row. Conjugation by $C$ takes each reversed row to the next, up to interchanging its two commuting spokes. Thus $K$ reversed rows agree, up to conjugation and commuting exchanges, with the inversion sequence of $Q^K$. Here $Q^n$ is reduced for the longest element. It negates the rim coordinates and acts on the center by $(-1)^n$, so every positive root, whose larger-index coordinate is positive, becomes negative. The word has the same length as the longest element.

The complete reverse row word is pure by~\Cref{lem:descending-word-purity}. By~\Cref{lem:opposite-row-prefix}, the complex for two spoke colors is vertex-decomposable.

Begin with the last two spoke colors and add the preceding colors one at a time, each in increasing row order. The pair tests are invariant under a common cyclic shift of the spoke colors. We may therefore call the new color $1$. When we add $v=r_{0s}[1]$, color $1$ is still absent in the rows $i>s$. Only the next color in row $s$, color 1 in the smaller rows, and rim positions can occur in that link.

Move the prefix before $v$ to the end, replacing each moved label $t$ by $C^{-1}tC$. A subword of length $j$ with product $ta$ is reduced and noncrossing precisely when $\ell_T((ta)^{-1}C)=r-j$. This test is unchanged since the complements
\[
 (ta)^{-1}C=a^{-1}t^{-1}C,\qquad
 (a(C^{-1}tC))^{-1}C=C^{-1}t^{-1}Ca^{-1}C
\]
are conjugate. The link of $v$ is now the remaining word restricted to $[1,vC]_T$. The element $vC$ is a balanced cycle on
\[
 0,s,s+1,\ldots,n,1,\ldots,s-1.
\]
Put $b_0=0$, $b_i=2$ for $s\leq i\leq n$, and $b_i=1$ for $1\leq i<s$. In the basis $\xi_m^{b_i}e_i$ the cycle has no phases. Thus $r_{ij}[a]$ belongs to $[1,vC]_T$ precisely when $a=b_j-b_i$, which is $\mathbf1_{i<s\leq j}$ for a rim pair and $b_j$ for a spoke. Now index the positions of the cycle by $0,1,\ldots,n$ in the displayed order.

For the cycle indices, write
\[
 F_j\defeq ((j-1,j),\ldots,(0,j)),\qquad
 B_n\defeq ((n-1,n),\ldots,(1,n)),
\]
and let $T_a$ list the pairs on $1,\ldots,a$ by decreasing larger endpoint and then decreasing smaller endpoint. The link word is
\begin{equation}\label{eq:centered-spoke-link-word}
 (0,1)\ F_n F_{n-1}\cdots F_{n-s+2}\ T_{K-s}\ B_n.
\end{equation}
The next spoke in row $s$ supplies the first letter. Each unshifted row $i<s$ supplies its unphased pairs with smaller indices, its phased pairs with indices at least $s$, and its color-1 spoke, giving $F_{n-s+i+1}$. In each shifted row $i>s$, the original unphased pairs $r_{ji}[0]$ with $s<j<i$ are the only surviving labels. They give $(j-s,i-s)$ in $T_{K-s}$. The shifted rims of row $s$ all survive and give $B_n$. Indeed, $C^{-1}e_1=\xi_m e_n$ gives $C^{-1}r_{1j}[a]C=r_{j-1,n}[1-a]$ at the wrap.

Map the positions of \eqref{eq:centered-spoke-link-word} to diagonals of the polygon with vertices $0,1,\ldots,n+2$. Send the initial position to $(0,2)$, a middle position $(ij)$ to $(i+1,j+2)$, and a final position $(in)$ to $(0,i+2)$. For two middle positions with disjoint supports, crossing is the interlacing test in absolute order. With three labels $a<b<d$, the ordered pairs $(bd)(ad)$ and $(ad)(ab)$ give the increasing cycle $(abd)$, and $(bd)(ab)$ gives its inverse and is the crossing pair. A middle position $(ab)$ is incompatible with a final $(in)$ precisely when $a\leq i<b$. The initial position is incompatible precisely with middle positions of smaller label $0$. The initial and final positions give the complete fan at 0.

For a fixed larger label $j$, the middle positions contain all smaller labels, all positive smaller labels, or none. Indeed, the columns in the $F_j$ have $j\geq n-s+2$, whereas $T_{K-s}$ has $j\leq K-s\leq n-s$. By flagness and the suffix-column lemma in \Cref{lem:suffix-column-m-diagonals} for ordinary diagonals, the link is pure of dimension $r-2$ and vertex-decomposable. The previous complex is the deletion and has dimension $r-1$ by induction. Therefore the new position is a shedding vertex. This proves the claim for the least parameters.

\emph{Full twist shifts.} Use the full centered row block with $K=n$. Its forward product is $\zeta_{c^{-1}}$ by~\Cref{lem:zero-one-monomial-rows}, so~\Cref{rem:increasing-el-criterion} gives a reflection EL-order. Realize it by~\Cref{prop:uniform-combinatorial-full-twist}. For~\Cref{lem:opposite-full-twist-shifts}, we check vertex-decomposability in each lower interval. The parabolic components split the interval by~\Cref{lem:geometric-parabolic-marking}, and the corresponding complex is the join of the component complexes.

A zero block must contain the center. Otherwise its component element $y$ is supported on a set $J$ of rim coordinates and has rank $|J|$. Each outer cycle of $y^{-1}C$ meets $J$, so there are at most $|J|$ such cycles. Their total phase is $-1$, and the center has phase 1. Thus $\dim V^{y^{-1}C}\leq |J|-1$, contrary to $y\leq_T C$. For a zero block with rim indices $i_1<\cdots<i_k$, its local inverse Coxeter element cycles these indices with phase $-1$ at the wrap and has phase 1 at the center. The complement in $C$ has phase-zero cycles on the intervening arcs and the center. This verifies that the element is below $C$, so its fixed flat identifies it. The row block restricts to the full centered row block on these indices. This is vertex-decomposable by the least-parameter argument, with a single spoke path when $k=1$.

For a balanced block, subtract the phase of its first rim index from all the phases $b_i$ in~\Cref{subsec:zero-one-monomial-targets}. For increasing rim indices $i<j$ the difference $b_j-b_i$ is $0$ or $1$. Comparing with the first gives $b_i\in\{0,1\}$. Since $m\geq3$, a $1$ followed by a $0$ would give the forbidden difference $-1$. When both phases occur, write $A$ for the initial segment of phase $0$ and $B$ for the final segment of phase $1$. If all phases agree, take $A=\varnothing$ and put all rim indices in $B$. The balanced cycle is increasing on the rim. Indeed, in the original coordinates, its complement has phase-zero intervening arcs, except a phase-$-1$ arc at the transition from $A$ to $B$ or at the wrap if $A=\varnothing$. If the block contains the center, insert it before the first index of $B$, joining the phase-$-1$ arc to the center in the complement. These complements factor in their codimension by the cycle argument above. Thus the cycles are below $C$ and their fixed flats identify them.

Treat the center, when present, as the first element of $B$. After removing the phases, the restricted word has decreasing rows in $B$, each with a fan through the smaller indices in $B$, then decreasing rows in $A$, each with a fan through the smaller indices in $A$ followed by all of $B$ in decreasing order. These are the inversion labels of a reduced longest word $Q$ for the simple system whose initial wire order is
\[
 [B\text{ decreasing},A\text{ increasing}].
\]
The first group of rows reverses the $B$ wires. Each successive $A$ wire crosses the smaller $A$ wires and all $B$ wires. This reverses the entire order with each pair crossing once. If the block has $l$ wires and $b=|B|$, its balanced cycle $x$ has inverse $(s_1\cdots s_{b-1})(s_{l-1}\cdots s_b)$ in this simple system. By~\Cref{lem:descending-word-purity}, the complex is pure. Its facets therefore have complementary reduced word for $xw_0$, whose Coxeter length is $|Q|-(l-1)$. It is the ordinary subword complex for $(Q,xw_0)$ and is vertex-decomposable.

Joins of vertex-decomposable complexes are vertex-decomposable, as follows by taking a shedding vertex in either factor. Thus the full centered row block satisfies the hypotheses of \Cref{lem:opposite-full-twist-shifts}. Prefixing the braid word by a full twist appends this block to the reversed word. This proves the result at every admissible parameter.
\end{proof}

\begin{proof}[Proof of~\Cref{thm:opposite-purity,prop:opposite-factorization-existence}]
In rank one the complex is a nonempty set of vertices. In rank two the inverse labels of the cyclic word $\overrightarrow{F}$ in~\Cref{subsec:rank-two-rational-target} give a reflection EL-order, since the unique increasing pair starts with its least label. Its reversal gives a path at $p=h-1$ and the reversed two-letter prefix at $p=d-1$ gives an edge. Deleting an end vertex gives a vertex decomposition of a path. The full block in a reducible rank-two interval gives an edge, and on a rank-one interval it gives a vertex. Thus~\Cref{lem:opposite-full-twist-shifts} supplies all higher parameters.

\medskip\noindent\emph{The family $G(m,1,r)$.}
Write $p=mK-1$. The positive seed at $K=1$ in \eqref{eq:monomial-opposite-first-word} has $r$ noncrossing positions. These form a simplex, since the top face count is one by \Cref{prop:opposite-coxeter-subwords}. For $2\leq K\leq r$ use the first $K$ rows in~\eqref{eq:zero-one-monomial-rows}. As in the proof of~\Cref{prop:explicit-monomial-full-twist}, the coordinates $y_i=x_i^m$ give the same quotient discriminant, tunnels and Coxeter braid for $G(m,1,r)$ and $B_r$. By~\cite[Theorem~7.12]{Bessis2015KPi1}, a sequence of dual atoms extends to a reduced factorization of the Coxeter element in one group if and only if it does in the other. Inverting and reversing gives the same ordered face test on inverse atoms.

In $B_r$ let $Q=s_{r-1}\cdots s_1D_1$ be the simple word for $c_B$, with $D_i$ the sign change at $i$. The reversed active row at $i$ consists of
\[
 (i-1,i),\ldots,(1,i),\quad
 (i,-r),\ldots,(i,-(i+1)),\quad D_i .
\]
The row at $r$ is $\invseq(Q)$. Conjugation by $c_B^{-1}$ takes the row at $i$ to the row at $i+1$, cyclically, since $c_Be_1=-e_r$ and $c_Be_i=e_{i-1}$ for $i>1$. Consequently the reversed first $K$ rows, after conjugation by $c_B^K$, are $\invseq(Q^K)$.

The word $Q^r$ is reduced for the longest element $c_B^r=-I$. The full row word is pure by~\Cref{lem:descending-word-purity}, so~\Cref{lem:opposite-row-prefix} gives vertex-decomposability.

For full twist shifts use the reflection order of a bipartite Coxeter element conjugate to $c_B^{-1}$. This is an EL-order by~\cite[Theorem~4.2]{AthanasiadisBradyWatt2005}. Read in reverse, its complex on each lower interval is the corresponding $\Delta_+(x)$ in~\cite[Theorem~2.3 and Remark~3.4]{AthanasiadisTzanaki2008}, which is vertex-decomposable. Transport the order to $G(m,1,r)$ and realize it by~\Cref{prop:uniform-combinatorial-full-twist}. The shift lemma now treats every $p$.

\medskip\noindent\emph{The family $G(m,m,r)$.}
Apply~\Cref{prop:centered-opposite-vertex-decomposable}.

\medskip\noindent\emph{Nonreal exceptional groups.}
Use the positive factorizations constructed in~\Cref{subsec:opposite-factorization-constructions}. The computational supplement~\cite[Faces and topology of the opposite complexes]{canonicalTraceChecks2026} checks all $49$ least positive residues in the $20$ groups. For each chosen word it enumerates the accepted reduced subwords of the reversed word and checks a vertex decomposition by recursively verifying the deletions and links. The same check on the chosen full twist blocks yields vertex decompositions on all lower intervals. Apply~\Cref{lem:opposite-full-twist-shifts} for the remaining parameters.

\medskip\noindent\emph{Real type.}
The type~$A$ choices are given in~\Cref{lem:type-a-parking-polygon}. Types $B$ and $D$ are the $m=2$ cases of the row arguments above, using the bipartite orders for the full twist shifts. For the remaining least parameters in $F_4,E_6,H_4,E_7,E_8$, the words and vertex decompositions are given in~\cite[Least parameters in real exceptional type]{canonicalTraceChecks2026}. For $F_4,E_6$ the checked Defant--Williams words are fixed by Artin reversal, so~\Cref{prop:uniform-real-closing-word} applies. For the other words, the same supplement entry checks the inverse rotation products and orbit counts. The counts satisfy~\Cref{cor:sparse-large-orbit-budgets} in $H_4$ and at $E_7,p=13$, and~\eqref{eq:e8-correction-capacity} in $E_8$. For $E_7,p=5,7,11$, use~\eqref{eq:real-top-degree-capacity} in top degree. The checked supporting words from~\Cref{lem:anchored-hurwitz-unit-transfer} use at most three labels per orbit in degrees four through six, and words of degree at most three already fit. Thus~\Cref{thm:annular-good-factorization} realizes the targets. The choice matters. Other words give a nonpure complex in $G_6$ at $p=11$ and a pure nonshellable complex in $H_4$ at $p=19$~\cite[Faces and topology of the opposite complexes and Least parameters in real exceptional type]{canonicalTraceChecks2026}.

At $p=1$, use the inversion word of~\Cref{prop:uniform-real-closing-word} with the empty $\fulltwist_1$ word. The whole word has reduced product $c^{-1}$, so its complex is a simplex. Use the full and positive Fuss choices in~\Cref{subsec:subword-kirkman}. For all other parameters, start at the least positive residue and prepend full twist blocks with a bipartite reflection order. On every lower interval the reversed block is vertex-decomposable by the same Athanasiadis--Tzanaki result used above, so~\Cref{lem:opposite-full-twist-shifts} applies.
\end{proof}

\subsubsection{Arbitrary full twist orders}\label{subsec:arbitrary-full-blocks}

\begin{proposition}\label{thm:arbitrary-full-blocks}
Let $B$ be a complete decreasing block in a reflection word. The complex of reduced subwords of this word below $c^{-1}$ is pure and homotopy equivalent to a wedge of $(r-1)$-spheres indexed by the facets disjoint from $B$. For a reversed opposite rational word containing such a block the number of spheres is $h_r$ in~\eqref{eq:opposite-top-h}. For a concatenation of $k\geq1$ complete decreasing blocks, with their orders chosen independently, the number is
\[
  \prod_{i=1}^r\frac{kh-d_i}{d_i}.
\]
\end{proposition}
\begin{proof}
Put $C\defeq c^{-1}$. A single vertex is nonevasive, as is a complex admitting a vertex whose deletion and link are both nonevasive. Such a complex collapses to a point: lift the collapses of the link to the cone on the deleted vertex, remove the remaining edge with that vertex, and then collapse the deletion.

Restrict a complete decreasing block to the atoms below $1<\sigma\leq_T C$ and let $t$ be the last letter of a nonempty prefix. Its link is the preceding prefix restricted to the atoms below $y\defeq\sigma t^{-1}$. If the prefix has at least two letters, this link is nonempty. Indeed $t$ cannot divide $y$, since otherwise $\sigma$ would have a reduced word ending in $tt$. If all atoms below $y$ were smaller than $t$, the increasing word for $y$ followed by $t$ would be the increasing word for $\sigma$. But that word ends in the greatest atom below $\sigma$, by the same argument applied to the greatest atom. Thus the link contains an earlier letter. It is itself a nonempty prefix in the smaller interval $[1,y]_T$. Induction on the rank for the link and on prefix length for the deletion proves nonevasiveness.

Remove the faces of size $r$ disjoint from $B$, keeping their boundaries. We show that the remaining complex is nonevasive. For $B$ alone this was just proved. In rank one we retain the unique vertex of $B$. Otherwise take an end letter outside $B$, discarding it if it gives no vertex. Its deletion and link retain $B$ restricted to their respective intervals by the end-letter calculation in~\Cref{lem:opposite-full-twist-shifts}. The same induction from~\Cref{lem:descending-word-purity} gives purity. The removed facets are precisely the facets of the deletion disjoint from $B$ and the cones on the facets of the link disjoint from $B$. Since every face of the link has smaller dimension than the facets of the deletion, the remaining deletion and link are the two nonevasive complexes obtained by induction. Collapsing the contractible remainder to a point gives one sphere for each removed facet.

The reduced Euler characteristic gives $h_r$ spheres. By~\Cref{prop:uniform-combinatorial-full-twist}, each decreasing block is the reversal of a positive full twist word after omitting the crossing positions, which never occur in a face. Thus for $k$ blocks we may take $p=kh-1$ in~\eqref{eq:opposite-top-h}, giving the displayed product.
\end{proof}

\label{page:technical-appendices-end}

\makeatletter
\def\toclevel@section{0}
\makeatother
\bibliographystyle{amsalpha}
\bibliography{references}
\end{document}